\documentclass{amsart}
\ifdefined\pdfinfoomitdate\pdfinfoomitdate=1\fi
\ifdefined\pdftrailerid\pdftrailerid{}\fi
\ifdefined\pdfsuppressptexinfo\pdfsuppressptexinfo=15\fi
\usepackage[T1]{fontenc}
\usepackage[utf8]{inputenc}
\usepackage{lmodern}
\usepackage{amsmath,amssymb,amsthm,mathtools,mathrsfs}
\usepackage{microtype,enumitem,booktabs,array,needspace,capt-of}
\usepackage{xurl}
\usepackage[hidelinks]{hyperref}
\usepackage[nameinlink,noabbrev]{cleveref}
\numberwithin{equation}{section}
\newtheorem{theorem}{Theorem}[section]
\newtheorem{proposition}[theorem]{Proposition}
\newtheorem{lemma}[theorem]{Lemma}
\newtheorem{corollary}[theorem]{Corollary}
\theoremstyle{definition}

\theoremstyle{remark}
\newtheorem{remark}[theorem]{Remark}
\newcommand*{\keepstatementhead}[1]{\AddToHook{env/#1/before}{\Needspace{6\baselineskip}}}
\keepstatementhead{theorem}\keepstatementhead{proposition}\keepstatementhead{lemma}
\keepstatementhead{corollary}\keepstatementhead{remark}\keepstatementhead{definition}\keepstatementhead{example}
\crefname{theorem}{Theorem}{Theorems}
\crefname{proposition}{Proposition}{Propositions}
\crefname{lemma}{Lemma}{Lemmas}
\crefname{corollary}{Corollary}{Corollaries}
\crefname{definition}{Definition}{Definitions}
\crefname{remark}{Remark}{Remarks}
\crefname{section}{Section}{Sections}
\crefname{table}{Table}{Tables}
\crefname{appendix}{Appendix}{Appendices}
\newcommand{\N}{\mathbb N}
\newcommand{\Z}{\mathbb Z}
\newcommand{\R}{\mathbb R}
\newcommand{\Q}{\mathbb Q}
\newcommand{\C}{\mathbb C}
\newcommand{\Sx}{\mathscr S}
\newcommand{\St}{\widetilde{\mathscr S}}
\newcommand{\Prb}{\mathbb P}
\newcommand{\E}{\mathbb E}
\newcommand{\muG}{\mu_{\mathrm G}}
\newcommand{\muh}{\widehat\mu}
\newcommand{\hG}{h_{\mathrm G}}
\newcommand{\sigG}{\sigma_{\mathrm G}}
\newcommand{\cstar}{c_*}
\newcommand{\ccut}{c_{\mathrm{cut}}}
\newcommand{\PP}{\mathcal P}
\newcommand{\pressure}{\mathfrak p}
\newcommand{\ent}{\mathcal H}
\newcommand{\TV}{d_{\mathrm{TV}}}
\newcommand{\Law}{\mathcal L}
\newcommand{\Lip}{\operatorname{Lip}}
\newcommand{\vol}{\operatorname{vol}}
\newcommand{\Poi}{\operatorname{Poi}}
\newcommand{\PRM}{\operatorname{PRM}}
\newcommand{\1}{\mathbf 1}
\newcommand{\dd}{\,\mathrm d}
\newcommand{\doi}[1]{\href{https://doi.org/#1}{\nolinkurl{#1}}}
\DeclareMathOperator{\gcdop}{gcd}
\newcommand{\etad}{\eta^{\vee}}
\newcommand{\norm}[1]{\lVert#1\rVert}
\newcommand{\abs}[1]{\lvert#1\rvert}

\DeclareMathOperator{\Var}{Var}
\newcommand{\varR}{\operatorname{var}_{\R}}
\DeclareMathOperator{\supp}{supp}

\DeclareMathOperator{\diag}{diag}
\DeclareMathOperator{\SL}{SL}

\hypersetup{pdftitle={A Total-Variation Cutoff for Continued-Fraction Words in Hickerson's Ensemble},pdfauthor={Guan Huang},pdfsubject={Gauss word laws, denominator tails, and signed errors at integer depths}}
\title[Cutoff for continued-fraction words]{A Total-Variation Cutoff for Continued-Fraction Words in Hickerson's Ensemble}
\author{Guan Huang}
\date{}
\begin{document}
\begin{abstract}
Choose a triple of positive integers \((m,q,k)\) uniformly subject to
\(|q-k|<2m\) and nonsquare height \(d=m^2+kq\le X\), with or without
the restriction \(\gcd(m,q,k)=1\). Write the reduced quadratic
irrational as \((\sqrt d+m)/q=[A_1;A_2,\ldots]\). For each ensemble
let \(D_X(n)\) denote the total variation distance between the law of
\((A_1,\ldots,A_n)\) and the stationary Gauss law on \(n\) digits.

We prove a Gaussian cutoff for both ensembles. Put \(L=\log X\), \(\ccut=9\log2/\pi^2\) and
\(s_n=(n-\ccut L)/\sqrt L\). As \(X\to\infty\),
\[
 D_X(n)=\Phi(\gamma s_n)+O(L^{-1/2})
\]
uniformly in \(n\ge1\), where \(\Phi\) is the standard normal
distribution function and \(\gamma>0\) is an explicit constant.

Let \(q_n\) be the \(n\)th convergent denominator under Gauss
measure \(\muG\). The tail probability \(\muG\{q_n>X^{3/4}\}\)
approximates \(D_X(n)\) with the same uniform error bound.
For every fixed \(S>0\) and all sufficiently large \(X\),
\[
 \muG\{q_n>X^{3/4}\}<D_X(n)<\Phi(\gamma s_n)
 \qquad (|s_n|\le S).
\]
Here both gaps are uniformly of order \(L^{-1/2}\).
We compute their leading terms using the expected relative shortfall
of lattice-point counts in square pyramids. For a Haar-distributed
unimodular lattice in \(\R^3\), we count all nonzero vectors or only
primitive vectors according to the ensemble. The second gap also
involves an Edgeworth correction for \(2\log q_n\) and a change of scale.

We prove moderate-deviation estimates and extend the Gaussian profile to
\(X<d\le X+H\) with \(H\asymp X\) and \(H\le X\).
For \(d\le X\) and \(n=\lfloor c\log X\rfloor\), the points
\((j/n,A_j\log2/n)\) with \(A_j\log2/n>\delta\) admit a Poisson
approximation on the same grid with total variation error
\(O(1/\log X)\) whenever \(0<c<\ccut\) and \(\delta>0\) are fixed.
\end{abstract}
\maketitle
{\fontencoding{OT1}\footnotesize\tiny}

\setcounter{tocdepth}{2}
\tableofcontents
\clearpage

\section{Introduction and principal results}\label{sec:introduction}

\subsection{The sampling laws and the denominator threshold}\label{sec:ensemble}
A real quadratic irrational $z$ is reduced if $z>1$ and its conjugate
$z'$ lies in $(-1,0)$. Its regular continued fraction is then purely
periodic \cite[p.~429, (2)]{Hickerson1973}. We choose a triple
$(m,q,k)$ uniformly from one of the sets in
\eqref{eq:ensemble}--\eqref{eq:primitiveensemble}. Its height
$d=m^2+kq\le X$ is nonsquare. We read the first $n$
digits of the reduced irrational $z=(\sqrt d+m)/q$, starting with
its integer part and repeating the period as necessary. We call the
word length $n$ the \emph{depth}.
As $X\to\infty$, how fast can $n=n(X)$ grow while the total variation
distance from the stationary Gauss word law still tends to zero?
Over what range of depths does the distance rise from zero to one?
Total variation controls every event determined by the word, including
the occurrence of a given block and the position at which the largest
digit first occurs.

For both ensembles the distance has a Gaussian transition centered at
$(9\log2/\pi^2)\log X$, with a window of order $\sqrt{\log X}$.
The key step is to compare the distance at every depth $n$ with the
Gauss probability that the $n$th convergent denominator exceeds $X^{3/4}$.
In the cutoff window we compute the leading correction to this
probability using lattice counts in square pyramids.

Throughout, $\N=\{1,2,\ldots\}$ and unsubscripted logarithms are natural.
For real $X\ge2$, put
\begin{align}
 \St_X&=\{(m,q,k)\in\N^3:m^2+kq\le X,\quad q-2m<k<q+2m\},\label{eq:auxensemble}\\
 \Sx_X&=\{(m,q,k)\in\St_X:m^2+kq\quad\text{is not a square}\},\label{eq:ensemble}\\
 \Sx_X^{\mathrm{prim}}&=\{(m,q,k)\in\Sx_X:\gcdop(m,q,k)=1\}.\label{eq:primitiveensemble}
\end{align}
We call the triples in $\Sx_X$ \emph{states}. In auxiliary counts
we also allow states of square height, as in $\St_X$.
Since $k=(d-m^2)/q$, the
triples at a fixed nonsquare height correspond exactly to Hickerson's
pairs $(m,q)\in\N^2$ with $m<\sqrt d$, $|q-\sqrt d|<m$ and
$q\mid(d-m^2)$ \cite[\S2, p.~431]{Hickerson1973}.
We call the uniform law on $\Sx_X$ the \emph{all-state ensemble}
(Hickerson's ensemble). Conditioning on $\gcdop(m,q,k)=1$ gives the
\emph{primitive ensemble}.
For $S=(m,q,k)\in\Sx_X$, define
\begin{equation}
 z(S)=\frac{\sqrt d+m}{q},\qquad x(S)=\frac1{z(S)},\qquad
 A_j(S)=a_j(x(S)),\label{eq:digits}
\end{equation}
where $x=[0;a_1(x),a_2(x),\ldots]$ denotes the regular continued
fraction of an irrational $x\in(0,1)$. The inequalities
$\sqrt d-m<q<\sqrt d+m$ give $z(S)>1$ and
$-1<z'(S)=(m-\sqrt d)/q<0$. Thus $z(S)$ is reduced and
$A_1(S)=\lfloor z(S)\rfloor$. Arithmetic reduction shifts its digit
sequence by one place (\cref{prop:reduction}).

Each reduced quadratic irrational $z$ has a unique primitive state
(\cref{prop:primitiveunique}). If that state has height $d_0$, its
positive integer multiples have heights $j^2d_0$ for $j=1,2,\ldots$
and give all representatives of $z$. Thus $z$ occurs $\lfloor\sqrt{X/d_0}\rfloor$
times in $\Sx_X$, and once in $\Sx_X^{\mathrm{prim}}$ if $d_0\le X$.

We treat the two ensembles simultaneously. The index $\varepsilon$ ranges
over $\{\mathrm{all},\mathrm{prim}\}$, with
\begin{equation}
 \Sx_X^{\mathrm{all}}=\Sx_X,\qquad
 \eta_{\mathrm{all}}=1,\qquad \eta_{\mathrm{prim}}=\zeta(3)^{-1}.
 \label{eq:eta}
\end{equation}
By \eqref{eq:total}, $\eta_{\mathrm{prim}}$ is the limiting proportion
of primitive states in $\Sx_X$ as $X\to\infty$. The state $(1,1,1)$
belongs to both ensembles for every $X\ge2$. Put $N=\#\Sx_X^\varepsilon$.
Write $\Prb_{X,\varepsilon}$ for the uniform law on $\Sx_X^\varepsilon$
and $\Prb_{X,\varepsilon}^{(n)}$ for the law of $(A_1,\ldots,A_n)$.
Thus a reduction cycle $C$ in the chosen ensemble has probability $|C|/N$.

For the Gauss map $T$ we take the Gauss measure $\muG$ and write
$\hG$ for its metric entropy \cite{IosifescuKraaikamp2002}. Thus
\begin{equation}
 T(x)=x^{-1}-\lfloor x^{-1}\rfloor,\qquad
 \dd\muG(x)=\frac{\dd x}{(1+x)\log2},\qquad
 \hG=\frac{\pi^2}{6\log2}.\label{eq:Gauss}
\end{equation}
The stationary $n$-digit Gauss law $\muG^{(n)}$ is the distribution of
$(a_1(x),\ldots,a_n(x))$ when $x$ has law $\muG$.
For probabilities $\nu_1,\nu_2$ on the same measurable space, our convention is
$\TV(\nu_1,\nu_2)=\sup_B|\nu_1(B)-\nu_2(B)|$.
Write
\begin{equation}
 D_{X,\varepsilon}(n)=\TV(\Prb_{X,\varepsilon}^{(n)},\muG^{(n)}).
 \label{eq:defD}
\end{equation}

The arithmetic digit processes are stationary because reduction
permutes the states in each ensemble (\cref{prop:reduction}).
The Gauss digit process is stationary because $T$ preserves $\muG$.
For either ensemble, deleting the last digit cannot increase total variation,
so $D_{X,\varepsilon}(n)\le D_{X,\varepsilon}(n+1)$.

For $w=(a_1,\ldots,a_n)\in\N^n$, write
$p_w/q_w=p_n(w)/q_n(w)=[0;a_1,\ldots,a_n]$ in lowest terms.
If the irrational $x$ begins with $w$, then $q_n(x)=q_w$.
We distinguish $q_w$ from the state coordinate $q$ in \eqref{eq:digits}.
Let $J_w$ be the open interval with the same endpoints as the cylinder
of irrationals beginning with $w$, and put $g_w=\muG(J_w)$.
By \eqref{eq:Gauss} and the
cylinder length formula \eqref{eq:cylinderlength},
$g_w\asymp q_w^{-2}$ uniformly in the word and its length.

Let $K_w$ count the states in $\Sx_X^\varepsilon$ with prefix $w$ and
put $P_w=K_w/N$. The Gauss law predicts $T_w=Ng_w$ such states.
Since $N\asymp X^{3/2}$ by \eqref{eq:total}, we have
$T_w\asymp X^{3/2}/q_w^2$. Thus $T_w$ is of order one when
$q_w\asymp X^{3/4}$.
Writing $u_+=\max\{u,0\}$, we have
\begin{equation}\label{eq:shortfallidentity}
 D_{X,\varepsilon}(n)
 =\sum_{w\in\N^n}(g_w-P_w)_+
 =\sum_{w\in\N^n}g_w(1-K_w/T_w)_+ .
\end{equation}
Here $(g_w-P_w)_+$ is the probability deficit of $w$, and
$(1-K_w/T_w)_+$ is its relative shortfall. For $T_w\le1$, the
relative shortfall is one if $w$ is absent and zero otherwise.

For $q_w$ well below $X^{3/4}$ the predicted count is large, so one
might expect a small relative shortfall. At the other extreme, the
realized words with $q_w>B X^{3/4}$ have total Gauss mass $O(B^{-2})$
for $B\ge1$, since there are at most $N$ of them and $g_w\ll q_w^{-2}$.
This suggests replacing the relative shortfall in \eqref{eq:shortfallidentity}
by $\1_{\{q_w>X^{3/4}\}}$. The resulting sum is $\muG\{q_n>X^{3/4}\}$.
Individual counts can differ widely from their predicted values
(\cref{prop:individualsharpness}), but \cref{thm:tailcomparison}
bounds the error in this replacement after summation, uniformly in $n$.

\subsection{The Gaussian cutoff and its signed corrections}
\label{sec:mainresults}
L\'evy's denominator law gives $2\log q_n(x)/n\to\hG$ for
$\muG$-almost every $x$ (see \cite[\S1]{Takahasi2020}). Since the
denominators are nondecreasing, the first index $j$ with
$q_j(x)>X^{3/4}$ is asymptotic to $3\log X/(2\hG)$ as $X\to\infty$
for almost every $x$. This identifies the candidate logarithmic cutoff
depth. Let $\pressure(u)$ denote the pressure of the potential
$-u\log|T'|$ for the Gauss map near $u=1$, with $\pressure(1)=0$, and set
\begin{align}
 \sigG^2&=\pressure''(1)>0,\label{eq:variance}\\
 \ccut&=\frac3{2\hG}=\frac{9\log2}{\pi^2}.\label{eq:ccut}
\end{align}
Here $\sigG^2$ is the asymptotic variance of $\log|T'|$ for the
stationary system $(T,\muG)$ (\cref{prop:variance}), and $\sigG>0$.
We write $\Phi$ and $\phi=\Phi'$ for
the standard normal distribution function and density, and put
\[
 L=\log X,\qquad n_X(s)=\lfloor\ccut L+s\sqrt L\rfloor,
 \qquad \gamma=\frac{\hG}{\sigG\sqrt{\ccut}}.
\]
The fluctuations of $2\log q_n$ about $n\hG$ have scale
$\sigG\sqrt n$ (\cref{cor:denominatorCLT}). At $n=n_X(s)$ for fixed
$s$, the difference $n\hG-3L/2$ is $s\hG\sqrt L+O(1)$,
or $\gamma s+o(1)$ in units of $\sigG\sqrt n$.

\begin{theorem}[Sharp logarithmic cutoff]\label[theorem]{thm:sharp}
For both ensembles, uniformly in \(X\ge2\) and \(0<c<\ccut\) with
\(c\log X\ge1\),
\begin{equation}
 \sup_{1\le n\le\lfloor c\log X\rfloor}D_{X,\varepsilon}(n)
       \ll X^{-\delta(c)}
 \label{eq:sharpprefix}
\end{equation}
with an absolute implied constant and $\delta(c)>0$ as defined in
\cref{sec:furtherbounds}. For every fixed $c>\ccut$,
$D_{X,\varepsilon}(\lfloor c\log X\rfloor)\to1$, with an error bounded
by a negative power of $X$, as in \eqref{eq:supercritical}.
There are constants $C,X_0$ such that, for $X\ge X_0$ and either ensemble,
\begin{equation}
 \sup_{\substack{s\in\R\\n_X(s)\ge1}}
 \left|D_{X,\varepsilon}(n_X(s))-\Phi(\gamma s)\right|
 \le\frac{C}{\sqrt L}.
 \label{eq:sharpprofile}
\end{equation}
The order of the uniform absolute error is optimal on every fixed
interval $[-S,S]$, $S>0$, by \cref{rem:profilefloor}.
In particular, $D_{X,\varepsilon}(\lfloor\ccut\log X\rfloor)\to1/2$.
\end{theorem}

For an integer depth $n=n(X)\ge1$, put $s_n=(n-\ccut L)/\sqrt L$.
Since $n_X(s_n)=n$ and $\Phi(\gamma s)$ increases strictly from zero
to one, \eqref{eq:sharpprofile} answers the opening question. For
every sequence of positive integer depths, as $X\to\infty$,
\[
 D_{X,\varepsilon}(n)\to0\iff s_n\to-\infty,\qquad
 D_{X,\varepsilon}(n)\to1\iff s_n\to+\infty.
\]

The uniform bound in \eqref{eq:sharpprofile} rests on the following arithmetic estimate.

\begin{theorem}[Uniform comparison with the Gauss denominator tail]
\label[theorem]{thm:tailcomparison}
There are constants $K,X_0>0$ such that for $X\ge X_0$
and either ensemble,
\begin{equation}\label{eq:profileunshifted}
 \sup_{n\ge1}
 \left|D_{X,\varepsilon}(n)-\muG\{2\log q_n>\tfrac32 L\}\right|
 \le \frac{K}{\sqrt L}.
\end{equation}
\end{theorem}

\smallskip\noindent\emph{The correction to the denominator tail.}
Write
\[
 r_{X,\varepsilon}(n)=D_{X,\varepsilon}(n)-\muG\{2\log q_n>3L/2\}.
\]

For fixed $M>0$, the words with $|2\log q_w-3L/2|\le M$
have total Gauss mass $O_M(L^{-1/2})$ by \cref{cyl:scalar}.
By \cref{prop:shelllocalization}, the contribution from outside
this band to $r_{X,\varepsilon}(n)$ is $O(e^{-M/3}/\sqrt L)$,
uniformly in $n\ge1$ and $0\le M\le L$. We can therefore determine
the leading term for bounded $s_n$ by first letting $X\to\infty$
with $M$ fixed and then letting $M\to\infty$.

In this band $T_w\asymp_M1$, and each count $K_w$ is deterministic.
To compare the relative shortfalls with those of random lattice counts,
we average over words with Gauss weights and a smooth cutoff in
$2\log q_w-3L/2$ (\cref{lem:centralreplacement}). For $t>0$ and $\eta=\eta_\varepsilon$, take
the open square pyramid
$\{(x,s,y)\in\R^3:0<x,y<s<(3t/\eta)^{1/3}\}$, with apex at the
origin and volume $t/\eta$. For a Haar-distributed unimodular lattice
in $\R^3$, let $N_\eta(t)$ count all nonzero vectors in the pyramid
for the all-state ensemble and only primitive vectors for the primitive
ensemble. In both cases $\E N_\eta(t)=t$. Define
\[
 B_\eta=\log\frac{3}{2\eta}
 +\int_0^\infty
 \left(\E[(1-N_\eta(t)/t)_+]-\1_{\{t<1\}}\right)\frac{\dd t}{t}.
\]
Here $t$ plays the role of the predicted count $T_w$ in
\eqref{eq:shortfallidentity}. The indicator subtracts the limiting
shortfall of one as $t\downarrow0$. The logarithm comes from
expressing the denominator threshold in terms of $t$ and averaging
over the two ends of the word (\cref{sec:signedtailproof}).
We prove the mean identity and absolute convergence in
\cref{sec:latticecoefficient} and give positive lower bounds for
$B_\eta$ in \cref{lem:pyramidpositive}.

\begin{theorem}[Signed correction to the denominator tail]\label[theorem]{thm:signedprofile}
For either ensemble put $\eta=\eta_\varepsilon$. Then $B_\eta>0$ and,
for every fixed $S>0$, uniformly over integer depths with $|s_n|\le S$,
\begin{equation}\label{eq:localsignedprofile}
 \sqrt L\,r_{X,\varepsilon}(n)
   =\frac{\phi(\gamma s_n)}{\sigG\sqrt{\ccut}}\,B_\eta+o_S(1)
 \qquad(X\to\infty).
\end{equation}
In particular, for fixed $a<b$ and $I_X(a,b)=\{n\ge1:a<s_n\le b\}$,
\begin{equation}\label{eq:signedprofile}
 \lim_{X\to\infty}\sum_{n\in I_X(a,b)}r_{X,\varepsilon}(n)
 =\frac{B_\eta}{\hG}\,[\Phi(\gamma b)-\Phi(\gamma a)] .
\end{equation}
\end{theorem}

The positive correction in \eqref{eq:localsignedprofile} makes the
order in \eqref{eq:profileunshifted} sharp already at
$n=\lfloor\ccut L\rfloor$. The restriction to bounded $s_n$ matters.
For fixed $X$, the minimum possible $q_n$ grows without bound, so
the denominator tail eventually has probability one. Each ensemble
realizes at least one word of positive Gauss mass. Hence
$D_{X,\varepsilon}(n)<1$ and eventually $r_{X,\varepsilon}(n)<0$.

\smallskip\noindent\emph{Two Gaussian approximations at integer depths.}
Since $n_X(s)$ is constant on intervals of length $L^{-1/2}$,
rounding alone gives a lower bound of order $L^{-1/2}$ for the
uniform error in \eqref{eq:sharpprofile}. How much of the error
remains at the grid points $s_n$, where $n_X(s_n)=n$?
We compare $D_{X,\varepsilon}(n)$ with the cutoff profile $\Phi(z_n)$
and the normal approximation $\Phi(w_n)$ to the denominator tail, where
\begin{equation}\label{eq:sampledarguments}
 z_n=\gamma s_n=\frac{n\hG-3L/2}{\sigG\sqrt{\ccut L}},\qquad
 w_n=\frac{n\hG-3L/2}{\sigG\sqrt n}.
\end{equation}
Write $\kappa_3=-\pressure'''(1)$ and put
\begin{equation}\label{eq:gausscoeff}
 k_{\mathrm G}=\frac{\kappa_3}{6\sigG^2},\qquad
 t_{\mathrm G}=2+\log2-\hG+k_{\mathrm G},\qquad
 d_{\mathrm G}=\frac{\sigG^2}{2\hG}-k_{\mathrm G}.
\end{equation}

\begin{theorem}[Gaussian corrections at prescribed depths]
\label[theorem]{thm:prescribed}
For either ensemble let $\eta=\eta_\varepsilon$.
For each fixed $S>0$, uniformly over the integer depths with $|s_n|\le S$,
\begin{equation}\label{eq:prescribedsharpness}
 \begin{aligned}
 \sqrt L\,\bigl[\Phi(z_n)-D_{X,\varepsilon}(n)\bigr]
   &=\frac{\phi(z_n)}{\sigG\sqrt{\ccut}}\,
       (t_{\mathrm G}-B_\eta+d_{\mathrm G}z_n^2)+o_S(1),\\
 \sqrt L\,\bigl[\Phi(w_n)-D_{X,\varepsilon}(n)\bigr]
   &=\frac{\phi(z_n)}{\sigG\sqrt{\ccut}}\,
       (t_{\mathrm G}-B_\eta-k_{\mathrm G}z_n^2)+o_S(1).
 \end{aligned}
\end{equation}
Let $n_0=\lfloor\ccut L\rfloor$. For either choice $v_n=z_n$ or $v_n=w_n$,
\begin{equation}\label{eq:centralsharpness}
 \lim_{X\to\infty}\sqrt L\,\bigl[\Phi(v_{n_0})-D_{X,\varepsilon}(n_0)\bigr]
  =\frac{\phi(0)}{\sigG\sqrt{\ccut}}\,(t_{\mathrm G}-B_\eta)>0 .
\end{equation}
\end{theorem}

By \cref{thm:signedprofile,lem:pressurebounds,lem:pyramidupper},
$B_\eta$, $t_{\mathrm G}-B_\eta$, $d_{\mathrm G}$ and $k_{\mathrm G}$
are positive. For each fixed $S>0$, \eqref{eq:localsignedprofile}
and the first line of \eqref{eq:prescribedsharpness} therefore give,
for all sufficiently large $X$,
\[
 \muG\{q_n>X^{3/4}\}<D_{X,\varepsilon}(n)<\Phi(z_n)
 \qquad (|s_n|\le S).
\]
Both gaps are uniformly of order $L^{-1/2}$ in this range, since
$\phi(z_n)\ge\phi(\gamma S)>0$.

The first Edgeworth correction for $2\log q_n$ in \eqref{eq:edgeY}
contributes the term $-k_{\mathrm G}z_n^2$ in the second line of
\eqref{eq:prescribedsharpness}. Changing the scale from $\sigG\sqrt n$
to $\sigG\sqrt{\ccut L}$ adds $\sigG^2/(2\hG)$ to the quadratic
coefficient in the first line.
The sign of $\Phi(w_n)-D_{X,\varepsilon}(n)$ depends on the depth.
We discuss it and the effect of rounding $\ccut L$ in
\cref{sec:sampledgaussianproof}.

\subsection{Moderate deviations and bounds away from the cutoff}\label{sec:furtherbounds}
For displacements from the center much larger than $\sqrt L$ but
$o(L)$, the absolute error bound in \eqref{eq:sharpprofile} can exceed $D_{X,\varepsilon}(n)$ before the cutoff or
$1-D_{X,\varepsilon}(n)$ after it. The shifted thresholds of \cref{prop:sharpfinite},
combined with \cref{lem:denominatormoderate}, give logarithmic
asymptotics for both quantities. If the displacement $r_X$ also
satisfies $r_X=o(L^{2/3})$, Vall\'ee's Cram\'er expansions
\cite[Theorems~8 and~9]{Vallee1997} also give a relative estimate
(see \cref{sec:moddev}).

\begin{corollary}[Moderate deviations]
\label[corollary]{cor:critical}
Let \(r_X\) be a displacement in depth with \(r_X/\sqrt L\to\infty\)
and \(r_X=o(L)\),
and put \(n_\pm=\lfloor\ccut L\pm r_X\rfloor\). For both ensembles,
\begin{align}
 \log D_{X,\varepsilon}(n_-)
 &=-\left(\frac{\hG^3}{3\sigG^2}+o(1)\right)\frac{r_X^2}{L},
 \label{eq:nearcritical}\\
 \log\bigl(1-D_{X,\varepsilon}(n_+)\bigr)
 &=-\left(\frac{\hG^3}{3\sigG^2}+o(1)\right)\frac{r_X^2}{L}.
 \label{eq:supercriticalmoderate}
\end{align}
If in addition \(r_X=o(L^{2/3})\), then
\[
 D_{X,\varepsilon}(n_-)\sim 1-D_{X,\varepsilon}(n_+)
 \sim \Phi\!\left(-\frac{\gamma r_X}{\sqrt L}\right).
\]
\end{corollary}

\smallskip\noindent\emph{Two exponents below the cutoff.}
Put $\Omega=(0,1)\setminus\Q$. Both $\delta(c)$ in \eqref{eq:sharpprefix}
and the slicing exponent $\beta(c)$ in \cref{thm:block} are determined
by the large-deviation rate function for $2\log q_n/n$,
\begin{equation}
 I(\alpha)=\alpha\{1-b(\alpha)\},\quad
 b(\alpha)=\dim_{\mathrm H}\left\{x\in\Omega:\lim_{n\to\infty}
             \frac2n\log q_n(x)=\alpha\right\}.
 \label{eq:defrate}
\end{equation}
We use $I$ on $(2\log\varphi,\infty)$, where
$\varphi=(1+\sqrt5)/2$. The properties of $I$, the finite-$n$ tail
bounds, and the dependence of their constants are stated in \cref{lem:LD}.

For \(0<c<\ccut\), the exponent in \eqref{eq:sharpprefix} is
\(\delta(c)=cI(a_c)\), where \(a_c>\hG\) solves
\(a_c+2I(a_c)=3/(2c)\) (see \eqref{eq:explicitmargin}--\eqref{eq:explicitdelta}).
Slicing the state region parallel to a cylinder face gives a second
bound, \eqref{eq:prefixuniform}, with exponent $\beta(c)$.
For the all-state ensemble we split the words at $q_w=\sqrt X$.
M\"obius inversion gives the primitive bound (\cref{sec:slicedproof}).
The exponent $\beta(c)$ applies only for $0<c<1/\hG$ and exceeds
$\delta(c)$ in part of this range.

\begin{theorem}[Explicit bounds for total variation]
\label[theorem]{thm:block}
There is an absolute constant $C$ such that both ensembles satisfy
\begin{equation}
 D_{X,\varepsilon}(n)\le
 C\exp\left\{-nI\!\left(\frac{\log X}{n}\right)\right\}
 \label{eq:directblock}
\end{equation}
for all $X\ge2$ and integers $n\ge1$ with $(\log X)/n>\hG$.
Set
\begin{equation}
 \cstar=\frac1{\hG}=\frac{6\log2}{\pi^2}.
 \label{eq:cstar}
\end{equation}
For $0<c<\cstar$, put
\begin{equation}
 \alpha_c=\frac1c,\qquad \beta(c)=cI(1/c)>0.
 \label{eq:betadef}
\end{equation}
If $X\ge2$ and $c\log X\ge1$, then
\begin{equation}
 \sup_{1\le n\le\lfloor c\log X\rfloor}D_{X,\varepsilon}(n)
       \le C X^{-\beta(c)}
 \label{eq:prefixuniform}
\end{equation}
with the same absolute constant $C$ for all $0<c<\cstar$.
For all $X\ge2$ and integers $n\ge1$ we also have
\begin{equation}
 D_{X,\varepsilon}(n)
       \le \frac{C}{\sqrt X}\left(1+\tfrac12\log X\right)^n.
 \label{eq:fixedword}
\end{equation}
\end{theorem}

For $n=1$, \cref{prop:onedigit} gives a matching lower bound of order $(\log X)/\sqrt X$.

The exponent $\beta(c)$ in \eqref{eq:prefixuniform} vanishes
quadratically at the endpoint of the slicing range (\cref{sec:slicedproof}),
\begin{equation}
 \beta(c)=\frac{\hG^3}{2\sigG^2}(\cstar-c)^2
                +O((\cstar-c)^3)\qquad(c\uparrow\cstar).
 \label{eq:betaexpansion}
\end{equation}
At $\cstar=2\ccut/3$, the exponent $\delta(\cstar)$ remains positive.
For $0<c<\cstar$, both $a_c$ and $1/c$ exceed $\hG$. Since $I(a)$ and
$a+2I(a)$ increase strictly for $a>\hG$, we have
\[
 \beta(c)>\delta(c)
 \iff 1/c>a_c
 \iff 1/c+2I(1/c)>3/(2c)
 \iff \beta(c)>1/4 .
\]

The only arithmetic input to the next lower bound is that at most
$\#\Sx_X\ll X^{3/2}$ words can occur at each depth.

\begin{theorem}[A finite-support obstruction]\label[theorem]{thm:obstruction}
Fix $\alpha\in(2\log\varphi,\hG)$. Uniformly in $X\ge2$ and $n\ge1$,
\begin{equation}
 D_{X,\varepsilon}(n)\ge
 1-C_\alpha\left\{X^{3/2}e^{-\alpha n}+e^{-nI(\alpha)}\right\}.
 \label{eq:obstruction}
\end{equation}
Consequently, for every fixed $c>\ccut$ and
$n=\lfloor c\log X\rfloor$, there is $\delta_c>0$ such that
\begin{equation}
 D_{X,\varepsilon}(n)\ge1-O_c(X^{-\delta_c})\qquad(X\to\infty).
 \label{eq:supercritical}
\end{equation}
For any probability $\nu$ on $\Sx_X$, let $\nu^{(n)}$ be its $n$-digit
word law. Both \eqref{eq:obstruction} and \eqref{eq:supercritical} hold
with $D_{X,\varepsilon}(n)$ replaced by $\TV(\nu^{(n)},\muG^{(n)})$.
\end{theorem}

For $n=n_X(s)\ge1$, \cref{cor:supportboundary} gives a Gaussian lower
bound for every law on $\Sx_X$ with the digit map fixed. We can also
fix $M=\#\Sx_X^\varepsilon$ equiprobable inputs and vary the map to
$\N^n$. For fixed $s$, the infimum of the distances to $\muG^{(n)}$
then tends to $\Phi(\gamma s)$, the limit attained by the digit map
in \cref{thm:sharp} (see the argument following \cref{cor:supportboundary}).
This implies neither finite-sample optimality nor agreement of the
first corrections.

\subsection{Relation to earlier work}\label{sec:priorwork}
Convergence on each fixed cylinder gives no rate at which the word
length may grow. As the depth increases, we must control the sum of
the deficits in \eqref{eq:shortfallidentity}, even over words with
predicted counts of order one. Both the sampling weights and the
starting position matter.

\smallskip\noindent\emph{Sampling laws and growing words.}
For $1\le d\le X$, let $g(d)$ count the triples of height $d$ in
\eqref{eq:auxensemble}, including square values of $d$.
Battistoni--Greni\'e--Molteni
\cite[\S2.1, (4), and Theorem~1]{BattistoniGrenieMolteni2024} proved
that $\sum_{d\le X}g(d)=\tfrac43(\log2)X^{3/2}+O(X)$, and Korolev
\cite[Theorem~1]{Korolev2025} obtained an asymptotic formula for
$\sum_{d\le X}g(d)^2$. G\"otze--Kaliada--Zaporozhets
\cite[Theorem~2.1]{GotzeKaliadaZaporozhets2015} count tuples of real
conjugates using a different height, the na\"ive height of the
polynomial. Their error is uniform over shrinking intervals when the
number and degrees of the algebraic boundary surfaces are bounded.

Guo--Hayashi--Sueyoshi \cite[Theorem~1.1 and Proposition~4.5]{GuoHayashiSueyoshi2026}
counted reduced ideals over positive fundamental discriminants and
determined the limiting law of the endpoints $(f,\bar f)$ of a
uniformly chosen reduced ideal of discriminant $\Delta$ as $\Delta$
tends to infinity through such discriminants. In coordinates $x=1/f$,
$y=-\bar f$, the limit is \eqref{eq:naturalmeasure}, with first
marginal $\muG$ (see the proof of \cref{prop:coordinates}).
At fixed depth the endpoints of each $J_w$ have Gauss measure zero,
so its probability tends to $g_w$. Each deficit is bounded by $g_w$
and $\sum_w g_w=1$. Dominated convergence in the first sum of
\eqref{eq:shortfallidentity} gives convergence in total variation.

For uniform sampling at a single nonsquare height $d$ in either
ensemble, we use a quantitative form of Duke's theorem
\cite[\S2.2, Theorem~2.3]{AkaEinsiedler2016}. For some $c_0,\xi>0$,
\cref{lem:singleheight} gives a total variation bound $O(d^{-\xi})$
uniformly for $1\le n\le\lfloor c_0\log d\rfloor$ and all sufficiently
large $d$. The implied constant and the threshold for $d$ are
ineffective. The bound covers all eligible cycles together and gives
no such estimate for the period of $\sqrt d$ alone.

For monic quadratics, Arnol'd \cite[pp.~848, 853]{Arnold2007} compared
the number of coefficient pairs in a disc of radius $R$, of order
$R^2$, with the exponentially many typical Gauss words of length $n$.
Comparable counts for complete periods would suggest
$n\asymp\log R$. His data suggested faster average growth
\cite[pp.~23--24]{Arnold2008}. Our words may cover part of a period
or traverse it several times.

Lerner \cite[Theorem~1]{Lerner2008} considered the positive root of
$rx^2+px=q$ for fixed $r\in\N$, $p\in\Z$ and $q$ uniform on
$\{1,\ldots,R\}$. The $O_{r,p}(\sqrt R)$ square discriminants may be
discarded without affecting the limit. As $R\to\infty$, the digits
at fixed positions
$1\le i_1<\cdots<i_k$ after the integer part converge in law to
$(a_{i_1}(U),\ldots,a_{i_k}(U))$ for $U$ uniform on $(0,1)$.
The first digit after the integer part is one with limiting probability
$1/2$, compared with $\log(4/3)/\log2$ under Gauss measure.
For $x^2+px=q$, Lerner
\cite[Theorem~1]{Lerner2010} chose $(p,q)$ uniformly in
$p^2+q^2\le R^2$, excluding nonpositive and square discriminants.
He sampled a digit from the period of the fractional part of the
larger root with weights proportional to $w^{i-1}$ at position $i$,
$0<w<1$. The Gauss digit law emerges as $R\to\infty$ followed by
$w\uparrow1$.

Under geodesic-length ordering, Pollicott \cite[\S5, Theorem~3]{Pollicott1986}
proved Gauss equidistribution of the reciprocals $x=1/z$ of reduced
quadratic irrationals $z>1$. Boca \cite[arXiv v4, Proposition~1.3]{Boca2007}
gave an effective total count. Let $\Delta_x$ be the discriminant of
the primitive irreducible polynomial in $\Z[Z]$ with root $x$ and
positive leading \mbox{coefficient}. In the order of discriminant
$\Delta_x$, let $\epsilon(x)$ be the least totally positive unit
greater than one. The primitive geodesic has length $2\log\epsilon(x)$.
Cesaratto--Vall\'ee \cite[arXiv v3, Theorem~1.1]{CesarattoVallee2021}
sampled distinct reciprocals uniformly subject to $\epsilon(x)\le N$.
For each nonzero cost $\ell:\N\to[0,\infty)$ with
$\ell(m)=O(\log(1+m))$, they obtained a Gaussian approximation with
error $O((\log N)^{-1/2})$ for its sum over the minimal digit period,
counting an odd period once. Such a period is doubled only when
forming the orientation-preserving geodesic.

Ustinov's count \cite[\S5, Theorem~3]{Ustinov2013} applies to the
same sample with $\epsilon(x)\le N$. In
\hyperref[par:quadraticwordlaws]{\cref*{sec:comparisonwordlaws}} we
use it to prove convergence in total variation for words of logarithmic
length. We deduce a similar result from Aka--Shapira
\cite[Theorem~2.8(1), (2.2)]{AkaShapira2018} for a uniform starting
position in the period of $r\alpha$, where $\alpha$ is a fixed
quadratic irrational, $r=a/b\ne0$ is in lowest terms and $|ab|\to\infty$
with all prime divisors of $ab$ in a fixed finite set. These estimates
give sufficient ranges of convergence but do not locate a cutoff in
either sample.

For rational prefixes the reference law changes. In
\cref{prop:rationalprofiles} we compare prefixes of length $n$ with
the first $n$ digits of a uniform point of $(0,1)$. Expansions shorter
than $n$ receive a separate outcome.

\smallskip\noindent\emph{Denominator fluctuations and finite samples.}
The scale $\ccut\log X$ also arises in Lochs' theorem \cite{Lochs1964}.
For Lebesgue-almost every $x\in(0,1)$, the first $k$ decimal places
determine $(6\log2/\pi^2)k\log 10+o(k)$ continued-fraction digits.
This is asymptotic to $\ccut\log X$ when $10^{-k}\asymp X^{-3/2}$,
the order of the reciprocal sample size. Faivre \cite{Faivre1998}
proved a central limit theorem for this number of digits for $x$
uniform on $(0,1)$.

For $\log q_n$ under Lebesgue measure, Morita
\cite[Theorem~8.1]{Morita1994} proved a Berry--Esseen estimate
(see \cite{Morita1995} for the correction to the proof of his
Theorem~6.1). Vall\'ee \cite[Theorem~9]{Vallee1997} obtained the
same rate and two-sided Cram\'er expansions in the moderate-deviation
range for initial densities strictly positive on $[0,1]$ and analytic
in a neighborhood of that interval. The Gauss density satisfies these
hypotheses. In \cref{app:variance} we use her exact moment identity
for the denominator \cite[Proposition~1(ii), (15)]{Vallee1997} to
compute the first Edgeworth correction for $2\log q_n$ under $\muG$.

Renewal theorems study the first crossing $n_R=\min\{j\ge1:q_j>R\}$.
Since $\{n_R\le n\}=\{q_n>R\}$, the tail in \cref{thm:tailcomparison}
is the distribution function of $n_R$ at $n$ for $R=X^{3/4}$.
Ustinov \cite{Ustinov2007} gave two-term
asymptotics for the Lebesgue mean and variance of $n_R-1$.
Sinai--Ulcigrai \cite[Theorem~1.1]{SinaiUlcigrai2008} proved joint
convergence under Gauss measure of $q_{n_R}/R$ and a fixed block of
digits ending at $n_R$. For $j=n_R$ and $x$ uniform on $(0,1)$,
Ustinov \cite[Theorem~1]{Ustinov2009} gave the explicit joint limiting
law of $q_{j-1}/R$, $R/q_j$, $T^j x$ and $q_{j-1}/q_j$.

The finite-sample comparison in \cref{sec:furtherbounds} also involves
the denominator. The self-information of a word $w$ under the Gauss
law is $-\log g_w=2\log q_w+O(1)$. For $M=\#\Sx_X^\varepsilon$,
the condition $-\log g_w=\log M+O(1)$ is therefore equivalent to
$q_w\asymp X^{3/4}$. Nomura--Han
\cite[Theorem~3.1]{NomuraHan2013} relate the optimal second-order rate
in source resolvability to the upper tail of self-information.

\smallskip\noindent\emph{Lattice counts for windows of varying size.}
For directions observed from a lattice point, Marklof and
Str\"ombergsson \cite[Theorems~2.1 and~2.5]{MarklofStrombergsson2010}
express the limiting counts of ordinary and visible lattice points in
shrinking angular caps through cone counts in a Haar-distributed
lattice. Marklof's multidimensional Farey theorem
\cite[Theorem~3]{Marklof2013} gives the limiting law of the count in
a uniformly translated window in terms of primitive vectors in a
Haar-distributed unimodular lattice. \Cref{rem:fareyvacancy}
identifies the window for our primitive pyramid count.

For a window of fixed rescaled area $t$, the limiting mean Farey
count is $t$. Even at a fixed depth, the predicted count $T_w$
varies with $w$. The coefficient $B_\eta$ therefore depends on the
expected relative shortfall over the full range of predicted counts.

\subsection{Proof strategy and applications}
Put $U=\sqrt X$ and $V=X^{3/4}$. Subtracting the denominator tail
from \eqref{eq:shortfallidentity} gives
\[
 r_{X,\varepsilon}(n)
 =\sum_{q_w\le V}(g_w-P_w)_+ - \sum_{q_w>V}\min(g_w,P_w)
\]
at each depth $n$ (see \eqref{eq:prescribeddeficits}). The first sum
measures the probability deficits at and below the threshold. The second
measures the mass common to the two laws above it. Bounding the sums
separately gives \cref{thm:tailcomparison}. Evaluating their difference
near the cutoff gives \cref{thm:signedprofile}.

\smallskip\noindent\emph{Bounds on either side of the cutoff.}
Normalized volume on the reduced cone truncated at height $X$ projects
to the invariant measure of the Gauss natural extension
(\cref{prop:coordinates,prop:reduction}). For a word $w$ with convergent
$p/Q=p_w/q_w$, the region where $x\in J_w$ has a face in the plane
$x=p/Q$ of \eqref{eq:plane}. Slicing parallel to this face in
\cref{sec:cylinders} gives \cref{thm:block}.

To treat the full subcritical range, we stretch the region and $\Z^3$
by a factor $Q^2$ normal to the face. For the resulting lattice
$\Lambda_w$ of \eqref{eq:anisotropicmap}, the third successive minimum
$\lambda_3(\Lambda_w)$ is the least radius of a ball about the origin
containing three linearly independent lattice vectors. By
\eqref{eq:dualdeficit},
\[
 (g_w-P_w)_+\ll g_w\min(1,\lambda_3(\Lambda_w)/U).
\]
A short nonzero vector in $\Lambda_w$ gives a nonzero integer polynomial
of degree at most two that is small throughout $J_w$. We bound the
number of such words and use Minkowski's second theorem and
\eqref{eq:minimaproduct} to estimate the sum of the third minima
weighted by $g_w$ (\cref{prop:sharpband}). Balancing the resulting
deficit bound against the Gauss denominator tail gives
\eqref{eq:sharpprefix}. Above the cutoff, the number of available
states and the lower tail of the denominator suffice
(\cref{thm:obstruction}).

\smallskip\noindent\emph{Shifted thresholds.}
At $V=X^{3/4}$, summing the deficit bound with \cref{prop:sharpband}
gives only $O(V^{2/3}/U)=O(1)$. Write $Y_n=2\log q_n$ and
$A=2\log V=3L/2$. For $b\ge0$, \cref{prop:sharpfinite} bounds
$D_{X,\varepsilon}(n)$ from above and below by the tails of $Y_n$
at $A-b$ and $A+b$, respectively, with errors that decay exponentially
in $b$. Taking $b=6\log L$ reduces both errors to $O(L^{-2})$ but
shifts the normal argument by $O_S((\log L)/\sqrt L)$ at
$n=n_X(s)$ for $|s|\le S$. For moderate deviations we choose $b$
so that both errors are negligible relative to the tails
(\cref{sec:moddev}).

\smallskip\noindent\emph{The exact threshold.}
To remove the logarithmic factor, we estimate the third minimum jointly
with the denominator. Let $\etad_w$ be the length of a shortest nonzero
vector in the rescaled dual lattice $q_w^{2/3}\Lambda_w^*$ and set
$\etad_n=\etad_w$ on the cylinder of $w$. By \eqref{eq:dualtransference},
$\lambda_3(\Lambda_w)\asymp q_w^{2/3}/\etad_w$.

\Needspace{6\baselineskip}
Fix $\kappa_0>1$ and let $R$ be the lower endpoint of the shell
$E_R=\{R\le q_n\le\kappa_0R\}$. For some $c=c(\kappa_0)>0$,
\cref{thm:jointcusp} gives, uniformly for all sufficiently large $R$,
$n\ge1$ and $0<a\le1$,
\[
 \muG(E_R\cap\{\etad_n<a\})\ll_{\kappa_0}
 a^3\muG(E_R)+R^{-c}.
\]
Let $j$ be the first index with $q_j\ge\sqrt R$. We treat large
overshoots separately, including $j=n$. For the remaining words
write $w=uv$ with $|u|=j$. Since $q_w\asymp q_uq_v$ by
\cref{cyl:concat}, a bounded overshoot $q_u/\sqrt R$ makes both
denominators comparable to $\sqrt R$. Write $\overleftarrow u$
for the reversal of $u$. For each remaining word with $\etad_w<a$
and each $(x,y)\in J_v\times J_{\overleftarrow u}$, the dual of the
lattice $\mathcal L_R(x,y)$ in \eqref{eq:commonlattice} contains a
nonzero point in a sheared box of volume $O(a^3)$. The covering
estimate in \cref{cyl:marked}, equidistribution with measurable product
weights (\cref{lem:centralbox}) and Siegel's formula give the joint bound.

The shell has Gauss mass $O_{\kappa_0}((\log R)^{-1/2})$ by
\cref{cyl:scalar}. Integrating the estimate in $a$ shows that
$\int_{E_R\cap\{\etad_n\ge1/\log R\}}(\etad_n)^{-1}\dd\muG
\ll_{\kappa_0}(\log R)^{-1/2}$.
For smaller minima we use \cref{prop:sharpband}. Summing over shells
(\cref{prop:sharpminima}) gives
\[
 \sum_{q_w\le V}g_w\lambda_3(\Lambda_w)\ll
 \frac{V^{2/3}}{\sqrt{\log V}}.
\]
Dividing by $U$ bounds the first sum in the signed error by
$O(L^{-1/2})$. Above $V$, each realized word supplies a nonzero
vector in $\Lambda_w$ of length $O(U)$, so
$\etad_w\ll(V/q_w)^{1/3}$ by \eqref{eq:primaldualtransfer}.
Using the joint bound near $V$ and finite support farther out,
\cref{prop:occupiedtail} bounds the Gauss mass of these words, hence
the second sum, by $O(L^{-1/2})$. This proves \eqref{eq:profileunshifted}.
The Berry--Esseen bound for $Y_n$ gives the Gaussian approximation
for $n\ge\ccut L/2$, and monotonicity covers smaller depths.
\Cref{lem:gaussiancomparison} accounts for the change of scale and
the floor in $n_X(s)$, giving \eqref{eq:sharpprofile}.

\smallskip\noindent\emph{The signed correction.}
For bounded $s_n$ we return to the fixed shell $|Y_w-A|\le M$,
where $Y_w=2\log q_w$. In \cref{sec:signedprofile} we set $R=V$ and
split $w=uv$ at the first $j$ with $q_j\ge\sqrt V=X^{3/8}$.
Except on a set of Gauss mass $O(L^{-1})$, we have $j<n$.
After $j$ reductions the two coordinates begin with $v$ and
$\overleftarrow u$, respectively. The full rectangle
$J_v\times J_{\overleftarrow u}$ has mass $g_w$ under the natural
extension and contains exactly $K_w$ projected states, counted
with multiplicity.

Here we count points of $\mathcal L_R(x,y)$ itself. For bounded
overshoots, linearizing the rescaled counting region gives a pyramid
of volume $T_w/\eta+o(1)$, where $\eta=\eta_\varepsilon$.
For fixed smooth $b$ of compact support, we can replace the relative
shortfalls by their Haar averages with error $o(L^{-1/2})$ after
summation with weights $g_w b(Y_w-A)$
(\cref{lem:centralbox,lem:centralreplacement}).

For the forward and reversed convergents $r_w=[0;w]$ and
$v_w=[0;\overleftarrow w]$, \eqref{eq:criticalpyramidmean} gives,
with $y_w=Y_w-A$,
\[
 T_w=s_\eta(r_w,v_w)e^{-y_w}+o_M(1),\qquad
 s_\eta(r,v)=\frac{4\eta}{3(1+r)(1+v)}.
\]
In the limiting integral, $t=s_\eta(r,v)e^{-y}$ takes $y>0$ to
$t<s_\eta(r,v)$. Integrating the difference
$\1_{\{t<1\}}-\1_{\{t<s_\eta(r,v)\}}$ against $\dd t/t$ gives
$-\log s_\eta(r,v)$. By \cref{lem:centralendpoints}, the limiting
law of the two ends is the product Gauss measure. The resulting
average is $\log(3/(2\eta))$, the logarithmic term in $B_\eta$
(\cref{sec:signedtailproof}).
Combining the signed correction with the Edgeworth expansion
\eqref{eq:edgeY} gives \cref{thm:prescribed}. The bounds in
\cref{lem:pressurebounds,lem:pyramidupper} determine the signs of
the two Gaussian gaps at $n_0$.

\smallskip\noindent\emph{Applications.}
The Gaussian profile persists when we sample states uniformly with
$X<d\le X+H$, $H\asymp X$ and $H\le X$ (\cref{thm:windowsharp}).
In \cref{sec:digitstats} we transfer Poisson estimates for large digits
from the Gauss law to the arithmetic laws. Let $M_n=\max_{1\le j\le n}A_j$
and let $J_n$ be the least index with $A_{J_n}=M_n$. If $n\to\infty$
and the total variation distance from the Gauss word law tends to zero,
then $J_n/n$ and $(\log2)M_n/n$ converge jointly to independent limits.
The first is uniform on $[0,1]$ and the second has distribution function
$e^{-1/u}$ for $u>0$ (\cref{thm:marked}). For example, both hypotheses
hold at $n=\lfloor c\log X\rfloor$ for fixed $0<c<\ccut$.

\section{Reduced states and the Gauss natural extension}\label{sec:geometry}

On the real reduced cone, multiplying $(m,q,k)$ by $\lambda>0$
multiplies $u=\sqrt{m^2+kq}$ by $\lambda$ and leaves $x=q/(u+m)$
and $y=(u-m)/q$ unchanged. For a state, $x=1/z$ and $y=-z'$.
The $x$-marginal of normalized volume on the truncated cone is the
Gauss measure. Reduction shifts the digits of $x$ and records them in $y$.

\begin{proposition}[Natural-extension coordinates]\label[proposition]{prop:coordinates}
The real reduced cone $m,q,k>0$, $q-2m<k<q+2m$ is parametrized bijectively by
$u>0$ and $0<x,y<1$ through
\begin{equation}
 m=\frac{u(1-xy)}{1+xy},\qquad q=\frac{2ux}{1+xy},\qquad
 k=\frac{2uy}{1+xy}.\label{eq:inversecoordinates}
\end{equation}
The inverse map and the absolute Jacobian determinant of \eqref{eq:inversecoordinates} are
\begin{equation}
 \begin{aligned}
 &u=\sqrt{m^2+kq},\qquad x=\frac q{u+m},\qquad y=\frac{u-m}q,\\
 &\left|\frac{\partial(m,q,k)}{\partial(u,x,y)}\right|
       =\frac{4u^2}{(1+xy)^2}.
 \end{aligned}
 \label{eq:jacobian}
\end{equation}
The cone cut off at height $X$ has volume $(4/3)(\log2)X^{3/2}$.
Projecting normalized Lebesgue volume on this truncated cone onto the
$(x,y)$-square gives the probability measure
\begin{equation}
 \dd\muh(x,y)=\frac1{\log2}\frac{\dd x\dd y}{(1+xy)^2}.
 \label{eq:naturalmeasure}
\end{equation}
\end{proposition}
\begin{proof}
For positive $m,q,k$, write $u=\sqrt{m^2+kq}>m$.
The inequalities $0<x,y<1$ hold precisely when $u-m<q<u+m$,
equivalently $|q-m|<u<q+m$. Squaring the latter inequalities gives
exactly $q-2m<k<q+2m$.
Solving $xy=(u-m)/(u+m)$ for $m$ gives the first formula in
\eqref{eq:inversecoordinates}. The other two follow from $q=x(u+m)$
and $kq=(u-m)(u+m)$.
Substitution verifies $m^2+kq=u^2$, and differentiating the three rational
expressions gives the Jacobian in \eqref{eq:jacobian}. Guo--Hayashi--Sueyoshi
\cite[proof of Lemma~3.1]{GuoHayashiSueyoshi2026} give an equivalent
change of variables with $(A,b,r)=(q,2m,k)$, $Q=4u^2$ and
$(w_+,w_-)=(1/x,-y)$.
Finally,
\[
 \int_0^{\sqrt X}4u^2\dd u=\frac43X^{3/2},\qquad
 \int_0^1\frac{\dd y}{(1+xy)^2}=\frac1{1+x},\qquad
 \int_0^1\frac{\dd x}{1+x}=\log2.
\]
These integrals give the stated volume and show that the $x$-marginal
of \eqref{eq:naturalmeasure} is the Gauss measure \eqref{eq:Gauss}.
\end{proof}

\Needspace{4\baselineskip}
\begin{proposition}[Reduction at a fixed nonsquare height]\label[proposition]{prop:reduction}
Let $(m,q,k)\in\N^3$ be in the reduced cone and let $d=m^2+kq$ be
nonsquare. With $a=\lfloor(\sqrt d+m)/q\rfloor$, put
\begin{equation}
 R(m,q,k)=(aq-m,\ k+2am-a^2q,\ q).\label{eq:reduction}
\end{equation}
At each nonsquare height, $R$ permutes the reduced states and
preserves $\gcdop(m,q,k)$. In the coordinates of \cref{prop:coordinates}
it acts by
\begin{equation}
 (u,x,y)\longmapsto\left(u,Tx,\frac1{a+y}\right).
 \label{eq:naturalmap}
\end{equation}
On $\Omega^2$, the last two coordinates of \eqref{eq:naturalmap}
with $a=\lfloor1/x\rfloor$ define the natural extension of the
Gauss map. This map preserves $\muh$.
In either ensemble, uniform sampling from any nonempty finite union of
complete height levels gives an $R$-invariant law and hence a
stationary digit process.
\end{proposition}
\begin{proof}
Write $(M,Q,K)=R(m,q,k)$ and $u=\sqrt d$. The updates
$M=aq-m$ and $Q=(d-M^2)/q$ agree with Hickerson's complete-quotient
recurrence \cite[p.~430, items~(3)--(4)]{Hickerson1973}.
Since $x$ is irrational, $t=z-a=Tx$ lies in $(0,1)$.
Formula \eqref{eq:reduction} gives
\[
 u-M=qt,\qquad u+M=q(a+y),\qquad qQ=u^2-M^2.
\]
Thus $Q>0$, and $M>0$ since $a+y>t$. As $K=q$, the image has height
$M^2+QK=d$. Its coordinates are $x_1=Q/(u+M)=t$ and
$y_1=(u-M)/Q=1/(a+y)$. Both lie in $(0,1)$, so
\cref{prop:coordinates} gives the cone inequalities and
\eqref{eq:naturalmap} follows. If $x=[0;a_1,a_2,\ldots]$ and
$y=[0;b_1,b_2,\ldots]$, then
\[
 x_1=[0;a_2,a_3,\ldots],\qquad y_1=[0;a_1,b_1,b_2,\ldots].
\]
Thus $y$ records the past digits in reverse order.

The inverse of $R$ on its image is
\begin{equation}
 b=\left\lfloor\frac{\sqrt d+M}{K}\right\rfloor,\qquad
 (m,q,k)=(bK-M,\ K,\ Q+2bM-b^2K).
 \label{eq:inverse-reduction}
\end{equation}
Indeed, $(u+M)/K=1/y_1=a+y$, so $b=a$, and substitution recovers
$(m,q,k)$. Thus $R$ is injective on the finite set of reduced states
of height $d$ and hence permutes it. By \eqref{eq:reduction} every
common divisor of $m,q,k$ divides $M,Q,K$, and
\eqref{eq:inverse-reduction} gives the converse.
Thus $R$ also permutes the primitive states and preserves the
uniform law on any such union of height levels in either ensemble.
Since $A_j(RS)=A_{j+1}(S)$, the digit process is stationary.

To check invariance of $\muh$, take $(x_1,y_1)\in\Omega^2$ and
put $b=\lfloor1/y_1\rfloor$. The unique preimage of $(x_1,y_1)$
under the planar map in \eqref{eq:naturalmap} is $((b+x_1)^{-1},1/y_1-b)$.
On each branch,
\[
 \left|\frac{\partial(x_1,y_1)}{\partial(x,y)}\right|
 =\frac1{x^2(a+y)^2},\qquad
 1+x_1y_1=\frac{1+xy}{x(a+y)}.
\]
Thus $(1+x_1y_1)^{-2}
\left|\partial(x_1,y_1)/\partial(x,y)\right|=(1+xy)^{-2}$,
which proves invariance of $\muh$.
\end{proof}

\begin{remark}[Why square heights are excluded from the dynamics]
In auxiliary counts we call all triples in $\St_X$ states, including
those of square height. Neither ensemble samples square-height triples.
For such a triple, $x$ is rational and its Gauss orbit reaches zero.
For example, $(2,3,4)$ has height $16$ and
$(x,y)=(1/2,2/3)$. Here $T(1/2)=0$, and formal substitution in
\eqref{eq:reduction} gives $(4,0,3)$, outside the reduced cone.
\end{remark}

\Needspace{4\baselineskip}
\begin{proposition}[Primitive states and distinct reduced irrationals]
\label[proposition]{prop:primitiveunique}
Two states of nonsquare height represent the same $z$ in
\eqref{eq:digits} if and only if one is a positive rational multiple
of the other. Every reduced quadratic irrational has a unique
primitive representative.

For a primitive triple of nonsquare height, let $e=\gcdop(q,2m,k)$.
Then $e\in\{1,2\}$ and the discriminant $\Delta$ of the primitive
irreducible polynomial in $\Z[Z]$ with root $z$ and positive leading
coefficient is
\begin{equation}
 \Delta=\frac{4d}{e^2}.
 \label{eq:discriminant}
\end{equation}
Here $e=2$ exactly when $q,k$ are even and $m$ is odd.
\end{proposition}
\begin{proof}
The number $z$ is a root of
\begin{equation}
 qZ^2-2mZ-k.\label{eq:minpoly}
\end{equation}
This polynomial is irreducible over $\Q$ since its discriminant $4d$ is
nonsquare. If two states represent the same $z$, their polynomials
\eqref{eq:minpoly} are proportional over $\Q$. Both leading coefficients
are positive, so the triples lie on the same ray. Conversely, positive
rescaling leaves $z$ unchanged by \eqref{eq:digits}.
Divide one triple on this ray by its gcd to obtain a primitive
triple $v$. If $(r/s)v$ is integral for coprime $r,s\in\N$, then $s$
divides every coordinate of $v$, so $s=1$.
Thus the integral triples on the ray are exactly the positive integer
multiples of $v$.

For existence, let $z$ be a reduced quadratic irrational and write
its primitive irreducible polynomial as $aZ^2-bZ-c$, with $a>0$.
The sum and product of the
roots give $b,c>0$, and $\Delta=b^2+4ac$ is nonsquare.
If $b$ is even, take $(m,q,k)=(b/2,a,c)$. Its height is $\Delta/4$,
and any common divisor of $b/2,a,c$ divides $b,a,c$, so the triple is
primitive. If $b$ is odd, take $(m,q,k)=(b,2a,2c)$, of height $\Delta$.
Any common divisor is then odd and again divides $b,a,c$.
In both cases the height is nonsquare, and the positive and negative
roots of \eqref{eq:minpoly} are $z$ and $z'$. Thus $x=1/z$ and $y=-z'$
lie in $(0,1)$, so the triple is reduced by \cref{prop:coordinates}.

For a primitive triple, $e$ divides $\gcdop(2q,2m,2k)=2$. Hence $e=2$
exactly when $q,k$ are even, in which case $m$ is odd. Dividing
\eqref{eq:minpoly} by its content $e$ divides its discriminant $4d$
by $e^2$, giving \eqref{eq:discriminant}.
\end{proof}

\begin{remark}[Polynomial discriminants and reduction cycles]
For a primitive state with $e=2$, we have $d=m^2+kq\equiv1\pmod4$.
Thus by \eqref{eq:discriminant} the bound $d\le X$ for a primitive
state is equivalent to $\Delta\le4X$ if $\Delta\equiv0\pmod4$
and to $\Delta\le X$ if $\Delta\equiv1\pmod4$.

Reduction preserves the gcd, so each reduction cycle at a nonsquare
height $d\le X$ belongs to the all-state ensemble and precisely those
with gcd one belong to the primitive ensemble. For example, $(2,2,2)$
and its primitive representative $(1,1,1)$ form one-state cycles at
heights $8$ and $2$, respectively. At $X=8$ they give the same digit
sequence and together have probability $2/N$ in the all-state ensemble.

Primitive states can lie on different reduction cycles even when
both $d$ and $\Delta$ agree. At $d=10$ and $\Delta=40$, the
state $(3,1,1)$ represents the periodic complete
quotient $[\overline{6}]$ of $\sqrt{10}=[3;\overline{6}]$, whereas
$(2,2,3)$ represents $[\overline{2,1,1}]$.
\end{remark}

\section{Rectangle counts and the contribution of square heights}\label{sec:counting}

For intervals \(I,J\subset[0,1]\) with rational endpoints, the number
of states in \(\St_X\) with \((x,y)\in I\times J\) differs from the
corresponding volume by \(O(X)\), uniformly in \(I,J\). The total number
of square-height states is of order \(X\log X\). In both ensembles,
the volume term and the leading square-height term are proportional to
the same integral over \(I\times J\). Both cancel upon normalization,
leaving a uniform \(O(X^{-1/2})\) error in the rectangle probabilities.

\subsection{Rectangle counts including square heights}

Only square-height states can lie on a side \(x=t\) or \(y=t\) with
\(t\) rational. To distinguish open and closed sides, we express the
endpoint conditions as strict or weak linear inequalities in \((m,q,k)\).

\begin{lemma}[Linear inequalities for rational endpoints]\label[lemma]{lem:plane}
Let $t=p/s\in[0,1]$, where $p,s\in\Z$ and $s>0$. On the real reduced
cone,
\begin{equation}
 s^2q-2spm-p^2k
    =\frac{2u}{1+xy}(sx-p)(s+py).
 \label{eq:plane}
\end{equation}
The linear form on the left has the sign of $x-t$. Exchanging $q,k$
and $x,y$ gives the corresponding assertion for $y-t$.
\end{lemma}
\begin{proof}
Substitute \eqref{eq:inversecoordinates} and factor. The factor
$2u(s+py)/(1+xy)$ is positive even when $p=0$.
\end{proof}

\begin{lemma}[Uniform rectangle counts including square heights]\label[lemma]{lem:lattice}
Let $I,J$ be intervals with rational endpoints in $[0,1]$, with each
endpoint either included or excluded. Then
\begin{equation}
 \#\{S\in\St_X:x(S)\in I,y(S)\in J\}
  =\frac43X^{3/2}\int_{I\times J}\frac{\dd x\dd y}{(1+xy)^2}+O(X),
 \label{eq:auxrect}
\end{equation}
uniformly in $I,J$ and $X\ge2$.
\end{lemma}
\begin{proof}
Theorem 1.3 of Barroero--Widmer \cite{BarroeroWidmer2014} gives, for a
fixed definable family $Z$ with bounded fibers $Z_\tau\subset\R^3$,
\[
 \big|\#(Z_\tau\cap\Z^3)-\vol(Z_\tau)\big|
       \le C_Z\{1+V_1(Z_\tau)+V_2(Z_\tau)\},
\]
where $V_j$ is the sum of the $j$-dimensional coordinate-projection
volumes. Semialgebraic families are admissible.
Dividing \eqref{eq:plane} by $s^2$ gives
\[
 q-2tm-t^2k=\frac{2u}{1+xy}(x-t)(1+ty).
\]
By continuity, this identity and its counterpart for $y$ hold for every
real $t\in[0,1]$. For each of the finitely many choices of strict or weak
inequalities, the cone and height conditions together with the four
endpoint inequalities define a semialgebraic family parametrized by $X$
and the four endpoints.
The coordinate formulas give $m<\sqrt X$ and $q,k<2\sqrt X$.
Hence $V_1=O(\sqrt X)$ and $V_2=O(X)$ uniformly. By
\cref{prop:coordinates}, the volume is the main term in
\eqref{eq:auxrect}, since $\int_0^{\sqrt X}4u^2\dd u=\tfrac43X^{3/2}$.
\end{proof}

\Needspace{6\baselineskip}
\subsection{Counting states of square height}

At square height \(r^2\), both coordinates \(x\) and \(y\) are rational.
For each reduced fraction \(y=(r-m)/q=a/b\), the factorization
\(qk=(r-m)(r+m)\) reduces the count over \(r\le\sqrt X\) to a planar
lattice count. A parity condition makes the main term half the area
of a polygon. Summing over \(b\) gives the \(X\log X\) term in the
square-height count. Subtracting this contribution gives the second
term in \cref{prop:rectangles}.

\begin{lemma}[Square-height counts in rectangles]
\label[lemma]{lem:squares}
Let $I,J$ be as in \cref{lem:lattice}, and put
\[
 \mathcal A(I,J)=\int_{I\times J}\frac{\dd x\dd y}{(1+xy)^2}.
\]
Let $\operatorname{Sq}_{X,\varepsilon}(I,J)$ count the square-height
states in $\St_X$ with $(x,y)\in I\times J$, imposing
$\gcdop(m,q,k)=1$ when $\varepsilon=\mathrm{prim}$. Define
\begin{equation}
 \chi_{\mathrm{all}}=\frac1{2\zeta(2)},\qquad
 \chi_{\mathrm{prim}}=\frac1{2\zeta(2)^2}.
 \label{eq:squarecoefficients}
\end{equation}
Uniformly in the intervals and in $X\ge2$,
\begin{equation}
 \operatorname{Sq}_{X,\varepsilon}(I,J)
   =\chi_\varepsilon X\log X\,\mathcal A(I,J)+O(X).
 \label{eq:squarerectangles}
\end{equation}
In particular, $\St_X$ contains $O(X\log(2X))$ states of square
height, with or without the primitivity condition.
\end{lemma}
\begin{proof}
Put $U=\sqrt X$. We first count all square-height triples in $\St_X$.
They correspond bijectively to the quadruples $(a,b,h,c)\in\N^4$ satisfying
\[
 \begin{gathered}
 \gcdop(a,b)=1,\qquad 1\le a<b,\qquad 1\le h<c,\\
 ah+bc\equiv0\pmod2,\qquad ah+bc\le2U,
 \end{gathered}
\]
with state and coordinates given by
\[
 m=\frac{bc-ah}{2},\qquad q=bh,\qquad k=ac,\qquad
 x=\frac hc,\qquad y=\frac ab.
\]
At height $r^2$, write $(r-m)/q=a/b$ in lowest terms and set
$r-m=ah$, $q=bh$. The identity $(r-m)(r+m)=qk$ and
$\gcdop(a,b)=1$ force $r+m=bc$ and $k=ac$. The reduced-cone inequalities
give $a<b$ and $h<c$. We impose no coprimality condition on $h,c$.

Conversely, $bc>ah$ and the parity condition make $m$ and $r=(ah+bc)/2$
positive integers, with $r\le U$ by the bound on $ah+bc$.
Since $m^2+qk=r^2$ and
$0<h/c,a/b<1$, \cref{prop:coordinates} puts the triple in the reduced cone.

Fix $(a,b)$ with $a/b\in J$, and put $y=a/b$ and $T=2U/b$.
The region for $(h,c)$ is
\[
 0<h<c,\qquad c+yh\le T,\qquad h/c\in I.
\]
Since $c>0$, the bounds on $h/c$ are linear inequalities in $(h,c)$.
For each choice of open or closed endpoints, these regions form a
semialgebraic family with parameters $T,y$ and the endpoints of $I$.
Each region has diameter $O(T)$.
For each of the three possible parity classes of the coprime pair
$(a,b)$, the congruence selects an index-two sublattice of $\Z^2$.
It requires $h+c$ even when $a,b$ are odd, $c$ even when $a$ is even,
and $h$ even when $b$ is even. Each lattice has covolume $2$, and its first
successive minimum is at least $1$. Since the region's coordinate projections have
length $O(T)$, Barroero--Widmer's Theorem~1.3 \cite{BarroeroWidmer2014}
in dimension two gives half its area with error $O(T+1)$, uniformly
in the intervals and their endpoint conventions. Putting $h=xc$ gives
$\dd h\dd c=c\dd x\dd c$. The area is
\[
 \int_I\int_0^{T/(1+xy)}c\dd c\dd x=\frac{T^2}{2}F_I(y),\qquad
 F_I(y)=\int_I\frac{\dd x}{(1+xy)^2}.
\]
The local main term is consequently $U^2b^{-2}F_I(a/b)$.
Only $b\le2U$ can occur. Summing the local errors over $(a,b)$ costs
\[
 O\left(\sum_{b\le2U}b\left(\frac Ub+1\right)\right)=O(U^2).
\]

Put $G=\1_J F_I$. Since $F_I$ is nonincreasing and takes values in
$[0,1]$, its total variation is at most one. Multiplication by $\1_J$
adds at most two to this bound. Thus for $n\ge1$,
\[
 \sum_{j=1}^{n-1}G(j/n)=n\mathcal A(I,J)+O(1).
\]
Indeed, the error for the sum through $j=n$ is bounded by the total
variation of $G$, and omitting the last term costs $|G(1)|\le1$.

Let $\mu$ denote the M\"obius function. To impose $\gcdop(a,b)=1$,
we insert $\sum_{d\mid\gcdop(a,b)}\mu(d)$ and use the estimate with
$n=b/d$, obtaining
\[
 \begin{aligned}
 \sum_{\substack{1\le a<b\\\gcdop(a,b)=1}}G(a/b)
   &=\sum_{d\mid b}\mu(d)\sum_{1\le j<b/d}G(jd/b)\\
   &=\varphi_{\rm E}(b)\mathcal A(I,J)+O(\tau(b)).
 \end{aligned}
\]
Here $\varphi_{\rm E}$ is Euler's totient function and $\tau$ counts
divisors. Each divisor contributes a bounded error.
We use the elementary estimates
\[
 \sum_{b\le B}\frac{\varphi_{\rm E}(b)}{b^2}
     =\frac{\log B}{\zeta(2)}+O(1),\qquad
 \sum_{b\ge1}\frac{\tau(b)}{b^2}=\zeta(2)^2.
\]
The first follows by summing $\varphi_{\rm E}(b)/b=\sum_{d\mid b}\mu(d)/d$
with weight $1/b$ and using the harmonic sum estimate. The second follows
by writing $\tau(b)=\sum_{d\mid b}1$. With weights $U^2/b^2$, the
$O(\tau(b))$ errors therefore sum to $O(U^2)$. Taking $B=2U$ gives
\[
 \operatorname{Sq}_{X,\mathrm{all}}(I,J)
   =\frac{U^2\log(2U)}{\zeta(2)}\mathcal A(I,J)+O(U^2).
\]
Since $\log(2U)=\tfrac12\log X+\log 2$, this proves
\eqref{eq:squarerectangles} for $\varepsilon=\mathrm{all}$.

To impose primitivity, let \(\ell\) be a positive common divisor of
\(m,q,k\). Dividing the triple by \(\ell\) preserves \((x,y)\) and
divides its height by \(\ell^2\). For a square height \(d\), the new
height \(d/\ell^2\) is again an integer square. The count
\(\operatorname{Sq}_{X/\ell^2,\mathrm{all}}(I,J)\) therefore already includes
the parity condition for the divided triple. Its height is at least $2$,
so $\ell\le\sqrt{X/2}$. M\"obius inversion gives
\[
 \operatorname{Sq}_{X,\mathrm{prim}}(I,J)
   =\sum_{\ell\le\sqrt{X/2}}\mu(\ell)
       \operatorname{Sq}_{X/\ell^2,\mathrm{all}}(I,J).
\]
The remainders in the unrestricted square-height counts sum to
$O(X\sum_{\ell\ge1}\ell^{-2})=O(X)$. In the main term,
\[
 \sum_{\ell\ge1}\frac{\mu(\ell)}{\ell^2}=\frac1{\zeta(2)},\qquad
 \sum_{\ell\ge1}\frac{|\mu(\ell)|\log\ell}{\ell^2}<\infty.
\]
In \(\log(X/\ell^2)=\log X-2\log\ell\), the second term contributes \(O(X)\)
by absolute convergence. Extending the \(\ell^{-2}\) sum in the first term
to infinity costs \(O(\sqrt X\log(2X))=O(X)\). This gives the stated
primitive coefficient.
Taking $I=J=(0,1)$ proves the final bound.
\end{proof}

\subsection{Nonsquare counts and digit tails}

\begin{proposition}[Uniform two-term counts for both ensembles]
\label[proposition]{prop:rectangles}
Let $X\ge2$ and $\varepsilon\in\{\mathrm{all},\mathrm{prim}\}$. Take
$I,J$ as in \cref{lem:lattice} and $\eta_\varepsilon,\chi_\varepsilon$
as in \eqref{eq:eta} and \eqref{eq:squarecoefficients}, respectively.
All estimates are uniform in the intervals and the inclusion of their
endpoints. We have
\begin{gather}
 \#\Sx_X^{\varepsilon}
   =(\log2)\left\{\eta_\varepsilon\frac43X^{3/2}
                   -\chi_\varepsilon X\log X\right\}+O(X),
       \label{eq:total}\\
 \begin{aligned}
 &\#\{S\in\Sx_X^\varepsilon:(x(S),y(S))\in I\times J\}\\
 &\qquad=\left\{\eta_\varepsilon\frac43X^{3/2}
                   -\chi_\varepsilon X\log X\right\}
          \mathcal A(I,J)+O(X).
 \end{aligned}
 \label{eq:rectangles}
\end{gather}
The coefficients of
$X\log X$ in the all-state and primitive total counts are, respectively,
$-3\log2/\pi^2$ and $-18\log2/\pi^4$.
The normalized rectangle discrepancy satisfies
\begin{equation}
 \left|\Prb_{X,\varepsilon}\{(x,y)\in I\times J\}
                -\muh(I\times J)\right|\ll X^{-1/2}.
 \label{eq:rectanglenormalized}
\end{equation}

For the auxiliary count, let $R\in\N$ and take pairwise disjoint
rectangles $I_j\times J_j$, $1\le j\le R$, with intervals as above.
The number of states
in $\St_X$ with $(x,y)$ in their union, subject to $\gcdop(m,q,k)=1$
if $\varepsilon=\mathrm{prim}$, is
$\tfrac43\eta_\varepsilon X^{3/2}\sum_{j=1}^R\mathcal A(I_j,J_j)+O(RX)$.
Removing square-height states from the union costs $O(X\log(2X))$,
independently of $R$.
\end{proposition}
\begin{proof}
Write $N(X;I,J)$ for the count in \eqref{eq:auxrect}.
Since the height scales quadratically, M\"obius inversion over the common
divisors of \(m,q,k\) gives its primitive part
\begin{equation}
 N^{\mathrm{prim}}(X;I,J)=
 \sum_{\ell\le\sqrt{X/2}}\mu(\ell)N(X/\ell^2;I,J),
 \label{eq:mobius}
\end{equation}
where the minimal possible height is $2$.
The errors in \cref{lem:lattice} sum to
$O(X\sum \ell^{-2})=O(X)$. The main term uses
$\sum_{\ell\ge1}\mu(\ell)\ell^{-3}=1/\zeta(3)$, and its omitted tail is
$O(X^{3/2}\sum_{\ell>\sqrt{X/2}}\ell^{-3})=O(\sqrt X)$.
Thus
\[
 N^{\mathrm{prim}}(X;I,J)
   =\frac{4}{3\zeta(3)}X^{3/2}\mathcal A(I,J)+O(X).
\]

Subtract \eqref{eq:squarerectangles} to obtain \eqref{eq:rectangles}.
Taking $I=J=(0,1)$ and using $\mathcal A((0,1),(0,1))=\log2$
gives \eqref{eq:total}. Since $\muh(I\times J)=\mathcal A(I,J)/\log2$,
subtracting $\muh(I\times J)$ times \eqref{eq:total} from
\eqref{eq:rectangles} cancels both the volume and square-height terms.
The remainder is $O(X)$ uniformly in $I,J$, as $\muh(I\times J)\le1$.
Equation~\eqref{eq:total} gives $\#\Sx_X^\varepsilon\asymp X^{3/2}$
for large $X$. Since $(1,1,1)$ lies in both ensembles, adjusting the
constants extends this comparison to every $X\ge2$. Dividing the
remainder by $\#\Sx_X^\varepsilon$ gives
\eqref{eq:rectanglenormalized}.

Sum \eqref{eq:auxrect} or its primitive counterpart over the $R$
rectangles. The errors sum to $O(RX)$. The square-height count in the
union is bounded by the total in \cref{lem:squares}, so removal costs
$O(X\log(2X))$ independently of $R$.
\end{proof}

\begin{corollary}[Uniform digit tails]\label[corollary]{cor:tails}
For either ensemble and $X\ge2$, uniformly over integers $K\ge1$,
\begin{equation}
 \Prb_{X,\varepsilon}(A_1\ge K)
 =\frac{\log(1+1/K)}{\log2}+O(X^{-1/2}).
 \label{eq:tails}
\end{equation}
By stationarity, \eqref{eq:tails} also holds with $A_1$ replaced by $A_j$,
uniformly in the deterministic index $j\ge1$.
\end{corollary}
\begin{proof}
For irrational $x$, the event $A_1\ge K$ corresponds to the rectangle
$(0,1/K)\times(0,1)$. Apply \eqref{eq:rectanglenormalized} and integrate
the first marginal of \eqref{eq:naturalmeasure} over $(0,1/K)$.
By \cref{prop:reduction}, the same estimate holds at every deterministic
index $j\ge1$.
\end{proof}

\section{Counting continued-fraction words by denominator}\label{sec:cylinders}

For \(R\) distinct cylinders of depth \(n\), \eqref{eq:rectanglenormalized}
bounds the discrepancy of their union by \(O(R/\sqrt X)\).
For an individual word \(w\), slicing gives an error
\(O(X/q_w+\sqrt X)\) in the count of states in \(\St_X\) with
\(x(S)\in J_w\) (\cref{prop:slicing}). We sum these errors before
removing the square-height states from the union.

For \((\log X)/n>\hG\), the threshold \(q_w\le\sqrt X\) balances the
slicing errors against the omitted Gauss mass in \eqref{eq:slicedblock}.
This gives \eqref{eq:directblock} for all states. For primitive states
we apply M\"obius inversion to the difference between observed and
predicted counts. Thus the proof of \cref{thm:block} by slicing
is independent of the estimates for successive minima in
\cref{sec:sharpcount}, which we need when \(q_w\asymp X^{3/4}\).

\subsection{Cylinders and convergents}
Fix \(n\ge1\). The cylinders \(I_w\) of points beginning with
\(w=(a_1,\ldots,a_n)\in\N^n\) partition \(\Omega=(0,1)\setminus\Q\).
In the notation of \cref{sec:ensemble}, \(I_w=J_w\cap\Omega\) and
\(\muG^{(n)}(w)=\muG(I_w)=g_w\).
With \(p_{-1}=q_0=1\) and \(p_0=q_{-1}=0\), set
\[
 p_j=a_jp_{j-1}+p_{j-2},\qquad q_j=a_jq_{j-1}+q_{j-2},
 \qquad 1\le j\le n.
\]
Then \(p_j/q_j=[0;a_1,\ldots,a_j]\). We write \(p_w=p_n(w)\)
and \(q_w=q_n(w)\). The inverse of \(T^n:I_w\to\Omega\) is the
restriction to \(\Omega\) of the fractional linear map
\begin{equation}
 h_w(t)=\frac{p_n+p_{n-1}t}{q_n+q_{n-1}t},\qquad 0<t<1.
 \label{eq:inversebranch}
\end{equation}
This map takes \((0,1)\) bijectively onto \(J_w\) and extends
continuously to the endpoints, with \(h_w(0)=p_n/q_n\) and
\(h_w(1)=(p_n+p_{n-1})/(q_n+q_{n-1})\).
The determinant identity for convergents \cite{IosifescuKraaikamp2002} gives
\begin{equation}
 |J_w|=\frac1{q_n(q_n+q_{n-1})},\qquad
 \frac1{2q_n^2}\le |J_w|\le\frac1{q_n^2}.
 \label{eq:cylinderlength}
\end{equation}
At depth \(n\) the open intervals \(J_w\) are disjoint. For nonsquare
states \(x(S)\) is irrational, so \(I_w\) and \(J_w\) give the same count. In
\(\St_X\) we use \(J_w\), including rational interior
points and excluding both endpoints.

\subsection{Lattice counts and total variation}
Let \(\ell\) be a primitive integral normal to the plane in
\eqref{eq:plane} corresponding to \(x=p_n/q_n\). The integer points
on the planes \(\ell\cdot S=j\), \(j\in\Z\), form translates of one
planar lattice. To recover the volume from the areas of these sections,
we need an estimate uniform in the direction of \(\ell\).

\begin{lemma}[A sum--integral estimate for parallel sections]
\label[lemma]{lem:sections}
Let $Z\subset\R^3$ be bounded and semialgebraic, and let $e$ be a unit
vector. Suppose that the intersection of $Z$ with every line parallel
to $e$ has at most $M$ connected components, including isolated points.
Write
\[
 A(t)=\operatorname{area}\{w\in e^\perp:w+te\in Z\}.
\]
Here $\pi_{e^\perp}$ is orthogonal projection onto $e^\perp$, and
$\varR(A)$ is the supremum of the sums of absolute increments of $A$
over finite increasing sequences in $\R$.
Then $\varR(A)\le2M\operatorname{area}(\pi_{e^\perp}Z)$.
Consequently, for any $N>0$, $G(t)=A(t/N)/N$ satisfies
\begin{equation}
 \left|\sum_{j\in\Z}G(j)-\int_{\R}G(t)\dd t\right|
 \le \varR(G)
 \le \frac{2M}{N}\operatorname{area}(\pi_{e^\perp}Z).
 \label{eq:sectionquadrature}
\end{equation}
The interval components of a line section may be open, closed or
half-open. The function $A$ need not be continuous.
\end{lemma}
\begin{proof}
For a finite increasing sequence $t_0,\ldots,t_s$, the triangle
inequality gives
\[
 \sum_{i=1}^s |A(t_i)-A(t_{i-1})|
 \le \int_{e^\perp}\sum_{i=1}^s
       |\1_Z(w+t_i e)-\1_Z(w+t_{i-1}e)|\dd w .
\]
For each $w\in e^\perp$, the function $t\mapsto\1_Z(w+te)$ has
variation at most $2M$. It vanishes identically for
$w\notin\pi_{e^\perp}Z$. Taking the supremum over all such sequences
proves the first assertion. Rescaling the argument preserves total
variation, so $\varR(G)=\varR(A)/N$.
Finally compare $G(j)$ with $\int_j^{j+1}G(t)\dd t$ on each unit
interval and sum the variation bounds. The functions have bounded
support, so the sums are finite. This proves \eqref{eq:sectionquadrature}
even when some nonempty sections are isolated.
\end{proof}

\Needspace{4\baselineskip}
\begin{proposition}[A lattice point estimate in terms of $q_n$]
\label[proposition]{prop:slicing}
Fix $w\in\N^n$ and put $Q=q_w$. Let $I,J$ be
intervals with rational endpoints in $[0,1]$, with
$I\subseteq\overline{J_w}$. Each endpoint of either interval
may be included or excluded. Uniformly for $X\ge2$ and all these data,
\begin{align}
 &\#\{S\in\St_X:(x,y)\in I\times J\}\notag\\
 &\quad=\frac43X^{3/2}\int_{I\times J}\frac{\dd x\dd y}{(1+xy)^2}
       +O\!\left(\frac XQ+\sqrt X\right),\label{eq:slicedcount}\\
 &\#\{S\in\St_X:(x,y)\in I\times J,\ \gcdop(m,q,k)=1\}\notag\\
 &\quad=\frac4{3\zeta(3)}X^{3/2}\int_{I\times J}\frac{\dd x\dd y}{(1+xy)^2}
        +O\!\left(\frac XQ+\sqrt X\log(2X)\right).
       \label{eq:slicedprimitive}
\end{align}
\end{proposition}
\begin{proof}
Put $p=p_w$, $Q'=q_{n-1}(w)$ and $U=\sqrt X$.
The vector
\[
 \ell=(-2pQ,Q^2,-p^2)
\]
is primitive because $\gcdop(p,Q)=1$. Its Euclidean length satisfies
$Q^2\le |\ell|\le\sqrt6\,Q^2$. For every integer $j$, the integer
points of $\ell\cdot S=j$ form a translate of the rank-two lattice
$\Lambda=\ell^\perp\cap\Z^3$, whose covolume in its plane is $|\ell|$.
Indeed, choose $v\in\Z^3$ with $\ell\cdot v=1$. A basis of
$\Lambda$ together with $v$ is then a basis of $\Z^3$.
The corresponding parallelepiped has volume one and height
$1/|\ell|$ above $\ell^\perp$, so its base has area $|\ell|$.

The first successive minimum of $\Lambda$ in the Euclidean norm satisfies
\begin{equation}
 \lambda_1(\Lambda)\ge Q/2.\label{eq:sliceminimum}
\end{equation}
To see this, let $(M,V,W)\ne0$ lie in $\Lambda$. Reduction of
$Q^2V-2pQM-p^2W=0$ modulo $Q$ gives $Q\mid W$.
If $W\ne0$ the length is at least $Q$. If $W=0$, the same equation
gives $Q\mid2M$. Since $M=0$ would force $V=0$, we have
$|M|\ge Q/2$. This proves \eqref{eq:sliceminimum}.

Let $Z$ be the part of the real reduced cone with $u\le U$ and
$(x,y)\in I\times J$.
For every $S\in Z$, we have $x(S)\in I\subseteq\overline{J_w}$,
so the cylinder length formula \eqref{eq:cylinderlength} gives
\[
 |Qx-p|\le\frac1{Q+Q'},\qquad 0\le p\le Q.
\]
Using \eqref{eq:plane}, we obtain
\begin{equation}
 |\ell\cdot S|
 =\left|\frac{2u}{1+xy}(Qx-p)(Q+py)\right|\le4U.
 \label{eq:layercount}
\end{equation}
Thus only $O(U)$ planes $\ell\cdot S=j$ with $j\in\Z$ meet $Z$.
Moreover, $Z$ lies in the box $0<m<U$, $0<q,k<2U$.

On each plane $\ell\cdot S=j$, choose orthonormal coordinates with
origin at a lattice point. In these coordinates the section of $Z$ is
defined by one quadratic inequality and a fixed number of linear
inequalities. Taking the frame, origin, height bound and interval
endpoints as real parameters gives a fixed semialgebraic family of
bounded sections for each of the finitely many endpoint conventions.
Let $V_1$ be the sum of the lengths of the two coordinate projections
of the section. Since the box has diameter $3U$, we have $V_1\ll U$
uniformly in the choice of coordinates. In dimension two,
Barroero--Widmer's Theorem~1.3 \cite{BarroeroWidmer2014} bounds the
discrepancy by $O(1+V_1/\lambda_1(\Lambda))$. Thus \eqref{eq:sliceminimum}
gives
\begin{equation}
 \#(Z\cap\{\ell\cdot S=j\}\cap\Z^3)
 =\frac{\operatorname{area}(Z\cap\{\ell\cdot S=j\})}{|\ell|}
          +O(1+U/Q).
 \label{eq:layerestimate}
\end{equation}

Consecutive planes $\ell\cdot S=j$ are $1/|\ell|$ apart.
We therefore take $e=\ell/|\ell|$ and $N=|\ell|$ in \cref{lem:sections}. Then
\[
 G(j)=\frac{\operatorname{area}(Z\cap\{\ell\cdot S=j\})}{|\ell|},
 \qquad
 \int_{\R}G(t)\dd t=\int_{\R}A(s)\dd s=\vol(Z)
\]
by a change of variables and Fubini's theorem. On any line meeting $Z$,
the linear inequalities define an interval, which the quadratic inequality
cuts into at most two connected components. Thus we may take $M=2$.
The projection of $Z$ onto $e^\perp$ has area $O(U^2)$, so
\eqref{eq:sectionquadrature} gives a quadrature error of $O(U^2/Q^2)$.
By \eqref{eq:layercount}, $G(j)=0$ for $|j|>4U$. Summing
\eqref{eq:layerestimate} over $|j|\le4U$ therefore gives
\[
 \#(Z\cap\Z^3)-\vol(Z)
       =O(U^2/Q+U+U^2/Q^2)=O(X/Q+\sqrt X).
\]
Integrating the Jacobian in \eqref{eq:jacobian} over
$(0,U]\times I\times J$ gives the main term in \eqref{eq:slicedcount}.

For \eqref{eq:slicedprimitive}, apply M\"obius inversion as in
\eqref{eq:mobius}. Dividing a state by a common divisor $r$ leaves
$x,y$ unchanged, so the same rectangle and denominator $Q$ apply
when the height bound is reduced to $X/r^2$. With
$R=\lfloor\sqrt{X/2}\rfloor$, the total error $E$ from
\eqref{eq:slicedcount} satisfies
\[
 E\ll \frac XQ\sum_{1\le r\le R}r^{-2}
       +\sqrt X\sum_{1\le r\le R}r^{-1}
 \ll \frac XQ+\sqrt X\log(2X).
\]
The omitted tail of the main term is $O(\sqrt X)$, as in the proof
of \cref{prop:rectangles}. Both counts include square-height states.
\end{proof}

\Needspace{6\baselineskip}
\smallskip\noindent\textit{From cylinder counts to total variation.}\par\nobreak
We first use \eqref{eq:rectanglenormalized} to bound the total variation
distance in terms of the number of retained words. \Cref{lem:weightedTV}
then uses \cref{prop:slicing} to account for their denominators.
\Cref{rem:rateimprovement} compares the resulting exponents.

\begin{proposition}[Uniform discrepancy for individual cylinders]\label[proposition]{prop:cylinders}
Uniformly for $X\ge2$, $n\ge1$, $w\in\N^n$ and either ensemble,
\begin{equation}
 \left|\Prb_{X,\varepsilon}^{(n)}(w)-\muG(I_w)\right|
       \ll X^{-1/2}.\label{eq:worddiscrepancy}
\end{equation}
Put $V_X=\tfrac43(\log 2)X^{3/2}$. The number of states in $\St_X$
with $x(S)\in J_w$ is $V_X\muG(I_w)+O(X)$. For primitive states
in $\St_X$ the count is $V_X\muG(I_w)/\zeta(3)+O(X)$, with the
same uniformity.
\end{proposition}
\begin{proof}
The rectangle $J_w\times(0,1)$ has $\muh$-mass $\muG(I_w)$.
Applying \eqref{eq:rectanglenormalized} to this rectangle gives
\eqref{eq:worddiscrepancy}. The counts including square heights
follow from \eqref{eq:auxrect} and \eqref{eq:mobius}.
\end{proof}

We now sum the errors over a finite family of words. The following
lemma shows that the Gauss mass of the omitted words enters the
bound for total variation with coefficient one.

\begin{lemma}[A truncation bound for total variation]
\label[lemma]{lem:sharpTV}
Let $P$ and $\mu$ be probability measures on a countable discrete
space $W$, and let $\mathcal A\subseteq W$ be finite.
If $|P(B)-\mu(B)|\le E$ for every $B\subseteq\mathcal A$, then
\begin{equation}
 \TV(P,\mu)\le\mu(\mathcal A^c)+E.
 \label{eq:sharpTV}
\end{equation}
\end{lemma}
\begin{proof}
Write $\TV(P,\mu)=\sum_w(\mu_w-P_w)_+$. Within $\mathcal A$ the sum is
$\mu(B)-P(B)$ for $B=\{w\in\mathcal A:\mu_w>P_w\}$, hence is at most
$E$. Outside $\mathcal A$ each summand is at most $\mu_w$.
\end{proof}

Summing \eqref{eq:worddiscrepancy} over each subset of $\mathcal A$
and applying \cref{lem:sharpTV} gives the following bound.
\begin{corollary}[A bound in terms of the number of words]\label[corollary]{lem:finiteTV}
For any finite $\mathcal A\subset\N^n$,
\begin{equation}
 D_{X,\varepsilon}(n)\le\muG^{(n)}(\mathcal A^c)
             +C\frac{|\mathcal A|}{\sqrt X}.\label{eq:finiteTV}
\end{equation}
The constant $C$ is absolute and works for both ensembles.
\end{corollary}

\begin{lemma}[A bound in terms of the denominators]
\label[lemma]{lem:weightedTV}
Let $X\ge2$, $n\ge1$, and let $\mathcal A\subset\N^n$ be finite. Put
$S(\mathcal A)=\sum_{w\in\mathcal A}q_w^{-1}$,
$N(\mathcal A)=|\mathcal A|$, and $L_X=\log(2X)$. There is an absolute
constant $C$ such that
\begin{align}
 D_{X,\mathrm{all}}(n)&\le\muG^{(n)}(\mathcal A^c)+C\left(
 \frac{S(\mathcal A)}{\sqrt X}+\frac{N(\mathcal A)}X
       +\frac{L_X}{\sqrt X}\right),
       \label{eq:weightedTVall}\\
 D_{X,\mathrm{prim}}(n)&\le\muG^{(n)}(\mathcal A^c)+C\left(
 \frac{S(\mathcal A)}{\sqrt X}+\frac{L_XN(\mathcal A)}X
       +\frac{L_X}{\sqrt X}\right).
       \label{eq:weightedTVprim}
\end{align}
\end{lemma}
\begin{proof}
Fix $\mathcal B\subseteq\mathcal A$ and write $b=\muG^{(n)}(\mathcal B)$.
Of the $H=\#\Sx_X^\varepsilon$ nonsquare states, let $H_{\mathcal B}$
count those with word in $\mathcal B$. Then
\[
 H_{\mathcal B}-bH
   =(H_{\mathcal B}-b\eta_\varepsilon V_X)+b(\eta_\varepsilon V_X-H).
\]
Summing \eqref{eq:slicedcount} or \eqref{eq:slicedprimitive} over the
disjoint rectangles $J_w\times(0,1)$, $w\in\mathcal B$,
gives the main term $b\eta_\varepsilon V_X$. The sum of the errors is
\[
 \begin{cases}
 O\bigl(XS(\mathcal B)+\sqrt X\,N(\mathcal B)\bigr),
    &\varepsilon=\mathrm{all},\\
 O\bigl(XS(\mathcal B)+\sqrt X\,L_XN(\mathcal B)\bigr),
    &\varepsilon=\mathrm{prim}.
 \end{cases}
\]
By \cref{lem:squares}, removing the square-height states from the
whole union costs $O(XL_X)$ independently of $|\mathcal B|$.
The normalization term $b(\eta_\varepsilon V_X-H)$ is also $O(XL_X)$
by \eqref{eq:total} and $0\le b\le1$. Divide by $H\asymp X^{3/2}$ and use
$S(\mathcal B)\le S(\mathcal A)$ and $N(\mathcal B)\le N(\mathcal A)$.
Applying \cref{lem:sharpTV} gives \eqref{eq:weightedTVall} and
\eqref{eq:weightedTVprim} with coefficient one on the omitted mass.
\end{proof}

\subsection{Denominator tails and word counts}\label{sec:metricwordbounds}
For \(n\ge1\) and \(\alpha>0\), put
\[
 R=e^{n\alpha/2},\qquad
 \mathcal T_{n,\alpha}=\{w\in\N^n:q_w\le R\}.
\]
To apply \cref{lem:weightedTV}, we need the number of retained words,
the sum of \(1/q_w\) over them, and the Gauss mass of the omitted words.
We estimate all three quantities using the same partition sum.

For \(x\in I_w\), differentiate \(T^n\circ h_w=\mathrm{id}\) at
\(t=T^nx\). By \eqref{eq:inversebranch},
\(\lvert(T^n)'(x)\rvert=1/\lvert h'_w(t)\rvert=(q_n+q_{n-1}t)^2\).
Thus
\begin{equation}
 0\le\log|(T^n)'(x)|-2\log q_n(x)
 =2\log\!\left(1+\frac{q_{n-1}(x)}{q_n(x)}T^nx\right)\le\log4.
 \label{eq:derivative-denominator}
\end{equation}
Dividing by \(n\) identifies the level sets in \eqref{eq:defrate} with
the Lyapunov level sets of the Gauss map. The recurrence for the
denominators gives \(q_n\ge F_{n+1}\) for the Fibonacci numbers
(\(F_1=F_2=1\)), with equality at every depth for
\([0;1,1,\ldots]\). The least possible limiting exponent is therefore
\(\alpha_{\min}=\lim_{n\to\infty}(2/n)\log F_{n+1}=2\log\varphi\).

For \(s>1/2\), define \(Z_n(s)=\sum_{|w|=n}q_w^{-2s}\).
Since \(q_w\ge\prod_{j=1}^n a_j\), the set \(\mathcal T_{n,\alpha}\)
is finite and \(Z_n(s)\le\zeta(2s)^n\). For words \(u,v\) of lengths
\(m,n\ge1\), the identity \(h_{uv}=h_u\circ h_v\) gives
\[
 q_{uv}=q_uq_v+q_{m-1}(u)p_v,\qquad q_uq_v\le q_{uv}\le2q_uq_v.
\]
It follows that \(4^{-s}Z_m(s)Z_n(s)\le Z_{m+n}(s)\le Z_m(s)Z_n(s)\).
By subadditivity, \(\pressure(s)=\lim_{n\to\infty}n^{-1}\log Z_n(s)\)
exists, and the word \((1,\ldots,1)\) gives
\(\pressure(s)\ge-s\alpha_{\min}\). Iterating the lower bound for
\(Z_{m+n}\) yields \(Z_{kn}(s)\ge4^{-s(k-1)}Z_n(s)^k\).
Taking logarithms, dividing by \(k\), and letting \(k\to\infty\), we obtain
\begin{equation}
 Z_n(s)\le4^s e^{n\pressure(s)}.\label{eq:partitionbound}
\end{equation}

By H\"older's inequality, each \(n^{-1}\log Z_n(s)\) is convex in
\(s\), hence so is \(\pressure\). Since
\(\sup_{0<t<1}|h'_w(t)|^s=q_w^{-2s}\), the limit agrees near \(s=1\)
with the pressure of \(-s\log|T'|\) used in \eqref{eq:variance}.
For \(s>1/2\) it is the Diophantine pressure \(P_D\) of Kesseb\"ohmer
and Stratmann \cite[Theorem~1.3]{KesseboehmerStratmann2007}.
For \(\alpha>\alpha_{\min}\) put \(\ent(\alpha)=\alpha-I(\alpha)\).
Their dimension formula for the level set in \eqref{eq:defrate} gives
\[
 \ent(\alpha)=\alpha b(\alpha)=\inf_{s>1/2}\{\pressure(s)+s\alpha\}.
\]
They also show that \(b\) is real analytic on this interval and has
its unique maximum \(b(\hG)=1\). Summing \eqref{eq:cylinderlength}
gives \(1\le Z_n(1)\le2\), so \(\pressure(1)=0\).

For Lebesgue measure, Fang, Wu and Li
\cite[\S\S3.1--3.2]{FangWuLi2016} used exponential moments to estimate
both tails of \(n^{-1}\log q_n\), and Takahasi \cite{Takahasi2020}
obtained finite-\(n\) bounds with rate \(I\). For Gauss measure,
\eqref{eq:partitionbound} gives explicit constants for both tails
throughout the ranges below.

\begin{lemma}[Large deviations for convergent denominators]
\label[lemma]{lem:LD}
The rate \(I\) in \eqref{eq:defrate} is convex and real analytic on
\((\alpha_{\min},\infty)\), has its unique zero at \(\hG\), and is
strictly increasing above \(\hG\). For every \(n\ge1\) and \(\alpha>\hG\),
\begin{equation}
 \muG\{2\log q_n\ge n\alpha\}\le C_+ e^{-nI(\alpha)},
 \qquad C_+=4/\log2.
 \label{eq:upperLD}
\end{equation}
For every \(n\ge1\) and \(\alpha_{\min}<\alpha<\hG\),
\begin{equation}
 \muG\{2\log q_n\le n\alpha\}\le C_\alpha e^{-nI(\alpha)},
 \qquad C_\alpha=4^{\alpha/(\alpha-\alpha_{\min})}/\log2.
 \label{eq:lowerLD}
\end{equation}
For \(0<\delta<\hG-\alpha_{\min}\), one may use the single constant
\(C_-=C_{\hG-\delta}\) throughout \([\hG-\delta,\hG)\).
For \(\alpha\ge\hG\),
\begin{equation}
 0\le I'(\alpha)\le\frac12,\qquad
 \frac12\le\ent'(\alpha)\le1,\qquad \ent(\hG)=\hG.
 \label{eq:entropyslope}
\end{equation}
\end{lemma}
\begin{proof}
Analyticity and the unique zero follow from \(I(\alpha)=\alpha(1-b(\alpha))\).
The spectrum formula expresses \(I\) as the supremum of the affine
functions \((1-s)\alpha-\pressure(s)\), \(s>1/2\). Hence \(I\) is
convex, and the bound \(1-s\le1/2\) gives \(I'(\alpha)\le1/2\).
Since \(I'(\hG)=0\) and
\(I'(\alpha)\ge I(\alpha)/(\alpha-\hG)>0\) for \(\alpha>\hG\),
we obtain strict increase and \eqref{eq:entropyslope}. In particular,
\(I(\alpha)\le(\alpha-\hG)/2\) for \(\alpha\ge\hG\).

To bound the tails, we first restrict the range of \(s\) in the spectrum
formula. At \(\hG\) the formula gives \(\pressure(s)+s\hG\ge\hG\), so
\[
 \pressure(s)+s\alpha\ge\alpha+(s-1)(\alpha-\hG).
\]
The value at \(s=1\) is \(\alpha\). For the upper tail
\(\alpha>\hG\) we may therefore take \(1/2<s\le1\). For the lower
tail \(\alpha_{\min}<\alpha<\hG\) we may take \(s\ge1\), and we may
also impose \(s\le\alpha/(\alpha-\alpha_{\min})\), since beyond
this point \(\pressure(s)+s\alpha\ge s(\alpha-\alpha_{\min})>\alpha\).

Let \(E\) be either tail event. On the upper tail \(q_w\ge R\) and
\(2s-2\le0\), while on the lower tail \(q_w\le R\) and \(2s-2\ge0\).
In both cases \(q_w^{-2}\le R^{2s-2}q_w^{-2s}\). The Gauss density in
\eqref{eq:Gauss} and the length bound \eqref{eq:cylinderlength} give
\(\muG(I_w)\le q_w^{-2}/\log2\). Summing over these cylinders and
using \eqref{eq:partitionbound}, we obtain
\begin{equation*}
 \muG(E)\le\frac{R^{2s-2}}{\log2}Z_n(s)
 \le\frac{4^s}{\log2}\exp\{n(\pressure(s)+(s-1)\alpha)\}.
\end{equation*}
Replacing \(4^s\) by \(4\) for the upper tail and by
\(4^{\alpha/(\alpha-\alpha_{\min})}\) for the lower tail, we may now
take the infimum in \(s\). This proves \eqref{eq:upperLD} and
\eqref{eq:lowerLD}. Uniformity on \([\hG-\delta,\hG)\) follows
because \(C_\alpha\) decreases with \(\alpha\).
\end{proof}

\begin{lemma}[Words with bounded denominator]\label[lemma]{lem:compression}
For every \(n\ge1\) and \(\alpha>\hG\),
\begin{equation}
 |\mathcal T_{n,\alpha}|\le 4e^{n\ent(\alpha)},\qquad
 \muG^{(n)}(\mathcal T_{n,\alpha}^c)\le C_+e^{-nI(\alpha)},
 \label{eq:compression}
\end{equation}
and
\begin{equation}
 \sum_{w\in\mathcal T_{n,\alpha}}\frac1{q_w}
       \le 4e^{n(\alpha/2-I(\alpha))}.
 \label{eq:halfcompression}
\end{equation}
\end{lemma}
\begin{proof}
For \(j=0,1\) and \(1/2<s\le1\), we have \(2s-j>0\). Thus
\eqref{eq:partitionbound} gives
\[
 \sum_{w\in\mathcal T_{n,\alpha}}q_w^{-j}
 \le R^{2s-j}Z_n(s)\le4\exp\{n(\pressure(s)+s\alpha-j\alpha/2)\}.
\]
As in the proof of \cref{lem:LD}, the infimum of
\(\pressure(s)+s\alpha\) over \(1/2<s\le1\) is \(\ent(\alpha)\).
This gives the word count for \(j=0\) and \eqref{eq:halfcompression} for \(j=1\).
The omitted mass is \(\muG\{2\log q_n>n\alpha\}\), which is bounded
by \eqref{eq:upperLD}.
\end{proof}

\subsection{Bounds at logarithmic depths}\label{sec:slicedproof}
We prove \eqref{eq:directblock} and \eqref{eq:prefixuniform} of
\cref{thm:block}, together with the expansion \eqref{eq:betaexpansion}.
The next subsection proves \eqref{eq:fixedword}. Put $L=\log X$ and
$\alpha_X=L/n$. For \eqref{eq:directblock} we assume $\alpha_X>\hG$.

\begin{proof}[Proof of \eqref{eq:directblock} for all states]
For $\alpha>\hG$, apply \eqref{eq:weightedTVall} to $\mathcal T_{n,\alpha}$.
By \cref{lem:compression} and $\log(2X)\le2L$,
\begin{equation}
 D_{X,\mathrm{all}}(n)\ll
 X^{-1/2}e^{n(\alpha/2-I(\alpha))}
 +X^{-1}e^{n(\alpha-I(\alpha))}
 +e^{-nI(\alpha)}+\frac{L}{\sqrt X}.
 \label{eq:slicedblock}
\end{equation}
At $\alpha=\alpha_X$ we have $R=e^{n\alpha_X/2}=\sqrt X$, and the
first three terms all equal $e^{-nI(\alpha_X)}$.

To bound the last term, observe that $I(u)/u$ increases for $u>\hG$.
Indeed, convexity and $I(\hG)=0$ give
$uI'(u)-I(u)\ge\hG I'(u)>0$ by \cref{lem:LD}.
Thus $nI(\alpha_X)=L\,I(\alpha_X)/\alpha_X$ decreases with $n$ in this
range. In particular, $nI(\alpha_X)\le I(L)$.
At depth one, $q_1(a)=a$, so \eqref{eq:halfcompression} with $\alpha=L$ gives
\[
 \frac L2\le\log(\lfloor\sqrt X\rfloor+1)
 \le\sum_{a\le\sqrt X}\frac1a
 \le4\sqrt X\,e^{-I(L)}.
\]
Hence $L/\sqrt X\le8e^{-I(L)}\le8e^{-nI(\alpha_X)}$.
\end{proof}

\begin{proof}[Proof of \eqref{eq:directblock} for primitive states]
Applying \eqref{eq:weightedTVprim} directly introduces a logarithmic
factor in the term involving the number of words. To avoid this loss,
we apply M\"obius inversion to the difference between the observed and
predicted counts. For every integer $r\ge1$, $d(rS)=r^2d(S)$ and
$x(rS)=x(S)$, so scaling preserves the nonsquare condition and the word.
Write $N_\varepsilon(Y)=\#\Sx_Y^\varepsilon$ and $Y_r=X/r^2$.
Fix $n$ and $B\subseteq\N^n$. Subtract $\muG^{(n)}(B)$ times the
inversion formula for the total count from that for $B$. Since the
minimum height is $2$, we obtain
\begin{align}
 &N_{\mathrm{prim}}(X)
 \{\Prb_{X,\mathrm{prim}}^{(n)}(B)-\muG^{(n)}(B)\}\notag\\
 &\hspace{8mm}=\sum_{r\le\sqrt{X/2}}\mu(r)N_{\mathrm{all}}(Y_r)
 \{\Prb_{Y_r,\mathrm{all}}^{(n)}(B)-\muG^{(n)}(B)\}.
 \label{eq:probabilitymobius}
\end{align}
By \eqref{eq:total} and the proof of \cref{prop:rectangles},
$N_\varepsilon(Y)\asymp Y^{3/2}$ for $Y\ge2$. Taking absolute
values and then the supremum over $B$ yields
\begin{equation}
 D_{X,\mathrm{prim}}(n)
       \ll\sum_{r\le\sqrt{X/2}}r^{-3}D_{Y_r,\mathrm{all}}(n).
 \label{eq:mobiusdistance}
\end{equation}
Put $u_r=\max\{\hG,(\log Y_r)/n\}$. Then
$D_{Y_r,\mathrm{all}}(n)\ll e^{-nI(u_r)}$ by the all-state bound
if $u_r>\hG$ and by $D_{Y_r,\mathrm{all}}(n)\le1$ if $u_r=\hG$.
Since $\log Y_r=L-2\log r$, we have
\[
 \alpha_X-u_r=\min\{\alpha_X-\hG,\,2\log r/n\}.
\]
By \eqref{eq:entropyslope}, $n\{I(\alpha_X)-I(u_r)\}\le\log r$, so
$e^{-nI(u_r)}\le r e^{-nI(\alpha_X)}$. The weight $r^{-3}$ in
\eqref{eq:mobiusdistance} thus leaves the summable factor $r^{-2}$,
proving \eqref{eq:directblock}.
\end{proof}

\begin{proof}[Proof of \eqref{eq:prefixuniform}]
For $0<c<\cstar$ and $1\le n\le cL$ we have
$\alpha_X\ge\alpha_c>\hG$. As $I(u)/u$ increases there,
$nI(\alpha_X)=L\,I(\alpha_X)/\alpha_X\ge L\,I(\alpha_c)/\alpha_c
=L\beta(c)>\nobreak0$. Now apply \eqref{eq:directblock}.
\end{proof}

We now optimize \eqref{eq:slicedblock} over the denominator threshold.
Suppose $\alpha_X>\hG$ and let $A(\alpha)$ be the sum of the first
three terms on the right. The first is the
geometric mean of the other two. For $\hG<\alpha\le\alpha_X$ the
largest term is $e^{-nI(\alpha)}$, which decreases with $\alpha$.
For $\alpha\ge\alpha_X$ it is $X^{-1}e^{n\ent(\alpha)}$, which
increases with $\alpha$ by \eqref{eq:entropyslope}. Hence
\[
 e^{-nI(\alpha_X)}\le\inf_{\alpha>\hG}A(\alpha)
 \le A(\alpha_X)=3e^{-nI(\alpha_X)}.
\]
For fixed $0<c<\cstar$ and $n=\lfloor cL\rfloor\ge1$, the proof
of \eqref{eq:prefixuniform} gives $nI(\alpha_X)\ge L\beta(c)$.
Since $n(\alpha_X-\alpha_c)=(cL-n)/c$, \eqref{eq:entropyslope} gives
\[
 nI(\alpha_X)-L\beta(c)
 =n\{I(\alpha_X)-I(\alpha_c)\}-(cL-n)I(\alpha_c)
 \le\frac{cL-n}{2c}.
\]
Thus $\beta(c)$ is the best exponent obtainable by varying $\alpha$
in \eqref{eq:slicedblock} at this depth.

\begin{remark}[Comparison with a uniform error per cylinder]
\label[remark]{rem:rateimprovement}
Combining \eqref{eq:finiteTV} and \eqref{eq:compression} gives, for both ensembles,
\begin{equation}
 D_{X,\varepsilon}(n)\ll
 \frac{e^{n\ent(\alpha)}}{\sqrt X}+e^{-nI(\alpha)}
       \qquad(\alpha>\hG).
 \label{eq:block}
\end{equation}

For $0<c<c_{\mathrm u}=1/(2\hG)$ and $n=\lfloor cL\rfloor\ge1$,
taking $\alpha=L/(2n)$ in \eqref{eq:block} makes the two terms equal.
Since $I(u)/u$ increases for $u>\hG$, we have
$nI(L/(2n))\ge LcI(1/(2c))$. This gives the exponent
$\beta_{\mathrm u}(c)=cI(1/(2c))$. The bound \eqref{eq:prefixuniform}
holds over twice this range, $0<c<\cstar=2c_{\mathrm u}$, with
$\beta(c)=2\beta_{\mathrm u}(c/2)$.
\end{remark}

\begin{proof}[Proof of \eqref{eq:betaexpansion}]
By \cref{prop:variance} and its proof, $\pressure$ is analytic near $1$,
with $-\pressure'(1)=\hG$ and $\pressure''(1)=\sigG^2>0$.
The local analytic inverse $s(\alpha)$ of $-\pressure'$ therefore
satisfies $s(\hG)=1$. By convexity, $s(\alpha)$ minimizes
$\pressure(s)+s\alpha$ for $\alpha$ near $\hG$.
The spectrum formula in \cref{sec:metricwordbounds} and differentiation give
\begin{gather}
 -\pressure'(s(\alpha))=\alpha,\qquad
 I(\alpha)=(1-s(\alpha))\alpha-\pressure(s(\alpha)),
 \label{eq:legendre}\\
 I'(\alpha)=1-s(\alpha),\qquad
 I''(\alpha)=\frac1{\pressure''(s(\alpha))},\qquad
 I(\hG+t)=\frac{t^2}{2\sigG^2}+O(t^3).
 \label{eq:rateexpansion}
\end{gather}
Put $\delta=\cstar-c$. Substituting $t=1/c-\hG=\hG\delta/c$ in
\eqref{eq:rateexpansion} gives $cI(1/c)=\hG^2\delta^2/(2c\sigG^2)
+O(\delta^3)$. Since $1/c=\hG+O(\delta)$, this proves
\eqref{eq:betaexpansion}.
\end{proof}

\subsection{Continuant sums and sharpness for one digit}
For a word of length $m$, the denominator $q_m$ is its continuant.
The following estimates hold for every $m\ge1$ and $Q\ge1$. They
give \eqref{eq:fixedword} without the restriction $(\log X)/n>\hG$.
We also use them for the intervening digits in \cref{sec:correlations}.

\Needspace{11\baselineskip}
\begin{lemma}[Continuant sums]
\label[lemma]{lem:fixedcontinuants}
Put $H_Q=\sum_{a\le Q}1/a$ for real $Q\ge1$. For every integer $m\ge1$,
\begin{align}
 N_m(Q)&:=\#\{w\in\N^m:q_w\le Q\}
                  \le QH_Q^{m-1},\label{eq:fixedN}\\
 S^{\mathrm{rec}}_m(Q)&:=\sum_{\substack{w\in\N^m\\q_w\le Q}}
                  \frac1{q_w}\le H_Q^m,\label{eq:fixedS}\\
 \muG\{q_m>Q\}&\le\frac{3H_Q^{m-1}}{Q\log 2}.\label{eq:fixedtail}
\end{align}
\end{lemma}
\begin{proof}
Since $q_m\ge a_1\cdots a_m$, every digit of a word with $q_m\le Q$
is at most $Q$. For each prefix of length $m-1$, at most
$Q/(a_1\cdots a_{m-1})$ final digits meet the cutoff. Summing over
$1\le a_1,\ldots,a_{m-1}\le Q$ gives \eqref{eq:fixedN}, with the empty
product equal to one. Summing $1/(a_1\cdots a_m)$ over the full box
$1\le a_1,\ldots,a_m\le Q$ gives \eqref{eq:fixedS}.

For \eqref{eq:fixedtail}, suppose first that $Q\ge2$. Since the
denominators are nondecreasing, we can partition $\{q_m>Q\}$ according
to the first index $j+1$ with $q_{j+1}>Q$. Fix a prefix of length $j$
with $b=q_j\le Q$ and put $c=q_{j-1}$, so $(b,c)=(1,0)$ for the empty
prefix. Let $A$ be the least positive integer with $Ab+c>Q$. The next
digit can be any $a\ge A$, and all subsequent digits are unrestricted.
By \eqref{eq:cylinderlength}, the corresponding intervals have total length
\[
 \sum_{a\ge A}\frac1{(ab+c)((a+1)b+c)}
 =\frac1{b(Ab+c)}\le\frac1{bQ}.
\]
Using \eqref{eq:Gauss} and summing over prefixes, with $S^{\mathrm{rec}}_0(Q)=1$, gives
\[
 \muG\{q_m>Q\}\le\frac1{Q\log2}\sum_{j=0}^{m-1}S^{\mathrm{rec}}_j(Q)
 \le\frac1{Q\log2}\sum_{j=0}^{m-1}H_Q^j
 \le\frac{3H_Q^{m-1}}{Q\log2},
\]
since $H_Q\ge3/2$. For $1\le Q<2$ the right side exceeds one.
\end{proof}

\begin{proof}[Proof of \eqref{eq:fixedword}]
In \cref{lem:weightedTV}, take $Q=\sqrt X$ and retain the words with
$q_n\le Q$. Put $B=1+\log Q$ and $L_X=\log(2X)$. Since $H_Q\le B$ and
$1\le L_X\le2B$, \cref{lem:fixedcontinuants} gives, for both ensembles,
\[
 D_{X,\varepsilon}(n)
 \ll\frac{B^{n-1}+B^n+L_X B^{n-1}+L_X}{\sqrt X}
 \ll\frac{B^n}{\sqrt X}.
\]
In both \eqref{eq:weightedTVall} and \eqref{eq:weightedTVprim},
we bounded the term involving $N(\mathcal A)$ by $L_XN_n(Q)/X$.
The implied constants are absolute.
\end{proof}

For each tail event $A_1\ge K$, \eqref{eq:tails} gives a discrepancy
of $O(X^{-1/2})$ uniformly in $K$. The next proposition shows that
the supremum over all sets of digits has order $(\log X)/\sqrt X$.

\begin{proposition}[Total variation for one digit]\label[proposition]{prop:onedigit}
For both ensembles,
\[
 D_{X,\varepsilon}(1)\asymp\frac{\log X}{\sqrt X}
 \qquad(X\to\infty).
\]
\end{proposition}
\begin{proof}
The upper bound follows from \eqref{eq:fixedword}. For the lower bound,
fix an ensemble and put $U=\sqrt X$ and $N=\#\Sx_X^\varepsilon$.
Let $K_a$ count its states with first digit $a$ and put
$g_a=\muG\{a_1=a\}$. Each such state satisfies $aq<\sqrt d+m<2U$.
We shall find a set $\mathcal D$ of digits with
$\sum_{a\in\mathcal D}1/a\gg\log U$ such that $Ng_a-K_a\gg U^2/a$
for each $a\in\mathcal D$. The deficit comes from rounding the
upper bound $2U/a$ on $q$.

For $a\in\N$ and $V\ge1$, let $T_\varepsilon(a,V)$ count the triples
$(m,q,k)\in\N^3$ with
\[
 q\le V,\qquad q-2m<k<q+2m,\qquad
 a<z=\frac{\sqrt{m^2+kq}+m}{q}<a+1,
\]
subject also to $\gcdop(m,q,k)=1$ in the primitive case.
This count allows square heights and imposes no bound on $d$.
Thus $K_a\le T_\varepsilon(a,2U/a)$ for $a\le2U$.

First count all triples at fixed $q$. Put $j=2m-aq$ and
$f(t)=qt^2-2mt-k$. Since $z$ is the positive root of $f$, the
inequalities $a<z<a+1$ are equivalent to $f(a)<0<f(a+1)$.
They also imply $f(1)<0$, so $k>q-2m$. The conditions on $k$ reduce to
\[
 \max\{0,-aj\}<k<\min\{(a+1)(q-j),(a+1)q+j\}.
\]
The interval is nonempty exactly when $|j|<q$. Its length is
$(a+1)(q-|j|)$. Since the interval is open with integer endpoints,
there are $(a+1)(q-|j|)-1$ choices for $k$. Each such $j$ with
$j\equiv aq\pmod 2$ gives a positive integer $m$.
The sum of $q-|j|$ over these $j$ counts
ordered pairs in $\{1,\ldots,q\}^2$ whose difference has the prescribed
parity, so it is $q^2/2+O(1)$. Summing over the admissible $j$
therefore gives $(a+1)q^2/2+O(a+q)$ triples.

Writing $\{V\}$ for the fractional part of $V$, we have
\[
 \sum_{q\le V}q^2=\frac{V^3}{3}
     +\left(\frac12-\{V\}\right)V^2+O(V).
\]
Thus
\[
 T_{\mathrm{all}}(a,V)
 =\frac{(a+1)V^3}{6}+\frac{(a+1)V^2}{4}(1-2\{V\})+O(aV+V^2).
\]
Scaling a triple preserves $z$ and the cone inequalities, so
M\"obius inversion gives
\[
 T_{\mathrm{prim}}(a,V)=\sum_{r\le V}\mu(r)T_{\mathrm{all}}(a,V/r).
\]
Replacing $\sum_{r\le V}\mu(r)/r^3$ by $1/\zeta(3)$ changes the cubic
term by $O(aV)$. The quadratic terms with $r\ge2$ contribute at most
$\tfrac14(a+1)V^2\bigl(\zeta(2)-1\bigr)$ in absolute value.
For $T_{\mathrm{all}}$ only the term with $r=1$ occurs.
Summing the errors over $r\le V$ gives, for either value of $\varepsilon$,
\[
 T_\varepsilon(a,V)\le\eta_\varepsilon\frac{(a+1)V^3}{6}
 +\frac{(a+1)V^2}{4}\bigl(\zeta(2)-2\{V\}\bigr)
 +O\bigl(aV\log(2V)+V^2\bigr).
\]

Now take $V=2U/a$ and restrict to the digits
\[
 \mathcal D=\{a\in\N:U^{2/3}\le a\le U^{3/4},\ \{2U/a\}\ge9/10\}.
\]
Then $\zeta(2)-2\{V\}\le\zeta(2)-9/5<0$. By \eqref{eq:Gauss}
and \eqref{eq:total},
\[
 \begin{aligned}
 g_a&=\frac{\log(1+1/(a(a+2)))}{\log2}
      =\frac{1}{a^2\log2}+O(a^{-3}),\\
 Ng_a&=\eta_\varepsilon\frac{(a+1)V^3}{6}
       +O\left(\frac{U^3}{a^3}+\frac{U^2\log U}{a^2}\right).
 \end{aligned}
\]
The negative term in the bound for $T_\varepsilon$ has magnitude
$\asymp U^2/a$. Dividing the combined errors in $T_\varepsilon$ and
$Ng_a$ by $U^2/a$ gives
\[
 O\!\left(\frac{U}{a^2}+\frac{\log U}{a}
           +\frac{a\log(2V)}{U}+\frac1a\right)=o(1)
\]
uniformly for $U^{2/3}\le a\le U^{3/4}$. Hence
\[
 Ng_a-K_a\ge Ng_a-T_\varepsilon(a,V)\gg U^2/a
 \qquad(a\in\mathcal D).
\]

Group the digits by $h=\lfloor2U/a\rfloor$. For each integer $h$
with $3U^{1/4}\le h\le U^{1/3}$, the interval
\[
 \frac{2U}{h+1}<a\le\frac{2U}{h+9/10}
\]
contains $\gg U/h^2$ integers, all in $\mathcal D$ for sufficiently
large $U$. Indeed, its length is $\asymp U/h^2\gg U^{1/3}$.
These intervals are disjoint. Since $1/a\ge h/(2U)$ on each interval,
its contribution to the reciprocal sum is $\gg1/h$. Thus
\[
 \sum_{a\in\mathcal D}\frac1a
 \gg\sum_{3U^{1/4}\le h\le U^{1/3}}\frac1h\gg\log U.
\]
Summing the deficits in the first equality of \eqref{eq:shortfallidentity}
and using $N\asymp U^3$ gives
\[
 D_{X,\varepsilon}(1)\ge\frac1N\sum_{a\in\mathcal D}(Ng_a-K_a)
 \gg\frac{\log U}{U}\asymp\frac{\log X}{\sqrt X}.\qedhere
\]
\end{proof}

\section{Lattice counts near the cutoff}\label{sec:sharpcount}

Put \(U=\sqrt X\) and \(L=\log X\). For a word \(w\) with convergent
\(p/Q\), the condition \(x\in J_w\) cuts out a region of volume
\(\asymp U^3/Q^2\) in the reduced cone of height at most \(X\).
When \(Q\asymp X^{3/4}\), the predicted count \(Ng_w\) is of order
one, but some words occur much more often
(\cref{prop:individualsharpness}). By \eqref{eq:shortfallidentity},
it suffices to sum the probability deficits \((g_w-P_w)_+\) at a
fixed depth. We first bound the deficit of a single word and then
estimate the sum over words with \(q_w\le V\).

\subsection{Lattice counts for a single word}

For a word \(w\) of depth \(n\), write \(p=p_n(w)\), \(Q=q_n(w)\)
and \(g_w=\muG(J_w)\). By \eqref{eq:layercount}, the region
\(u\le U\), \(x\in J_w\) lies within distance \(4U/Q^2\) of the plane
\(x=p/Q\), since its normal vector \(\ell\) has length at least
\(Q^2\). We stretch the region and \(\Z^3\) by \(Q^2\) in the normal
direction. Put
\begin{equation}
 \ell=(-2pQ,Q^2,-p^2),\quad e=\frac{\ell}{|\ell|},\quad
 A_{p/Q}=I+(Q^2-1)ee^{\mathsf T},\quad
 \Lambda_w=A_{p/Q}\Z^3.
 \label{eq:anisotropicmap}
\end{equation}
The eigenvalues of \(A_{p/Q}\) are \(1,1,Q^2\), so
\(\det\Lambda_w=Q^2\). We use Euclidean successive minima and
write \(\lambda_w=\lambda_1(\Lambda_w)\). In particular,
\(\lambda_w\ge1\).

For \(U>0\), let \(Z_w(U)\) be the region in the real reduced cone
defined by \(u\le U\) and \(x\in J_w\). By \cref{prop:coordinates}
and \eqref{eq:cylinderlength},
\begin{equation}
 V_w(U):=\vol Z_w(U)=\frac43(\log2)U^3g_w,\qquad
 \frac1{4(\log2)Q^2}\le g_w\le\frac1{(\log2)Q^2}.
 \label{eq:sharpcylmass}
\end{equation}
For \(S\in Z_w(U)\), we have \(|S|\le3U\) and
\(|e\cdot S|\le4U/Q^2\). Hence
\(|A_{p/Q}S|\le3U+4U(1-Q^{-2})<7U\), so
\begin{equation}
 A_{p/Q}Z_w(U)=U A_{p/Q}Z_w(1)\subset B(0,7U).
 \label{eq:anisotropicball}
\end{equation}

For a lattice \(\Lambda\), write \(\Lambda_{\mathrm{all}}=\Lambda\)
and let \(\Lambda_{\mathrm{prim}}\) consist of the nonzero vectors of
\(\Lambda\) that cannot be written as \(rv\) with \(v\in\Lambda\)
and an integer \(r\ge2\). Recall the constants \(\eta_\varepsilon\)
in \eqref{eq:eta}.

\begin{lemma}[Counting lattice points in dimension three]
\label[lemma]{lem:anisotropic}
Let \(\Lambda\subset\R^3\) be a full-rank lattice of covolume \(d\)
with successive minima \(\lambda_1\le\lambda_2\le\lambda_3\).
Let \(K\) range over a fixed semialgebraic family of subsets of
\(B(0,C_0)\setminus\{0\}\), where \(C_0>0\). For \(U>0\) and
\(\varepsilon\in\{\mathrm{all},\mathrm{prim}\}\),
\begin{equation}
 \#(UK\cap\Lambda_\varepsilon)
 =\eta_\varepsilon\frac{\vol(UK)}d
   +O\!\left(1+\frac U{\lambda_1}
              +\frac{U^2}{\lambda_1\lambda_2}\right).
 \label{eq:latticeboth}
\end{equation}
For primitive points the term \(U/\lambda_1\) may be omitted.
The implied constants depend only on the family and \(C_0\).
\end{lemma}

\begin{proof}
For all lattice points apply Barroero--Widmer
\cite[Theorem~1.3]{BarroeroWidmer2014}. The dilates form a fixed
semialgebraic family with bounded fibers. Their coordinate projections
have lengths \(O(U)\) and areas \(O(U^2)\).

For the primitive count, choose a shortest nonzero vector \(v_1\)
of \(\Lambda\) and put \(D=\R v_1\). Then \(\Lambda\cap D=\Z v_1\),
so the only primitive points on \(D\) are \(\pm v_1\). Every lattice
vector outside \(D\) has length at least \(\lambda_2\). Thus the
M\"obius sum off \(D\) stops at \(C_0U/\lambda_2\), which lets us
bound the sum of the linear errors by \(O(U^2/(\lambda_1\lambda_2))\).

Put \(u_i=U/\lambda_i\) and \(T=C_0u_2\). By Minkowski's second
theorem \cite[\S2]{BarroeroWidmer2014},
\(\lambda_1\lambda_2\lambda_3\asymp d\). If \(T<1\), all lattice
points of \(UK\) lie on \(D\), and
\(\vol(UK)/d\ll u_1u_2u_3\ll u_1u_2\) since \(u_3\le u_2<1/C_0\).
This proves the primitive estimate in this case.

Suppose \(T\ge1\) and put \(N(V)=\#((VK\setminus D)\cap\Lambda)\).
Removing \(D\) leaves the volume unchanged and removes at most
\(2\lfloor C_0V/\lambda_1\rfloor\) lattice points, so the estimate
for all lattice points applies to \(N(V)\). Since \(rD=D\),
multiplication by a positive integer \(r\) maps the points counted
by \(N(U/r)\) bijectively onto \((UK\setminus D)\cap r\Lambda\).
Thus \(N(U/r)=0\) for \(r>T\), and M\"obius inversion gives
\begin{equation}
 \begin{aligned}
 \#((UK\setminus D)\cap\Lambda_{\mathrm{prim}})
 &=\sum_{r\le T}\mu(r)N(U/r)\\
 &=\frac{\vol(UK)}d\sum_{r\le T}\frac{\mu(r)}{r^3}
   +O\bigl(T+u_1\log(2T)+u_1u_2\bigr).
 \end{aligned}
 \label{eq:offlinemobius}
\end{equation}
Since \(u_1\ge u_2\ge1/C_0\) and \(\log(2T)\ll T\), the error is
\(O(u_1u_2)\). Replacing the finite sum by \(1/\zeta(3)\)
introduces an error of size
\[
 \frac{\vol(UK)}d\left|\sum_{r>T}\frac{\mu(r)}{r^3}\right|
 \ll\frac{u_1u_2u_3}{T^2}\ll u_1u_2,
\]
since \(u_3\le u_2=T/C_0\). Including the possible contributions
of \(\pm v_1\) gives the stated error \(O(1+u_1u_2)\).
\end{proof}

To apply the lemma, take \(K=A_{p/Q}Z_w(1)\). These sets belong to
a fixed semialgebraic family. By the proof of \cref{lem:lattice},
\(q-2tm-t^2k\) has the sign of \(x-t\) on the reduced cone for
every real \(t\in[0,1]\).
For \(v\in\R^3\), impose the cone, height and interval conditions on
\((m,q,k)=Bv\), treating the entries of \(B\) and the two endpoints
as real parameters. Intersect with \(0<|v|<7\) to bound every fiber.
For \(B=A_{p/Q}^{-1}\) and the endpoints of \(J_w\) this gives exactly
\(K\) by \eqref{eq:anisotropicball}.

Let \(N_{w,\varepsilon}(U)\) count the integer points in \(Z_w(U)\),
including those of square height, with \(\gcdop(m,q,k)=1\) imposed
when \(\varepsilon=\mathrm{prim}\). The map \(A_{p/Q}\) preserves
primitivity relative to the image lattice and multiplies volume by
\(\det\Lambda_w\). Write \(\lambda_i=\lambda_i(\Lambda_w)\).
By \cref{lem:anisotropic}, uniformly in the word and its depth,
\begin{equation}
 \begin{aligned}
 N_{w,\varepsilon}(U)&=\eta_\varepsilon V_w(U)+E_{w,\varepsilon}(U),\\
 |E_{w,\varepsilon}(U)|&\ll
 1+\1_{\{\varepsilon=\mathrm{all}\}}\frac U{\lambda_1}
     +\frac{U^2}{\lambda_1\lambda_2}.
 \end{aligned}
 \label{eq:wordlattice}
\end{equation}
The next inequality bounds the primitive counting error in terms
of \(U\) and \(Q\) and controls the contribution of small \(\lambda_w\)
in \cref{prop:sharpband}. For every word \(w\),
\begin{equation}
 \lambda_1(\Lambda_w)\lambda_2(\Lambda_w)\ge Q/\sqrt5.
 \label{eq:minimaproduct}
\end{equation}
To see this, let \(P\) be the plane spanned by independent \(v_1,v_2\in\Lambda_w\)
with \(|v_i|=\lambda_i\). The vectors
\[
 b=(Q,2p,0),\qquad c=(p,0,-2Q)
\]
span \(\ell^\perp\) and are fixed by \(A_{p/Q}\). If \(P\ne\ell^\perp\),
choose \(v\in\{b,c\}\setminus P\). The three vectors generate a
sublattice of \(\Lambda_w\), so
\[
 Q^2=\det\Lambda_w\le|\det(v_1,v_2,v)|
 \le\sqrt5\,Q\lambda_1\lambda_2.
\]
If \(P=\ell^\perp\), then
\(v_1=A_{p/Q}^{-1}v_1\in\Z^3\), so \eqref{eq:sliceminimum} gives
\(\lambda_1\ge Q/2\). Since \(\lambda_2\ge1\), this proves
\eqref{eq:minimaproduct} in the remaining case.

For primitive points, \eqref{eq:wordlattice} and
\eqref{eq:minimaproduct} give \(\lvert E_{w,\mathrm{prim}}(U)\rvert
\ll1+U^2/Q\). This improves the error in \eqref{eq:slicedprimitive}
to \(O(1+X/Q)\), also for the subrectangles allowed there.
Indeed, \eqref{eq:layercount} still gives the inclusion in \(B(0,7U)\),
and the conditions on \(y\) use the forms \(k-2tm-t^2q\).
The bound is uniform over all choices of open or closed endpoints.

\begin{proposition}[Maximum word-count discrepancy near \(Q=X^{3/4}\)]
\label[proposition]{prop:individualsharpness}
For either ensemble let \(N=\#\Sx_X^\varepsilon\) and let \(K_w\)
count its states with prefix \(w\). As \(X\to\infty\),
\[
 \max_{X^{3/4}\le q_w\le 3X^{3/4}} |K_w-Ng_w|
 \asymp
 \begin{cases}
 X^{1/2} & \text{if }\varepsilon=\mathrm{all},\\
 X^{1/4} & \text{if }\varepsilon=\mathrm{prim}.
 \end{cases}
\]
The maximum ranges over all word lengths.
\end{proposition}
\begin{proof}
Throughout this range \(Ng_w\asymp1\) by \eqref{eq:total} and
\eqref{eq:sharpcylmass}. For large \(X\) we have \(Q=q_w>2U\),
so no state of square height in \(\St_X\) has \(x\in J_w\).
Indeed, the reduced denominator \(b\) of \(x=q/(u+m)\) would satisfy
\(b\le u+m<2U<Q\), but \(x\in J_w\) would imply
\(1/(bQ)\le|x-p/Q|<1/Q^2\).
Since \(Q\asymp U^{3/2}\), \eqref{eq:slicedcount} gives an error
\(O(U)\) for all states, while \eqref{eq:wordlattice} and
\eqref{eq:minimaproduct} give \(O(1+U^2/Q)=O(U^{1/2})\) for
primitive states.

For the all-state ensemble take \(S_0=(1,1,1)\), with
\(x(S_0)=\sqrt2-1=[0;2,2,\ldots]\). Choose the shortest prefix \(w\)
with \(Q\ge U^{3/2}\). The recurrence for the denominators gives
\(Q<3U^{3/2}\). All \(\lfloor U/\sqrt2\rfloor\) positive multiples
of \(S_0\) of height at most \(X\) have this prefix.

For the primitive ensemble a word of length three suffices. Let \(a\)
be the least positive even integer with \(a^2-1\ge U^{3/2}\). For
\(w=(a-1,1,a-1)\) we have
\[
 p=a,\qquad Q=a^2-1\sim U^{3/2},\qquad
 J_w=\left(\frac{a+1}{Q+a},\frac aQ\right).
\]
We choose \(m,q,k\) so that the linear form in \cref{lem:plane}
has opposite signs at the two endpoints of \(J_w\). For each coprime pair
\(1\le r,s\le T=\lfloor U^{1/4}/2\rfloor\), put
\[
 q=2r+s,\qquad m=aq/2-r,\qquad k=2ar-q.
\]
Since \(a\) is even, \(m\) is an integer. For large \(U\),
we have \(q\le3T=o(a)\), \(m>q\), \(k>0\) and
\(2m-k=(a+1)s>0\). Thus the state is reduced. It is primitive since
\(\gcdop(m,q)=\gcdop(r,s)=1\), and
\[
 m^2+kq=(aq/2+r)^2-q^2<X,
 \qquad aq/2+r\le(3/4+o(1))U.
\]
Writing \(F(h,b)=b^2q-2bhm-h^2k\), we find
\[
 F(a,Q)=-k<0,\qquad F(a+1,Q+a)=(a+2)s+2r>0.
\]
Hence \(x\in J_w\) by \cref{lem:plane}, and the height is nonsquare
since \(Q>2U\). The state determines \(r=aq/2-m\) and \(s=q-2r\).
Excluding pairs with a common divisor \(j\ge2\) leaves at least
\(T^2-\sum_{j=2}^T\lfloor T/j\rfloor^2\ge(2-\zeta(2))T^2\)
pairs. Thus \(K_w\gg U^{1/2}\).
\end{proof}

\subsection{The dual lattice and word probabilities}\label{sec:dualwords}

By Minkowski's second theorem, the quadratic term in
\eqref{eq:wordlattice} satisfies
\(U^2/(\lambda_1\lambda_2)\asymp U^2\lambda_3/Q^2\).
We estimate \(\lambda_3\) in terms of the first successive minimum
of the dual lattice, defined by
\[
 \Lambda^*=\{z\in\R^3:z\cdot v\in\Z\text{ for every }v\in\Lambda\}.
\]

\begin{lemma}[Transference in dimension three]
\label[lemma]{lem:primaldualtransfer}
Let \(\Lambda\subset\R^3\) be a full-rank lattice of covolume \(d\)
with Euclidean successive minima \(\lambda_1\le\lambda_2\le\lambda_3\).
Then
\begin{align}
 1\le\lambda_3\lambda_1(\Lambda^*)&\le 6/\pi,
 \label{eq:lastdual}\\
 d^{1/3}\lambda_1(\Lambda^*)
 &\le\sqrt{\frac6\pi}\,\sqrt{d^{-1/3}\lambda_1}.
 \label{eq:primaldualtransfer}
\end{align}
\end{lemma}
\begin{proof}
A nonzero dual vector has a nonzero integral scalar product with at
least one of three independent lattice vectors of lengths at most
\(\lambda_3\). This proves the lower bound in \eqref{eq:lastdual}.
Choose independent \(v_1,v_2\in\Lambda\) with \(|v_i|=\lambda_i\).
For \(v\in\Lambda\), the quotient \(\det(v_1,v_2,v)/d\) is an integer,
by expansion in a positively oriented lattice basis. Hence \((v_1\times v_2)/d\) is a nonzero dual vector and
\[
 \lambda_1(\Lambda^*)\le\lambda_1\lambda_2/d.
\]
Minkowski's second theorem for the unit ball of volume \(4\pi/3\)
gives \(\lambda_1\lambda_2\lambda_3\le6d/\pi\). This proves the
upper bound in \eqref{eq:lastdual}. Since \(\lambda_2\le\lambda_3\),
we also have \(\lambda_2^2\le6d/(\pi\lambda_1)\). Substitution gives
\eqref{eq:primaldualtransfer}.
\end{proof}

For a word \(w\) with convergent \(p/Q\), put
\begin{equation}
 \etad_w=Q^{2/3}\lambda_1(\Lambda_w^*)
        =Q^{2/3}\lambda_1(A_{p/Q}^{-1}\Z^3).
 \label{eq:dualmark}
\end{equation}
The second equality uses the symmetry of \(A_{p/Q}\). The factor
\(Q^{2/3}\) rescales the dual lattice to covolume one. Define
\(\etad_n(x)=\etad_w\) on each depth-\(n\) cylinder \(I_w\).
By \eqref{eq:lastdual},
\begin{equation}
 \frac{\lambda_3(\Lambda_w)}U
 \asymp\frac{Q^{2/3}}{U\etad_w}.
 \label{eq:dualtransference}
\end{equation}

In \cref{sec:jointcusp} we bound the Gauss mass of words with
\(R\le q_n\le\kappa_0R\) and \(\etad_n<a\).
In \cref{sec:tailproof} we combine this
estimate with \eqref{eq:dualtransference} to bound the weighted
sum of third successive minima.
For realized words, \cref{prop:occupiedtail} also uses
\eqref{eq:primaldualtransfer} to bound \(\etad_w\).

\smallskip\noindent\emph{States of square height with \(x\in J_w\).}
To pass from \eqref{eq:wordlattice} to word probabilities, we
subtract the square-height states. For a single word we need an
error of order \(U^2g_w\asymp(U/Q)^2\). The \(O(X)\) error in
\eqref{eq:squarerectangles} is too large when \(Q\) grows.
Let \(s_{w,\varepsilon}(U)\) be the number of
square-height states included in \(N_{w,\varepsilon}(U)\), and put
\(\log^+ t=\max(0,\log t)\). We claim that for every \(U>0\),
uniformly in the word and its depth,
\begin{equation}\label{eq:wordsquarecount}
 s_{w,\varepsilon}(U)
 =2\chi_\varepsilon(\log2)U^2g_w\log^+(U/Q)+O(U^2g_w).
\end{equation}

First take \(\varepsilon=\mathrm{all}\). In the parametrization of
\cref{lem:squares} we have \(x=h/c\), \(y=a/b\), \(1\le a<b\) and
\(\gcdop(a,b)=1\). The integer \(ah+bc\) is even and at most \(2U\).
Write \(p'/Q'\) for the
preceding convergent, with \((p',Q')=(0,1)\) at depth one.
The endpoint vectors of \(J_w\) in \eqref{eq:inversebranch} have
determinant \(\pm1\). Thus for positive integers \(h,c\),
\begin{equation}\label{eq:cylinderintegercoordinates}
 \frac hc\in J_w
 \quad\Longleftrightarrow\quad
 (h,c)=i(p,Q)+j(p+p',Q+Q'),\qquad i,j\in\N.
\end{equation}
Both coefficients are strictly positive because the interval is open.
No coprimality condition is imposed on \(h,c\). Since \(c\ge2Q+Q'\)
and \(bc\le2U\), we have \(2\le b<V\), where \(V=U/Q\).
For \(V\le2\) the count vanishes and \(\log^+V=O(1)\), so the
claimed estimate holds.

Assume \(V>2\). For each coprime pair \(1\le a<b<V\) the region
in the new coordinates is the triangle
\[
 i,j>0,\qquad (Q+yp)i+\bigl(Q+Q'+y(p+p')\bigr)j\le 2U/b.
\]
Since \(a,b\) are coprime, the coefficients of \(ah+bc\) are
not both even. This remains true after the unimodular change of
coordinates, so the parity condition selects a sublattice of index two.
Its first minimum is at least one. The triangles form a semialgebraic
family and have diameter
\(O(V/b)\), so the planar estimate
\cite[Theorem~1.3]{BarroeroWidmer2014} gives the count
\(U^2F(y)/b^2+O(1+V/b)\). The main term is half the area, with
\[
 F(y)=\frac1{(Q+yp)(Q+Q'+y(p+p'))}
     =\int_{J_w}\frac{\dd x}{(1+xy)^2}.
\]
The errors sum to \(O(\sum_{2\le b<V}b(1+V/b))=O(V^2)\).

Since \(F\) is nonincreasing and \(0\le F\le Q^{-2}\), the
Riemann sum argument in the proof of \cref{lem:squares} gives
\[
 \sum_{\substack{1\le a<b\\\gcdop(a,b)=1}}F(a/b)
 =\varphi_{\rm E}(b)\int_0^1 F(y)\dd y+O\bigl(\tau(b)/Q^2\bigr).
\]
Using \(\int_0^1F(y)\dd y=(\log2)g_w\) and the totient and divisor
sums in the proof of \cref{lem:squares}, we obtain
\[
 \begin{aligned}
 s_{w,\mathrm{all}}(U)
 &=U^2(\log2)g_w\sum_{2\le b<V}\frac{\varphi_{\rm E}(b)}{b^2}
   +O(V^2)\\
 &=\frac{U^2(\log2)g_w}{\zeta(2)}\log V+O(V^2).
 \end{aligned}
\]
Here \(1/\zeta(2)=2\chi_{\mathrm{all}}\) by
\eqref{eq:squarecoefficients}, and \(V^2\asymp U^2g_w\) by
\eqref{eq:sharpcylmass}.

Dividing the three state coordinates by a common divisor \(r\)
fixes \(x,y\) and divides the height by \(r^2\). M\"obius inversion
therefore gives
\[
 s_{w,\mathrm{prim}}(U)=\sum_{r\ge1}\mu(r)s_{w,\mathrm{all}}(U/r).
\]
The errors sum to \(O(U^2g_w)\). In the main term,
\(0\le\log^+ V-\log^+(V/r)\le\log r\) and
\(\sum_{r\ge1}(\log r)/r^2<\infty\), so
\[
 \sum_{r\ge1}\frac{\mu(r)}{r^2}\log^+(V/r)
   =\frac{\log^+ V}{\zeta(2)}+O(1).
\]
Thus the coefficient \(2\chi_{\mathrm{all}}\) in
\eqref{eq:wordsquarecount} becomes
\(2\chi_{\mathrm{all}}/\zeta(2)=2\chi_{\mathrm{prim}}\).

\smallskip\noindent\emph{Nonsquare counts and word probabilities.}
Write \(N=\#\Sx_X^\varepsilon\), \(P_w=\Prb_{X,\varepsilon}^{(n)}(w)\)
and \(K_w=NP_w\).

\begin{proposition}[Errors in word counts and probabilities]
\label[proposition]{prop:worderrors}
Let \(X\ge2\) and \(w\in\N^n\) with \(n\ge1\). For either ensemble,
writing \(\lambda_i=\lambda_i(\Lambda_w)\), we have
\begin{equation}
 |K_w-Ng_w|\ll
 1+\1_{\{\varepsilon=\mathrm{all}\}}\frac U{\lambda_1}
          +\frac{U^2}{\lambda_1\lambda_2}.
 \label{eq:firsterror}
\end{equation}
In particular, the primitive count satisfies
\(\lvert K_w-Ng_w\rvert\ll1+X/Q\).
For both ensembles the probability deficit satisfies
\begin{equation}
 (g_w-P_w)_+\ll g_w\min\!\left(1,\frac{\lambda_3}U\right).
 \label{eq:dualdeficit}
\end{equation}
All implied constants are absolute.
\end{proposition}
\begin{proof}
Since nonsquare states have irrational \(x\), we have
\(K_w=N_{w,\varepsilon}(U)-s_{w,\varepsilon}(U)\).
Subtracting \(Ng_w\) and using \eqref{eq:total},
\eqref{eq:sharpcylmass}, \eqref{eq:wordlattice} and
\eqref{eq:wordsquarecount}, we obtain
\[
 K_w-Ng_w=E_{w,\varepsilon}(U)
 +2\chi_\varepsilon(\log2)U^2g_w\log\min(U,Q)+O(U^2g_w).
\]
Here \(\log\min(U,Q)=\log U-\log^+(U/Q)\). Since
\(1+\log\min(U,Q)\ll\log(2Q)\), it suffices to absorb
\(U^2g_w\log(2Q)\) into \(U^2/(\lambda_1\lambda_2)\).
Choose independent \(v_i\in\Lambda_w\) with
\(\lvert v_i\rvert=\lambda_i\). They generate a sublattice, so
\[
 Q^2=\det\Lambda_w\le\lvert\det(v_1,v_2,v_3)\rvert
       \le\lambda_1\lambda_2\lambda_3\le 6Q^2/\pi,
\]
where the last inequality is Minkowski's second theorem. Thus
\(\lambda_3\ge Q^{2/3}\) and \(\lambda_1\lambda_2\ll Q^{4/3}\).
It follows that
\[
 g_w\log(2Q)\ll Q^{-4/3}\ll\frac1{\lambda_1\lambda_2}.
\]
Together with \eqref{eq:wordlattice}, this proves \eqref{eq:firsterror}.
The primitive bound follows from \eqref{eq:minimaproduct}.

If \(\lambda_3\le U\), then
\(1\le U/\lambda_1\le U^2/(\lambda_1\lambda_2)\).
Since \(N\asymp U^3\) by \eqref{eq:total}, dividing
\eqref{eq:firsterror} by \(N\) gives
\[
 |P_w-g_w|\ll\frac1{U\lambda_1\lambda_2}
 \le\frac{\lambda_3}{UQ^2}\ll g_w\frac{\lambda_3}U.
\]
If \(\lambda_3>U\), use \((g_w-P_w)_+\le g_w\).
This proves \eqref{eq:dualdeficit}.
\end{proof}

\Cref{prop:individualsharpness} rules out a uniform bound
\(\lvert P_w-g_w\rvert\ll g_w\). At any fixed depth we can still sum
the one-sided estimate \eqref{eq:dualdeficit}.
For \(n\ge1\) and \(V>0\), put
\begin{equation}
 S_n(V)=\sum_{\substack{|w|=n\\q_w\le V}}g_w\lambda_3(\Lambda_w).
 \label{eq:minimasum}
\end{equation}
At depth \(n\), split the first sum in \eqref{eq:shortfallidentity}
at \(q_w=V\). Bounding each deficit for \(q_w>V\) by \(g_w\) gives
\begin{equation}
 D_{X,\varepsilon}(n)
 \le\muG\{q_n>V\}+\sum_{q_w\le V}(g_w-P_w)_+
 \le\muG\{q_n>V\}+\frac{C}{U}S_n(V)
 \label{eq:minimacomparison}
\end{equation}
for \(X\ge2\) and either ensemble, with an absolute constant \(C\).

\subsection{Small values of polynomials of degree at most two}

On a shell \(R\le q_w<2R\), Minkowski's second theorem and
\eqref{eq:minimaproduct} give
\(g_w\lambda_3(\Lambda_w)\ll1/\max\{R,\lambda_w^2\}\)
(see the proof of \cref{prop:sharpband}). To estimate \(S_n(V)\),
we therefore count words with small first minimum \(\lambda_w\).
By \cref{lem:badcylinders}, if \(\lambda_w<H\), a single nonzero
integer polynomial of degree at most two has absolute value at most
\((\sqrt6+4)H/R^2\) throughout \(J_w\).

\Cref{lem:quadraticexception} bounds the Gauss measure of the union
of these polynomial sublevel sets.
The estimates for simple and repeated roots give the terms
\(H^3/R^2\) and \(H/R\), respectively. For this distinction in
approximation on the parabola, see
Hussain \cite[arXiv v2, p.~7]{Hussain2015} and Hussain, Schleischitz and
Simmons \cite[arXiv v3, \S5.1]{HussainSchleischitzSimmons2026}.

\begin{lemma}[Quadratic sublevel sets]\label[lemma]{lem:quadraticexception}
Fix $C_0>0$, and for $H,R>0$ put
\[
 E(H,R)=\left\{x\in(0,1):
 \begin{array}{l}
 \exists\,0\ne(M,V,W)\in\Z^3,\quad
       \max(|M|,|V|,|W|)\le H,\\
 |V-2Mx-Wx^2|\le C_0H/R^2
 \end{array}\right\}.
\]
Then
\begin{equation}
 \muG(E(H,R))
   \ll_{C_0}\frac{H^3}{R^2}+\frac HR.
 \label{eq:quadraticexception}
\end{equation}
\end{lemma}
\begin{proof}
If \(H<1\), the set is empty. Put \(\epsilon=C_0H/R^2\).
If \(H\epsilon\ge1/2\), then \(1\le\sqrt{2C_0}\,H/R\) and the bound
is immediate. We may therefore assume \(H\ge1\) and
\(H\epsilon<1/2\). Since the Gauss density is bounded, it suffices to
estimate Lebesgue measure.

Write \(P(x)=V-2Mx-Wx^2\).
If \(W=0\) and \(M\ne0\), each sublevel interval has length at most
\(\epsilon/|M|\). Summing over \(M,V\) gives
\(O(\epsilon H\log(2H))=O(\epsilon H^2)\).
If \(W=M=0\), the nonzero integer \(V\) cannot satisfy
\(|V|\le\epsilon<1\).

Now suppose \(W\ne0\) and put \(D_P=M^2+VW\). The discriminant
of \(P\) is \(4D_P\), and
\[
 (Wx+M)^2=D_P-WP(x).
\]

If \(D_P<0\), then \(D_P\le-1\), so the
right side is negative whenever \(|P(x)|\le\epsilon\). There are no
such points. If \(D_P>0\), then \(D_P\ge1\). On
\(|P(x)|\le\epsilon\) we have \(|WP(x)|\le H\epsilon<1/2\), so
\(\lvert P'(x)\rvert=2|Wx+M|\ge\sqrt{2D_P}\).
On each of the two intervals of monotonicity of \(P\), the sublevel
set therefore has length at most \(2\epsilon/\sqrt{2D_P}\).

Fix \(M,W\) with \(|M|\le H\) and \(1\le |W|\le H\).
For \(|V|\le H\) the positive values of \(M^2+VW\) form a progression
\(D_1<\cdots<D_k\) of step \(d=|W|\). Hence
\(D_j\ge1+(j-1)d\) and \(k\le2\lfloor H\rfloor+1\), so
\[
 \sum_{j=1}^k D_j^{-1/2}
 \le 1+d^{-1/2}\sum_{1\le j\le2H}j^{-1/2}
 \ll\sqrt{H/d}.
\]
Summing over \(|M|\le H\) and \(1\le|W|\le H\) gives
\[
 \sum_{\substack{|M|,|V|,|W|\le H\\W\ne0,\ M^2+VW>0}}
       (M^2+VW)^{-1/2}
 \ll H^{3/2}\sum_{1\le d\le H}d^{-1/2}\ll H^2.
\]
Thus the quadratics with positive discriminant contribute
\(O(\epsilon H^2)=O_{C_0}(H^3/R^2)\).

Finally, suppose \(D_P=0\). Write the double root
\(-M/W=a/b\) in lowest terms with \(b>0\). Since
\(V=-Wa^2/b^2\) is integral, \(b^2\mid W\) and \(b\le\sqrt H\).
We have \(P(x)=t(bx-a)^2\) with \(t=-W/b^2\in\Z\setminus\{0\}\).
If \(x\in(0,1)\) and \(|P(x)|\le\epsilon\), then
\[
 |bx-a|\le\sqrt{\epsilon/|t|}\le\sqrt\epsilon<1,
 \qquad 0\le a\le b .
\]
One interval of radius \(\sqrt\epsilon/b\) thus suffices for each
root \(a/b\), regardless of \(t\). Summing over these roots,
including \(0\) and \(1\), bounds the total length by
\[
 2\sqrt\epsilon\sum_{1\le b\le\sqrt H}\frac{b+1}{b}
 \ll\sqrt{\epsilon H}=\sqrt{C_0}\,\frac HR .
\]
Combining the cases proves the lemma.
\end{proof}

\begin{lemma}[A uniform polynomial bound from a short vector]\label[lemma]{lem:badcylinders}
Let \(H,R>0\) and let \(w\) have convergent \(p/Q\).
If \(\lambda_w<H\), there is a
nonzero integer triple \((M,V,W)\) with
\(\max(|M|,|V|,|W|)\le H\) such that every \(x\in J_w\) satisfies
\begin{equation}
 |V-2Mx-Wx^2|\le(\sqrt6+4)\frac H{Q^2}.
 \label{eq:badpolynomial}
\end{equation}
In particular, if \(Q\ge R\) and \(\lambda_w<H\), then
\(J_w\subseteq E(H,R)\) for \(C_0=\sqrt6+4\).
\end{lemma}
\begin{proof}
With \(A_{p/Q}\), \(\ell\) and \(e\) as in \eqref{eq:anisotropicmap},
choose \(v=(M,V,W)\in\Z^3\setminus\{0\}\) with \(|A_{p/Q}v|<H\).
The least singular value of \(A_{p/Q}\) is one, so \(|v|<H\).
Since \(e\cdot A_{p/Q}v=Q^2e\cdot v\), we have
\(|e\cdot v|<H/Q^2\). For \(P(x)=V-2Mx-Wx^2\) we obtain
\[
 |P(p/Q)|=\frac{|\ell\cdot v|}{Q^2}
       \le\frac{\sqrt6 H}{Q^2},
\]
since \(|\ell|\le\sqrt6\,Q^2\). By \eqref{eq:cylinderlength},
every \(x\in J_w\) satisfies \(|x-p/Q|\le |J_w|\le Q^{-2}\).
As \(|P'(x)|\le4H\) on \([0,1]\), the mean value theorem gives
\eqref{eq:badpolynomial} throughout \(J_w\).
\end{proof}

\Needspace{10\baselineskip}
\subsection{Below and above the cutoff}\label{sec:strictrange}

To prove \eqref{eq:sharpprefix}, take \(V=e^{nu/2}\) with \(u>\hG\)
in \eqref{eq:minimacomparison}. Then \eqref{eq:upperLD} bounds the
denominator tail. It remains to estimate \(S_n(V)\).

\begin{proposition}[Weighted sums of third successive minima]
\label[proposition]{prop:sharpband}
Fix \(n\ge1\) and consider words of depth \(n\).
For any \(R\ge1\) and any subset \(\mathcal A\) of the shell
\(\{w\in\N^n:R\le q_w<2R\}\),
\[
 \sum_{w\in\mathcal A}g_w\lambda_3(\Lambda_w)
 \ll (\#\mathcal A)^{1/3}.
\]
For every \(V>0\),
\begin{equation}
 S_n(V)\ll V^{2/3},
 \qquad
 \sum_{q_w\le V}(g_w-P_w)_+\ll\frac{V^{2/3}}U .
 \label{eq:sharpband}
\end{equation}
The second bound holds for \(X\ge2\) and either ensemble.
For \(u>\hG\) we have the sharper estimate
\[
 S_n(e^{nu/2})\ll e^{n\ent(u)/3},\qquad \ent(u)=u-I(u).
\]
All implied constants are absolute.
\end{proposition}
\begin{proof}
Put \(m=\#\mathcal A\) and
\(F(t)=\#\{w\in\mathcal A:\lambda_w<t\}\).
By \eqref{eq:sharpcylmass}, each word in \(\mathcal A\) has Gauss
mass \(\asymp R^{-2}\). The intervals counted by \(F(t)\) are
disjoint and lie in \(E(t,R)\) with \(C_0=\sqrt6+4\).
Thus \cref{lem:quadraticexception,lem:badcylinders} give
\[
 F(t)\ll R^2\muG(E(t,R))\ll t^3+Rt\qquad(t>0).
\]
We also have \(F(t)\le m\).

For \(w\in\mathcal A\), write \(Q=q_w\) and
\(\lambda_i=\lambda_i(\Lambda_w)\). Minkowski's second theorem gives
\(\lambda_3\ll Q^2/(\lambda_1\lambda_2)\). By
\eqref{eq:minimaproduct} and \(\lambda_2\ge\lambda_1=\lambda_w\),
we have \(\lambda_1\lambda_2\ge\max(Q/\sqrt5,\lambda_w^2)\). Hence
\[
 g_w\lambda_3\ll\frac1{\lambda_1\lambda_2}
       \ll\frac1{\max(R,\lambda_w^2)}.
\]
Writing \(1/\max(R,\lambda_w^2)\) as the integral of \(2t^{-3}\)
from \(\max(\sqrt R,\lambda_w)\) to infinity, we need \(F(t)\)
only for \(t\ge\sqrt R\). In this range the repeated-root term
satisfies \(Rt\le t^3\), so \(F(t)\ll\min(t^3,m)\). Thus
\[
 \sum_{w\in\mathcal A}\frac1{\max(R,\lambda_w^2)}
 =2\int_{\sqrt R}^\infty\frac{F(t)}{t^3}\,\dd t
 \ll\int_0^\infty\frac{\min(t^3,m)}{t^3}\,\dd t
 =\frac32m^{1/3}.
\]
For \(m>0\) the last equality follows by splitting the integral
at \(m^{1/3}\).

If \(V<1\), then \(S_n(V)=0\). Otherwise, for each dyadic \(R\)
with \(1\le R\le V\), let \(\mathcal A_R\) consist of the words with
\(R\le q_w<2R\) and \(q_w\le V\). Since
\(\#\mathcal A_R\le 2R\sum_{q_w\le V}q_w^{-1}\), the subset bound
and the geometric sum \(\sum_{R\le V,\ R\ \mathrm{dyadic}}R^{1/3}
\ll V^{1/3}\) give
\[
 S_n(V)\ll\sum_{\substack{1\le R\le V\\R\ \mathrm{dyadic}}}
          (\#\mathcal A_R)^{1/3}
 \ll\left(V\sum_{q_w\le V}\frac1{q_w}\right)^{1/3}.
\]
By \cref{sec:metricwordbounds},
\(\sum_{q_w\le V}q_w^{-1}\le VZ_n(1)\le2V\).
This proves the first bound in \eqref{eq:sharpband}, and the second
follows from \eqref{eq:dualdeficit}. For \(V=e^{nu/2}\) with
\(u>\hG\), \eqref{eq:halfcompression} gives
\(\sum_{q_w\le V}q_w^{-1}\le4e^{n(u/2-I(u))}\), whence
\(S_n(V)\ll e^{n(u-I(u))/3}\).
\end{proof}

\begin{proof}[Proof of \eqref{eq:sharpprefix}]
We choose the denominator threshold to balance our bounds for
the sum of deficits and the tail in \eqref{eq:minimacomparison}.
For \(0<c<\ccut\), let \(a_c>\hG\) be the unique solution of
\begin{equation}
 a_c+2I(a_c)=\frac{3}{2c}.
 \label{eq:explicitmargin}
\end{equation}
Indeed, \(a+2I(a)\) increases continuously from \(\hG\) to infinity
on \([\hG,\infty)\), and \(3/(2c)>\hG\). We claim that
\eqref{eq:sharpprefix} holds with
\begin{equation}
 \delta(c)=cI(a_c)>0.
 \label{eq:explicitdelta}
\end{equation}

Write \(Y_n=2\log q_n\). For \(a>\hG\), take \(V=X^{ca/2}\)
at every depth \(1\le n\le cL\).
Then \(V=e^{nu/2}\) with \(u=caL/n\ge a\). Convexity of \(I\)
and \(I(\hG)=0\) give \(I(u)/u\ge I(a)/a\), so
\(nI(u)\ge cL I(a)\). By \eqref{eq:minimacomparison}, \cref{prop:sharpband}
and \eqref{eq:upperLD},
\begin{align*}
 D_{X,\varepsilon}(n)
 &\le C U^{-1}S_n(V)+\muG\{Y_n>nu\}\\
 &\ll U^{-1}e^{n(u-I(u))/3}+e^{-nI(u)}\\
 &\le X^{-1/2+c(a-I(a))/3}+X^{-cI(a)}.
\end{align*}
The two powers agree at \(a=a_c\), proving \eqref{eq:sharpprefix}.
By \eqref{eq:entropyslope} the first term increases with \(a\)
and the second decreases, so this choice maximizes the decay
exponent in this bound.
\end{proof}

To bound \(\delta(c)\) from below without solving
\eqref{eq:explicitmargin}, put \(d_c=3/2-c\hG\).
We have \(d_c/c=a_c-\hG+2I(a_c)\) and
\(0\le2I(a_c)\le a_c-\hG\) by \eqref{eq:entropyslope}. Thus
\(d_c/(2c)\le a_c-\hG\le d_c/c\), which gives
\(\delta(c)\ge cI(\hG+d_c/(2c))\).
As \(c\uparrow\ccut\), \eqref{eq:explicitmargin} and
\eqref{eq:rateexpansion} give \(a_c-\hG=d_c/c+O(d_c^2)\), whence
\[
 \delta(c)=\frac{d_c^2}{2c\sigG^2}+O(d_c^3)
 =\frac{\hG^3}{3\sigG^2}(\ccut-c)^2+O((\ccut-c)^3).
\]

Above the cutoff we bound total variation from below by the Gauss
mass of words missing from the support. Let \(\pi\) be any probability
on \(\N^n\) supported on a finite set \(\mathcal W\).
For \(u\in\R\) put \(B_u=\{w:2\log q_n(w)>u\}\).
Testing total variation on \(B_u\setminus\mathcal W\) and applying
\eqref{eq:sharpcylmass} to each word in \(B_u\cap\mathcal W\) gives
\begin{equation}
 \muG^{(n)}(B_u)-\TV(\pi,\muG^{(n)})
 \le \muG^{(n)}(B_u\cap\mathcal W)
 \le \frac{\#\mathcal W}{\log 2}\,e^{-u}.
 \label{eq:finitewordsupport}
\end{equation}

\begin{proof}[Proof of \cref{thm:obstruction}]
Let \(\mathcal W\) consist of the words of depth \(n\) realized by
states in \(\Sx_X\). Since \(0<m<U\) and \(0<q,k<2U\),
\(\#\mathcal W\le\#\Sx_X\le4X^{3/2}\). Apply
\eqref{eq:finitewordsupport} with \(u=\alpha n\) and use
\eqref{eq:lowerLD} for \(\muG^{(n)}(B_u^c)\). Since
\(C_\alpha\ge4/\log2\) in \eqref{eq:lowerLD}, this gives
\eqref{eq:obstruction} for every law supported on these words.
If \(c>3/(2\hG)\), choose
\[
 \max\{2\log\varphi,3/(2c)\}<\alpha<\hG.
\]
At \(n=\lfloor c\log X\rfloor\) this gives \eqref{eq:supercritical}
with \(\delta_c=\min\{c\alpha-3/2,cI(\alpha)\}>0\).
\end{proof}

\subsection{Bounds with shifted denominator thresholds}

For moderate deviations the error terms must be smaller than the
tails we estimate. We lower the threshold to bound the sum of
deficits below it and raise it to bound the Gauss mass of realized
words above it. For \(Y_n=2\log q_n\), shifting \(A=3L/2\) by
\(\pm b\), with \(b\ge0\), gives
\begin{equation}
 Q_\pm=e^{(A\pm b)/2}=U^{3/2}e^{\pm b/2},\qquad
 \frac{Q_-^{2/3}}U=e^{-b/3},\qquad \frac{U^3}{Q_+^2}=e^{-b}.
 \label{eq:shifteddenominators}
\end{equation}

\begin{proposition}[Comparison with shifted denominator tails]\label[proposition]{prop:sharpfinite}
Let \(X\ge2\), \(L=\log X\) and \(A=3L/2\).
For either ensemble, uniformly in \(n\ge1\) and \(b\ge0\),
\begin{align}
 D_{X,\varepsilon}(n)&\le\muG\{Y_n>A-b\}+Ce^{-b/3},
 \label{eq:sharpfiniteupper}\\
 D_{X,\varepsilon}(n)&\ge\muG\{Y_n>A+b\}-Ce^{-b},
 \label{eq:sharpfinitelower}
\end{align}
where \(C\) is absolute. The lower bound also holds for the word law
of any probability measure on \(\Sx_X\).
\end{proposition}
\begin{proof}
For \eqref{eq:sharpfiniteupper}, take \(V=Q_-\) in
\eqref{eq:minimacomparison}. The tail is \(\muG\{Y_n>A-b\}\),
and \eqref{eq:sharpband} and \eqref{eq:shifteddenominators}
give \(S_n(Q_-)/U\ll e^{-b/3}\).

For \eqref{eq:sharpfinitelower}, apply \eqref{eq:finitewordsupport}
with \(u=A+b\). Every probability measure on \(\Sx_X\) induces a
word law supported on at most \(4U^3\) words, so the error is at
most \(4U^3/(Q_+^2\log2)=(4/\log2)e^{-b}\).
\end{proof}

\smallskip\noindent\emph{A preliminary Gaussian approximation for bounded \(s\).}
Fix \(S>0\) and take \(n=n_X(s)\) with \(|s|\le S\).
For \(b=6\log L\) and \(L\) sufficiently large, both errors in
\cref{prop:sharpfinite} are \(O(L^{-2})\). Since
\(n=\ccut L+s\sqrt L+O(1)\) and \(\ccut\hG=3/2\), we have
\[
 \frac{A\pm b-n\hG}{\sigG\sqrt n}
 =-\gamma s+O_S\!\left(\frac{\log L}{\sqrt L}\right).
\]
The Berry--Esseen bound \eqref{eq:denominatorBE} and the bounded
normal density therefore give
\[
 D_{X,\varepsilon}(n_X(s))
 =\Phi(\gamma s)+O_S\!\left(\frac{\log L}{\sqrt L}\right)
 \qquad (|s|\le S).
\]
The shifted bounds also give the moderate deviations in
\cref{sec:moddev}. To remove the factor \(\log L\) and compare
\(D_{X,\varepsilon}(n)\) with the unshifted tail at every depth,
we estimate the dual minimum jointly with the convergent denominator
in \cref{sec:jointcusp}.

\section{Convergent denominators and short dual vectors}
\label{sec:jointcusp}

By \eqref{eq:dualtransference} and \eqref{eq:minimasum},
\[
 S_n(V)\asymp\int_{\{q_n\le V\}}\frac{q_n^{2/3}}{\etad_n}\dd\muG.
\]
Here \(\etad_n=\etad_w\) on each depth-\(n\) cylinder \(I_w\),
where \(\etad_w\) is the first minimum of the dual lattice rescaled
to covolume one. To improve the bound \(S_n(V)\ll V^{2/3}\) of
\cref{prop:sharpband} to \(S_n(V)\ll V^{2/3}/\sqrt{\log V}\)
in \cref{prop:sharpminima}, we estimate the Gauss mass of words
satisfying both \(R\le q_n\le\kappa_0R\) and \(\etad_n<a\).

\Needspace{5\baselineskip}
\begin{theorem}[A joint bound for \(q_n\) and \(\etad_n\)]\label[theorem]{thm:jointcusp}
Fix \(\kappa_0>1\). There are constants \(c>0\), \(C>0\) and \(R_0\),
depending only on \(\kappa_0\), such that for every \(R\ge R_0\),
every integer \(n\ge1\) and every \(0<a\le1\),
\begin{equation}
 \muG\{R\le q_n\le\kappa_0R,\ \etad_n<a\}
 \le C a^3\muG\{R\le q_n\le\kappa_0R\}+C R^{-c}.
 \label{eq:jointrelative}
\end{equation}
In particular, for \(R^{-c/4}\le a\le1\),
\begin{equation}
 \muG\{R\le q_n\le\kappa_0R,\ \etad_n<a\}
 \le\frac{Ca^3}{\sqrt{\log R}}.
 \label{eq:jointcusp}
\end{equation}
\end{theorem}

The estimate \eqref{eq:jointcusp} cannot hold uniformly in the depth
over the full range \(0<a\le1\).
At depth one the word $(Q)$ has convergent $1/Q$. For the integer
vector $v=(0,1,0)$, \eqref{eq:anisotropicmap} gives
\[
 \|A_{1/Q}^{-1}v\|^2=
 \frac{4Q^{-2}+2Q^{-4}}{1+4Q^{-2}+Q^{-4}}<4Q^{-2}.
\]
By \eqref{eq:dualmark}, \(\etad_{(Q)}<2Q^{-1/3}\). For \(a=2R^{-1/3}\),
every word of length one in the shell satisfies \(\etad_{(Q)}<a\).
The shell has mass \(\asymp_{\kappa_0}R^{-1}\), whereas the right side
of \eqref{eq:jointcusp} is \(O_{\kappa_0}(R^{-1}/\sqrt{\log R})\).
This example leaves the optimal lower bound on \(a\) open.

Suppose a word counted in \eqref{eq:jointrelative} splits as \(w=uv\)
with both parts nonempty. In \cref{cyl:sec-dualvectors} we associate
a quadratic polynomial to the short vector. After the substitution
in \eqref{cyl:eq-polynomial} we bound the coefficients of \(1,y,y^2\),
in that order, by constant multiples of
\[
 q_u^2aR^{-2/3},\qquad aR^{-2/3},\qquad aR^{4/3}/q_u^2.
\]
The first and third bounds balance at \(q_u\asymp\sqrt R\).
We split at the first \(m\) with \(q_m\ge\sqrt R\). Even when the
overshoot \(q_m/\sqrt R\) is large, the product of the three bounds
remains \(O(a^3)\). We estimate the mass of large overshoots separately.

\subsection{Cylinder identities and denominator shells}
\label{cyl:sec-prelim}

For a finite word \(w\) of positive integers, write \(p_w/q_w\)
for its convergent and \(\overleftarrow w\) for its reversal.
Recall that \(J_w=h_w((0,1))\), where \(h_w\) is the inverse branch
in \eqref{eq:inversebranch}. We write \(\abs E\) for the Lebesgue
measure of \(E\subset(0,1)\), so \(\abs E\asymp\muG(E)\).
We fix \(\kappa_0>1\), take \(R\) sufficiently large in terms of
\(\kappa_0\), and write
\[
 0<a\le1,\qquad H=aR^{1/3},\qquad \epsilon_R=aR^{-2/3}.
\]

\begin{lemma}[Concatenation and reversal]\label[lemma]{cyl:concat}
Let \(w=uv\), where \(u,v\) are nonempty words of lengths \(m,k\).
Put
\[
 \begin{gathered}
 p=p_u,\quad q=q_u,\quad p_-=p_{m-1}(u),\quad q_-=q_{m-1}(u),\\
 d=q_v,\quad
 \theta_0=\frac{q_-}{q},\quad z_0=\frac{p_v}{d}.
 \end{gathered}
\]
Then
\begin{equation}\label{cyl:eq-concat}
 q_w=qd(1+\theta_0z_0),\qquad
 q_{\overleftarrow u}=q,\qquad
 p_{\overleftarrow u}=q_-.
\end{equation}
If \(I=J_{\overleftarrow u}\) and \(J=J_v\), then
\begin{equation}\label{cyl:eq-rectmass}
 \muG(J_w)\asymp \abs I\,\abs J,\qquad
 \abs{\theta-\theta_0}\le q^{-2}\ (\theta\in I),\qquad
 \abs{z-z_0}\le d^{-2}\ (z\in J),
\end{equation}
with absolute comparison constants. For every irrational \(x\in(0,1)\)
and every integer \(i\ge0\), we have \(q_{i+2}(x)\ge2q_i(x)\).
\end{lemma}

\begin{proof}
The product of the symmetric digit matrices is
\[
 \begin{pmatrix}a_1&1\\1&0\end{pmatrix}
 \cdots
 \begin{pmatrix}a_m&1\\1&0\end{pmatrix}
 =
 \begin{pmatrix}q&q_-\\p&p_-\end{pmatrix}.
\]
Multiplication proves the concatenation formula, and transposition proves
the reversal identities. Since \(qd\le q_w\le2qd\), the cylinder lengths
in \eqref{eq:cylinderlength} and the bounds on the Gauss density give
\(\muG(J_w)\asymp q_w^{-2}\asymp(qd)^{-2}\asymp\abs I\,\abs J\).
By reversal, \(\theta_0=q_-/q\) is an endpoint of \(I\), and
\(z_0=p_v/d\) is an endpoint of \(J\). The bounds \(\abs I\le q^{-2}\)
and \(\abs J\le d^{-2}\) therefore give the two distance estimates
in \eqref{cyl:eq-rectmass}. Finally, the denominator recurrence gives
\(q_{i+2}\ge q_{i+1}+q_i\ge2q_i\) whenever these indices are defined.
\end{proof}

\Needspace{5\baselineskip}
\begin{lemma}[Gauss mass of a denominator shell]
\label[lemma]{cyl:scalar}
For each fixed \(B>1\),
\begin{equation}\label{cyl:eq-scalar}
 \sup_{k\ge1}\muG\{V\le q_k\le BV\}
 \ll_B(\log V)^{-1/2}\qquad(V\ge2).
\end{equation}
The same estimate holds for Lebesgue measure.
\end{lemma}

\begin{proof}
Put $m=\lfloor(\log V)/\hG\rfloor$. It suffices to consider large
$V$, so $m\ge1$ and $m\asymp\log V$. At this depth the threshold
$2\log V$ is at least twice the centering term $m\hG$ in
\eqref{eq:denominatorBE}. For $k\le m$ we have $q_k\le q_m$.
Taking the left limit of the distribution function gives
\[
 \muG\{q_k\ge V\}
 \le \muG\{2\log q_m\ge 2m\hG\}
 \le 1-\Phi\!\left(\frac{\hG\sqrt m}{\sigG}\right)+\frac C{\sqrt m}
 \ll m^{-1/2}.
\]
For $k>m$, the interval $[2\log V,2\log(BV)]$ has standardized
width $2\log B/(\sigG\sqrt k)$. Applying \eqref{eq:denominatorBE}
at both endpoints, with the left limit at the lower one, bounds its
probability by $O_B(k^{-1/2})=O_B((\log V)^{-1/2})$.
The Gauss density is bounded below on $[0,1]$, which gives the
Lebesgue estimate.
\end{proof}

\subsection{Short dual vectors and products of cylinder intervals}
\label{cyl:sec-dualvectors}

A short dual vector gives a quadratic polynomial whose value and
derivative are small throughout \(J_w\). We first obtain these bounds
and then transform the polynomial using the inverse branch of a
prefix of \(w\).

\begin{lemma}[Uniform bounds on a cylinder interval]\label[lemma]{cyl:shortness}
Let \(p/Q\) be the convergent of \(w\). If \(R\le Q\le\kappa_0R\) and
\(\etad_w<a\), there is a triple \((\rho,b,t)\in\Z^3\) such that,
for every \(x\in J_w\),
\begin{equation}\label{cyl:eq-shortness}
 1\le b\le C_1aR^{4/3},\qquad
 \abs{\rho+2bx},\ \abs{t+bx^2}\le C_2\epsilon_R,\qquad
 \abs{\Delta}\le C_3H^2.
\end{equation}
Here \(\Delta=\rho^2+4bt\), and the constants depend only on
\(\kappa_0\). Moreover, \(P(x)=bx^2+\rho x-t\) satisfies
\(\abs{P(x)}+\abs{P'(x)}\le3C_2\epsilon_R\) on \(\overline{J_w}\).
\end{lemma}

\begin{proof}
By \eqref{eq:dualmark}, choose \(\nu=(\rho,b,t)\in\Z^3\setminus\{0\}\)
with \(\norm{A_{p/Q}^{-1}\nu}<aQ^{-2/3}\).
Since \(A_{p/Q}\) has operator norm \(Q^2\), we have
\(\norm \nu<aQ^{4/3}\). At \(x_0=p/Q\), the vectors
\((1,2x_0,0)\) and \((0,x_0^2,1)\) are perpendicular to
\((-2x_0,1,-x_0^2)\). By \eqref{eq:anisotropicmap}, their scalar
products with \(\nu\) equal those with \(A_{p/Q}^{-1}\nu\). Hence
\(\abs{\rho+2bx_0},\abs{t+bx_0^2}\ll aQ^{-2/3}\).
For \(x\in J_w\) we have \(\abs{x-x_0}\le Q^{-2}\), so both
expressions change by at most \(2\abs b Q^{-2}\ll\epsilon_R\).
If \(b=0\), integrality forces \(\rho=t=0\) for large \(R\),
a contradiction. Change the sign of \(\nu\) if needed to make \(b>0\).
Writing
\(\rho=-2bx+e_1\), \(t=-bx^2+e_2\) gives
\[
 \Delta=-4bxe_1+e_1^2+4be_2,\qquad
 \abs\Delta\ll b\epsilon_R+\epsilon_R^2\ll b\epsilon_R\ll H^2,
\]
since \(b\ge1\) and \(\epsilon_R\le1\).
The identities
\[
 P(x)=x(\rho+2bx)-(t+bx^2),\qquad P'(x)=\rho+2bx
\]
give the last bound on \(J_w\) by \eqref{cyl:eq-shortness}, and
continuity extends it to both endpoints.
\end{proof}

Put \(d_0=2b\) and \(j=-\rho\). By \eqref{cyl:eq-shortness} and
the bound \(\abs\Delta\ll b\epsilon_R\) just proved,
\[
 \abs{d_0x-j}\ll\epsilon_R,\qquad
 \abs{j^2/d_0+2t}=\frac{\abs\Delta}{2b}\ll\epsilon_R.
\]
J.-J.~Huang \cite[Theorem~4]{Huang2020} bounds the number of residues
\(j\bmod d_0\) for which \(j^2/d_0\) is close to an integer.
Here the nearby integer is even, and we also require \(q_n(x)\)
to lie in a given shell at a prescribed depth \(n\).

\Needspace{5\baselineskip}
\begin{lemma}[Transformation of a quadratic polynomial]\label[lemma]{cyl:coordinates}
Use the notation of \cref{cyl:concat} and put
\[
 e=p_-q-pq_-\in\{-1,1\},\qquad
 h_u(z)=\frac{p+p_-z}{q+q_-z},\qquad x_0=h_u(z_0)=p_w/q_w.
\]
For \(P(x)=bx^2+\rho x-t\) with integer coefficients, the polynomial
\[
 \widetilde P(z)=(q+q_-z)^2P(h_u(z))
   =\widetilde b z^2+\widetilde\rho z-\widetilde t
\]
has integer coefficients and discriminant \(\Delta=\rho^2+4bt\).
For \(M=(\widetilde\rho,\widetilde b,\widetilde t)\), let
\(\mathcal A_M,\mathcal B_M,\mathcal D_M\) be the coefficients of
\(1,y,y^2\), respectively, in
\((1-\theta y)^2\widetilde P((z+y)/(1-\theta y))\). Thus
\begin{equation}\label{cyl:eq-forms}
 \begin{aligned}
 \mathcal A_M(z)&=\widetilde P(z),\\
 \mathcal B_M(\theta,z)&=2\widetilde b z+
          \widetilde\rho(1-\theta z)+2\widetilde t\theta,\\
 \mathcal D_M(\theta)&=\widetilde b-\theta\widetilde\rho
                              -\theta^2\widetilde t.
 \end{aligned}
\end{equation}
The function \(\mathcal B_M\) is affine in each variable.
At the corner \((\theta_0,z_0)\) of \(J_{\overleftarrow u}\times J_v\),
\begin{equation}\label{cyl:eq-values}
 \mathcal A_M=q^2(1+\theta_0z_0)^2P(x_0),\quad
 \mathcal B_M=e(1+\theta_0z_0)P'(x_0),\quad
 \mathcal D_M=b/q^2.
\end{equation}
More generally, for \(\theta,z\in[0,1]\) put
\[
 x=h_u(z),\qquad L_z=q+q_-z,\qquad c_\theta=q_--q\theta,\qquad
 \omega=\frac{e(1+\theta z)}{L_z}.
\]
Then as polynomials in \(y\),
\begin{equation}\label{cyl:eq-polynomial}
 \begin{aligned}
 &\mathcal A_M(z)+\mathcal B_M(\theta,z)y+\mathcal D_M(\theta)y^2\\
 &\qquad=(L_z+c_\theta y)^2P(x)
       +\omega y(L_z+c_\theta y)P'(x)+b\omega^2y^2.
 \end{aligned}
\end{equation}
\end{lemma}

\begin{proof}
The substitution in the binary quadratic form
\(bX^2+\rho XY-tY^2\) has integer matrix
\(\left(\begin{smallmatrix}p_-&p\\q_-&q\end{smallmatrix}\right)\)
of determinant \(e\). It preserves integrality and multiplies the
discriminant by \(e^2=1\).

As an identity of rational functions of \(y\), we have
\begin{equation}\label{cyl:eq-branchshift}
 h_u\!\left(\frac{z+y}{1-\theta y}\right)
 =\frac{p+p_-z+(p_--p\theta)y}{L_z+c_\theta y}
 =x+\frac{\omega y}{L_z+c_\theta y}.
\end{equation}
Thus the polynomial with coefficients \eqref{cyl:eq-forms} equals
\((L_z+c_\theta y)^2P(x+\omega y/(L_z+c_\theta y))\).
Expanding the quadratic gives \eqref{cyl:eq-polynomial}.
Since \(c_{\theta_0}=0\) and \(\omega=e/q\) at the corner,
comparison of coefficients gives \eqref{cyl:eq-values}.
\end{proof}

\Needspace{5\baselineskip}
\begin{lemma}[Bounds on a product of cylinder intervals]\label[lemma]{cyl:rectangle}
Let \(w=uv\) be any split into two nonempty words, with the notation
of \cref{cyl:coordinates}. Suppose \(R\le Q=q_w\le\kappa_0R\) and
\[
 \abs b\le T,\qquad \abs{P(x_0)},\abs{P'(x_0)}\le\epsilon,\qquad
 \epsilon\le T,\qquad T/R^2\le C_0\epsilon.
\]
Throughout \(J_{\overleftarrow u}\times J_v\) we have
\begin{equation}\label{cyl:eq-thickening}
 \abs{\mathcal A_M(z)}\ll q^2\epsilon,\qquad
 \abs{\mathcal B_M(\theta,z)}\ll\epsilon,\qquad
 \abs{\mathcal D_M(\theta)}\ll T/q^2.
\end{equation}
Moreover,
\begin{equation}\label{cyl:eq-height}
 \max(\abs{\widetilde b},\abs{\widetilde\rho},
                    \abs{\widetilde t})
 \ll q^2\epsilon+T/q^2.
\end{equation}
The implied constants depend only on \(C_0,\kappa_0\).
\end{lemma}

\begin{proof}
By \cref{cyl:concat}, \(qd\ge R/2\) and
\[
 \abs{x-x_0}=\frac{\abs{z-z_0}}{L_z L_{z_0}}
 \le(qd)^{-2}\le4R^{-2}.
\]
Since \(\abs{P'(x)-P'(x_0)}\le8T/R^2\), Taylor's formula and
\(T/R^2\le C_0\epsilon\) give \(\abs{P(x)}+\abs{P'(x)}\ll\epsilon\).
We have \(L_z\asymp q\), \(\abs{c_\theta}=q\abs{\theta-\theta_0}\le q^{-1}\)
and \(\abs\omega\le2/q\). In \eqref{cyl:eq-polynomial} the constant
and linear coefficients are therefore \(O(q^2\epsilon)\) and
\(O(\epsilon)\), respectively. The quadratic coefficient satisfies
\[
 \mathcal D_M=c_\theta^2P(x)+\omega c_\theta P'(x)+b\omega^2
 \ll(\epsilon+T)/q^2\ll T/q^2,
\]
which proves \eqref{cyl:eq-thickening}.

For fixed \(\theta,z\), the linear map
\(M\mapsto(\mathcal A_M,\mathcal B_M,\mathcal D_M)\) in
\eqref{cyl:eq-forms} has bounded entries and absolute determinant
\((1+\theta z)^3\ge1\).
Its inverse is uniformly bounded, proving \eqref{cyl:eq-height}.
\end{proof}

\subsection{A first-crossing decomposition at fixed depth}
\label{cyl:sec-stopping}

For a word \(w\) of length \(n\) with \(q_w\ge\sqrt R\), let \(m\)
be the first index with \(q_m(w)\ge\sqrt R\). Write \(w=uv\) with
\(\abs u=m\), allowing \(v\) to be empty when \(m=n\). Set
\(r=r(w)=\lfloor\log_2(q_u/\sqrt R)\rfloor\).

For integers \(m\ge1\) and \(r\ge0\), let \(E_m^r\) be the union of
the intervals \(J_{\overleftarrow u}\) over all \(m\)-digit words \(u\)
satisfying
\[
 2^r\sqrt R\le q_u<2^{r+1}\sqrt R,\qquad
 q_{m-1}(u)<\sqrt R.
\]
For the suffixes put
\[
 V_r=2^{-r-2}\sqrt R,\qquad
 F_k^r=\bigcup_{\substack{v\in\N^k\\
             V_r\le q_v\le4\kappa_0V_r}}J_v\quad(k\ge1).
\]
If \(R\le q_w\le\kappa_0R\) and \(m<n\), then
\eqref{cyl:eq-concat} gives
\[
 V_r<\frac{R}{2q_u}\le q_v\le\frac{\kappa_0R}{q_u}\le4\kappa_0V_r.
\]
Thus \(J_{\overleftarrow u}\times J_v\subseteq E_m^r\times F_{n-m}^r\).

The shell condition couples \(u\) and \(v\) through
\(q_{uv}=q_uq_v+q_{m-1}(u)p_v\). We group prefixes with nearby
denominator pairs so that we can choose suffixes independently
within each group while controlling the total area.

\begin{lemma}[Areas of the cylinder rectangles]
\label[lemma]{cyl:marked}
For each integer \(r\ge0\) and each \(T\ge1\),
\begin{align}
 \sum_{m\ge1}|E_m^r|&\ll2^{-r},\label{cyl:eq-prefix}\\
 \muG\{q_n\ge\sqrt R,\ 2^{r(w)}>T\}&\ll T^{-1}.
 \label{cyl:eq-crossingtail}
\end{align}
Here \(w\) denotes the word of length \(n\).
Given \(R^{-1}\le h\le1\), for each pair \(1\le m<n\), \(r\ge0\)
we can cover the rectangles arising from words of length \(n\)
with these indices and \(R\le q_w\le\kappa_0R\) by
\(O(h^{-2})\) products \(E_{m,i}^r\times F_{n-m,i}^r\) of unions of
the open intervals \(J_{\overleftarrow u}\) and \(J_v\), respectively,
with \(E_{m,i}^r\subseteq E_m^r\) and
\(F_{n-m,i}^r\subseteq F_{n-m}^r\). The covers can be chosen so that
\begin{equation}
 \sum_{r\ge0}\sum_{m=1}^{n-1}\sum_i
     |E_{m,i}^r|\,|F_{n-m,i}^r|
 \ll_{\kappa_0}\muG\{R\le q_n\le\kappa_0R\}+h .
 \label{cyl:eq-productarea}
\end{equation}
\end{lemma}

\begin{proof}
Fix \(r\). If \(\theta\in E_m^r\) is irrational, then
\(q_m(\theta)=q_{\overleftarrow u}=q_u\) lies in
\([2^r\sqrt R,2^{r+1}\sqrt R)\). Since \(q_{m+2}\ge2q_m\), at most
two indices \(m\) are possible. By reversal and \eqref{eq:cylinderlength},
\[
 \theta\le\frac{q_{m-1}(u)}{q_u}+q_u^{-2}
      \le2^{-r}+2^{-2r}/R\le2^{1-r}.
\]
Integration gives \eqref{cyl:eq-prefix}. The same length formula gives
\(\muG(J_u)\ll|J_{\overleftarrow u}|\) since \(q_u=q_{\overleftarrow u}\).
Summing first over \(m\), including \(m=n\), and then over \(2^r>T\)
gives \eqref{cyl:eq-crossingtail}.

For fixed \(m,r\), group the prefixes defining \(E_m^r\) by the
location of
\[
 \frac{(q_u,q_{m-1}(u))}{2^r\sqrt R}
\]
in a partition of \([0,2]^2\) into \(O(h^{-2})\) rectangles of side
lengths at most \(h\). Let \(E_{m,i}^r\) be the union of the reversed
prefix intervals in part \(i\). For \(F_{n-m,i}^r\) take the union
of those \(J_v\) with \(\abs v=n-m\) for which some prefix \(u'\)
in part \(i\) satisfies \(R\le q_{u'v}\le\kappa_0R\).
These products cover the required rectangles.

For any other prefix \(u\) in the same part, \(p_v\le q_v\le
\kappa_0 2^{-r}\sqrt R\) and \eqref{cyl:eq-concat} give
\[
 |q_{uv}-q_{u'v}|
 \le h\,2^r\sqrt R\,(q_v+p_v)\le 2\kappa_0hR.
\]
By \eqref{cyl:eq-rectmass},
\(|J_{\overleftarrow u}|\,|J_v|\ll\muG(J_{uv})\).
Each resulting word \(uv\), even one outside the shell, determines
its first crossing \(m\), hence \(r\) and the part \(i\). It therefore
occurs only once in the sum of the product areas. The intervals
\(J_{uv}\) are disjoint because all words have length \(n\), although
the rectangles for different crossing depths may overlap.
For \(h\le1/(4\kappa_0)\), any denominator outside the shell lies
within \(2\kappa_0hR\) of one of its endpoints and is comparable
to \(R\). At a fixed denominator \(Q\) there are at most \(2Q\) words,
since each reduced fraction has at most two finite expansions.
Each such interval has mass \(O(Q^{-2})\). Summing over the
\(O_{\kappa_0}(hR+1)\) extra denominators gives a total mass
\(O_{\kappa_0}(h+R^{-1})=O_{\kappa_0}(h)\).
For \(h>1/(4\kappa_0)\), disjointness of the \(J_{uv}\) suffices.
\end{proof}

\subsection{Equidistribution on an expanding horosphere}
\label{sec:productmixing}

We use the following estimate in the proofs of
\cref{thm:jointcusp,lem:centralreplacement}. Both proofs involve
products of sets that may depend on \(R\) and have arbitrarily many
components, so the estimate must be uniform in the two measurable
weights. In the first application the compact set outside which the
observable is constant may also vary with the box.

Write \(\mathcal X_d=\SL_d(\R)/\SL_d(\Z)\) for the space of
unimodular lattices in \(\R^d\) and \(m_d\) for its invariant
probability measure. For \(v\in\R^2\) a column vector and \(R\ge2\), put
\[
 \mathsf u(v)=\begin{pmatrix}I_2&v\\0&1\end{pmatrix},\qquad
 a_R=\diag(R^{1/3},R^{1/3},R^{-2/3}),\qquad
 a_R \mathsf u(v)a_R^{-1}=\mathsf u(Rv).
\]
Fix a right-invariant Riemannian metric on \(\SL_3(\R)\) and use the
induced metric on \(\mathcal X_3\). Write \(\mathcal S_r(F)\) for the
maximum of \(\norm{DF}_\infty\) over all compositions \(D\) of at most
\(r\) infinitesimal generators from a fixed basis for the left action,
including the identity operator.

\begin{lemma}[Measurable product weights]
\label[lemma]{lem:centralbox}
Let \(f\) be a smooth diffeomorphism from an open set
\(\mathcal U\subset\R^2\) onto its image, and let \(K\subset\mathcal U\) be
compact. There are an integer \(r\ge1\) and \(\kappa>0\) such that
\[
 \sup_{\lvert b_1\rvert,\lvert b_2\rvert\le1}
 \left|\int\psi(x,y)b_1(x)b_2(y)
 F\bigl(a_R \mathsf u(-f(x,y))\Z^3\bigr)\dd x\dd y\right|
 \ll_{f,K} R^{-\kappa}\norm{\psi}_{C^r} \mathcal S_r(F).
\]
The supremum is over measurable \(b_i\colon\R\to\C\) with
\(\norm{b_i}_\infty\le1\). Here \(\psi\in C_c^\infty(\mathcal U)\) has
support in \(K\), and \(F\) is smooth on \(\mathcal X_3\), constant
outside a compact set and of \(m_3\)-mean zero.
The implied constant is independent of the compact set outside
which \(F\) is constant.
\end{lemma}

\begin{proof}
Two applications of Cauchy--Schwarz remove the measurable weights and
leave a product over the four corners of a rectangle. Equidistribution
on the horosphere reduces its average to a Haar correlation, which we
bound by mixing in each direction.

Write \(T_vF(\Lambda)=F(\mathsf u(v)\Lambda)\). The mixing estimate
of Kleinbock and Margulis \cite[Corollary~3.5]{KleinbockMargulis1999}
applies to every element of \(\SL_3(\R)\). Taking that element to be
\(\mathsf u(v)\) gives an integer \(\ell\ge1\) and \(\delta>0\) such
that for smooth \(F_1,F_2\) constant outside compact sets, with
arbitrary means,
\begin{equation}\label{eq:centralmixing}
 \left|\int F_1 T_vF_2\dd m_3-
               \int F_1\dd m_3\int F_2\dd m_3\right|
 \ll \mathcal S_\ell(F_1)\mathcal S_\ell(F_2)(1+|v|)^{-\delta}.
\end{equation}
The distance of \(\mathsf u(v)\) from the identity is at least a positive
multiple of \(\log(1+|v|)\) up to an additive constant, by its matrix
norm. The indicated suprema bound the Sobolev norms on the probability
space \((\mathcal X_3,m_3)\).

For smooth \(w\) supported in a fixed compact subset of \(\R^2\) and
smooth \(\Psi\) constant outside a compact set, we also use
\begin{equation}\label{eq:centralhoro}
 \left|\int w(v)\Psi(a_R\mathsf u(v)\Z^3)\dd v-
              \int w(v)\dd v\int\Psi\dd m_3\right|
 \ll R^{-\delta_0}\norm{w}_{C^\ell}\mathcal S_\ell(\Psi)
\end{equation}
for some \(\delta_0>0\), increasing \(\ell\) if necessary.
We apply \cite[Theorem~2.3, (2.4) and its proof]{KleinbockMargulis2012}
to \(\Psi_0=\Psi-\int\Psi\dd m_3\), with \(m=2\), \(n=1\) and
\(t=(2/3)\log R\). Then \(g_t=a_R\). Since \(m_3\) is a probability
measure, for \(\ell\ge1\) we have
\[
 \norm{\Psi_0}_{W^{\ell,2}(m_3)}+\Lip(\Psi_0)
 \ll_\ell \mathcal S_\ell(\Psi).
\]
Here the Sobolev norm uses the same infinitesimal generators.

For sufficiently small \(\rho>0\), cover the support of \(w\) by
\(O(\rho^{-2})\) balls of radius \(\rho\) with bounded overlap.
Choose a subordinate nonnegative smooth partition of unity with
derivatives of order \(j\) bounded by \(O_j(\rho^{-j})\). Translate
each piece of \(w\) to the origin, writing \(w_i\) for the translated
weight and \(v_i\) for the original center. The new base points
\(z_i=\mathsf u(v_i)\Z^3\) lie in a fixed compact set, so their
injectivity radii have a common positive lower bound.

In the notation of the cited theorem, \(N=m^2+mn+n^2-1=6\).
Its proof gives, for each piece,
\[
 \begin{aligned}
 &\left|\int w_i(v)\Psi_0(a_R\mathsf u(v)z_i)\dd v\right|\\
 &\quad\ll \rho\norm{w_i}_1\Lip(\Psi_0)
 +\rho^{-(2\ell+3)}R^{-2\gamma/3}
   \norm{w_i}_{W^{\ell,2}}\norm{\Psi_0}_{W^{\ell,2}(m_3)} ,
 \end{aligned}
\]
where \(\gamma>0\) is the mixing exponent in (2.1) of the same paper.
Since \(\sum_i\norm{w_i}_1=\norm w_1\) and
\(\norm{w_i}_{W^{\ell,2}}\ll\rho^{-\ell}\norm w_{C^\ell}\),
the left side of \eqref{eq:centralhoro} is bounded by a constant times
\[
 \rho\norm w_1\mathcal S_1(\Psi)
 +\rho^{-C_0}R^{-c_0}\norm w_{C^\ell}\mathcal S_\ell(\Psi),
 \qquad C_0=3\ell+5,\quad c_0=2\gamma/3 .
\]
The constant is uniform in the compact set outside which \(\Psi\)
is constant.
Since \(\norm{w}_1\ll\norm{w}_{C^\ell}\) and
\(\mathcal S_1(\Psi)\le\mathcal S_\ell(\Psi)\), taking
\(\rho=R^{-\epsilon}\) with \(0<\epsilon<c_0/C_0\) proves
\eqref{eq:centralhoro} with
\(\delta_0=\min\{\epsilon,c_0-C_0\epsilon\}>0\).

\smallskip\noindent\emph{Averaging over rectangles.}
By homogeneity and separation into real and imaginary parts, we may take
all functions real and assume \(\norm{\psi}_{C^r},\mathcal S_r(F)\le1\), with \(r\)
at least as large as the derivative orders used below. For \(p\in\mathcal U\)
put \(\Lambda(p)=a_R\mathsf u(-f(p))\Z^3\) and
\(W(p)=\psi(p)F(\Lambda(p))\). Extend \(W\) by zero outside \(\mathcal U\).

Choose \(1<H_1<H_2<R^{1/3}\), put \(d_i=H_i/R\), and write
\(Q_{s,t}=[s,s+d_1]\times[t,t+d_2]\). For fixed weights the integral
\(I\) in the lemma satisfies, by Fubini,
\[
 I=\int_{\R^2}\frac{1}{|Q_{s,t}|}
      \int_{Q_{s,t}} b_1(x)b_2(y)W(x,y)\dd x\dd y\dd s\dd t .
\]
Only \((s,t)\in K+[-1,0]^2\) contribute. H\"older's inequality bounds
\(|I|^4\) by a constant times the integral of the fourth powers of
the rectangle averages. On each rectangle let \(x,x'\) and \(y,y'\)
be independent and uniform on the respective intervals. Applying
Cauchy--Schwarz first in \(y\) and then in \((x,x')\) gives
\[
 \big|\E_{x,y} b_1(x)b_2(y)W(x,y)\big|^4
 \le \E_{x,x'}\big(\E_y W(x,y)W(x',y)\big)^2.
\]
Expanding the square gives the product of \(W\) at the four corners.
Integrate in \(s,t\) and put \(p=(x,y)\), \(h=R(x'-x)\),
\(k=R(y'-y)\). We obtain
\begin{equation}\label{eq:centralboxaverage}
 \begin{aligned}
 |I|^4 &\ll \int \omega_{H_1}(h)\omega_{H_2}(k)
        \int \prod_{i,j\in\{0,1\}}W\bigl(p+(ih,jk)/R\bigr)
                  \dd p\dd h\dd k,\\
 \omega_H(v)&=H^{-1}(1-|v|/H)_+ .
 \end{aligned}
\end{equation}
Indeed, the set of left endpoints of intervals of length \(d_1\)
containing both \(x,x'\) has length \((d_1-|x-x'|)_+\), so
\[
 \frac{(d_1-|x-x'|)_+}{d_1^2}\,\dd x'
 =\frac{(H_1-|h|)_+}{H_1^2}\,\dd h=\omega_{H_1}(h)\,\dd h.
\]
The second coordinate gives \(\omega_{H_2}(k)\,\dd k\).

\smallskip\noindent\emph{Local linearization.}
Fix a compact neighborhood \(K'\subset\mathcal U\) of \(K\).
Set \(A(p)=-\partial_xf(p)\) and \(B(p)=-\partial_yf(p)\). Their
norms are bounded above and away from zero on \(K'\).
The unshifted factor in \eqref{eq:centralboxaverage} vanishes off \(K\).
For \(p\in K\), each shift has length at most \(\sqrt{2}H_2/R\), so
for large \(R\) the segment from \(p\) to each shifted point lies in
\(K'\). Conjugation by \(a_R\) and Taylor's formula give
\[
 \Lambda\bigl(p+(ih,jk)/R\bigr)
 =\mathsf u\bigl(ihA(p)+jkB(p)+O(H_2^2/R)\bigr)\Lambda(p).
\]
Replacing the shifted cutoffs by \(\psi(p)\) costs \(O(H_2/R)\).
By the first derivative bound on \(F\), the inner integral in
\eqref{eq:centralboxaverage} therefore equals
\[
 \int \psi(p)^4
  [F\,T_{hA(p)}F\,T_{kB(p)}F\,T_{hA(p)+kB(p)}F](\Lambda(p))\dd p
 +O(H_2^2/R).
\]

For \(0<\rho_1<1\), choose a nonnegative smooth partition of unity on \(K\)
subordinate to \(O(\rho_1^{-2})\) patches of diameter \(O(\rho_1)\)
with bounded overlap. Choose the partition functions so that their
derivatives of order \(i\) are \(O_i(\rho_1^{-i})\). Replace \(A,B\)
on each patch by their values at a single point.
Commutativity of the unipotent subgroup and the first derivative
bound give a total error \(O(H_2\rho_1)\). On each patch change variables
to \(v=-f(p)\). The new weight has \(C^\ell\) norm \(O(\rho_1^{-C})\),
since the inverse and Jacobian have bounded derivatives on the compact
set. For fixed shifts, the product is constant outside the union
of four inverse translates of the compact set for \(F\).
For each infinitesimal generator \(Z\) and fixed shift \(w\),
\(Z(T_wF)=T_w((\operatorname{Ad}_{\mathsf u(w)}Z)F)\).
Since \(\norm{\operatorname{Ad}_{\mathsf u(w)}}\ll(1+|w|)^2\)
and all four shifts are \(O(H_2)\), the product rule bounds the
\(\mathcal S_\ell\) norm of the product by \(O((1+H_2)^C)\).
By \eqref{eq:centralhoro} we may replace this product by its Haar mean
in each integral. The total error is \(O(R^{-\delta_0}\rho_1^{-C}(1+H_2)^C)\),
after increasing \(C\) to account for all patches.

\smallskip\noindent\emph{Mixing in the two directions.}
For fixed \(A,B\) on a patch put \(G_h=F\,T_{hA}F\).
The Haar mean of the product is \(\int G_h T_{kB}G_h\dd m_3\).
Since \(\int F\dd m_3=0\), \eqref{eq:centralmixing} first gives
\(\lvert\int G_h\dd m_3\rvert\ll(1+|h|)^{-\delta}\). Increasing
\(C\) if necessary, we have \(\mathcal S_\ell(G_h)^2\ll(1+|h|)^C\).
A second application gives
\[
 \left|\int G_h T_{kB}G_h\dd m_3\right|
 \ll(1+|h|)^{-2\delta}+(1+|h|)^C(1+|k|)^{-\delta}.
\]
By the partition of unity and change of variables, the sum of the
\(L^1\) norms of the transformed weights is \(\int|\psi|^4\ll1\). For
\(0<b<\min(1,\delta)\) the triangular average of
\((1+|v|)^{-\delta}\) at scale \(H\) is \(O(H^{-b})\). Thus
\[
 |I|^4\ll H_2^2/R+H_2\rho_1+
   R^{-\delta_0}\rho_1^{-C}(1+H_2)^C+
   H_1^{-b}+(1+H_1)^CH_2^{-b}.
\]
To make the decay in the second shift dominate the growth in the first,
choose \(d,\beta,\alpha\) in this order, subject to
\[
 0<d<\min\{1/3,\delta_0/(4C)\},\quad 0<\beta<d/2,\quad
 0<\alpha<\min\{\beta/2,b\beta/(2C)\}.
\]
Set \(\rho_1=R^{-d}\), \(H_2=R^\beta\) and \(H_1=R^\alpha\).
Taking the fourth root gives the desired estimate with
\[
 \kappa=\tfrac14\min\{1-2\beta,\ d-\beta,\ \delta_0-C(d+\beta),\
 b\alpha,\ b\beta-C\alpha\}>0 .
\]
For bounded \(R\) the supremum norms suffice.
\end{proof}

\subsection{Proof of the joint estimate}
\label{cyl:sec-joint-proof}

For each word retained after discarding large overshoots, a short
vector of \(q_w^{2/3}\Lambda_w^*\) will give a nonzero point of
\(\mathcal L_R(x,y)^*\) in a sheared box at every point \((x,y)\)
of the corresponding rectangle. The family \(\mathcal L_R(x,y)\)
also occurs in \cref{sec:signedprofile}. For \((x,y)\in[0,1]^2\) put
\begin{equation}
 d_*(x,y)=1+2x-xy,\qquad V(x,y)=\frac{(2x,2y)}{d_*(x,y)},\qquad
 \mathcal L_R(x,y)=a_R\mathsf u(-V(x,y))\Z^3 .
 \label{eq:commonlattice}
\end{equation}
Here \(V\) is viewed as a column. We have \(1\le d_*\le3\) and
\begin{equation}
 \det DV=\frac{4(1+xy)}{d_*^3},\qquad
 V^{-1}(s,v)=\frac{(s,v)}{1-s+\sqrt{(1-s)^2+sv}} .
 \label{eq:commoninverse}
\end{equation}
Indeed, at \((s,v)=V(x,y)\) the square root is \((1+xy)/d_*\)
and the denominator in the inverse formula is \(2/d_*\). Both
remain positive on a neighborhood of the image of the square.
Thus \(V\) is a smooth diffeomorphism on a neighborhood of the
closed square, including the corner \((1,1)\).

\begin{proof}[Proof of \cref{thm:jointcusp}]
Take \(f=V\) in \cref{lem:centralbox} and fix a smooth cutoff
supported in this neighborhood and equal to one on \([0,1]^2\).
Write \(s\) for the derivative order in the lemma and \(\kappa\)
for its exponent. Fix
\[
 0<c<\min\{1/4,\kappa/(4s+7)\}.
\]
We may assume the shell is nonempty, so \(n\ll_{\kappa_0}\log R\)
by the Fibonacci lower bound for \(q_n\). By
\eqref{cyl:eq-crossingtail} the words with \(2^r>R^c\) have total
Gauss mass \(O(R^{-c})\). For the others,
\(q_m<2R^{1/2+c}<R\le q_w\) for large \(R\), so \(m<n\).

\paragraph{From a short vector to a box in the dual lattice.}
Fix \(m,r\) with \(2^r\le R^c\) and write \(\lambda=4^r\).
For a word \(w=uv\) in the event on the left of
\eqref{eq:jointrelative}, choose \(P\) as in \cref{cyl:shortness}.
Let \(M=(\widetilde\rho,\widetilde b,\widetilde t)\) be its
transformed triple in \cref{cyl:coordinates} and write \(A,B,D\)
for the three forms in \eqref{cyl:eq-forms}. The substitution is
invertible over \(\Z\), so \(M\ne0\).

Apply \cref{cyl:rectangle} to the original polynomial \(P\) with
\(T=C_1aR^{4/3}\) and \(\epsilon=3C_2aR^{-2/3}\).
By \cref{cyl:shortness}, \(\abs b\le T\) and
\(\abs{P(x_0)}+\abs{P'(x_0)}\le\epsilon\) at the endpoint
\(x_0=p_w/q_w\). Also \(T/R^2\asymp\epsilon\le T\) for large \(R\).
As \(q_u^2\asymp\lambda R\), we have throughout
\(J_{\overleftarrow u}\times J_v\)
\begin{equation}
 |A|\ll H\lambda,\qquad |B|\ll\epsilon_R,\qquad
 |D|\ll H/\lambda,\qquad
 \max(|\widetilde b|,|\widetilde\rho|,|\widetilde t|)\ll H\lambda .
 \label{eq:boxwidths}
\end{equation}
All implied constants here depend only on \(\kappa_0\).

For \((\theta,z)\in J_{\overleftarrow u}\times J_v\), put
\((x,y)=(z,\theta)\in J_v\times J_{\overleftarrow u}\).
Thus the product \(E\times F\) in \cref{cyl:marked} becomes
\(F\times E\) in the lattice integral.
We now omit the tildes on the transformed coefficients.
The integer change of variables
\[
 j_1=b-\rho,\qquad j_2=t,\qquad j_0=\rho
\]
is unimodular. Put \(\xi=j_0+V(x,y)\cdot(j_1,j_2)\).
Substituting \(j_0=\xi-2(xj_1+yj_2)/d_*\) into the formula for
\(B\) and into \(D=j_1+(1-y)j_0-y^2j_2\) gives
\begin{equation}
 B=d_*\xi,\qquad
 D=\frac{1+xy}{d_*}\bigl(j_1-y(2-y)j_2\bigr)+(1-y)\xi .
 \label{eq:boxshear}
\end{equation}
Both \(d_*\) and \((1+xy)/d_*\) are bounded away from zero.
The inverse transpose
of \(a_R\mathsf u(-V(x,y))\) sends \((j_1,j_2,j_0)\) to
\[
 (X_1,X_2,Y)=(R^{-1/3}j_1,R^{-1/3}j_2,R^{2/3}\xi)
       \in\mathcal L_R(x,y)^*\setminus\{0\}.
\]
Using \eqref{eq:boxwidths} and \eqref{eq:boxshear}, we obtain
\[
 |Y|\ll a,\qquad |X_2|\ll a\lambda,\qquad
 |X_1-y(2-y)X_2|\ll a/\lambda .
\]
In the last bound the contribution of \(\xi\) is \(O(a/R)\), since
\(|\xi|\ll\epsilon_R\), and \(\lambda\le R^{2c}\).

\paragraph{A smooth majorant.}
The ratio of the two extreme widths is
\((a/\lambda)/(a\lambda)=\lambda^{-2}\). We use this scale both to approximate the shear
and to smooth the indicator below.
Partition \([0,1]\) into \(O(\lambda^2)\) intervals \(J\) of length
at most \(\lambda^{-2}\). In each choose \(y_J\in J\).
For \(y\in J\), replacing \(y(2-y)\) by \(y_J(2-y_J)\) costs
\(O(\lambda^{-2}|X_2|)=O(a/\lambda)\). Thus the dual lattice meets
the box
\[
 P_J=\{(X_1,X_2,Y):
 |X_1-y_J(2-y_J)X_2|\le C_0a/\lambda,\quad
 |X_2|\le C_0a\lambda,\quad |Y|\le C_0a\}
\]
away from zero, for a fixed \(C_0\) depending only on \(\kappa_0\).
The shear has determinant one, so \(\vol P_J=8C_0^3a^3\).

Let \(H_J\) be the indicator of the set of lattices \(\Lambda\)
for which \(\Lambda^*\) has a nonzero point in \(2P_J\). Bounding
\(H_J\) by the number of such points and using invariance of \(m_3\)
under duality and Siegel's formula \cite{Siegel1945}, we get
\(\int H_J\dd m_3\le\vol(2P_J)=64C_0^3a^3\).
For a sufficiently small absolute constant \(\epsilon_0>0\), rescale
a fixed nonnegative smooth bump in local coordinates on \(\SL_3(\R)\)
to a ball of radius \(\epsilon_0\lambda^{-2}\) about the identity
and normalize its Haar integral to one. Let \(G_J(\Lambda)\) be the
average of \(H_J(g\Lambda)\) against this density.
Every vector in \(P_J\) has norm \(O(C_0a\lambda)\),
so \(g^{-\mathsf T}\) moves it by \(O(\epsilon_0 C_0a/\lambda)\).
Hence \(g^{-\mathsf T}P_J\subseteq2P_J\), and \(G_J(\Lambda)=1\)
whenever \(\Lambda^*\) meets \(P_J\) away from zero.

We have
\[
 0\le G_J\le1,\qquad \int G_J\dd m_3=\int H_J\dd m_3,\qquad
 \mathcal S_s(G_J)\ll_s\lambda^{2s}.
\]
The derivatives of order \(j\) of the rescaled density have
\(L^1\) norm \(O_j(\lambda^{2j})\).
Right translation of the integration variable transfers each
derivative of the left action to the density. These estimates
are independent of \(a\). Since \(P_J\) contains a ball about zero
of radius comparable to \(a/\lambda\), we have \(G_J(\Lambda)=1\)
whenever \(\lambda_1(\Lambda^*)\) is sufficiently small. By Mahler's
compactness criterion and continuity of duality, \(G_J\) thus equals
one outside a compact set, which may depend on \(a,\lambda,J\)
as allowed in \cref{lem:centralbox}.

\paragraph{Summation over the products of cylinder intervals.}
Apply \cref{cyl:marked} with \(h=R^{-c}\). For a product with
\(E=E_{m,i}^r\) and \(F=F_{n-m,i}^r\), apply \cref{lem:centralbox}
to \(G_J-\int G_J\dd m_3\) with weights \(\1_F(x)\) and
\(\1_{E\cap J}(y)\). For each strip this gives
\[
 \int_{F\times(E\cap J)}G_J(\mathcal L_R(x,y))\dd x\dd y
 \ll a^3|F|\,|E\cap J|+R^{-\kappa}\lambda^{2s}.
\]
Since the \(O(\lambda^2)\) strips partition the \(y\)-interval,
\(\sum_J|E\cap J|=|E|\). Hence
\[
 \sum_J\int_{F\times(E\cap J)}G_J(\mathcal L_R(x,y))\dd x\dd y
 \ll a^3|E|\,|F|+R^{-\kappa}\lambda^{2s+2}.
\]
For fixed \(m,r\) the rectangles of distinct words are disjoint.
On each rectangle in the event of \eqref{eq:jointrelative} the
integrand equals one in every strip \(y\in J\) that it meets.
Thus, by \eqref{cyl:eq-rectmass}, summing over \(i\) bounds the
Gauss mass of these words up to a constant factor.

Summing the first term over \(m,r,i\) and using
\eqref{cyl:eq-productarea} gives
\(O_{\kappa_0}(a^3(\muG\{R\le q_n\le\kappa_0R\}+R^{-c}))\).
There are \(O((\log R)^2)\) pairs \(m,r\) and \(O(R^{2c})\)
products per pair. Since \(\lambda\le R^{2c}\), the total error is
\[
 O_{\kappa_0}\bigl((\log R)^2R^{-\kappa+(4s+6)c}\bigr)=o(R^{-c}).
\]
Together with the discarded mass this proves \eqref{eq:jointrelative}.
For \(a\ge R^{-c/4}\), \(R^{-c}/a^3\le R^{-c/4}\), so
\cref{cyl:scalar} gives \eqref{eq:jointcusp}.
\end{proof}

\begin{corollary}[Short dual vectors in the central limit range]
\label[corollary]{cor:centralcusp}
Let \(\kappa_0,c\) be as in \cref{thm:jointcusp}.
Let \(n=n(R)\) be positive integers such that, as \(R\to\infty\),
\[
 z_R=\frac{2\log R-n\hG}{\sigG\sqrt n}\longrightarrow z\in\R.
\]
Then
\begin{equation}\label{eq:weightedcusp}
 \limsup_{R\to\infty}\sqrt n
 \sup_{R^{-c/4}\le a\le1}\frac{\muG\{R\le q_n\le\kappa_0R,\ \etad_n<a\}}{a^3}
 \le C_{\kappa_0}\phi(z).
\end{equation}
\end{corollary}

\begin{proof}
Apply \eqref{eq:weightedYshell} with weight one, translation
\(2\log R\) and interval \([0,2\log\kappa_0]\). The shell mass
multiplied by \(\sqrt n\) tends to
\(2(\log\kappa_0)\phi(z)/\sigG\). In \eqref{eq:jointrelative} the
scaled error is \(O(\sqrt n\,R^{-c/4})=o(1)\) uniformly in the
indicated range, since \(n\sim2\log R/\hG\).
\end{proof}

\section{The denominator tail and the Gaussian cutoff}\label{sec:rates}

We compare the total variation distance \(D_{X,\varepsilon}(n)\)
with \(\muG\{q_n>X^{3/4}\}\) at every depth. Together with the
Gaussian approximation for \(2\log q_n\), this gives the uniform
cutoff profile. For the signed correction in \cref{sec:signedprofile},
we estimate the two sums in \eqref{eq:prescribeddeficits} separately
to control the contribution of words with \(q_w\) far from \(X^{3/4}\).

\subsection{Proof of the uniform tail comparison}\label{sec:tailproof}
Throughout this section write \(L=\log X\), \(A=3L/2\) and
\(Y_n=2\log q_n\). For a word \(w\) of depth \(n\), put
\[
 Y_w=2\log q_w,\qquad g_w=\muG(J_w),\qquad
 P_w=\Prb_{X,\varepsilon}^{(n)}(w).
\]
All sums over words are at depth \(n\) unless stated otherwise.
To compute the signed error \(r_{X,\varepsilon}(n)\), subtract
\(\muG\{Y_n>A\}\) from the sum of the probability deficits
in \eqref{eq:shortfallidentity}.
Since \((g_w-P_w)_+-g_w=-\min(g_w,P_w)\), we obtain
\begin{equation}\label{eq:prescribeddeficits}
 r_{X,\varepsilon}(n)=
 \sum_{Y_w\le A}(g_w-P_w)_+ -\sum_{Y_w>A}\min(g_w,P_w).
\end{equation}
The first sum measures deficits at and below the threshold.
The second is the mass common to the two laws above the threshold.
Only realized words contribute to it, each by at most its Gauss mass.
To bound the first sum, we use
\cref{thm:jointcusp} to improve the estimate \(S_n(V)\ll V^{2/3}\)
of \cref{prop:sharpband} by a factor of \(\sqrt{\log V}\).

\begin{proposition}[Probability deficits and third successive minima]
\label[proposition]{prop:sharpminima}
For either ensemble and all sufficiently large \(X\),
\begin{equation}
 \sup_{n\ge1}\sum_{\substack{|w|=n\\q_w\le X^{3/4}}}(g_w-P_w)_+
 \ll L^{-1/2}.
 \label{eq:cutoffdeficits}
\end{equation}
For the weighted sum of third successive minima in \eqref{eq:minimasum},
we have
\begin{equation}
 \sup_{n\ge1}S_n(V)\asymp\frac{V^{2/3}}{\sqrt{\log V}}
 \qquad(V\to\infty).
 \label{eq:weightedminima}
\end{equation}
\end{proposition}
\begin{proof}
By \eqref{eq:dualdeficit}, the upper bound in \eqref{eq:weightedminima}
at \(V=X^{3/4}\) implies \eqref{eq:cutoffdeficits}.
Fix \(n\ge1\). For large \(R\) let \(B_R=\{R\le q_n<2R\}\).
Put \(\ell=\log R\) and split the shell at \(\etad_n=b\),
where \(b=1/\ell\). This choice keeps
\([b,1]\) within the range of \eqref{eq:jointcusp}, since
\(b\ge R^{-c/4}\) for large \(R\), with \(c\) as in
\cref{thm:jointcusp} for \(\kappa_0=2\). Thus
\[
 F_R(t):=\muG(B_R\cap\{\etad_n<t\})\ll t^3/\sqrt\ell
 \qquad(b\le t\le1).
\]
Below \(b\) we need only the estimate \(F_R(b)\ll\ell^{-7/2}\).
Since \(g_w\asymp R^{-2}\) on the shell by \eqref{eq:sharpcylmass},
the shell contains \(O(R^2\ell^{-7/2})\) words with \(\etad_w<b\).
By \cref{prop:sharpband}, their contribution is bounded by a
constant times the cube root of their number. Hence
\[
 \sum_{\substack{R\le q_w<2R\\\etad_w<b}}g_w\lambda_3(\Lambda_w)
 \ll R^{2/3}\ell^{-7/6}.
\]
For the remaining words, \eqref{eq:dualtransference} gives
\(\lambda_3(\Lambda_w)\ll R^{2/3}/\etad_w\).
For \(u\ge b\) we have
\(u^{-1}\le 1+\int_b^1\1_{\{u<t\}}t^{-2}\,\dd t\).
With \(u=\etad_n\), Tonelli's theorem and \cref{cyl:scalar} give
\[
 \int_{B_R\cap\{\etad_n\ge b\}}\frac{\dd\muG}{\etad_n}
 \le\muG(B_R)+\int_b^1\frac{F_R(t)}{t^2}\,\dd t
 \ll\ell^{-1/2}\left(1+\int_b^1 t\,\dd t\right)
 \ll\ell^{-1/2}.
\]
Thus each shell contributes \(O(R^{2/3}/\sqrt{\log R})\), uniformly in
\(n\). For dyadic \(\sqrt V<R\le V\), we have \(\log R\asymp\log V\)
and \(\sum_R R^{2/3}\ll V^{2/3}\). The smaller shells contribute at
most \(S_n(2\sqrt V)\ll V^{1/3}\) by \eqref{eq:sharpband}.
This proves the upper bound in \eqref{eq:weightedminima}.
Taking \(V=X^{3/4}\) and summing \eqref{eq:dualdeficit}, we obtain
\[
 \sum_{q_w\le V}(g_w-P_w)_+\ll\frac{S_n(V)}{\sqrt X}
 \ll\frac{V^{2/3}}{\sqrt{X\log V}}\ll L^{-1/2},
\]
which proves \eqref{eq:cutoffdeficits}.

For the matching lower bound on the supremum in
\eqref{eq:weightedminima}, one depth suffices.
Take \(n=\lfloor2\log V/\hG\rfloor\) and apply \eqref{eq:weightedYshell}
with \(H=1\), \(v=2\log V\) and \(J=(-2\log2,0]\).
Since \(v-n\hG=O(1)\), we obtain
\(\muG\{V/2<q_n\le V\}\asymp(\log V)^{-1/2}\).
By the determinant bound \(q_w^2\le\lambda_3(\Lambda_w)^3\)
in the proof of \cref{prop:worderrors}, each word in this shell
contributes at least \(g_w(V/2)^{2/3}\) to \(S_n(V)\).
\end{proof}

To bound the second sum in \eqref{eq:prescribeddeficits}, we
estimate the Gauss mass of words realized by states of height at
most \(\kappa X\), for fixed \(\kappa\ge1\). By \eqref{eq:anisotropicball},
each such word satisfies
\[
 \frac{\lambda_1(\Lambda_w)}{q_w^{2/3}}
 \le \frac{7\sqrt{\kappa X}}{q_w^{2/3}}
 =7\sqrt\kappa\,e^{-(Y_w-A)/3}.
\]
For the application to height windows in \cref{sec:windows},
we keep the threshold \(A=3\log X/2\) independent of \(\kappa\).

\begin{proposition}[Gauss mass of realized words above the threshold]
\label[proposition]{prop:occupiedtail}
Fix \(\kappa\ge1\) and let \(\mathcal W_{\kappa X,n}\) be the set of
words of depth \(n\) realized by states in \(\Sx_{\kappa X}^{\mathrm{all}}\).
For all sufficiently large \(X\), uniformly in \(M\ge0\),
\begin{equation}
 \sup_{n\ge1}
 \sum_{\substack{w\in\mathcal W_{\kappa X,n}\\Y_w>A+M}}g_w
 \ll_\kappa \frac{e^{-M/2}}{\sqrt L}.
 \label{eq:occupiedtail}
\end{equation}
Consequently, for every probability measure \(\nu\) on
\(\Sx_{\kappa X}^{\mathrm{all}}\) and every \(n\ge1\),
\begin{equation}
 \TV(\nu^{(n)},\muG^{(n)})
 \ge\muG\{Y_n>A\}-C_\kappa L^{-1/2},
 \label{eq:arbitrarylawlower}
\end{equation}
where \(C_\kappa\) depends only on \(\kappa\).
\end{proposition}

\begin{proof}
Fix \(n\ge1\). We claim that for every integer \(j\ge0\),
\begin{equation}
 m_j:=\sum_{\substack{w\in\mathcal W_{\kappa X,n}\\A+j<Y_w\le A+j+1}}g_w
 \ll_\kappa \frac{e^{-j/2}}{\sqrt L}.
 \label{eq:highbandoccupied}
\end{equation}
For \(j\ge\log L\) a count of all realized words suffices.
By \eqref{eq:total}, \(\#\mathcal W_{\kappa X,n}\ll_\kappa X^{3/2}=e^A\).
Thus \eqref{eq:finitewordsupport} gives
\begin{equation}
 m_j\le\sum_{\substack{w\in\mathcal W_{\kappa X,n}\\Y_w>A+j}}g_w
 \ll_\kappa e^{-j}.
 \label{eq:faroccupied}
\end{equation}
In this range \eqref{eq:faroccupied} implies \eqref{eq:highbandoccupied} since
\(e^{-j/2}\le L^{-1/2}\).

Suppose \(0\le j<\log L\) and put \(R_j=e^{(A+j)/2}\).
For each word in the sum for \(m_j\) we have \(R_j<q_w\le e^{1/2}R_j\),
so \(q_w^{2/3}>\sqrt X\,e^{j/3}\). Since
\(\lambda_1(\Lambda_w)\le7\sqrt{\kappa X}\) and \(\det\Lambda_w=q_w^2\),
\cref{lem:primaldualtransfer} gives
\[
 \etad_w\le\sqrt{\frac6\pi}
 \left(\frac{\lambda_1(\Lambda_w)}{q_w^{2/3}}\right)^{1/2}
  < \tau_j,\qquad
 \tau_j=\sqrt{\frac{42}{\pi}}\,\kappa^{1/4}e^{-j/6}.
\]
Here \(\log R_j=3L/4+j/2\asymp L\) and
\(\tau_j\ge L^{-1/6}\ge R_j^{-c/4}\) for large \(X\), with \(c\)
from \cref{thm:jointcusp} for \(\kappa_0=e^{1/2}\).
If \(\tau_j\le1\), the disjoint cylinders \(I_w\) in the sum lie in
\(\{R_j\le q_n\le e^{1/2}R_j,\ \etad_n<\tau_j\}\). Since
\(\muG(I_w)=g_w\), \eqref{eq:jointcusp} gives \(m_j\ll\tau_j^3/\sqrt L\).
If \(\tau_j>1\), \cref{cyl:scalar} gives
\(m_j\ll L^{-1/2}\le\tau_j^3/\sqrt L\).
Since \(\tau_j^3\ll_\kappa e^{-j/2}\), this proves
\eqref{eq:highbandoccupied} in both cases.

The sum in \eqref{eq:occupiedtail} is at most
\(\sum_{j\ge\lfloor M\rfloor}m_j\ll_\kappa e^{-M/2}/\sqrt L\).
Taking \(M=0\) and applying the left-hand inequality in
\eqref{eq:finitewordsupport} with \(u=A\) and
\(\mathcal W=\mathcal W_{\kappa X,n}\) proves \eqref{eq:arbitrarylawlower}.
\end{proof}

\begin{proof}[Proof of \cref{thm:tailcomparison}]
In \eqref{eq:prescribeddeficits} the first sum is \(O(L^{-1/2})\)
by \eqref{eq:cutoffdeficits}. Both ensembles are supported on
\(\Sx_X^{\mathrm{all}}\), so the second sum is at most
\(\sum_{w\in\mathcal W_{X,n},\,Y_w>A}g_w\). By \eqref{eq:occupiedtail}
with \(\kappa=1\) and \(M=0\), this is also \(O(L^{-1/2})\), uniformly in
\(n\ge1\). This proves \eqref{eq:profileunshifted}.
\end{proof}

\subsection{The Gaussian profile}\label{sec:gaussprofile}
We first approximate \(D_{X,\varepsilon}(n)\) by \(\Phi(w_n)\)
at every depth \(n\ge1\), where \(w_n=(n\hG-A)/(\sigG\sqrt n)\).
At \(n=n_X(s)\ge1\), replacing \(\sqrt n\) by \(\sqrt{\ccut L}\)
gives \(z_n=\gamma s_n\) as in \eqref{eq:sampledarguments}.
Finally, we use \(s_n\le s<s_{n+1}\) to pass from \(\Phi(z_n)\)
to the profile \(\Phi(\gamma s)\) in \cref{thm:sharp}.

\begin{corollary}[Gaussian approximation at every integer depth]
For either ensemble and all sufficiently large \(X\),
\begin{equation}\label{eq:globalnormal}
 \sup_{n\ge1}\left|D_{X,\varepsilon}(n)-\Phi(w_n)\right|
 \ll L^{-1/2}.
\end{equation}
\end{corollary}
\begin{proof}
Let \(m=\lceil\ccut L/2\rceil\). For \(n\ge m\), the error
\(O(n^{-1/2})\) in the Berry--Esseen bound \eqref{eq:denominatorBE}
is \(O(L^{-1/2})\). Applying this bound at \(-w_n\) gives
\(\muG\{Y_n\le A\}=\Phi(-w_n)+O(L^{-1/2})\). Hence by \eqref{eq:profileunshifted},
\[
 D_{X,\varepsilon}(n)=\muG\{Y_n>A\}+O(L^{-1/2})
                     =\Phi(w_n)+O(L^{-1/2}).
\]
Since \(m\hG-A=-3L/4+O(1)\), we have \(w_m\le-c\sqrt L\) for
some \(c>0\) and all large \(X\). Thus both \(D_{X,\varepsilon}(m)\)
and \(\Phi(w_m)\) are \(O(L^{-1/2})\). By \cref{sec:ensemble},
\(D_{X,\varepsilon}(n)\) is nondecreasing in \(n\). Since
\(w_n=(\hG\sqrt n-A/\sqrt n)/\sigG\) also increases,
both terms in \eqref{eq:globalnormal} lie between zero and their
respective values at \(m\) for \(1\le n<m\).
\end{proof}

\begin{lemma}[Uniform comparison of the Gaussian approximations]
\label[lemma]{lem:gaussiancomparison}
For \(L=\log X\ge1\),
\begin{equation}
 \sup_{s:\,n_X(s)\ge1}
 \left|\Phi(w_{n_X(s)})-\Phi(\gamma s)\right|\ll L^{-1/2}.
 \label{eq:gaussiancomparison}
\end{equation}
\end{lemma}
\begin{proof}
Put \(n=n_X(s)\ge1\). By \eqref{eq:sampledarguments},
\(w_n=z_n\sqrt{\ccut L/n}\), where \(z_n=\gamma s_n\).
Far from the cutoff, \(w_n-z_n\) can be large, so we compare
reciprocals. If \(z_n\ne0\), the arguments have the same sign and
\[
 \frac1{w_n}-\frac1{z_n}
 =\frac{\sqrt{n/(\ccut L)}-1}{z_n}
 =\frac1{\gamma\ccut\sqrt L\,(1+\sqrt{n/(\ccut L)})}.
\]
Since \(C_\phi=\sup_{u\in\R}u^2\phi(u)<\infty\), integrating
\(\phi(u)\le C_\phi/u^2\) between \(w_n\) and \(z_n\) gives
\[
 |\Phi(w_n)-\Phi(z_n)|
 \le C_\phi\left|\frac1{w_n}-\frac1{z_n}\right|\ll L^{-1/2}.
\]
If \(z_n=0\), then \(w_n=0\) as well. Finally,
\(0\le s-s_n<L^{-1/2}\), so
\(\lvert\Phi(z_n)-\Phi(\gamma s)\rvert\le\gamma\phi(0)L^{-1/2}\).
\end{proof}

\begin{proof}[Proof of \eqref{eq:sharpprofile}]
Apply \eqref{eq:globalnormal} at \(n=n_X(s)\ge1\) and use
\eqref{eq:gaussiancomparison}.
\end{proof}

For every fixed $S>0$, all depths $n_X(s)$ with $|s|\le S$ are
positive once $X$ is sufficiently large. The uniform estimate implies
\begin{equation}
 \left\|D_{X,\varepsilon}(n_X(\cdot))
                   -\Phi(\gamma\,\cdot)\right\|_{L^p([-S,S])}
 \le\frac{C(2S)^{1/p}}{\sqrt{\log X}}
 \qquad(1\le p\le\infty),
 \label{eq:profileLp}
\end{equation}
with $(2S)^{1/\infty}=1$ and the constant from
\eqref{eq:sharpprofile}.

\begin{remark}[The error forced by the floor in \(n_X(s)\)]
\label[remark]{rem:profilefloor}
Fix \(S>0\) and write \(F_X(s)=D_{X,\varepsilon}(n_X(s))\) and
\(G(s)=\Phi(\gamma s)\). Then
\begin{equation}
 \liminf_{X\to\infty}\sqrt L\,
       \sup_{|s|\le S}|F_X(s)-G(s)|
       \ge\frac{\gamma}{2\sqrt{2\pi}}.
 \label{eq:profileuniformlower}
\end{equation}
Indeed, \(F_X\) is constant on each interval \([s_k,s_{k+1})\),
\(k\ge1\).
Each interval has length \(\delta=L^{-1/2}\). For large \(X\) the one
containing zero lies in \([-S,S]\). Write it as \([a,a+\delta)\).
Since both endpoints are within \(\delta\) of zero and \(G''(0)=0\),
Taylor's formula gives
\(G(a+\delta)-G(a)=\gamma\phi(0)\delta+O(\delta^3)\).
By continuity, \(G\) comes arbitrarily close to each endpoint value
on a set of positive length inside this interval. Thus even the essential
supremum of the error is at least half this difference, proving
\eqref{eq:profileuniformlower}.

For every fixed $1\le p<\infty$, one also has
\begin{equation}
 \liminf_{X\to\infty}\sqrt L\,
       \|F_X-G\|_{L^p([-S,S])}
 \ge\frac{\|G'\|_{L^p([-S,S])}}{2(p+1)^{1/p}}>0.
 \label{eq:profileLplower}
\end{equation}
For each interval \(I=[s_k,s_{k+1})\) contained in \([-S,S]\), put
$m_I=\inf_{s\in I}G'(s)>0$. Given $c\in\R$, choose $t\in\overline I$
so that $G(t)$ is the point of $G(\overline I)$ closest to $c$. Then
$|G(s)-c|\ge |G(s)-G(t)|\ge m_I|s-t|$ for $s\in I$. Hence
\[
 \int_I|G(s)-c|^p\dd s
 \ge m_I^p\inf_{t\in\R}\int_I|s-t|^p\dd s
 =\frac{m_I^p\delta^{p+1}}{2^p(p+1)}.
\]
By symmetry and convexity, the infimum over \(t\) is attained
at the midpoint of \(I\).
Taking \(c\) to be the value of \(F_X\) on \(I\) and summing over
these intervals gives
\[
 \delta^{-p}\|F_X-G\|_{L^p([-S,S])}^p
 \ge \frac1{2^p(p+1)}\sum_{I\subseteq[-S,S]}\delta\,m_I^p .
\]
The sum on the right converges to the integral of \((G')^p\)
over \([-S,S]\), since the uncovered part has length at most
\(2\delta\). This proves \eqref{eq:profileLplower} and hence,
with \eqref{eq:profileuniformlower}, the optimal order in
\eqref{eq:profileLp} for every fixed \(1\le p\le\infty\).

These lower bounds use the variation of \(G\) within each interval.
At the left endpoints \(s_n\), \eqref{eq:prescribedsharpness} gives
the first correction to each Gaussian approximation uniformly for
bounded \(s_n\).
\end{remark}

\begin{corollary}[Gaussian lower bound for arbitrary laws on the state space]
\label[corollary]{cor:supportboundary}
Fix \(\kappa\ge1\). For all sufficiently large \(X\), uniformly over
probability measures \(\nu\) on \(\Sx_{\kappa X}^{\mathrm{all}}\)
and \(s\in\R\) with \(n_X(s)\ge1\), we have
\begin{equation}
 \TV(\nu^{(n_X(s))},\muG^{(n_X(s))})
 \ge\Phi(\gamma s)-\frac{C_\kappa}{\sqrt L}.
 \label{eq:supportgaussian}
\end{equation}
\end{corollary}
\begin{proof}
By \eqref{eq:arbitrarylawlower} and \eqref{eq:profileunshifted} for
the all-state ensemble up to height \(X\),
\[
 \TV(\nu^{(n)},\muG^{(n)})\ge D_{X,\mathrm{all}}(n)-C'_\kappa L^{-1/2}
 \qquad(n\ge1).
\]
Take \(n=n_X(s)\) and apply \eqref{eq:sharpprofile}.
\end{proof}

\smallskip\noindent\emph{Optimal approximation by a finite sample.}
In \cref{cor:supportboundary} we vary the probability law on the states
and keep the digit map fixed. We now take equiprobable inputs and
vary the map to words.
For $M\in\N$ and $P=\muG^{(n)}$, put
$d_M(P)=\inf_f\TV(\Law(f(U_M)),P)$, where $U_M$ is uniform on
$\{1,\ldots,M\}$ and $f$ ranges over maps into $\N^n$. In source
resolvability, Nomura--Han \cite[Theorem~3.1]{NomuraHan2013} express the optimal
second-order rate in terms of the upper tail of the self-information
$I_P(w)=-\log P(\{w\})$, using variational distance $2\TV$. For exactly
$M$ inputs one has
\[
 P(I_P>\log M+b)-e^{-b}\ \le\ d_M(P)
 \ \le\ P(I_P>\log M-b)+e^{-b}\qquad(b>0).
\]
The image of $f$ contains at most $M$ words from the tail
$I_P>\log M+b$. Each has $P$-mass less than $e^{-b}/M$.
The words in this tail outside the image therefore have total
$P$-mass at least $P(I_P>\log M+b)-e^{-b}$, giving the lower bound.

For the upper bound, $I_P(w)\le\log M-b$ implies $P(\{w\})\ge e^b/M$,
so at most $Me^{-b}$ words satisfy this inequality. Assign
$\lfloor MP(\{w\})\rfloor$ inputs to each such word. This uses at most
$M$ inputs, since the probabilities sum to one. Distribute the remaining
inputs arbitrarily. The probability deficit of each selected word
is then less than $1/M$. The sum of these deficits is at most
$Me^{-b}/M=e^{-b}$, and the deficits on all other words sum to at
most $P(I_P>\log M-b)$.

By the Gauss density \eqref{eq:Gauss} and the cylinder length formula
\eqref{eq:cylinderlength}, $I_P=2\log q_n+O(1)$ uniformly in the word.
At \(M=\#\Sx_X^\varepsilon\) and \(n=n_X(s)\), \eqref{eq:total} gives
\(n\hG-\log M=\hG s\sqrt L+O(1)\). With \(b=n^{1/4}\), the denominator
central limit theorem (\cref{cor:denominatorCLT}) yields
\(d_M(P)\to\Phi(\gamma s)\) for each fixed \(s\).
Thus, by \eqref{eq:sharpprofile}, the digit map
$S\mapsto(A_1(S),\ldots,A_n(S))$ satisfies
\[
 D_{X,\varepsilon}(n)-d_M(\muG^{(n)})\longrightarrow0
 \qquad(n=n_X(s),\ s\text{ fixed}).
\]
This comparison of limiting distances implies neither optimality at
finite $M$ nor agreement of the first correction terms.

\subsection{Moderate deviations}\label{sec:moddev}
The absolute error bound in \eqref{eq:profileunshifted} can exceed
either \(D_{X,\varepsilon}(n_-)\) or \(1-D_{X,\varepsilon}(n_+)\).
We therefore use
\cref{prop:sharpfinite} to shift the threshold for \(Y_n\) at the
prescribed depths \(n_\pm\).

\begin{proof}[Proof of \cref{cor:critical}]
Let \(n_\pm=\lfloor\ccut L\pm r_X\rfloor\) and put
\[
 t_X=\frac{r_X^2}{L},\qquad
 k_0=\frac{\hG^2}{2\sigG^2\ccut}=\frac{\hG^3}{3\sigG^2}.
\]
Since \(r_X/\sqrt L\to\infty\) and \(r_X=o(L)\), we have
\(t_X\to\infty\) and \(t_X=o(r_X)\). Take \(b=Kt_X\) with
\(K>3k_0\) fixed and write \(T_\pm=A\pm b\).
By \eqref{eq:sharpfiniteupper} and \eqref{eq:sharpfinitelower},
\begin{align*}
 \muG\{Y_{n_-}>T_+\}-Ce^{-b}
 &\le D_{X,\varepsilon}(n_-)
 \le\muG\{Y_{n_-}>T_-\}+Ce^{-b/3},\\
 \muG\{Y_{n_+}\le T_-\}-Ce^{-b/3}
 &\le1-D_{X,\varepsilon}(n_+)
 \le\muG\{Y_{n_+}\le T_+\}+Ce^{-b}.
\end{align*}
Both thresholds lie above \(n_-\hG\) and below \(n_+\hG\) for large
\(X\). For each \(T\in\{T_-,T_+\}\) and \(n\in\{n_-,n_+\}\), put
\(u=|T-n\hG|\). Then \(u=\hG r_X+O(b+1)\sim\hG r_X\).
Since \(n\sim\ccut L\), we have \(u=o(n)\) and the error in
\eqref{eq:denominatormoderate} is
\[
 O\!\left(\frac{u^3}{n^2}+\frac{u}{\sqrt n}+1\right)
 =O\!\left(t_X\frac{r_X}{L}+\sqrt{t_X}+1\right)=o(t_X).
\]
Thus \cref{lem:denominatormoderate}, which allows either strict or
weak inequalities, gives \(-(k_0+o(1))t_X\) for the logarithm of each
of the four tail probabilities. Both comparison errors are
\(O(e^{-Kt_X/3})\), hence negligible
relative to these probabilities. This proves \eqref{eq:nearcritical}
and \eqref{eq:supercriticalmoderate}.

For the relative estimate assume in addition that \(r_X=o(L^{2/3})\).
Put \(z=\gamma r_X/\sqrt L\), so \(z^2/2=k_0t_X\).
To allow for atoms at either threshold \(T\), we use
\[
\begin{aligned}
 \{Y_{n_-}\ge T+1\}&\subseteq\{Y_{n_-}>T\}\subseteq\{Y_{n_-}\ge T\},\\
 \{Y_{n_+}<T\}&\subseteq\{Y_{n_+}\le T\}\subseteq\{Y_{n_+}<T+1\}.
\end{aligned}
\]
For either depth and \(d\in\{0,1\}\), we have
\(\lvert T+d-n\hG\rvert=\hG r_X+O(t_X+1)\).
Since \(\sqrt{\ccut L/n}=1+O(r_X/L)\), changing the scale from
\(\sqrt{\ccut L}\) to \(\sqrt n\) contributes \(O(t_X/\sqrt L)\)
to the standardized argument. Hence
\[
 x=\frac{|T+d-n\hG|}{\sigG\sqrt n}
   =z+O\!\left(\frac{t_X+1}{\sqrt L}\right).
\]
Thus \(x\to\infty\), \(x=o(n^{1/6})\) and
\(z|x-z|=O(r_X^3/L^2+r_X/L)=o(1)\).
By Mills' ratio, \(\Phi(-x)\sim\Phi(-z)\).

The Gauss density is positive on \([0,1]\) and analytic near this
interval, so Vall\'ee's Cram\'er estimates
\cite[Theorems~8 and~9, pp.~133, 137--138]{Vallee1997} apply to
\(\log q_n\). Since the relative remainder in the proof of Theorem~9
is \(O(\alpha^n)\) for some \(0<\alpha<1\), the scale in Theorem~8
is \(\min\{\sqrt n,\alpha^{-n}\}=\sqrt n\) for large \(n\).
The linear terms in the mean and variance of \(\log q_n\) are
\(n\hG/2\) and \(n\sigG^2/4\), respectively. The distribution function
in Vall\'ee's Theorem~9 is therefore \(x\mapsto\muG\{Z_n<x\}\), where
\(Z_n=(Y_n-n\hG)/(\sigG\sqrt n)\). For the arguments above,
which satisfy \(x\to\infty\) and \(x=o(n^{1/6})\), the estimates give
\[
 \muG\{Z_n\ge x\}\sim\muG\{Z_n<-x\}\sim\Phi(-x).
\]
Indeed, the Cram\'er series starts at degree three, so in each
tail ratio the exponent is \(O(x^3/\sqrt n)=o(1)\). The other
factor is \(1+O(x/\sqrt n)=1+o(1)\).
The inclusions above now show that all four tails are asymptotic to
\(\Phi(-z)\). Finally,
\[
 \frac{e^{-b/3}+e^{-b}}{\Phi(-z)}
 \ll \sqrt{t_X}\exp\!\bigl(-(K/3-k_0)t_X\bigr)=o(1).
\]
The relative estimate follows from \cref{prop:sharpfinite}.
\end{proof}

For example, take \(r_X=\sqrt{2L\log L}/\gamma\).
By Mills' ratio,
\[
 D_{X,\varepsilon}(n_-)\sim 1-D_{X,\varepsilon}(n_+)
 \sim \frac{1}{L\sqrt{4\pi\log L}}.
\]
Here \eqref{eq:nearcritical} and \eqref{eq:supercriticalmoderate}
give only \(L^{-1+o(1)}\).
Since \(n_-\sim\ccut L\), the relative estimate gives
\(D_{X,\varepsilon}(n_-)=o(1/n_-)\).

\subsection{Localization of the signed error}\label{sec:prescribedproof}
In \cref{sec:signedtailproof} we multiply the summands in
\eqref{eq:prescribeddeficits} by a smooth cutoff \(b_M(Y_w-A)\),
where \(0\le b_M\le1\) and \(b_M=1\) on \([-M,M]\).
The next proposition bounds the two discarded contributions separately.
For \(0\le M\le L\) the resulting error in \(\sqrt L\,r_{X,\varepsilon}(n)\)
is \(O(e^{-M/3})\). We first let \(X\to\infty\) with \(M\) fixed
and then let \(M\to\infty\).

\begin{proposition}[Contribution outside the central denominator shell]
\label[proposition]{prop:shelllocalization}
For either ensemble and all sufficiently large \(X\), uniformly in
\(n\ge1\) and \(0\le M\le L\),
\[
 \sum_{Y_w<A-M}(g_w-P_w)_+
   +\sum_{Y_w>A+M}\min(g_w,P_w)
 \ll \frac{e^{-M/3}}{\sqrt L}.
\]
\end{proposition}
\begin{proof}
Put \(V=e^{(A-M)/2}=X^{3/4}e^{-M/2}\). Since \(M\le L\),
\(\log V\ge L/4\). By \eqref{eq:dualdeficit} and
\eqref{eq:weightedminima},
\[
 \sum_{Y_w<A-M}(g_w-P_w)_+
 \ll \frac{S_n(V)}{\sqrt X}
 \ll \frac{V^{2/3}}{\sqrt{X\log V}}
 \ll \frac{e^{-M/3}}{\sqrt L}.
\]
In either ensemble, \(P_w>0\) implies \(w\in\mathcal W_{X,n}\).
Thus \eqref{eq:occupiedtail} with \(\kappa=1\) gives
\[
 \sum_{Y_w>A+M}\min(g_w,P_w)
 \le\sum_{\substack{w\in\mathcal W_{X,n}\\Y_w>A+M}}g_w
 \ll \frac{e^{-M/2}}{\sqrt L}.
\]
Combining the two bounds proves the assertion.
\end{proof}

\section{The signed error at prescribed integer depths}\label{sec:signedprofile}

For \(n=\ccut L+O(\sqrt L)\), \cref{prop:shelllocalization}
allows us to study the signed error first on a fixed denominator
shell \(\lvert Y_w-A\rvert\le M\), where \(T_w=Ng_w\asymp_M1\).
\Cref{lem:centralreplacement} compares the weighted sum of relative
shortfalls on this shell with the corresponding sum for random
lattices. The joint limit law of the forward and reversed convergents
accounts for the logarithmic term in the coefficient \(B_\eta\)
of \cref{thm:signedprofile}.
We then combine this theorem with the Edgeworth expansion to prove
\cref{thm:prescribed}.

\subsection{The lattice coefficient}\label{sec:latticecoefficient}
Recall the space \(\mathcal X_3\) of unimodular lattices and its
invariant probability measure \(m_3\) from \cref{sec:productmixing}.
For \(V>0\), let
\[
 \mathcal P_V=\{(x,s,y)\in\R^3:0<x,y<s<(3V)^{1/3}\}
\]
be the reference pyramid of volume \(V\). Fix
\(\eta=\eta_\varepsilon\) as in \eqref{eq:eta}, draw a lattice
\(\Lambda\) according to \(m_3\), and set
\[
 N_\eta(t)=\#(\Lambda_\varepsilon\cap\mathcal P_{t/\eta})
 \qquad(t>0).
\]
We call the count of all nonzero lattice vectors the ordinary count.
The primitive count includes only primitive vectors.
In both ensembles Siegel's mean value formula \cite{Siegel1945} gives
\(\E N_\eta(t)=\eta\vol(\mathcal P_{t/\eta})=t\).
Write \(C(k,t)=(1-k/t)_+\) for the relative shortfall of a count
\(k\ge0\) from \(t\), and set
\begin{equation}\label{eq:pyramidfunctional}
 f_\eta(t)=\E(1-N_\eta(t)/t)_+,\qquad
 J_\eta=\int_0^\infty
 \bigl(f_\eta(t)-\1_{\{t<1\}}\bigr)\frac{\dd t}{t}.
\end{equation}

The lattice coefficient in \eqref{eq:localsignedprofile} is
\begin{equation}\label{eq:signedprofileconstant}
 B_\eta=J_\eta+\log\frac{3}{2\eta}.
\end{equation}

For \(0<t\le1\), \(f_\eta(t)=\Prb(N_\eta(t)=0)\), so
\(1-f_\eta(t)\le\E N_\eta(t)=t\). For large \(t\) we use the variance.
For the ordinary count in \(\mathcal P_t\), the linearly independent
pairs in Rogers' second moment formula
\cite[Theorem~4, formula~(9)]{Rogers1955} contribute \(t^2\), which
cancels the square of the mean. Since the pyramid lies in \(s>0\),
the two vectors in each remaining pair lie on the same ray.
Writing the ratio of their lengths in lowest terms as \(a/b\),
we sum over ordered pairs of coprime positive integers \(a,b\). For \(j=\max(a,b)\), the intersection of \(a^{-1}\mathcal P_t\) and
$b^{-1}\mathcal P_t$ is $j^{-1}\mathcal P_t$, of volume $t/j^3$.
Among all ordered pairs of positive integers, exactly \(2j-1\)
have maximum \(j\). Factoring out the greatest common divisor
shows that the sum of \(\max(a,b)^{-3}\) over all pairs is
\(\zeta(3)\) times the sum over coprime pairs. Hence
\[
 \Var N_1(t)=\frac{t}{\zeta(3)}\sum_{j\ge1}\frac{2j-1}{j^3}
 =\left(\frac{2\zeta(2)}{\zeta(3)}-1\right)t .
\]
For the primitive count, the diagonal contributes $t$ to the variance
and the pyramid contains no opposite pair, so
$\Var N_{1/\zeta(3)}(t)=t$ by \cite[Theorem~5, formula~(12), p.~252]{Rogers1955}.
Since $\E N_\eta(t)=t$, the positive and negative parts of
$N_\eta(t)-t$ have the same expectation. Thus
$f_\eta(t)=\E|N_\eta(t)-t|/(2t)\le\sqrt{\Var N_\eta(t)}/(2t)$, and
\begin{equation}\label{eq:pyramiddecay}
 1-f_\eta(t)\le t\quad(0<t<1),\qquad f_\eta(t)\ll t^{-1/2}\quad(t\ge1).
\end{equation}
The integral defining \(J_\eta\) therefore converges absolutely.

We will also need a continuity estimate. For \(0<u\le t\) and \(k\ge0\),
\[
 0\le C(k,t)-C(k,u)\le (t-u)/t .
\]
Count points of the same lattice in the two nested pyramids.
First increase the second argument of \(C\) from \(u\) to \(t\)
with the count fixed at \(N_\eta(u)\). Then increase the count to
\(N_\eta(t)\). Since \(C(\cdot,t)\) is nonincreasing and
\(1/t\)-Lipschitz,
\[
 -\frac{N_\eta(t)-N_\eta(u)}{t}
 \le C(N_\eta(t),t)-C(N_\eta(u),u)\le\frac{t-u}{t}.
\]
Taking expectations and using \(\E[N_\eta(t)-N_\eta(u)]=t-u\)
gives \(\lvert f_\eta(t)-f_\eta(u)\rvert\le(t-u)/t\).
Thus on \([a,\infty)\) with \(a>0\), both \(f_\eta\) and \(C(k,\cdot)\)
have Lipschitz constant \(1/a\), uniformly in \(k\).

\Needspace{5\baselineskip}
\begin{remark}[Farey points]\label[remark]{rem:fareyvacancy}
The primitive count \(N_{1/\zeta(3)}(t)\) has the limiting distribution
of the number of Farey points in a uniformly translated shrinking square.
Let \(\xi\) be uniform on
\(\R^2/\Z^2\) and set \(\sigma_Q=Q^3/(3\zeta(3))\).
The Farey points are the classes of \(\mathbf p/q\) modulo \(\Z^2\),
where \(\mathbf p=(p_1,p_2)\in\Z^2\), \(q\in\N\), \(q\le Q\)
and \(\gcdop(p_1,p_2,q)=1\). For a bounded set
\(A\subset\R^2\) with boundary of area zero, let \(P(j,A)\) be the
limiting probability, as \(Q\to\infty\), that the window
\(\xi+\sigma_Q^{-1/2}A\) modulo \(\Z^2\) contains exactly \(j\) Farey
points of denominator at most \(Q\).

Take \(Q_{\square}=(-1/2,1/2)^2\), \(A_t=\sqrt t\,Q_{\square}\)
and \(h=(3\zeta(3)t)^{1/3}\).
The determinant-one map
\[
 (x,s,y)\longmapsto
 \bigl(\sqrt h\,(y-s/2),\,\sqrt h\,(x-s/2),\,s/h\bigr)
\]
takes \(\mathcal P_{\zeta(3)t}\) to a cone of height one whose
section at height \(r\in(0,1)\) is
\(r h^{3/2}Q_{\square}=r\sqrt{3\zeta(3)}\,A_t\).
The image differs from Marklof's cone for \(A_t\) only by the top face.
By Siegel's formula this face almost surely contains no lattice point.
Haar invariance and
\cite[Theorem~3, (2), (4), (9) and (24)]{Marklof2013} give, for every \(t>0\),
\[
 \Prb\bigl(N_{1/\zeta(3)}(t)=j\bigr)=P(j,A_t)
 \quad(j\in\Z_{\ge0}),\qquad
 f_{1/\zeta(3)}(t)=\sum_{0\le j<t}(1-j/t)P(j,A_t).
\]
For \(j=0\) and \(t=V/\zeta(3)\), the probability that a pyramid
of volume \(V\) contains no primitive vectors is therefore
\(P(0,\sqrt{V/\zeta(3)}\,Q_{\square})\). This is the limiting probability
that the smallest denominator of a rational point in
\(\xi+\sigma_Q^{-1/2}A_t\) exceeds \(Q\). For the distribution of this
denominator, see Marklof \cite[Proposition~3, (2.4)--(2.6)]{Marklof2024}.

The number of Farey points in a uniformly chosen half-open cell of
an $m$-by-$m$ square grid converges in law to $N_{1/\zeta(3)}(t)$
as $m,Q\to\infty$ with
$Q^3/(3\zeta(3)m^2)\to t>0$, where $Q$ is the Farey denominator bound.
Indeed, for $Q_0=(3\zeta(3)tm^2)^{1/3}$ this follows from
\cite[arXiv v2, Proposition~8, (4.3)--(4.4)]{Marklof2024} applied to
$[0,\sqrt t)^2$. Under uniform translation on the torus, this
half-open square gives the same count in law as the centered open
square $A_t$ above, since the boundary has area zero.
Since $Q/Q_0\to1$ and each denominator $q$ supplies
at most $q^2$ points, replacing $Q_0$ by $Q$ changes the counts in at
most $(1+|Q-Q_0|)\max(Q,Q_0)^2=o(m^2)$ cells.
\end{remark}

\subsection{Averaging the relative shortfall over a denominator shell}

Write \(L=\log X\), \(A=3L/2\), \(U=\sqrt X\),
\(R=U^{3/2}\), and \(S=\sqrt R\). For the chosen ensemble let
\(N=\#\Sx_X^\varepsilon\) and \(\eta=\eta_\varepsilon\).
For a word \(w\), write \(Y_w=2\log q_w\) and \(g_w=\muG(J_w)\).
Let \(K_w\) be the number of states with prefix \(w\) and \(T_w=Ng_w\)
the predicted count. The probability deficit is
\(g_w C(K_w,T_w)=(g_w-K_w/N)_+\).
For fixed \(w\), \(K_w\) is deterministic. The corresponding
random lattice count \(N_\eta(T_w)\) has expected relative shortfall
\(f_\eta(T_w)=\E_{m_3} C(N_\eta(T_w),T_w)\).
The next lemma compares the two shortfalls after summation with
weights \(g_w b(Y_w-A)\).

\begin{lemma}[Averaged comparison with the lattice count]
\label[lemma]{lem:centralreplacement}
Fix \(b\in C_c^\infty(\R)\). As \(X\to\infty\), along integer depths
\(n=\ccut L+O(\sqrt L)\), either ensemble satisfies
\[
 \sqrt L\sum_{|w|=n}g_w b(Y_w-A)
       \bigl[C(K_w,T_w)-f_\eta(T_w)\bigr]\longrightarrow0 .
\]
\end{lemma}

\begin{proof}
Fix \(M>0\) with \(\supp b\subset[-M,M]\). On the shell
\(\lvert Y_w-A\rvert\le M\) we have
\(e^{-M/2}R\le q_w\le e^{M/2}R\), so \(T_w\asymp_M1\)
by \eqref{eq:sharpcylmass} and \eqref{eq:total}.
The shell has Gauss mass \(O_M(L^{-1/2})\) by \cref{cyl:scalar}.
We estimate the sum before multiplication by \(\sqrt L\).

\paragraph{The first crossing.}
For each word in the shell let \(j\le n\) be the first index with
\(q_j\ge S\). Write \(w=uv\) with \(|u|=j\) and put
\(r=\lfloor\log_2(q_u/S)\rfloor\). By \eqref{cyl:eq-crossingtail}
the words with \(2^r>L\) have total Gauss mass \(O(L^{-1})\).
This estimate includes the case \(j=n\).

For \(2^r\le L\) we have \(q_u<2LS<e^{-M/2}S^2\le q_w\) for large
\(X\), so \(j<n\). After \(j\) iterations of \eqref{eq:naturalmap},
the future coordinate \(x\) begins with \(v\) and the past
coordinate \(y\) begins with \(\overleftarrow u\). As in the proof
of \cref{thm:jointcusp}, we use the order \((x,y)=(z,\theta)\)
on \(J_v\times J_{\overleftarrow u}\).
By invariance, this rectangle has \(\muh\)-mass \(g_w\).
By \cref{prop:reduction}, exactly \(K_w\) states project into it
after \(j\) reductions, counted with multiplicity. Even when we
restrict the domain of integration below, \(K_w\) counts states
in the full rectangle.

The suffix range now depends on the width of the central shell.
Let \(E_j^r\) and \(V_r=2^{-r-2}S\) be as in
\cref{cyl:sec-stopping}. Then
\eqref{cyl:eq-concat} gives
\[
 e^{-M/2}V_r\le q_v\le 4e^{M/2}V_r.
\]
Let \(F_{n-j}^{r,M}\) be the union of \(J_v\) over all words \(v\)
of length \(n-j\) satisfying these bounds. The ratio of the endpoints
is \(4e^M\). For \(2^r\le L\) the lower endpoint is at least
\(e^{-M/2}S/(4L)\), whose logarithm is comparable to \(L\).
Hence \cref{cyl:scalar} gives
\(\sup_{1\le j<n}|F_{n-j}^{r,M}|\ll_M L^{-1/2}\).
By \eqref{cyl:eq-prefix} and the bounded density in \eqref{eq:naturalmeasure},
\[
 \sum_{1\le j<n}\muh(F_{n-j}^{r,M}\times E_j^r)
 \ll_M L^{-1/2}\sum_j|E_j^r|\ll_M 2^{-r}L^{-1/2}.
\]
Fix an integer \(K\ge1\). Since \(0\le C,f_\eta\le1\), the terms
with \(r>K\) contribute \(O_{M,b}(L^{-1}+2^{-K}/\sqrt L)\).
Take \(X\) large enough that \(2^K\le L\).

For fixed \(j,r\), set \(w=w_{j,r}(x,y)=uv\) on each rectangle
\(J_v\times J_{\overleftarrow u}\) in \(F_{n-j}^{r,M}\times E_j^r\).
These rectangles partition the product up to their boundaries.
The part of the sum with \(r\le K\), before multiplication by
\(\sqrt L\), is therefore
\[
 \sum_{r=0}^K\sum_{1\le j<n}
 \int_{F_{n-j}^{r,M}\times E_j^r}
 b(Y_w-A)\bigl[C(K_w,T_w)-f_\eta(T_w)\bigr]\dd\muh(x,y).
\]
The weight vanishes on any extra words outside the shell.
Each contributing word determines a unique first crossing and hence
a unique pair \((j,r)\), although products for different \(j\) may overlap.

\paragraph{The counting region.}
Fix \(1\le j<n\) and \(0\le r\le K\).
For \((x,y)\in F_{n-j}^{r,M}\times E_j^r\), write
\(w_{j,r}(x,y)=uv\) and set
\[
 I=R(J_v-x),\quad J=R(J_{\overleftarrow u}-y),\quad
 Q_u=q_u/S,\quad Q_v=q_v/S .
\]
For fixed \(M,K\), both \(q_u\) and \(q_v\) are comparable to \(S\).
By \eqref{eq:cylinderlength} the two cylinder lengths are therefore
comparable to \(S^{-2}=R^{-1}\). Thus \(I,J\) contain zero and
\(Q_u,Q_v,|I|,|J|\) lie in compact subintervals of \((0,\infty)\).

To express the count in terms of \(\mathcal L_R(x,y)\) from
\eqref{eq:commonlattice}, use the integer coordinates
\((q,k,\ell)\) with \(\ell=m+q\). This change is unimodular and preserves
primitivity. By \eqref{eq:inversecoordinates}, a state with
coordinates \((x',y')\) satisfies
\[
 \left(\frac{q}{\ell},\frac{k}{\ell}\right)=V(x',y'),\qquad
 \frac{\ell}{\sqrt{m^2+kq}}=t_*(x',y'),\qquad
 t_*(x,y)=\frac{d_*(x,y)}{1+xy}.
\]
Conversely, given \(\ell>0\) and \((q/\ell,k/\ell)=V(x',y')\) with
\(0<x',y'<1\), set \(m=\ell-q\). Then \((m,q,k)\) is exactly the
triple in \eqref{eq:inversecoordinates} with radial coordinate
\(\ell/t_*(x',y')\). In particular, it lies in the reduced cone.

For fixed \((x,y)\) and \((q,k,\ell)\in\Z^3\), put
\[
 (Z,t)=
 \bigl(U^{1/2}((q,k)^{\mathsf T}-\ell V(x,y)),\,\ell/U\bigr)
 \in\R^2\times\R.
\]
These vectors form \(\mathcal L_R(x,y)\). Dividing by \(t>0\)
gives \(Z/t=R[(q,k)^{\mathsf T}/\ell-V(x,y)]\), since \(R=U^{3/2}\).
Thus at \((x',y')=(x+\alpha/R,y+\beta/R)\) the slope and height
conditions are
\[
 (\alpha,\beta)\in I\times J,\qquad
 Z/t=R[V(x',y')-V(x,y)],\qquad 0<t\le t_*(x',y').
\]
In the primitive ensemble we also require \(\gcdop(q,k,\ell)=1\).
So far we have imposed no restriction on whether the height is a square.

For large \(X\) no triple of square height at most \(X\) lies in this
rectangle. Indeed, suppose such a triple has coordinates \(h/c,a_0/b_0\)
in the parametrization used in the proof of \cref{lem:squares}.
Since both coefficients in \eqref{eq:cylinderintegercoordinates}
are positive, \(c\ge 2q_v+q_{|v|-1}(v)>2q_v\) even if \(h/c\)
is unreduced. Likewise \(b_0>2q_{\overleftarrow u}=2q_u\).
Since \(q_u\ge2^rS\) and
\(q_v\ge2^{-r-2}e^{-M/2}S\), we would have
\[
 2U\ge a_0h+b_0c>4q_uq_v\ge e^{-M/2}U^{3/2},
\]
which is impossible for fixed \(M\).
Thus the exact lattice count equals \(K_w\) in the full rectangle.

\paragraph{Linearization and volume.}
The linearized region is the pyramid
\[
 \mathcal B=\{(Z,t):0<t<t_*(x,y),\quad Z/t\in DV(x,y)(I\times J)\}.
\]
On \(I\times J\) the exact slope map differs from
\(DV(x,y)(\alpha,\beta)\) by \(O(R^{-1})\) in \(C^1\), and the top
differs from \(t_*(x,y)\) by \(O(R^{-1})\). These estimates are
uniform up to the boundary of the square by \eqref{eq:commoninverse}.
In particular, \(t_*\) is bounded away from zero and \(DV\) and
its inverse are uniformly bounded.
Move each endpoint of \(I,J\) outward or inward by \(C/R\) in
the slope coordinates given by \((DV)^{-1}\), and raise or lower the
top by \(C/R\). This gives outer and inner approximations
to the exact region. For the inner inclusion, \(Z/t\) stays bounded
even as \(t\downarrow0\). By \eqref{eq:commoninverse}, \(V^{-1}\) is
smooth on a neighborhood of the image of the closed square.
Applying it to \(V(x,y)+Z/(Rt)\) gives the uniform estimate
\((\alpha,\beta)=(DV)^{-1}Z/t+O(R^{-1})\). Use strict inner and weak
outer inequalities, keeping \(t>0\).

By \eqref{eq:commoninverse} the volume of the linearized pyramid is
\[
 V_0=\tfrac13 t_*^3|\det DV|\,|I|\,|J|
     =\frac{4|I|\,|J|}{3(1+xy)^2}.
\]
To map the reference pyramid \(\mathcal P_{V_0}\) linearly onto
\(\mathcal B\), send the position vector of one base vertex and the
two adjacent edge vectors in the base to their counterparts in
\(\mathcal B\). Since the volumes agree, the determinant is \(\pm1\).
Choose the order of the edges to make it positive.
For a lattice \(\Lambda\) drawn from \(m_3\), the count
\(\#(\Lambda_\varepsilon\cap\mathcal B)\) has the law of
\(N_\eta(\eta V_0)\) by Haar invariance.

The full rectangle has side lengths \(|I|/R\) and
\(|J|/R\). The density in \eqref{eq:naturalmeasure} varies by
\(O_{M,K}(R^{-1})\) across it, so its mass is
\[
 g_w=\frac{|I|\,|J|}{R^2\log 2\,(1+xy)^2}+O_{M,K}(R^{-3}).
\]
Since \(N\sim(4\log 2/3)\eta R^2\) by \eqref{eq:total}, the predicted
count satisfies \(T_w=\eta V_0+o(1)\) uniformly, where \(\eta V_0\)
is the mean lattice count in \(\mathcal B\).

\paragraph{Product sets and comparison of counts.}

Fix compact ranges for \((x,Q_v,\inf I,\sup I)\) and
\((y,Q_u,\inf J,\sup J)\) satisfying the positive lower bounds on
the denominator ratios and interval lengths above. Partition each
range independently by a grid of mesh at most \(\delta\), assigning
each boundary point to just one cell. Choose a representative in
each nonempty cell independently of \(X,j,r\). For fixed \(j,r\),
the inverse image of a pair of cells is a product \(D=D_x\times D_y\)
up to cylinder boundaries, since the first group of parameters
depends only on \(x\) and the second only on \(y\).

By \eqref{cyl:eq-rectmass}, \(x=p_v/q_v+O_{M,K}(R^{-1})\)
and \(y=q_{j-1}(u)/q_u+O_{M,K}(R^{-1})\).
Since \(Y_w-A=2\log(q_w/R)\), \eqref{cyl:eq-concat} gives
\[
 Y_w-A=2\log\!\left(Q_uQ_v(1+xy)\right)+O_{M,K}(R^{-1}).
\]
At the chosen pair of representatives set
\[
 b_D=b\bigl(2\log(Q_uQ_v(1+xy))\bigr),\qquad
 \rho_D=\frac{1}{(\log 2)(1+xy)^2},\qquad t_D=\eta V_0 .
\]
These approximate the weight, the density in \eqref{eq:naturalmeasure}
and the predicted count \(T_w\), respectively, with uniform error
\(O_{M,K,b}(\delta)+o(1)\) on \(D\).
Since \(T_w,t_D\) are bounded away from zero, the Lipschitz estimates
in \cref{sec:latticecoefficient} give the same error when we replace
\(T_w\) by \(t_D\) in \(C(K_w,T_w)\) and \(f_\eta(T_w)\).

In the slope coordinates given by \((DV)^{-1}\) at the representative,
move the endpoints of \(I,J\) inward and lower the top to form
\(\mathcal B^-\). Move the endpoints outward and raise the top to form
\(\mathcal B^+\). Use displacements of size \(C_{M,K}\delta\),
with the same boundary conventions as above.
For sufficiently small \(\delta\) the inner pyramid has positive volume.
For fixed \(\delta\) take \(X\) large enough that \(R^{-1}\le\delta\).
Then every exact region on \(D\) lies between these pyramids, since
the linearization error is \(O(R^{-1})\) and \(DV\), its inverse
and \(t_*\) vary by \(O(\delta)\) on \(D\).
The volume difference is \(O_{M,K}(\delta)\).

Put \(G_\pm(\Lambda)=C(\#(\Lambda_\varepsilon\cap\mathcal B^\pm),t_D)\).
The larger pyramid gives the smaller shortfall. Thus on \(D\),
\[
 G_+(\mathcal L_R(x,y))\le C(K_w,t_D)
       \le G_-(\mathcal L_R(x,y)).
\]
The pyramid at the representative also lies between
\(\mathcal B^-\) and \(\mathcal B^+\), so the Haar means of
\(G_+\) and \(G_-\) bound \(f_\eta(t_D)\) from below and above.
By the \(1/t_D\)-Lipschitz bound on \(C(\cdot,t_D)\) and Siegel's formula,
\[
 0\le \E_{m_3}(G_--G_+)
 \le \frac{\eta}{t_D}\vol(\mathcal B^+\setminus\mathcal B^-)
 \ll_{M,K}\delta .
\]

\paragraph{Averaging on product sets.}
Each \(G\in\{G_+,G_-\}\) is locally constant at every lattice
with no nonzero vector on a boundary face. Indeed, under a small
perturbation only finitely many vectors in a fixed larger ball can
enter or leave the pyramid. The exceptional set is Haar-null by
Siegel's formula. By inner regularity, the open set where \(G\)
is locally constant contains a compact set of measure \(>1-\delta\).
Choose a smooth cutoff \(0\le\chi\le1\) with compact support in
this open set and equal to one on the compact set. Then
\(\chi G\le G\le\chi G+1-\chi\). Both bounds are smooth and constant
outside a compact set, and their Haar means differ by at most \(\delta\).
For fixed \(M,K,\delta\) we need only finitely many such smooth
functions, independent of \(X,j,r\).

Apply \cref{lem:centralbox} to the smooth lower and upper bounds after
subtracting their Haar means. Take \(f=V\), \(b_1=\1_{D_x}\),
\(b_2=\1_{D_y}\) and a fixed smooth cutoff supported in the domain
of \(V\) and equal to one on \([0,1]^2\). We obtain
\[
 \left|\int_D \bigl[C(K_w,t_D)-f_\eta(t_D)\bigr]\dd x\dd y\right|
 \le C_{M,K}\delta |D|+C_{M,K,\delta}R^{-\kappa},
 \qquad w=w_{j,r}(x,y).
\]
To allow for signed \(b\), we multiply the absolute value of each
integral by \(|b_D|\rho_D\) and then sum over \(D,j,r\).
The prefix and suffix bounds give \(O_{M,K,\delta}(n)\) products
of total area \(O_{M,K}(L^{-1/2})\), counted with multiplicity.
Including the errors from replacing the parameters by their values
at the representatives, we obtain a bound of
\[
 O_{M,K,b}(\delta/\sqrt L)+o(L^{-1/2})
   +O_{M,K,\delta,b}(nR^{-\kappa})
\]
for the sum with \(r\le K\). Since \(R=X^{3/4}\) and \(n\asymp L\),
we have \(\sqrt L\,nR^{-\kappa}\to0\). Write \(E_X\) for the full
sum in the lemma, including the factor \(\sqrt L\).
Restoring the discarded terms gives
\[
 \limsup_{X\to\infty}|E_X|\le C_{M,b}2^{-K}+C_{M,K,b}\delta .
\]
Letting \(\delta\downarrow0\) at fixed \(K\) and then \(K\to\infty\)
proves the lemma.
\end{proof}

\Needspace{8\baselineskip}
\subsection{Evaluation of the signed correction}\label{sec:signedtailproof}

\begin{proof}[Proof of \cref{thm:signedprofile}]
Let \(X\to\infty\) along a sequence with \(s_n\to s\in\R\).
For each word \(w\) of length \(n\) write \(y_w=Y_w-A\).
By \eqref{eq:prescribeddeficits},
\[
 r_{X,\varepsilon}(n)
  =\sum_{|w|=n}g_w\left[C(K_w,T_w)-\1_{\{y_w>0\}}\right].
\]
Fix \(M>0\) and choose \(b_M\in C_c^\infty(\R)\) with \(0\le b_M\le1\),
equal to one on \([-M,M]\) and zero outside \([-M-1,M+1]\).
By \cref{prop:shelllocalization}, multiplying each summand by
\(b_M(y_w)\) changes the sum by \(O(e^{-M/3}/\sqrt L)\) for \(M\le L\).
For fixed \(M\), \cref{lem:centralreplacement} lets us replace
\(C(K_w,T_w)\) by \(f_\eta(T_w)\) in the truncated sum with a further
error of \(o_M(L^{-1/2})\).

In the proof of \cref{lem:centralreplacement}, \(x,y\) described
the future and past at the cut. We now need the convergents obtained
by reading the full word from each end,
\[
 r_w=[0;w]=p_n/q_n,\qquad v_w=[0;\overleftarrow w]=q_{n-1}/q_n .
\]
The interval \(J_w\) has one endpoint at \(r_w\) and length
\(q_n^{-2}/(1+v_w)\). Since the Gauss density is Lipschitz,
\[
 g_w=\frac{q_n^{-2}}{(\log 2)(1+r_w)(1+v_w)}+O(q_n^{-4}).
\]
Multiplying by \(N\) and using \eqref{eq:total} and
\(X^{3/2}/q_n^2=e^{-y_w}\) gives, uniformly for \(|y_w|\le M+1\),
\begin{equation}\label{eq:criticalpyramidmean}
 T_w=s_\eta(r_w,v_w)e^{-y_w}+o_M(1),\qquad
 s_\eta(r,v)=\frac{4\eta}{3(1+r)(1+v)}.
\end{equation}
By \eqref{eq:criticalpyramidmean}, both \(T_w\) and
\(s_\eta(r_w,v_w)e^{-y_w}\) lie in a fixed compact subinterval of
\((0,\infty)\) on this shell. The Lipschitz estimate
in \cref{sec:latticecoefficient} and the mass bound in \cref{cyl:scalar}
therefore give
\[
 \sum_{|w|=n}g_w b_M(y_w)
 \bigl|f_\eta(T_w)-f_\eta(s_\eta(r_w,v_w)e^{-y_w})\bigr|
 =o_M(L^{-1/2}).
\]

On the compact box \([-M-1,M+1]\times[0,1]^2\),
\cref{lem:centralendpoints} gives weak convergence of the finite measures
\(\sqrt L\sum_{\substack{|w|=n\\|y_w|\le M+1}}
g_w\delta_{(y_w,r_w,v_w)}\) to
\[
 \frac{\phi(\gamma s)}{\sigG\sqrt{\ccut}}\,
 \1_{[-M-1,M+1]}(y)\dd y\,\dd\muG(r)\,\dd\muG(v).
\]
Indeed, \((A-n\hG)/(\sigG\sqrt n)\to-\gamma s\),
\(\phi\) is even and \(\sqrt{L/n}\to1/\sqrt{\ccut}\).
For an interval \(J\subset[-M-1,M+1]\) and continuous \(H,G\),
the lemma gives convergence against \(\1_J(y)H(r)G(v)\).
The factor \(\muG(H)\muG(G)\) gives the product Gauss measure for
the two ends of the full word. At the cut in
\cref{lem:centralreplacement} we integrated against \(\muh\).

Taking \(H=G=1\) bounds the total masses. To approximate a continuous
function on the box uniformly, first use step functions in \(y\),
then approximate each continuous coefficient in \(r,v\) by finite
sums of products \(H(r)G(v)\). The integrand below is bounded and
continuous except possibly at \(y=0\), a null set for the limiting
measure. Hence the truncated sum multiplied by \(\sqrt L\) converges to
\[
 \frac{\phi(\gamma s)}{\sigG\sqrt{\ccut}}
 \int_\R\!\int_{[0,1]^2} b_M(y)
     \bigl[f_\eta(s_\eta(r,v)e^{-y})-\1_{\{y>0\}}\bigr]
                \dd\muG(r)\dd\muG(v)\dd y .
\]

Since \(s_\eta\) is bounded
above and away from zero, \eqref{eq:pyramiddecay} bounds the bracket
by \(O(e^{y/2})\) as \(y\to-\infty\) and \(O(e^{-y})\) as
\(y\to+\infty\), uniformly in \(r,v\). We may therefore let
\(M\to\infty\). For fixed \(r,v\) the substitution
\(t=s_\eta(r,v)e^{-y}\) takes \(y>0\) to \(t<s_\eta(r,v)\).
Comparing this threshold with \(1\) in \eqref{eq:pyramidfunctional}
gives
\[
 \begin{aligned}
 \int_0^\infty
  \bigl[f_\eta(t)-\1_{\{t<s_\eta(r,v)\}}\bigr]\frac{\dd t}{t}
 &=J_\eta+\int_0^\infty
 \bigl[\1_{\{t<1\}}-\1_{\{t<s_\eta(r,v)\}}\bigr]\frac{\dd t}{t}\\
 &=J_\eta-\log s_\eta(r,v).
 \end{aligned}
\]
Since \(\int_0^1\log(1+x)\dd\muG(x)=\tfrac12\log2\), the average
over \(r,v\) is \(J_\eta+\log(3/(2\eta))=B_\eta\).
We conclude that
\[
 \lim_{X\to\infty}\sqrt L\,r_{X,\varepsilon}(n)
       =\frac{B_\eta}{\sigG\sqrt{\ccut}}\phi(\gamma s)
       \qquad(s_n\to s).
\]
If \eqref{eq:localsignedprofile} failed to hold uniformly on some
compact interval, a subsequence with \(s_n\to s\) in that interval
would contradict this limit and the continuity of \(\phi\).

There are \(O(\sqrt L)\) indices in \(I_X(a,b)\), so the
\(o(L^{-1/2})\) remainders in \(r_{X,\varepsilon}(n)\) sum to \(o(1)\).
The leading terms form a Riemann sum of mesh \(L^{-1/2}\), giving
\[
 \lim_{X\to\infty}\sum_{n\in I_X(a,b)} r_{X,\varepsilon}(n)
  =\frac{B_\eta}{\sigG\sqrt{\ccut}}\int_a^b\phi(\gamma u)\dd u
  =\frac{B_\eta}{\hG}\,[\Phi(\gamma b)-\Phi(\gamma a)].
\]
This proves \eqref{eq:signedprofile}. Positivity of \(B_\eta\) for both
ensembles follows from \cref{lem:pyramidpositive}.
\end{proof}

\subsection{Gaussian approximations at the two scales}\label{sec:sampledgaussianproof}
We prove the second line of \eqref{eq:prescribedsharpness} first,
since the Edgeworth expansion \eqref{eq:edgeY} uses the scale
\(\sigG\sqrt n\). We then change the scale to
\(\sigG\sqrt{\ccut L}\) to obtain the first line.

\Needspace{8\baselineskip}
\begin{proof}[Proof of \cref{thm:prescribed}]
Fix \(S>0\). All estimates below are uniform for \(|s_n|\le S\).
Put \(T_{X,n}=\muG\{2\log q_n>3L/2\}\) and use the coefficients
in \eqref{eq:gausscoeff}. By \eqref{eq:sampledarguments},
\[
 w_n=z_n\left(1+\frac{s_n}{\ccut\sqrt L}\right)^{-1/2}
     =z_n-\frac{z_ns_n}{2\ccut\sqrt L}+O(L^{-1}).
\]
Taking the complement in \eqref{eq:edgeY} at \(-w_n\) gives
\[
 T_{X,n}-\Phi(w_n)
   =\frac{\phi(w_n)}{\sigG\sqrt n}\,(k_{\mathrm G}w_n^2-t_{\mathrm G})+o(n^{-1/2}).
\]
Since \(n/L\to\ccut\) and \(w_n-z_n=O(L^{-1/2})\), the second line
of \eqref{eq:prescribedsharpness} follows by substituting this expansion
and \eqref{eq:localsignedprofile} into the identity
\[
 \Phi(w_n)-D_{X,\varepsilon}(n)
   =\Phi(w_n)-T_{X,n}-r_{X,\varepsilon}(n).
\]
For the first line, expand \(\Phi(w_n)\) at \(z_n=\gamma s_n\).
Since \(z_ns_n/(2\ccut)=z_n^2/(2\ccut\gamma)
=\sigG z_n^2/(2\hG\sqrt{\ccut})\), we obtain
\begin{equation}\label{eq:gaussianshift}
 \sqrt L\,[\Phi(z_n)-\Phi(w_n)]
 =\frac{\phi(z_n)}{\sigG\sqrt{\ccut}}\,
   \frac{\sigG^2}{2\hG}\,z_n^2+O(L^{-1/2}).
\end{equation}
Thus the quadratic coefficient in the first line is
\(-k_{\mathrm G}+\sigG^2/(2\hG)=d_{\mathrm G}\).
At \(n_0=\lfloor\ccut L\rfloor\) we have \(z_{n_0}=O(L^{-1/2})\),
so both expansions give \eqref{eq:centralsharpness}.
By \cref{lem:pressurebounds,lem:pyramidpositive,lem:pyramidupper},
\(k_{\mathrm G},d_{\mathrm G}>0\) and
\(0<B_\eta<0.98<t_{\mathrm G}\) in both ensembles.
\end{proof}

\smallskip\noindent\emph{The sign at scale $\sigG\sqrt n$ and the effect of rounding.}
Fix an ensemble and put $\eta=\eta_\varepsilon$.
Along any sequence with $s_n\to s\in\R$, the second line of
\eqref{eq:prescribedsharpness} shows that $\Phi(w_n)-D_{X,\varepsilon}(n)$
eventually has the sign of
$t_{\mathrm G}-B_\eta-k_{\mathrm G}(\gamma s)^2$ whenever this
quantity is nonzero. If it vanishes, the expansion gives only
$\Phi(w_n)-D_{X,\varepsilon}(n)=o(L^{-1/2})$. In particular, for
sufficiently large fixed $|s|$ we eventually have
$\Phi(w_n)<D_{X,\varepsilon}(n)<\Phi(z_n)$, with both gaps of
order $L^{-1/2}$.

Rounding matters at this precision, since
$0\le s-s_{n_X(s)}<L^{-1/2}$ whenever $n_X(s)\ge1$.
For $n_0=\lfloor\ccut L\rfloor$, put
$\theta_X=\ccut L-\lfloor\ccut L\rfloor$. Then
$z_{n_0}=-\gamma\theta_X/\sqrt L$ and
$w_{n_0}=z_{n_0}\sqrt{\ccut L/n_0}$, so the values $\Phi(z_{n_0})$
and $\Phi(w_{n_0})$ differ by $O(L^{-3/2})$. Taylor expansion of $\Phi$ at zero and
\eqref{eq:centralsharpness} give
\[
 \sqrt L\,\bigl[\tfrac12-D_{X,\varepsilon}(n_0)\bigr]
 =\frac{\phi(0)}{\sigG\sqrt{\ccut}}\,
   \bigl(t_{\mathrm G}-B_\eta+\hG\theta_X\bigr)+o(1).
\]
The fractional part $\theta_X$ can approach different values along
different sequences of real $X\to\infty$. Thus the scaled gap from
$1/2$ has no single limit.

\Needspace{11\baselineskip}
\begin{remark}[The summed gap at integer depths]
For \(\eta=\eta_\varepsilon\), put
\[
 G_\varepsilon(s)=\frac{\phi(\gamma s)}{\sigG\sqrt{\ccut}}
     \bigl(t_{\mathrm G}-B_\eta+d_{\mathrm G}(\gamma s)^2\bigr).
\]
For fixed \(a<b\), summing the first line of
\eqref{eq:prescribedsharpness} as in \eqref{eq:signedprofile} gives
\begin{equation}\label{eq:signedgaussianinterval}
 \lim_{X\to\infty}\sum_{n\in I_X(a,b)}
  \bigl[\Phi(z_n)-D_{X,\varepsilon}(n)\bigr]
       =\int_a^b G_\varepsilon(s)\dd s .
\end{equation}
The positive minimum of \(G_\varepsilon\) on \([a,b]\) and the
uniform remainder give, for all sufficiently large \(X\),
\[
 \sqrt L\,[\Phi(z_n)-D_{X,\varepsilon}(n)]
 \ge \tfrac12\min_{[a,b]}G_\varepsilon>0\qquad(n\in I_X(a,b)).
\]
\end{remark}

\section{Height windows and other sampling laws}\label{sec:windows}

For \(X\ge2\) and \(0<H\le X\), define
\begin{equation}
 \Sx_{X,H}^{\varepsilon}=
 \{S\in\Sx_{X+H}^{\varepsilon}:X<d(S)\le X+H\}.
 \label{eq:windows}
\end{equation}
When this set is nonempty, let \(\Prb_{X,H,\varepsilon}\) be the
uniform probability measure on its states. The probability of a
height is then proportional to the number of states of that height
in the chosen ensemble. Let \(\Prb_{X,H,\varepsilon}^{(n)}\) be the induced law of
the first \(n\) digits and write
\[
 D_{X,H,\varepsilon}(n)
 =\TV\bigl(\Prb_{X,H,\varepsilon}^{(n)},\muG^{(n)}\bigr).
\]
For \(H\asymp X\), \cref{thm:windowsharp}\textup{(iii)} gives the
same Gaussian cutoff profile as for uniform sampling up to height \(X\).
For \(H=X^\theta\) with \(1/2<\theta<1\), parts \textup{(i)} and
\textup{(ii)} give separate depth ranges in which
\(D_{X,H,\varepsilon}(n)\) tends to zero and to one, respectively.
Whether there is a sharp cutoff for these widths remains open.
Averaging the estimate in \cref{lem:singleheight} over the heights
gives convergence to the Gauss word law up to depth
\(\lfloor c_0\log X\rfloor\) for some \(c_0>0\) in every nonempty
window, even one containing a single nonsquare height.

\Needspace{8\baselineskip}
\subsection{State counts and word probabilities}

\begin{theorem}[State counts and a bound in total variation]
\label[theorem]{thm:windows}
Let \(\eta_\varepsilon\) and \(\chi_\varepsilon\) be as in
\eqref{eq:eta} and \eqref{eq:squarecoefficients}. For either ensemble,
uniformly for \(X\ge2\) and \(0<H\le X\),
\begin{align}
 \#\Sx_{X,H}^{\varepsilon}
  =(\log2)\bigg\{&\eta_\varepsilon\frac43
       ((X+H)^{3/2}-X^{3/2})\notag\\
   &-\chi_\varepsilon\big((X+H)\log(X+H)-X\log X\big)\bigg\}
       +O(X).
 \label{eq:windowcount}
\end{align}
There are absolute constants \(X_0,T_0>0\) such that for \(X\ge X_0\)
and \(T_0\sqrt X\le H\le X\), both ensembles are nonempty and
\(\#\Sx_{X,H}^\varepsilon\asymp H\sqrt X\). In this range, uniformly
over intervals \(I,J\subset[0,1]\) with rational endpoints,
\begin{equation}
 \left|\Prb_{X,H,\varepsilon}\{(x,y)\in I\times J\}
                 -\muh(I\times J)\right|
       \ll\frac{\sqrt X}{H}.
 \label{eq:windowrectangles}
\end{equation}
In the same range of \(X,H\), for every \(\alpha>\hG\) and \(n\ge1\),
\begin{equation}
 D_{X,H,\varepsilon}(n)
 \ll \frac{\sqrt X}{H}e^{n(\alpha/2-I(\alpha))}+e^{-nI(\alpha)}.
 \label{eq:windowTV}
\end{equation}
The implied constants in \eqref{eq:windowrectangles} and \eqref{eq:windowTV} are absolute.

In particular, let \(H=X^\theta\) with \(1/2<\theta\le1\). For every
fixed \(0<c<(2\theta-1)/\hG\),
\begin{equation}
 \sup_{1\le n\le\lfloor c\log X\rfloor}D_{X,H,\varepsilon}(n)
      =O_{c,\theta}(X^{-\beta_\theta(c)}),\qquad
 \beta_\theta(c)=cI\!\left(\frac{2\theta-1}{c}\right)>0.
 \label{eq:windowpower}
\end{equation}
\end{theorem}
\begin{proof}
In each of \eqref{eq:total} and \eqref{eq:rectangles}, subtract the
count at \(X\) from the count at \(X+H\). This gives
\eqref{eq:windowcount} and the same formula with \(\mathcal A(I,J)\)
in place of \(\log 2\) for the rectangle count. For \(0<H\le X\),
the mean value theorem gives
\[
 (X+H)^{3/2}-X^{3/2}\asymp H\sqrt X,\qquad
 (X+H)\log(X+H)-X\log X=H\log X+O(H).
\]
Relative to the leading term, the correction for square heights is
\(O(\log(2X)/\sqrt X)\) and the remainder is \(O(\sqrt X/H)\).
Choosing \(X_0\) and \(T_0\) sufficiently large gives the claimed
bounds on the number of states. Both the leading term and the
correction for square heights in the rectangle count are
\(\mathcal A(I,J)/\log 2=\muh(I\times J)\) times the corresponding
terms in the total count. Subtracting this multiple of the total
count leaves an error of \(O(X)\), so division by the total gives
\eqref{eq:windowrectangles}.

For the rest of the proof assume \(X\ge X_0\) and
\(T_0\sqrt X\le H\le X\). The bound \eqref{eq:windowrectangles}
is the same for every cylinder. To sum over words, we need a bound
on the probability deficit that decreases with the denominator.

For a word \(w\) of length \(n\), put \(Q=q_n(w)\), \(g_w=\muG(J_w)\)
and \(P_w=\Prb_{X,H,\varepsilon}^{(n)}(w)\). Let \(N(Z)=\#\Sx_Z^\varepsilon\)
and let \(K_w(Z)\) count the states in \(\Sx_Z^\varepsilon\) with
prefix \(w\). Both counts exclude square heights. Writing
\(R_w(Z)=K_w(Z)-N(Z)g_w\), we have
\begin{equation}
 \bigl(\#\Sx_{X,H}^\varepsilon\bigr)(P_w-g_w)=R_w(X+H)-R_w(X).
 \label{eq:windowcentered}
\end{equation}
By \eqref{eq:minimaproduct}, \(\lambda_1\lambda_2\ge Q/\sqrt5\),
where \(\lambda_i=\lambda_i(\Lambda_w)\). Since \(\lambda_1\ge1\)
and \(X+H\le 2X\), \eqref{eq:firsterror} gives, at both endpoints,
\[
 |R_w(Z)|\ll 1+\sqrt X+X/Q\qquad (Z=X,X+H).
\]
If \(Q\le\sqrt X\), this is \(O(X/Q)\), so \eqref{eq:windowcentered}
gives \(\lvert P_w-g_w\rvert\ll\sqrt X/(HQ)\).
If \(Q>\sqrt X\), \eqref{eq:sharpcylmass} and \(H\le X\) give
\[
 (g_w-P_w)_+\le g_w\ll Q^{-2}\le\frac{\sqrt X}{HQ}.
\]
Thus the same bound for the deficit holds for every word.
By \eqref{eq:shortfallidentity} applied to the window law,
\(D_{X,H,\varepsilon}(n)=\sum_w(g_w-P_w)_+\).
Using the deficit bound on
\(\mathcal T_{n,\alpha}=\{w\in\N^n:q_n(w)\le e^{n\alpha/2}\}\)
and the Gauss masses on its complement gives
\[
 D_{X,H,\varepsilon}(n)
 \ll\frac{\sqrt X}{H}\sum_{w\in\mathcal T_{n,\alpha}}\frac1{q_n(w)}
       +\muG^{(n)}(\mathcal T_{n,\alpha}^c).
\]
Now \cref{lem:compression} gives \eqref{eq:windowTV}.

For \(H=X^\theta\) with \(1/2<\theta\le1\), take
\(n=\lfloor c\log X\rfloor\) and \(\alpha=(2\theta-1)/c>\hG\).
Then
\[
 \frac{\sqrt X}{H}e^{n\alpha/2}\le X^{1/2-\theta+c\alpha/2}=1,
 \qquad e^{-nI(\alpha)}\ll_{c,\theta}X^{-\beta_\theta(c)}.
\]
Applying \eqref{eq:windowTV} and projecting onto shorter prefixes
proves \eqref{eq:windowpower}.
\end{proof}

The correction for square heights in \eqref{eq:windowcount} has order
\(H\log X\). If \(H\log X/X\to\infty\), the remainder is \(o(H\log X)\).
For \(H=X^\theta\) with fixed \(1/2<\theta<1\), the correction is
\(o(X)\) and can be absorbed into the remainder. In this case
\(H=o(X)\) and \(X=o(H\sqrt X)\), so
\(\#\Sx_{X,H}^\varepsilon\sim 2\eta_\varepsilon(\log 2)H\sqrt X\).

\Needspace{8\baselineskip}
\subsection{Successive minima and the Gaussian profile}

In a window of width \(H\), the scale \(T=H/\sqrt X\) replaces
\(\sqrt X\) in the bound for the deficit of a word. Summing this
bound using the third successive minima extends the depth range
in \eqref{eq:windowpower}. For \(H=X^\theta\) with
\(1/2<\theta\le1\), the two depth thresholds in
\cref{thm:windowsharp}\textup{(i)--(ii)} coincide only at
\(\theta=1\), when both equal \(\ccut\).

\begin{theorem}[Depth bounds and the Gaussian profile in height windows]
\label[theorem]{thm:windowsharp}
In parts \textup{(i)} and \textup{(iii)} we sample states uniformly
in either ensemble. Part \textup{(ii)} allows any probability
measure on \(\Sx_{X,H}^{\mathrm{all}}\).
\begin{enumerate}[label=\textup{(\roman*)}]
\item If \(H=X^\theta\), \(1/2<\theta\le1\), and
\(0<c<3(\theta-1/2)/\hG\), there is \(\delta(c,\theta)>0\) such that
\begin{equation}
 \sup_{1\le n\le\lfloor c\log X\rfloor}D_{X,H,\varepsilon}(n)
       =O_{c,\theta}(X^{-\delta(c,\theta)}).
 \label{eq:windowsharppower}
\end{equation}
\item If \(H=X^\theta\), \(1/2<\theta\le1\), and
\(2\log\varphi<\alpha<\hG\), then for all sufficiently large \(X\)
and every \(n\ge1\), any probability measure \(\nu\) on
\(\Sx_{X,H}^{\mathrm{all}}\) satisfies
\begin{equation}
 \TV(\nu^{(n)},\muG^{(n)})\ge
 1-C_{\alpha,\theta}\left\{
 X^{\theta+1/2}e^{-\alpha n}+e^{-nI(\alpha)}\right\}.
 \label{eq:windowsupport}
\end{equation}
For each fixed \(c>(\theta+1/2)/\hG\), there is \(\delta>0\) such
that at \(n=\lfloor c\log X\rfloor\) this distance is
\(1-O_{c,\theta}(X^{-\delta})\), uniformly in \(\nu\).
\item For each fixed \(0<\rho_0\le1\), there is \(C_{\rho_0}\) such that,
for all sufficiently large \(X\),
\begin{equation}
 \sup_{\rho_0X\le H\le X}\ 
 \sup_{\substack{s\in\R\\n_X(s)\ge1}}
 \left|D_{X,H,\varepsilon}(n_X(s))-\Phi(\gamma s)\right|
 \le\frac{C_{\rho_0}}{\sqrt{\log X}},
 \label{eq:windowprofile}
\end{equation}
where \(n_X(s)=\lfloor\ccut\log X+s\sqrt{\log X}\rfloor\) and
\(\gamma=\hG/(\sigG\sqrt{\ccut})\).
For every fixed \(S>0\) and \(1\le p\le\infty\),
\[
 \bigl\|D_{X,H,\varepsilon}(n_X(\cdot))-\Phi(\gamma\,\cdot)\bigr\|_{L^p([-S,S])}
 \asymp_{S,p,\rho_0}(\log X)^{-1/2},
\]
uniformly for \(\rho_0X\le H\le X\).
In the same range of widths, at \(n=\lfloor c\log X\rfloor\),
\(D_{X,H,\varepsilon}(n)\) tends to zero for \(0<c<\ccut\) and to
one for \(c>\ccut\). For each such fixed \(c\), the error is
\(O_{c,\rho_0}(X^{-\delta})\) for some \(\delta>0\) depending only on \(c\).
\end{enumerate}
\end{theorem}
\begin{proof}
Put \(U=\sqrt X\) and \(T=H/U\). In all three cases \(T\to\infty\),
so \cref{thm:windows} gives \(\#\Sx_{X,H}^{\varepsilon}\asymp U^2T\)
for large \(X\). For \textup{(ii)} we need only this bound on the
number of states. For \textup{(i)} and \textup{(iii)} we estimate
individual word deficits using \eqref{eq:windowcentered}, with
\(Q=q_n(w)\), \(g_w=\muG(J_w)\) and \(P_w=\Prb_{X,H,\varepsilon}^{(n)}(w)\).
The lattice \(\Lambda_w\) is the same at both endpoints. Write
\(\lambda_i=\lambda_i(\Lambda_w)\). If \(\lambda_3\le T\), then
\(\lambda_2\le\lambda_3\le T\le U\), so
\(1\le U/\lambda_1\le U^2/(\lambda_1\lambda_2)\).
Since \(\sqrt{X+H}\le\sqrt2\,U\), \eqref{eq:firsterror} bounds each
term on the right of \eqref{eq:windowcentered} by
\(O(U^2/(\lambda_1\lambda_2))\).
Dividing by the number of states and using
\(Q^2\le\lambda_1\lambda_2\lambda_3\) and \eqref{eq:sharpcylmass} gives
\[
 |P_w-g_w|\ll\frac1{T\lambda_1\lambda_2}
          \ll g_w\frac{\lambda_3}T .
\]
For \(\lambda_3>T\) we bound the deficit by \(g_w\). Hence
\begin{equation}
 (g_w-P_w)_+\ll g_w\min\!\left(1,\frac{\lambda_3(\Lambda_w)}T\right).
 \label{eq:windowdeficit}
\end{equation}
Recall from \eqref{eq:minimasum} that \(S_n(V)\) is the sum of
\(g_w\lambda_3(\Lambda_w)\) over words of length \(n\) with
\(q_w\le V\). Summing as in \eqref{eq:minimacomparison} and using
\eqref{eq:sharpband} gives, for \(n\ge1\) and \(V>0\),
\begin{equation}
 D_{X,H,\varepsilon}(n)
 \le\muG\{q_n>V\}+\frac C T S_n(V)
 \le\muG\{q_n>V\}+C'\frac{V^{2/3}}T.
 \label{eq:windowband}
\end{equation}

For \textup{(i)}, choose \(\hG<\alpha<3(\theta-1/2)/c\).
Take \(n=\lfloor c\log X\rfloor\) and \(V=e^{n\alpha/2}\).
Since \(T=X^{\theta-1/2}\), \eqref{eq:upperLD} and
\eqref{eq:windowband} give
\[
 D_{X,H,\varepsilon}(n)
 \ll_{c,\theta} X^{-cI(\alpha)}+X^{c\alpha/3-\theta+1/2}.
\]
Both exponents are negative. Projecting onto shorter prefixes gives
\eqref{eq:windowsharppower}.

For \textup{(ii)}, let \(\mathcal W\) be the set of words of length
\(n\) realized by states in \(\Sx_{X,H}^{\mathrm{all}}\).
Each state determines one word at depth \(n\), so by
\eqref{eq:windowcount} we have \(\#\mathcal W\ll_\theta X^{\theta+1/2}\) independently of
\(n\) and of the weights assigned to the states.
Apply \eqref{eq:finitewordsupport} with \(u=\alpha n\)
and use \eqref{eq:lowerLD} to obtain \eqref{eq:windowsupport}.
For \(c>(\theta+1/2)/\hG\), choose
\(\max\{2\log\varphi,(\theta+1/2)/c\}<\alpha<\hG\).
Both errors then decay as powers of \(X\) at \(n=\lfloor c\log X\rfloor\).

For \textup{(iii)}, write \(H=\rho X\) with \(\rho\in[\rho_0,1]\).
Since \(T=\rho U\ge\rho_0 U\), the proof of \textup{(i)} with
\(\theta=1\) gives the bound for \(c<\ccut\) uniformly in \(\rho\).
For \(c>\ccut\), the window law is supported on
\(\Sx_{2X}^{\mathrm{all}}\). Apply \eqref{eq:obstruction} at height
\(2X\), keeping \(n=\lfloor c\log X\rfloor\) and choosing
\(\max\{2\log\varphi,3/(2c)\}<\alpha<\hG\).

For the Gaussian profile, put \(L=\log X\), \(A=3L/2\) and
\(Y_n=2\log q_n\). At \(V=X^{3/4}\), the error term in the
last bound in \eqref{eq:windowband} is \(C'/\rho\), since
\(V^{2/3}=U\). In the first inequality we can use
\eqref{eq:weightedminima}, which gives
\(S_n(X^{3/4})\ll U/\sqrt L\) uniformly in \(n\ge1\).
Since \(T\ge\rho_0 U\),
\[
 D_{X,H,\varepsilon}(n)
 \le\muG\{Y_n>A\}+\frac C T S_n(X^{3/4})
 \le\muG\{Y_n>A\}+O_{\rho_0}(L^{-1/2}).
\]
The matching lower bound follows from \eqref{eq:arbitrarylawlower}
with \(\kappa=2\), since \(X+H\le2X\).
Thus for either ensemble, uniformly in
\(\rho_0X\le H\le X\),
\begin{equation}\label{eq:windowtailcomparison}
 \sup_{n\ge1}\left|D_{X,H,\varepsilon}(n)
                 -\muG\{Y_n>A\}\right|
 \ll_{\rho_0}L^{-1/2}.
\end{equation}
Since \eqref{eq:windowtailcomparison} and \eqref{eq:profileunshifted}
use the same threshold \(A\), the triangle inequality gives
\(\lvert D_{X,H,\varepsilon}(n)-D_{X,\varepsilon}(n)\rvert\ll_{\rho_0}L^{-1/2}\)
uniformly in \(n\ge1\). Taking \(n=n_X(s)\ge1\) and applying
\eqref{eq:sharpprofile} proves \eqref{eq:windowprofile}.
As in \eqref{eq:profileLp}, the \(L^p([-S,S])\) norm of the error
is at most \(C_{\rho_0}(2S)^{1/p}/\sqrt L\) for large \(X\), with
\((2S)^{1/\infty}=1\). The argument in \cref{rem:profilefloor}
applies to any constant value on each interval where \(n_X(s)\)
is fixed. These intervals are independent of \(H\), so the lower
bounds hold uniformly in \(H\) for every fixed \(1\le p\le\infty\).
\end{proof}

A one-sided bound holds for every probability measure on the
states in any nonempty window. Since \(H\le X\), we have
\(\Sx_{X,H}^{\mathrm{all}}\subseteq\Sx_{2X}^{\mathrm{all}}\).
Thus \cref{cor:supportboundary} with \(\kappa=2\) gives
\begin{equation}
 \TV(\nu^{(n_X(s))},\muG^{(n_X(s))})
 \ge\Phi(\gamma s)-\frac C{\sqrt{\log X}}
 \qquad(n_X(s)\ge1)
 \label{eq:windowarbitrarylower}
\end{equation}
for all sufficiently large \(X\), uniformly in \(s\), \(0<H\le X\) and
probability measures \(\nu\) on \(\Sx_{X,H}^{\mathrm{all}}\) whenever
this set is nonempty.

\Needspace{8\baselineskip}
\subsection{Sampling at a single height}

For \(H\ll\sqrt X\), the \(O(X)\) error in \eqref{eq:windowcount}
may obscure the main term. We therefore estimate the word law at
each nonsquare height. For a positive nonsquare integer \(d\), let
\(g_\varepsilon(d)\) count the states of height \(d\) in ensemble
\(\varepsilon\). Both ensembles contain the primitive state
\((m,1,d-m^2)\) with \(m=\lfloor\sqrt d\rfloor\), since
\(1\le d-m^2\le 2m\).

\begin{lemma}[Word laws at a fixed nonsquare height]\label[lemma]{lem:singleheight}
For nonsquare \(d\), let \(\nu_{d,\varepsilon}^{(n)}\) be the law of
the first \(n\) digits under the uniform measure on states of height
\(d\) in ensemble \(\varepsilon\). There exist \(c_0,\xi>0\) such that
for all sufficiently large nonsquare \(d\) and either ensemble,
\[
 \sup_{1\le n\le\lfloor c_0\log d\rfloor}
 \TV(\nu_{d,\varepsilon}^{(n)},\muG^{(n)})\ll d^{-\xi}.
\]
The implied constant and the threshold for \(d\) are ineffective.
\end{lemma}
\begin{proof}
\textit{From forms to arclength.}
By \cref{prop:primitiveunique}, primitive states at height \(d\)
correspond to primitive integral forms with positive leading
coefficient and reduced larger root. For \(e=\gcdop(q,2m,k)\in\{1,2\}\)
the primitive form has coefficients \((q,-2m,-k)/e\) and discriminant
\(\Delta=4d/e^2\) by \eqref{eq:discriminant}. The possible
discriminants are \(4d\) and, if \(d\equiv1\pmod4\), also \(d\).
For each such \(\Delta\), let \(\mathcal Q_\Delta\) consist of all
primitive integral forms of discriminant \(\Delta\) divided by
\(\sqrt\Delta\). In either case the normalized coefficients of the
form associated with a state are
\((q,-2m,-k)/(e\sqrt\Delta)=(q,-2m,-k)/(2\sqrt d)\).

Put \(G=\mathrm{PSL}_2(\R)\), \(\Gamma=\mathrm{PSL}_2(\Z)\) and
\(A_0=\{a_t=\diag(e^{t/2},e^{-t/2}):t\in\R\}\), with measure \(\dd t\).
For a row vector \(v\), write \(F_g(v)=(vg)_1(vg)_2\).
The stabilizer of \(F_{\mathrm{id}}(v)=v_1v_2\) is \(A_0\), since
an antidiagonal matrix of determinant one negates this form.
Thus \(gA_0\mapsto F_g\) parametrizes real binary quadratic forms of
discriminant \(1\), with \(Q\) and \(-Q\) distinguished. On a
neighborhood of \([0,1]^2\) we use the section
\[
 \sigma(x,y)=\frac1{\sqrt{1+xy}}
  \begin{pmatrix}x&1\\-1&y\end{pmatrix},\qquad
 F_{\sigma(x,y)}(r,s)=\frac{(xr-s)(r+ys)}{1+xy}.
\]
The roots of \(F_{\sigma(x,y)}(Z,1)\) are \(1/x\) and \(-y\)
for \(x>0\). Thus a form in \(\mathcal Q_\Delta\) has positive
leading coefficient and reduced larger root exactly when its
coordinates lie in \(B_0=(0,1)^2\).
By \eqref{eq:inversecoordinates} the coefficients are
\((a,b,c)=(x,xy-1,-y)/(1+xy)=(q,-2m,-k)/(2u)\).
The inverse \(x=2a/(1-b)\), \(y=-2c/(1-b)\) is regular even at \(x=0\).

Let \(f\) be smooth and compactly supported in this chart.
Choose a nonnegative \(\chi\in C_c^\infty(\R)\) of integral one
and define a lift to \(G\) by
\(\widetilde f(\sigma(x,y)a_t)=f(F_{\sigma(x,y)})\chi(t)\).
Extend \(f\) and \(\widetilde f\) by zero off their respective
charts and put
\(P\widetilde f(\Gamma g)=\sum_{\gamma\in\Gamma}\widetilde f(\gamma g)\).
Let \(\ell_\Delta\) be the sum of the lengths of the closed
\(A_0\)-orbits indexed by \(\Gamma\backslash\mathcal Q_\Delta\)
and let \(\mu_\Delta\) be arclength on this full packet divided by
\(\ell_\Delta\). The measure correspondence in
\cite[\S2.4.2, (2.8)]{EinsiedlerLindenstraussMichelVenkatesh2012} gives
\[
 \mu_\Delta(P\widetilde f)
  =\ell_\Delta^{-1}\sum_{Q\in\mathcal Q_\Delta} f(Q).
\]
Indeed, for the orbit through \(\Gamma g_i\) put
\(\Gamma_i=\Gamma\cap g_i A_0g_i^{-1}\).
The cosets in \(\Gamma/\Gamma_i\) index the distinct forms
\(F_{\gamma g_i}\) in the class of \(F_{g_i}\).
For each coset, summing over the stabilizer translates of one
period unfolds the orbit integral to
\(\int_{A_0}\widetilde f(\gamma g_i a)\dd a=f(F_{\gamma g_i})\),
since \(\int\chi=1\). Thus each form is counted once.

Choosing representatives of positive determinant identifies
\(\mathrm{PGL}_2(\Z)\backslash\mathrm{PGL}_2(\R)\) with \(\Gamma\backslash G\).
Right translation by \(j=\diag(1,-1)\in\mathrm{PGL}_2(\R)\)
induces the involution \(\iota(\Gamma g)=\Gamma jgj^{-1}\).
Since \(F_{jgj^{-1}}(r,s)=-F_g(r,-s)\), we have
\(F_{jgj^{-1}}\in\mathcal Q_\Delta\) whenever \(F_g\in\mathcal Q_\Delta\).
Thus \(\iota\) permutes the \(A_0\)-orbits in this packet.
By \cite[(2.7)]{EinsiedlerLindenstraussMichelVenkatesh2012}, the
stabilizers in the full diagonal group \(A_0\sqcup jA_0\) come from
the units of the order of discriminant \(\Delta\). Thus all full
orbits for this \(\Delta\) have equal total length. The stabilizer
meets \(jA_0\) exactly when the order has a unit of norm \(-1\).
In that case the full orbit is a single \(A_0\)-orbit. Otherwise it
consists of two \(A_0\)-orbits of equal length exchanged by \(\iota\).
For a test function \(F\) on \(\Gamma\backslash G\), the mean of
\((F+F\circ\iota)/2\) on any component therefore equals the mean
of \(F\) on the full orbit. This symmetrization also preserves
the Haar integral.

Normalize Haar measure on \(G\) so that \(\Gamma\backslash G\)
has mass one. With \(\dd t\) on \(A_0\), the integral of
\(P\widetilde f\) on \(\Gamma\backslash G\) is the quotient integral
of \(f\) on \(G/A_0\).
The action preserves Lebesgue measure on coefficient space and the
discriminant \(4u^2\) of \((q,-2m,-k)\). Disintegrating
\eqref{eq:jacobian} at \(u=1/2\), where the discriminant is one,
gives the invariant density \(c_1(1+xy)^{-2}\dd x\dd y\).
The constant \(c_1>0\) depends only on the Haar normalizations
and is independent of \(\Delta\).

\smallskip\noindent\textit{Rectangle discrepancy.}
For a rectangle \(B\subseteq B_0\), let \(N_\Delta(B)\) count the
forms in \(\mathcal Q_\Delta\) with coordinates in \(B\).
For small \(\tau>0\), move each side of \(B\) outwards and
inwards by \(\tau\) to obtain outer and inner rectangles in the
chart. Convolving their indicators with a fixed smooth probability
kernel rescaled to the ball of radius \(\tau\) gives upper and lower
bounds for \(\1_B\). Use zero for the lower bound if the inner
rectangle is empty. The boundary strip has area \(O(\tau)\)
uniformly in \(B\), so the integrals differ by \(O(\tau)\).
The convolutions are supported within \(2\tau\) of \([0,1]^2\) in the
supremum norm. Their derivatives of order \(j\) are \(O_j(\tau^{-j})\)
by the \(L^1\) bounds on the corresponding derivatives of the rescaled kernel.
The lifts have support in a fixed compact set whose
\(\Gamma\)-translates have bounded overlap. The periodizations
\(F=P\widetilde f\) and their symmetrizations therefore have
Sobolev norms \(O(\tau^{-s})\) for some fixed \(s>0\).
Applying the quantitative form of Duke's theorem
\cite[\S2.2, Theorem~2.3]{AkaEinsiedler2016} to the symmetrized
periodizations gives, for some \(\beta>0\),
\[
 \frac{N_\Delta(B)}{\ell_\Delta}
 =c_1\int_B\frac{\dd x\dd y}{(1+xy)^2}
  +O(\tau+\Delta^{-\beta}\tau^{-s}).
\]
With \(\tau=\Delta^{-\beta/(s+1)}\) we have
\(N_\Delta(B_0)/\ell_\Delta\to c_1\log 2>0\). Taking the ratio of
the estimates for \(B\) and \(B_0\) gives, uniformly in \(B\),
\[
 \frac{N_\Delta(B)}{N_\Delta(B_0)}
 =\muh(B)+O\bigl(\Delta^{-\beta/(s+1)}\bigr).
\]
Since \(g_{\mathrm{prim}}(d)=\sum_\Delta N_\Delta(B_0)\), the
weight of each ratio in the primitive ensemble is
\(N_\Delta(B_0)/g_{\mathrm{prim}}(d)\). As \(\Delta\in\{d,4d\}\), the
rectangle discrepancy for primitive states is \(O(d^{-\kappa})\)
for any fixed \(0<\kappa<\min\{1/2,\beta/(s+1)\}\).

The packet mass formula, including the conductor factor for nonmaximal
orders \cite[(2.9) and the subsequent discussion]{EinsiedlerLindenstraussMichelVenkatesh2012},
gives \(\ell_\Delta=\Delta^{1/2+o(1)}\). The estimate for \(B_0\)
then yields \(g_{\mathrm{prim}}(d)=d^{1/2+o(1)}\).

\smallskip\noindent\textit{From primitive states to all states.}
For \(r^2\mid d\), put \(d_r=d/r^2\). Scaling by \(r\) maps primitive
states of height \(d_r\) bijectively onto states of height \(d\)
with gcd \(r\) and preserves both coordinates. Thus
\(g_{\mathrm{all}}(d)=\sum_{r^2\mid d}g_{\mathrm{prim}}(d_r)\).
The error in the rectangle count for each gcd class is
\(O(g_{\mathrm{prim}}(d_r)d_r^{-\kappa})\), with a larger constant
for bounded \(d_r\). Since \(d_r\le d\), \(\kappa<1/2\) and \(d\)
has \(d^{o(1)}\) divisors, the sum of these errors is at most
\(d^{1/2-\kappa+o(1)}\).
Dividing by the total count, at least \(g_{\mathrm{prim}}(d)\), gives
a discrepancy of \(O(d^{-\kappa/2})\) for both ensembles. The lower
bound for \(g_{\mathrm{prim}}(d)\) uses Siegel's theorem, so the
implied constant and the threshold for \(d\) are ineffective.

\smallskip\noindent\textit{From rectangles to words.}
Choose \(c_0,t>0\) with \(c_0\hG<2t<\kappa/2\) and let
\(n=\lfloor c_0\log d\rfloor\). There are \(O(d^{2t})\) words with
\(q_n\le d^t\), since each reduced fraction has at most two finite
expansions. Since \(x\) is irrational, a state has prefix \(w\)
exactly when \((x,y)\in J_w\times(0,1)\). This rectangle has
\(\muh\)-mass \(g_w\). Summing the discrepancy bounds gives a
total probability deficit of \(O(d^{2t-\kappa/2})\) for these words.
The omitted words contribute at most \(\muG\{q_n>d^t\}\).
Since \(2t\log d\ge n(2t/c_0)\), \eqref{eq:upperLD} with
\(\alpha=2t/c_0>\hG\) bounds this mass by \(O(d^{-\delta})\)
with \(\delta=c_0I(\alpha)>0\). Projecting onto shorter prefixes proves the
lemma with \(\xi=\min\{\kappa/2-2t,\delta\}>0\).
\end{proof}

\Needspace{6\baselineskip}
\smallskip\noindent\textit{Consequences for nonempty windows.}
Conditioning on the height of a uniformly chosen state gives
\[
 \Prb_{X,H,\varepsilon}^{(n)}
  =\sum_{\substack{X<d\le X+H\\ d\ \mathrm{nonsquare}}}
   \frac{g_\varepsilon(d)}{\#\Sx_{X,H}^\varepsilon}
   \,\nu_{d,\varepsilon}^{(n)}.
\]
For every \(d\) in the sum we have
\(\lfloor c_0\log X\rfloor\le\lfloor c_0\log d\rfloor\) and
\(d^{-\xi}\le X^{-\xi}\). Thus \cref{lem:singleheight} and convexity
of total variation give
\[
 \sup_{1\le n\le\lfloor c_0\log X\rfloor}
 D_{X,H,\varepsilon}(n)\ll X^{-\xi}
\]
uniformly over \(0<H\le X\) for which \(\Sx_{X,H}^{\varepsilon}\ne\varnothing\),
for both ensembles and all sufficiently large \(X\).

Fix \(1/2<\theta<1\), put \(H=X^\theta\) and choose either ensemble.
Suppose there is a sharp cutoff coefficient \(c(\theta)>0\), in the
sense that \(D_{X,H,\varepsilon}(\lfloor c\log X\rfloor)\) tends to
zero for each fixed \(0<c<c(\theta)\) and to one for each fixed
\(c>c(\theta)\). The preceding bound and
\cref{thm:windowsharp}\textup{(i)--(ii)} then give
\[
 \max\{c_0,3(\theta-1/2)/\hG\}\le c(\theta)\le(\theta+1/2)/\hG.
\]
The bound \(c_0\) improves the lower endpoint for \(\theta\) close to \(1/2\).

\Needspace{4\baselineskip}
For uniform sampling in any nonempty window, the bound
\(D_{X,H,\varepsilon}(n)\ll X^{-\xi}\) gives the Poisson and
extreme-value limits of \cref{thm:poisson,thm:marked} whenever
\(n\to\infty\) and \(n\le\lfloor c_0\log X\rfloor\).

\Needspace{8\baselineskip}
\subsection{Other quadratic and rational samples}
\label{sec:comparisonwordlaws}
For probability laws $P$ and $P_0$ on a countable set $W$, the
first equality in \eqref{eq:shortfallidentity} takes the form
\[
 \TV(P,P_0)=\sum_{w\in W}\bigl(P_0(w)-P(w)\bigr)_+.
\]
We take $P_0$ to be the Gauss word law for the two quadratic samples
and the Lebesgue word law for the two rational samples.

\smallskip\noindent\phantomsection\label{par:quadraticwordlaws}%
\emph{Quadratic irrationals.}
Let $n=\lfloor c\log Y\rfloor$. In each case below, the indicated
range of fixed $c$ suffices for the total variation distance between
the $n$-digit law and $\muG^{(n)}$ to tend to zero as $Y\to\infty$.
\begin{enumerate}[label=\textup{(\roman*)},leftmargin=*,nosep]
\item Choose uniformly among the distinct reduced quadratic irrationals
$z>1$ for which $\omega=1/z$ satisfies $\epsilon(\omega)\le N$.
Here $\epsilon(\omega)$ is the least totally positive unit greater
than one in the order of discriminant $\Delta_\omega$ defined in
\cref{sec:priorwork}. Read the digits of $\omega$. Take $Y=N$ and
$0<c<1/(2\hG)$.
\item Fix a quadratic irrational $\alpha$ and a finite set of primes
$S$. Let $r=a/b\ne0$ be in lowest terms with all prime divisors of
$ab$ in $S$. Start at a uniformly chosen position in the period of
$r\alpha$ and read the digits cyclically. Here $Y=H=|ab|$ and
$0<c<\delta_0/(6\hG)$, where $\delta_0$ is the spectral gap exponent
of Aka and Shapira \cite{AkaShapira2018}. The limit holds along every
sequence of such $r=a/b$ with $|ab|\to\infty$, for fixed $\alpha$ and $S$.
\end{enumerate}

\smallskip\noindent\emph{Proof for the quadratic samples.}
For $2t>c\hG$ retain the words with $q_n\le Y^t$. There are
$O(Y^{2t})$ such words, since each reduced fraction has at most two
finite expansions. The sum of the deficits over the omitted words is
at most $\muG(q_n>Y^t)$. Since $n(2t/c)\le2t\log Y$ and
$2t/c>\hG$, \eqref{eq:upperLD} bounds this tail by
$O_{c,t}(Y^{-cI(2t/c)})$.

In case \textup{(i)} choose $c\hG<2t<1/2$. Ustinov counts points
with coordinates $(\omega,-1/\omega^*)=(1/z,-z')$, where $\omega^*$
is the conjugate of $\omega$. In \cite[\S5, Theorem~3]{Ustinov2013},
set $y=1$ and divide by the count at $x=y=1$. The distribution
function of $\omega$ is then $\log(1+x)/\log2+O(N^{-1/2}\log^4 N)$
uniformly in $x$. Taking differences at the endpoints of each
retained $J_w$ and summing gives a total error of
$O(N^{2t-1/2}\log^4 N)=o(1)$.

In case \textup{(ii)} let $\nu$ be uniform on the periodic part of the Gauss orbit of
$\{r\alpha\}$. Choose $c\hG<2t<s<\delta_0/6$. Let $E$ be the union of the open
intervals $J_w$ for retained words with $g_w>\nu(J_w)$. To estimate
the sum of their deficits, we approximate $\1_E$ from below by
\[
 f(x)=\min\{1,H^s\operatorname{dist}(x,[0,1]\setminus E)\}.
\]
Then $f\le\1_E$ and $\Lip(f)\le H^s$. The two functions differ only
within $H^{-s}$ of the $O(H^{2t})$ endpoints. Since the Gauss density
is bounded, these neighborhoods have total Gauss mass $O(H^{2t-s})$.
Applying \cite[Theorem~2.8(1), (2.2)]{AkaShapira2018} once to $f$ gives
\[
 \muG(E)-\nu(E)
 \le \muG(\1_E-f)+|\muG(f)-\nu(f)|
 \ll_{\alpha,S,\epsilon} H^{2t-s}+H^{s-\delta_0/6+\epsilon}=o(1)
\]
for $0<\epsilon<\delta_0/6-s$. The left side is the sum of the positive
deficits over the retained words.

\smallskip\noindent\emph{Rational prefixes.}
For a fixed denominator $N$ and a numerator chosen uniformly from
$1\le a<N$ with $\gcdop(a,N)=1$,
Aistleitner--Borda--Hauke \cite{AistleitnerBordaHauke2024} studied
digit sums, maxima, and counts of digits in a given range.
David--Kim--Mor--Shapira \cite[Theorem~1.2(1)]{DavidKimMorShapira2025}
bounded deviations of the empirical frequency of a fixed pattern in
the whole expansion. For reduced fractions sampled uniformly in
$(0,1)$ with denominator at most $M$, joint Gaussian limits for
counts of fixed digits over the entire expansion as $M\to\infty$ follow from
Bettin--Drappeau \cite[arXiv v2, Theorem~3.1 and Corollary~3.2]{BettinDrappeau2022}.
Berth\'e--Cantrell--Lee--Pollicott
\cite[Example~1.4 and (4)]{BertheCantrellLeePollicott2025} study these
counts in a general framework for finite orbits.

Here we compare initial blocks of growing length in both samples.
For each rational in $(0,1)$ we use the finite expansion ending in a
digit at least two. Assign a single extra outcome to all expansions
shorter than $n$. The reference law under Lebesgue measure $\lambda$
on $(0,1)$ assigns mass $|J_w|$ to each word $w$ of length $n$ and
zero to the extra outcome, which therefore contributes no deficit.

For $M\ge2$, let $\mathcal F_M$ consist of the reduced fractions
in $(0,1)$ with denominator at most $M$. Write $D_M^{\rm F}(n)$ for
the total variation distance from the reference law when sampling
uniformly from $\mathcal F_M$. For an integer $N\ge2$, let
$D_N^{\rm fix}(n)$ be the corresponding distance for $a/N$, with $a$
uniform among the reduced residues $1\le a<N$.

\begin{proposition}[Gaussian profiles for rational prefixes]
\label[proposition]{prop:rationalprofiles}
Fix $z\in\R$. Along sequences of positive integer depths $n$, we have
\[
 \begin{aligned}
 D_M^{\rm F}(n)&\to\Phi(z)
 &&\text{if }\ \frac{n\hG-2\log M}{\sigG\sqrt n}\to z
   \quad(M\to\infty),\\
 D_N^{\rm fix}(n)&\to\Phi(z)
 &&\text{if }\ \frac{n\hG-\log N}{\sigG\sqrt n}\to z
   \quad(N\to\infty).
 \end{aligned}
\]
For each fixed $0<c<2/\hG$ we also have
$D_M^{\rm F}(\lfloor c\log M\rfloor)=O_c(M^{-\eta_c})$ for some
$\eta_c>0$.
\end{proposition}

\begin{proof}
Every rational in $J_w$ has the form $h_w(t)$ with rational $0<t<1$,
so both its finite expansions begin with $w$.
Under our convention the only endpoint that can realize $w$ is
$h_w(0)$, and it does so exactly when $a_n\ge2$. The expansion of
$h_w(1)$ ends with $a_n+1$ in place of $a_n$. Thus counting interior
points gives a lower bound for the prefix probability in both samples.

\smallskip\noindent\emph{Denominators at most \(M\).}
We use the counting argument of Vandehey
\cite[arXiv v1, p.~2 and proof of Proposition~2.1]{Vandehey2016},
who takes the longer expansion ending in one. This convention gives
the same count in the open interval $J_w$.

For $|w|=n$ put
$q=q_n(w)$, $q'=q_{n-1}(w)$, $y=M/q$ and $\rho=q'/q$. By
\eqref{eq:inversebranch} the points of $\mathcal F_M$ in $J_w$ are
exactly $h_w(v/u)$ with $1\le v<u$, $\gcdop(u,v)=1$ and
$u+\rho v\le y$. The determinant identity gives the reduced
denominator $uq+vq'$.

For $y\ge1$ the count without coprimality is
$\sum_{1\le v\le y/(1+\rho)}(\lfloor y-\rho v\rfloor-v)$.
Dropping the floors costs at most $y$. Since $y-(1+\rho)v$ decreases,
its sum differs from its integral over $[0,y/(1+\rho)]$ by at most
$y$. This gives $y^2/(2(1+\rho))+O(y)$ uniformly in $0\le\rho\le1$.
M\"obius inversion gives the number of coprime pairs $(u,v)$ as
\[
 \frac{3}{\pi^2}\frac{y^2}{1+\rho}+O\bigl(y\log(2y)\bigr).
\]
Extending the sum of $\mu(r)/r^2$ over $r\le y$ to infinity gives
$1/\zeta(2)$ and costs $O(y)$ in the count, since
$y^2\sum_{r>y}r^{-2}=O(y)$. For $\rho=0$ and $y=M$, the same
calculation gives $\#\mathcal F_M=3M^2/\pi^2+O(M\log(2M))$.

For $2\le K\le M$ and $q\le M/K$, we have $y\ge K$. Since
$|J_w|=1/(q^2(1+\rho))$ by \eqref{eq:cylinderlength}, division by
$\#\mathcal F_M$ gives
\[
 \frac{\#(\mathcal F_M\cap J_w)}{\#\mathcal F_M}
 =|J_w|\left(1+O\!\left(\frac{\log(2K)}K
                    +\frac{\log(2M)}M\right)\right).
\]
Since the lengths of these intervals sum to at most one, the total
deficit for $q\le M/K$ is $O(\log(2K)/K+\log(2M)/M)$.
For $q>M/K$ the deficit is at most $|J_w|$, and for $q>M$ it equals
$|J_w|$, since no such prefix occurs. Thus for all $n\ge1$,
\[
 \lambda(q_n>M)\le D_M^{\rm F}(n)\le\lambda(q_n>M/K)
              +O\!\left(\frac{\log(2K)}K+\frac{\log(2M)}M\right).
\]
For fixed $0<c<2/\hG$ take $n=\lfloor c\log M\rfloor$ and choose
$c\hG/2<t<1$. Set $K=M^{1-t}$, so $M/K=M^t$. Since
$\dd\lambda/\dd\muG\le2\log2$, \eqref{eq:upperLD} gives
\[
 D_M^{\rm F}(n)\ll_{c,t}M^{-cI(2t/c)}+M^{t-1}\log M.
\]
This proves the power saving for any $0<\eta_c<\min\{cI(2t/c),1-t\}$.

In the central window take $K=(\log M)^2$. If
$(n\hG-2\log M)/(\sigG\sqrt n)\to z\in\R$, then $n\sim2\log M/\hG$
and $2\log K=o(\sqrt n)$. By \cref{cor:denominatorCLT} with
$H(x)=(1+x)\log2$, the limit \eqref{eq:denominatorCLT} holds under
$\lambda$, since $H\dd\muG=\dd\lambda$. After centering by $n\hG$
and dividing by $\sigG\sqrt n$, both $2\log M$ and $2\log(M/K)$
become $-z+o(1)$. Both upper tails therefore tend to
$1-\Phi(-z)=\Phi(z)$, giving $D_M^{\rm F}(n)\to\Phi(z)$.

\smallskip\noindent\emph{Fixed denominator \(N\).}
Put $m=\varphi_{\rm E}(N)$, $\ell=\log N$,
$A=\log m$ and $B=\ell^{1/4}$. For $|w|=n$ set
$\iota_n(w)=-\log|J_w|$. Writing $\iota_n(x)=\iota_n(w)$ on $J_w$
defines $\iota_n(x)$ for $\lambda$-almost every $x$.
For large $N$, the interval estimate of Aistleitner--Borda--Hauke
\cite[\S2, Lemma~8]{AistleitnerBordaHauke2024} with $T=\ell^2$
and $u=\log\ell$ gives, uniformly for open intervals $J\subset(0,1)$,
\[
 \#\{1\le a<N:\gcdop(a,N)=1,\ a/N\in J\}
 =m|J|\bigl(1+O(u^{-u/2}+\ell^{-1})\bigr)+O(T^u).
\]
Let $P_N(w)$ be the probability that $a/N$ begins with $w$.
If $\iota_n(w)\le A-B$, then $m|J_w|\ge e^B$ and
$T^u=\exp(2(\log\ell)^2)=o(e^B)$. Counting interior points therefore
gives $P_N(w)\ge(1-o(1))|J_w|$, so
$(|J_w|-P_N(w))_+\le o(1)|J_w|$ uniformly in these words and in $n$.
Their intervals have total length at most one, so the sum of their
deficits is $o(1)$.
At most $m$ words occur, including those realized at endpoints.
Each word with $\iota_n(w)>A+B$ has Lebesgue mass below $e^{-B}/m$.
Using the absent words in this tail for the lower bound and summing
deficits for the upper bound gives, uniformly in $n\ge1$,
\[
 \lambda(\iota_n>A+B)-e^{-B}\le D_N^{\rm fix}(n)
                    \le\lambda(\iota_n>A-B)+o(1).
\]

For the distinct prime factors $p_1<\cdots<p_k$ of $N$, we have
$p_j\ge j+1$, so $N/m\le\prod_{j=1}^k(j+1)/j=k+1\le1+\ell/\log2$.
Thus $A=\ell+O(\log\ell)$. If $(n\hG-\ell)/(\sigG\sqrt n)\to z\in\R$
as $N\to\infty$, then $n\sim\ell/\hG$ and $|A-\ell|+B=o(\sqrt n)$.
By \eqref{eq:cylinderlength}, $\iota_n=2\log q_n+O(1)$.
Both thresholds $A\pm B$ again have standardized value $-z+o(1)$,
so \eqref{eq:denominatorCLT} under $\lambda$ gives
$D_N^{\rm fix}(n)\to\Phi(z)$.
\end{proof}

\Needspace{7\baselineskip}

\section{Applications to digit statistics}\label{sec:digitstats}

For states sampled uniformly up to height \(X\), we estimate the
probability that \(A_1\ge K\) and \(A_{r+1}\ge M\) at each fixed lag
\(r\ge1\), uniformly in \(K\) and \(M\). We use rectangle counts directly.

We then study the sizes and positions of large digits in a word of
length \(n\). Above a fixed positive size threshold we approximate
the digit process in total variation by a Poisson process on the
same grid of positions and sizes. Passing from Gauss measure to
either arithmetic ensemble adds at most the total variation distance
between the word laws, both for sampling up to height \(X\) and for
sampling in a nonempty height window. The Poisson process with
diffuse intensity appears in \cref{sec:digitmarks} as a limit in
distribution for the vague topology.

\subsection{Joint tail probabilities at a fixed lag}\label{sec:correlations}

After one reduction step, the past coordinate \(y_1\) records
\(A_1\), and the expansion of the future coordinate \(x_1\) starts
with \(A_2\). Thus the two thresholds for adjacent digits define a
single rectangle. For \(r\ge2\), we obtain one rectangle for each
choice of the \(r-1\) intervening digits. Summing over these words
saves two powers of \(\log X\) compared with applying
\eqref{eq:fixedword} to all \(r+1\) digits.

For \(r\ge1\), put
\begin{equation}
 C_r(K,M)=\muG\{a_1\ge K,\ a_{r+1}\ge M\},\qquad K,M\in\N.
 \label{eq:Cr}
\end{equation}

\begin{theorem}[Joint tails of two continued-fraction digits]\label[theorem]{thm:correlations}
For either ensemble and each fixed integer \(r\ge1\), the following
estimates hold uniformly for \(K,M\in\N\).
\begin{align}
 \Prb_{X,\varepsilon}(A_1\ge K,A_2\ge M)
 &=C_1(K,M)+O(X^{-1/2}),\label{eq:adjintro}\\
 \Prb_{X,\varepsilon}(A_1\ge K,A_{r+1}\ge M)
 &=C_r(K,M)+O_r\!\left(\frac{(\log(2X))^{r-1}}{\sqrt X}\right)
 \quad(r\ge2).\label{eq:lagintro}
\end{align}
For \(r=1,2\) the Gauss probabilities are
\begin{align}
 C_1(K,M)&=\frac{\log(1+1/(KM))}{\log2},\label{eq:C1}\\
 C_2(K,M)&=\frac1{\log2}\log\frac{\Gamma(1+K^{-1}+M^{-1})}
                                    {\Gamma(1+K^{-1})\Gamma(1+M^{-1})}.
 \label{eq:C2}
\end{align}
\end{theorem}
\begin{proof}
Write \((x_0,y_0)\) for the initial coordinates and \((x_1,y_1)\)
for the coordinates after one reduction step. We have
\(1/y_1=A_1+y_0\) with \(0<y_0<1\), and \(A_2=\lfloor 1/x_1\rfloor\)
with \(x_1\) irrational. Thus
\[
 A_1\ge K\ \Longleftrightarrow\ y_1<1/K,
 \qquad A_2\ge M\ \Longleftrightarrow\ x_1<1/M.
\]
By \cref{prop:reduction}, \(R\) preserves the uniform law on either
ensemble, and the Gauss natural extension preserves \(\muh\).
Thus \cref{prop:rectangles} applied to
\((0,1/M)\times(0,1/K)\) gives \eqref{eq:adjintro}.
Integrating \eqref{eq:naturalmeasure} over this rectangle gives
\eqref{eq:C1}.

For \(r\ge2\), put \(m=r-1\), \(Q=\sqrt X\) and
\(\mathcal B_m(Q)=\{\mathbf b\in\N^m:q_m(\mathbf b)\le Q\}\).
By stationarity and \eqref{eq:fixedword},
\[
 \Prb_{X,\varepsilon}\{(A_2,\ldots,A_r)\notin\mathcal B_m(Q)\}
 \le \muG\{q_m>Q\}+D_{X,\varepsilon}(m)
 \ll_m \frac{(\log(2X))^m}{\sqrt X},
\]
where we used \cref{lem:fixedcontinuants} for the Gauss probability.
Fix \(\mathbf b\in\mathcal B_m(Q)\). On the cylinder
\((A_2,\ldots,A_r)=\mathbf b\), \eqref{eq:inversebranch} gives
\(x_1=h_{\mathbf b}(T^m x_1)\). Since \(T^m x_1=T^r x_0\) is irrational,
\(A_{r+1}\ge M\) is equivalent to \(T^m x_1<1/M\).
Thus the intervening word and the two thresholds together specify
the rectangle
\[
 x_1\in h_{\mathbf b}((0,1/M)),\qquad y_1\in(0,1/K).
\]
By invariance of the natural extension, the \(\muh\)-measure of this
rectangle is \(\muG\{a_1\ge K,\ (a_2,\ldots,a_r)=\mathbf b,\ a_{r+1}\ge M\}\).

Since \(h_{\mathbf b}((0,1/M))\subseteq J_{\mathbf b}\), we can apply
\cref{prop:slicing} to each rectangle and sum over the disjoint union.
As in the proof of \cref{lem:weightedTV}, we remove states of square
height and replace the leading term in \eqref{eq:total} by the actual
count once for the whole union. Each step costs \(O(X^{-1/2}\log(2X))\)
after normalization. For some constant \(C'_m\) depending only on
\(m\), the total error for the retained words is at most
\[
 C'_m\left\{X^{-1/2}\sum_{\mathbf b\in\mathcal B_m(Q)}q_m(\mathbf b)^{-1}
       +X^{-1}\log(2X)\,\#\mathcal B_m(Q)
       +X^{-1/2}\log(2X)\right\}.
\]
By \cref{lem:fixedcontinuants} this is
\(O_m(X^{-1/2}(\log(2X))^m)\). The bounds for the omitted words
now give \eqref{eq:lagintro}.

To evaluate \(C_2\), put \(u=1/M\) and \(v=1/K\). In the natural
extension, the rectangle for intervening digit \(a\) is given by
\(0<y_1<v\) and \(x_1\in h_a((0,u))=(1/(a+u),1/a)\).
Integrating first in \(y_1\) gives
\begin{align*}
 (\log2)C_2(K,M)
  &=\sum_{a\ge1}\int_{1/(a+u)}^{1/a}\frac{v\dd x}{1+vx}\\
  &=\sum_{a\ge1}\log\frac{(a+u)(a+v)}{a(a+u+v)}.
\end{align*}
The summands are nonnegative and \(O(uv/a^2)\), so the series converges.
Exponentiating the \(N\)th partial sum gives
\[
 \frac{\Gamma(N+1+u)\Gamma(N+1+v)\Gamma(1+u+v)}
 {\Gamma(1+u)\Gamma(1+v)\Gamma(N+1)\Gamma(N+1+u+v)}.
\]
By Stirling's formula, the ratios
\(\Gamma(N+1+u)/\Gamma(N+1)\) and
\(\Gamma(N+1+v)/\Gamma(N+1+u+v)\) are asymptotic to \(N^u\)
and \(N^{-u}\). Their product tends to one, proving \eqref{eq:C2}.
\end{proof}

For any lag \(r\), we can express \(C_r\) using the Gauss transfer
operator. Put \(f_K=\1_{(0,1/K)}\). Since \(a_{r+1}=a_1\circ T^r\),
the duality identity following \eqref{eq:PF} gives
\begin{equation}
 C_r(K,M)=\int f_K(f_M\circ T^r)\dd\muG
         =\int_0^{1/M}(\PP^r f_K)(x)\dd\muG(x).
 \label{eq:CrPF}
\end{equation}

\subsection{Poisson approximation on the digit grid}\label{sec:digitcounts}

In a word of length \(n\ge1\), a digit \(k\) at index \(j\) gives
the point \((j/n,k\log2/n)\). The digit grid consists of these
points for \(1\le j\le n\) and \(k\in\N\).
Here and in \cref{sec:digitmarks}, the window versions use uniform
sampling in a nonempty window \((X,X+H]\), with word law
\(\Prb_{X,H,\varepsilon}^{(n)}\) and discrepancy \(D_{X,H,\varepsilon}(n)\).

\begin{proposition}[Total variation under measurable maps]\label[proposition]{prop:transfer}
Let \(F_{X,n}\colon\N^n\to S\) be measurable, where \(S\) is a measurable
space. Then
\begin{equation}
 \TV\left((F_{X,n})_*\Prb_{X,\varepsilon}^{(n)},
          (F_{X,n})_*\muG^{(n)}\right)\le D_{X,\varepsilon}(n).
 \label{eq:transfer}
\end{equation}
In a height window the inequality holds with
\(\Prb_{X,H,\varepsilon}^{(n)}\) on the left and
\(D_{X,H,\varepsilon}(n)\) on the right. Both bounds hold
for a block of length \(n\) starting at any deterministic index, which
may depend on \(X\).
\end{proposition}
\begin{proof}
Apply the definition of total variation to \(F_{X,n}^{-1}(B)\) and
take the supremum over measurable \(B\subseteq S\).
By \cref{prop:reduction}, reduction preserves the uniform law and
leaves the height unchanged, so it also preserves the uniform law
in each nonempty window. Stationarity of the arithmetic and Gauss
digits gives the assertion for shifted blocks.
\end{proof}

For a general Poisson approximation for dependent indicators, see
Arratia, Goldstein and Gordon \cite[Theorem~2]{ArratiaGoldsteinGordon1989}.
For Gauss digits we argue directly. Given \(B\subseteq\N\),
we set digits outside \(B\) to zero and compare the resulting
sequence with independent variables having the same marginal law.
We then replace the Bernoulli count at each index by a Poisson count.

We use the exponential \(\psi\)-mixing estimate for Gauss digits
in \cite[(1.7)]{GhoshKirsebomRoy2021}, attributed there to
\cite[Lemma~2]{Galambos1972}. There are \(C>0\) and \(0<\rho<1\)
such that for all
\(m,r\ge1\), \(F\in\sigma(a_1,\ldots,a_m)\) and
\(G\in\sigma(a_{m+r},a_{m+r+1},\ldots)\),
\begin{equation}
 |\muG(F\cap G)-\muG(F)\muG(G)|
 \le C\rho^r\muG(F)\muG(G).
 \label{eq:psimixing}
\end{equation}
Here \(r=1\) corresponds to adjacent digits. Write
\(\psi_r=C\rho^r\) for this bound on the mixing coefficient and
put \(\Psi=\sum_{r\ge1}\psi_r\).
For \(1\le r<j\), \(k\in\N\) and \(A\in\sigma(a_1,\ldots,a_{j-r})\),
apply \eqref{eq:psimixing} to \(F=A\) and \(G=\{a_j=k\}\).
Dividing by \(\muG(a_j=k)>0\) gives
\begin{equation}
 \big|\muG(A\mid a_j=k)-\muG(A)\big|\le\psi_r\muG(A).
 \label{eq:pastdigitmixing}
\end{equation}

\begin{lemma}[Poisson approximation for digits in a prescribed set]\label[lemma]{lem:poissonmixing}
Let \(B\subseteq\N\), \(p=\muG(a_1\in B)\) and \(\lambda=np\).
Record each digit in \(B\) together with its index in the point measure
\[
 Z_B=\sum_{j=1}^n\1_{\{a_j\in B\}}\delta_{(j,a_j)},\qquad
 \Lambda_B=\E_{\muG}Z_B
   =\sum_{j=1}^n\delta_j\otimes\bigl(\Law_{\muG}(a_1)|_B\bigr).
\]
Let \(N=Z_B(\{1,\ldots,n\}\times B)\) and let \(P_B\) be a Poisson
random measure with intensity \(\Lambda_B\). Then
\begin{equation}
 \TV(\Law_{\muG}(N),\Poi(\lambda))
 \le \TV(\Law_{\muG}(Z_B),\Law(P_B))
 \le \frac{(1+2\Psi)\lambda^2}{n}.
 \label{eq:mixingPoisson}
\end{equation}
\end{lemma}
\begin{proof}
At each index the restricted digit law has mass \(p\), so
\(\Lambda_B\) has total mass \(np\). If \(p=0\), both processes
are empty. Suppose \(p>0\). Under \(\muG\), put
\[
 a_i^{(B)}=a_i\1_{\{a_i\in B\}},\qquad
 Q=\Law(a_1^{(B)}),\qquad \pi_k=Q(\{k\})\quad(k\in B).
\]

Fix \(1\le j\le n\) and \(k\in B\). Write
\(\mathbf H=(a_1^{(B)},\ldots,a_{j-1}^{(B)})\).
For \(1\le r\le j\), let \(\mathbf H_r\) be \(\mathbf H\) with all
entries after time \(j-r\) set to zero. For an indicator \(F\) on
\((B\cup\{0\})^{j-1}\) and \(1\le r<j\), put
\(\Delta_r=F(\mathbf H_r)-F(\mathbf H_{r+1})\).
The two vectors can differ only at index \(j-r\), so
\(\abs{\Delta_r}\le\1_{\{a_{j-r}\in B\}}\).
For \(k\in B\), the events \(\{a_j^{(B)}=k\}\) and \(\{a_j=k\}\)
coincide. Applying \eqref{eq:pastdigitmixing} to the atoms of
\(\mathbf H_r\) and summing with weights \(\abs{\Delta_r}\) gives
\[
 \big|\E(\Delta_r\mid a_j^{(B)}=k)-\E\Delta_r\big|
 \le\psi_r\E\abs{\Delta_r}\le p\psi_r.
\]
As \(\mathbf H_1=\mathbf H\) and \(\mathbf H_j\) is constant, we
telescope and take the supremum over \(F\) to get
\begin{equation}
 \TV\bigl(\Law(\mathbf H\mid a_j^{(B)}=k),\Law(\mathbf H)\bigr)
 \le p\sum_{r=1}^{j-1}\psi_r\le p\Psi .
 \label{eq:markedpastTV}
\end{equation}

For \(k\in B\cup\{0\}\), put
\(d_k=\Prb(a_j^{(B)}=k\mid\mathbf H)-Q(\{k\})\).
For \(k\in B\), Bayes' formula and \eqref{eq:markedpastTV} give
\[
 \E|d_k|=2\pi_k\,\TV\bigl(\Law(\mathbf H\mid a_j^{(B)}=k),
                            \Law(\mathbf H)\bigr)\le2\pi_k p\Psi.
\]
Since \(d_0=-\sum_{k\in B}d_k\) and \(\sum_{k\in B}\pi_k=p\),
\[
 \E\,\TV(\Law(a_j^{(B)}\mid\mathbf H),Q)
 =\tfrac12\E\Bigl(|d_0|+\sum_{k\in B}|d_k|\Bigr)
 \le\sum_{k\in B}\E|d_k|\le2p^2\Psi.
\]
For infinite \(B\), Tonelli's theorem justifies interchanging the
sum and expectation.

Put \(L_0=Q^{\otimes n}\) and
\(L_j=\Law(a_1^{(B)},\ldots,a_j^{(B)})\otimes Q^{\otimes(n-j)}\) for \(1\le j\le n\).
The laws \(L_j\) and \(L_{j-1}\) have the same marginal on the first
\(j-1\) entries and the same independent suffix. Conditioning on
\(\mathbf H\) therefore gives
\begin{equation}
 \TV(L_j,L_{j-1})=\E\,\TV(\Law(a_j^{(B)}\mid \mathbf H),Q)\le 2p^2\Psi .
 \label{eq:poissonmarkedproduct}
\end{equation}
Summing \eqref{eq:poissonmarkedproduct} over \(j\) gives
\(\TV(L_n,L_0)\le 2np^2\Psi\). Mapping each sequence to the point
measure of its nonzero entries and their indices preserves this
upper bound.

Under \(L_0\) the counts at the \(n\) indices are independent
Bernoulli variables of parameter \(p\). Given one point at an index, both models
assign probability \(\pi_k/p\) to mark \(k\). The Bernoulli probability exceeds the
Poisson probability only for a count of one. Thus the distance
at each index is \(p(1-e^{-p})\le p^2\). Coupling independently at the \(n\) indices
adds at most \(np^2\) to the error. Since \(np^2=\lambda^2/n\), this
proves the upper bound in \eqref{eq:mixingPoisson}. Taking total
counts gives the first inequality.
\end{proof}

Fix \(n\ge1\) and set \(p_\infty=0\). For \(u>0\), the Gauss
probability of a strict exceedance is
\begin{equation}
 p_u:=\muG\{a_1\log2/n>u\}
 =\frac1{\log2}\log\left(1+
        \frac1{\lfloor nu/\log2\rfloor+1}\right).
 \label{eq:exacttail}
\end{equation}
With \(x=nu/\log2\) and \(K=\lfloor x\rfloor+1\), we have
\(0\le x^{-1}-K^{-1}\le x^{-2}\) and
\(0\le K^{-1}-\log(1+K^{-1})\le(2K^2)^{-1}\). Hence
\[
 0\le u^{-1}-np_u\le\frac{3\log2}{2nu^2}.
\]

Let \(\nu\) be the measure on \((0,\infty]\) with density \(v^{-2}\)
on \((0,\infty)\) and no mass at infinity. Thus
\(\nu((u,v])=u^{-1}-v^{-1}\), with \(\infty^{-1}=0\).
Equip \(E=[0,1]\times(0,\infty]\) with the topology induced by
\((t,v)\mapsto(t,1/v)\). These coordinates identify \(E\) with
\([0,1]\times[0,\infty)\), so on every compact subset of \(E\)
the size \(v\) is bounded away from zero.
Write \(\PRM(\Lambda)\) for the law of a Poisson random measure
with intensity \(\Lambda\).

The arithmetic point process on \(E\) is
\begin{equation}
 \Xi_{X,n}=\sum_{j=1}^n\delta_{(j/n,A_j\log2/n)}.
 \label{eq:markedprocess}
\end{equation}
Under \(\muG\), put \(\Xi_n=\sum_{j=1}^n\delta_{(j/n,a_j\log2/n)}\).
For \(\delta>0\), let \(E_\delta=[0,1]\times(\delta,\infty]\) and
denote the restrictions of \(\Xi_n\) and \(\Xi_{X,n}\) to \(E_\delta\)
by \(\Xi_{n,\delta}\) and \(\Xi_{X,n,\delta}\), respectively.
Under Gauss measure, \(\Xi_{n,\delta}\) has intensity
\begin{equation}
 \Lambda_{n,\delta}:=\E_{\muG}\Xi_{n,\delta}
 =\sum_{j=1}^n\delta_{j/n}\otimes
        \left(\Law_{\muG}(a_1\log2/n)\big|_{(\delta,\infty]}\right).
 \label{eq:discreteintensity}
\end{equation}
Let \(\Pi_{n,\delta}\) have law \(\PRM(\Lambda_{n,\delta})\).

We use this same Poisson law for both the Gauss and the arithmetic
processes. For counts in finitely many disjoint rectangles we can
also replace the grid means by the limiting means.

\begin{proposition}[Poisson approximation for the point process and its counts]
\label[proposition]{prop:markedquantitative}
For every \(\delta>0\) and \(n\ge1\),
\begin{equation}
 \TV\bigl(\Law_{\muG}(\Xi_{n,\delta}),
                         \Law(\Pi_{n,\delta})\bigr)
       \le\frac{1+2\Psi}{n\delta^2}.
 \label{eq:discretePRM}
\end{equation}
Let \(B_i=T_i\times V_i\), \(1\le i\le m\), be pairwise disjoint
rectangles in \(E_\delta\), where \(T_i\subseteq[0,1]\) are intervals
and \(V_i=(u_i,v_i]\) with \(\delta\le u_i<v_i\le\infty\).
Each \(T_i\) may be open, closed or half-open.
Set \(\lambda_i=|T_i|\nu(V_i)\).
Then
\begin{equation}
 \TV\left(\Law_{\muG}(\Xi_n(B_1),\ldots,\Xi_n(B_m)),
                         \bigotimes_{i=1}^m\Poi(\lambda_i)\right)
       \le\frac{C_{\delta,m}}n.
 \label{eq:markedcountTV}
\end{equation}
For either ensemble sampled uniformly up to height \(X\),
\begin{equation}
 \TV\bigl(\Law_{X,\varepsilon}(\Xi_{X,n,\delta}),
                            \Law(\Pi_{n,\delta})\bigr)
       \le D_{X,\varepsilon}(n)+\frac{1+2\Psi}{n\delta^2}
 \label{eq:arithmeticdiscretePRM}
\end{equation}
and
\begin{equation}
 \TV\left(\Law_{X,\varepsilon}
          (\Xi_{X,n}(B_1),\ldots,\Xi_{X,n}(B_m)),
                         \bigotimes_{i=1}^m\Poi(\lambda_i)\right)
       \le D_{X,\varepsilon}(n)+\frac{C_{\delta,m}}n.
 \label{eq:arithmeticmarkedcounts}
\end{equation}
For fixed \(\delta,m\), the count bounds in
\cref{eq:markedcountTV,eq:arithmeticmarkedcounts} are uniform over
the rectangles, even when the endpoints depend on \(n\).
With uniform sampling up to height \(X\), both arithmetic errors are
\(O_{c,\delta,m}(1/\log X)\) for \(n=\lfloor c\log X\rfloor\) and
fixed \(0<c<\ccut\). In a height window,
\cref{eq:arithmeticdiscretePRM,eq:arithmeticmarkedcounts} hold with
\(\Law_{X,H,\varepsilon}\) and \(D_{X,H,\varepsilon}(n)\).
\end{proposition}
\begin{proof}
Take \(B=\{a\in\N:a\log2/n>\delta\}\), so \(np_\delta\le1/\delta\)
by \eqref{eq:exacttail}. The map \((j,a)\mapsto(j/n,a\log2/n)\)
sends \(Z_B\) to \(\Xi_{n,\delta}\) and \(P_B\) to a Poisson random
measure with intensity \eqref{eq:discreteintensity}.
Thus \eqref{eq:mixingPoisson} gives \eqref{eq:discretePRM}.

For \(V=(u,v]\) with \(\delta\le u<v\le\infty\), subtracting the
tails in \eqref{eq:exacttail} gives
\begin{equation}
 \muG(a_1\log2/n\in V)
        =p_u-p_v=\frac{\nu(V)}n+O_\delta(n^{-2}).
 \label{eq:raremarginal}
\end{equation}
Since \(\#\{1\le j\le n:j/n\in T_i\}=n|T_i|+O(1)\) for any choice
of endpoints,
\[
 \Lambda_{n,\delta}(B_i)
 =\#\{1\le j\le n:j/n\in T_i\}\,(p_{u_i}-p_{v_i})
 =\lambda_i+O_\delta(n^{-1}).
\]
Apply \eqref{eq:discretePRM} to the vector of rectangle counts.
The counts of \(\Pi_{n,\delta}\) are independent Poisson variables
because the rectangles are disjoint. In each coordinate we add
an independent Poisson increment to the variable with the smaller
mean to obtain one with the larger mean. This coupling gives
\[
 \TV\left(\bigotimes_{i=1}^m\Poi(\Lambda_{n,\delta}(B_i)),
          \bigotimes_{i=1}^m\Poi(\lambda_i)\right)
 \le\sum_{i=1}^m|\Lambda_{n,\delta}(B_i)-\lambda_i|
 =O_{\delta,m}(n^{-1}).
\]
This proves \eqref{eq:markedcountTV}.

Both the restricted process and its rectangle counts are measurable
functions of the word. Thus \cref{prop:transfer} and the triangle
inequality give \cref{eq:arithmeticdiscretePRM,eq:arithmeticmarkedcounts}
and their window versions. For sampling up to height \(X\),
\cref{thm:sharp} gives \(D_{X,\varepsilon}(n)=o(1/n)\) at the stated
logarithmic depths.
\end{proof}

The Gauss and arithmetic digit processes have at most one point at
each time. Under \(\Pi_{n,\delta}\) the counts at the \(n\) times are
independent \(\Poi(p_\delta)\) variables. For fixed \(\delta>0\),
\(p_\delta=(n\delta)^{-1}+O_\delta(n^{-2})\) by \eqref{eq:exacttail}.
Since \(\log(1+p_\delta)-p_\delta=-p_\delta^2/2+O(p_\delta^3)\),
the probability of at least two points at some time is
\[
 1-\bigl[e^{-p_\delta}(1+p_\delta)\bigr]^n
   =\frac{1}{2n\delta^2}+O_\delta(n^{-2}).
\]
This gives a lower bound of order \(n^{-1}\) in both
\cref{eq:discretePRM,eq:arithmeticdiscretePRM}.

For the uniform bounds on counts in
\cref{eq:markedcountTV,eq:arithmeticmarkedcounts}, take
\(B_n=(0,1/(2n)]\times(\delta,\infty]\). Its time interval contains
no grid point, so both digit processes give it count zero.
The comparison law is \(\Poi(1/(2n\delta))\), giving distance
\(1-e^{-1/(2n\delta)}\sim1/(2n\delta)\). For \(m>1\), include \(B_n\)
among the disjoint rectangles and project onto its count.

Thus under Gauss measure the order \(n^{-1}\) is sharp both for the
process on the grid and for the supremum of the count error over
admissible rectangles. The same holds in either ensemble sampled
uniformly up to height \(X\) at \(n=\lfloor c\log X\rfloor\) for
fixed \(0<c<\ccut\). For sampling in a nonempty height window,
the same conclusion follows whenever \(D_{X,H,\varepsilon}(n)=O(1/n)\).

\Needspace{16\baselineskip}
\subsection{Exceedance counts and extreme digits}\label{sec:digitmarks}

Counting the digits above a single threshold gives a common bound
for all ranks. The estimate \eqref{eq:arithmeticdiscretePRM}
gives an explicit constant in terms of the mixing bound \(\Psi\).

\begin{theorem}[Uniform bounds for exceedance counts and order statistics]
\label[theorem]{thm:poisson}
For \(u>0\), let \(E_{X,n}(u)\) count the indices \(1\le j\le n\)
for which \(A_j\log2/n>u\). Sample uniformly up to height \(X\)
in either ensemble. For every \(\delta>0\) and \(n\ge1\),
\begin{equation}
 \sup_{u\ge\delta}\TV\big(\Law_{X,\varepsilon}(E_{X,n}(u)),
                         \Poi(u^{-1})\big)
 \le D_{X,\varepsilon}(n)+\frac{C_\delta}{n}.
 \label{eq:Poisson}
\end{equation}
Let \(M_{X,n}^{(k)}\) be the \(k\)th largest of the values
\(A_1\log2/n,\ldots,A_n\log2/n\), counted with multiplicity. Then
\begin{equation}
 \sup_{1\le k\le n}\sup_{u\ge\delta}
 \left|\Prb_{X,\varepsilon}(M_{X,n}^{(k)}\le u)
   -e^{-1/u}\sum_{j=0}^{k-1}\frac{u^{-j}}{j!}\right|
 \le D_{X,\varepsilon}(n)+\frac{C_\delta}{n}.
 \label{eq:orderstats}
\end{equation}
In both bounds one may take
\(C_\delta=(1+2\Psi+\tfrac32\log2)/\delta^2\).
For a height window, use \(\Law_{X,H,\varepsilon}\) and
\(\Prb_{X,H,\varepsilon}\) on the left and \(D_{X,H,\varepsilon}(n)\)
on the right.
\end{theorem}
\begin{proof}
For \(u\ge\delta\), apply \eqref{eq:arithmeticdiscretePRM} to the count
in \([0,1]\times(u,\infty]\). Under \(\Pi_{n,\delta}\) its law is
\(\Poi(np_u)\). The estimate after \eqref{eq:exacttail} gives
\(\TV(\Poi(np_u),\Poi(1/u))\le|np_u-1/u|\le3\log2/(2n\delta^2)\),
proving \eqref{eq:Poisson}. Testing this bound on \(\{0,\ldots,k-1\}\)
gives \eqref{eq:orderstats}, since
\(M_{X,n}^{(k)}\le u\) exactly when \(E_{X,n}(u)\le k-1\).
\end{proof}

Let \(H_n\) be the distribution function of the rescaled maximum
under any law on \(n\)-digit words and put \(F(u)=e^{-1/u}\) for \(u>0\).
Fix \(\delta>0\), write \(h=(\log2)/n\) and set \(b_{n,\delta}=h\lceil\delta/h\rceil\).
On \([b_{n,\delta},b_{n,\delta}+h)\), \(H_n\) is constant.
The uniform error is at least half the oscillation of \(F\) there.
Taking the left limit at the right endpoint gives
\[
 \sup_{u\ge\delta}|H_n(u)-F(u)|
 \ge\frac{F(b_{n,\delta}+h)-F(b_{n,\delta})}{2}
 \sim\frac{(\log2)e^{-1/\delta}}{2\delta^2n}.
\]
For \eqref{eq:orderstats} take \(k=1\), and for \eqref{eq:Poisson}
test the count law on \(\{0\}\). Both choices give the error for
the maximum, since \(E_{X,n}(u)=0\) exactly when \(M_{X,n}^{(1)}\le u\).
Thus for fixed \(\delta>0\) both suprema have order \(1/n\) whenever
the word discrepancy is \(O(1/n)\), by \cref{thm:poisson}.

For either ensemble sampled uniformly up to height \(X\), this gives
order \(1/\log X\) at \(n=\lfloor c\log X\rfloor\) for fixed
\(0<c<\ccut\) by \cref{thm:sharp}. At the depth \(n_-\) in the
example at the end of \cref{sec:moddev}, the relative estimate
\(D_{X,\varepsilon}(n_-)=o(1/n_-)\) likewise gives order \(1/n_-\).

\smallskip\noindent\textit{Comparison with earlier bounds for Gauss digits.}
Ghosh, Kirsebom and Roy
\cite[Theorem~1.1 and Corollary~1.2]{GhoshKirsebomRoy2021}
give bounds of order \(\log(2n)/(n\min\{\delta,\delta^2\})\)
for \(u\ge\delta\), in total variation for counts and uniformly
in rank for the distribution functions of order statistics. Heinrich
\cite[Corollary~3, (2.6)]{Heinrich1997} gives a Kolmogorov bound
of order \(n^{-1}\) for the count at fixed \(u>0\).
We show how his Poisson--Charlier expansion
\cite[Theorem~2, (2.2)]{Heinrich1997} also yields a total variation
bound of order \(n^{-1}\) for the count, uniformly for \(u\ge\delta\).

Take \(L_n=nu/\log2\), \(p=p_u\) and \(\lambda=np\). The Gauss
density is Lipschitz and bounded away from zero. For \(f(t)=1/t\),
\(t>1\), we have \(|f'|\le1\), \(|f''/f'|\le2\) and
\(\abs{(h_a\circ h_b)'(x)}=(a(b+x)+1)^{-2}\le1/4\).
This verifies Conditions~1--3 of \cite{Heinrich1997}. The constant
in the remainder bound depends only on the density and maps.
By stationarity, the product of the maximum and the sum of the
exceedance probabilities in condition~(2.1) is
\(np^2\le1/(n\delta^2)\). Hence the condition holds for every
nondecreasing sequence of levels \(L_n\ge n\delta/\log2\).
This gives uniformity in \(u\ge\delta\). Indeed, from any sequence
of violations with \(n\to\infty\) one could select a subsequence
with increasing levels and fill each gap with the next selected
level, contradicting the bound for that nondecreasing sequence.

For \(I_j=\1_{\{a_j>L_n\}}\), the second factorial cumulant of
\(\sum_{j=1}^n I_j\) satisfies, by stationarity and \eqref{eq:psimixing},
\[
 \kappa_{[2]}=-np^2+2\sum_{r=1}^{n-1}(n-r)\operatorname{Cov}_{\muG}(I_1,I_{1+r}),
 \qquad |\kappa_{[2]}|\le(1+2\Psi)np^2.
\]
Write \(F_n(x)=\muG\{\sum_{j=1}^n I_j<x\}\) and let \(R_n\)
denote the remainder in the expansion of \(F_n\). Then
\(\norm{R_n}_\infty=O(p(1+\lambda)np^2)=O_\delta(n^{-2})\).
Write \(\pi_\lambda(k)\) for the Poisson mass of mean \(\lambda\),
extended by zero to \(k<0\). Taking \(F_n(k+1)-F_n(k)\) gives the
correction \(\kappa_{[2]}/2\) times the second backward difference
of \(\pi_\lambda\). This difference has \(\ell^1\) norm at most four. The count
probability can exceed \(\pi_\lambda(k)\) only for \(0\le k\le n\).
Summing the positive differences therefore bounds the total variation
distance to \(\Poi(\lambda)\) by
\[
 2|\kappa_{[2]}|+2(n+1)\norm{R_n}_\infty=O_\delta(n^{-1}).
\]
Replacing \(\lambda\) by \(1/u\) adds at most
\(|\lambda-1/u|\ll 1/(nu^2)\). Testing on \(\{0,\ldots,k-1\}\)
as in \cref{thm:poisson} gives the same rate for order statistics,
uniformly in the rank \(k\).

\smallskip\noindent\textit{The joint limit of sizes and locations.}
For the corresponding point process limit on positive times under
Gauss measure, see
Tyran-Kami\'nska \cite[proof of Corollary~4.1 and Example~4.1]{TyranKaminska2010}
with \(b_n=n/\log2\). Zweim\"uller
\cite[Theorem~10.2(b) and Proposition~10.4]{Zweimueller2022} obtains
the limiting rescaled waiting times between exceedances and independent
indicators of whether the digits reach a second, higher threshold.
We derive the limit on \([0,1]\) directly from the approximation on
the digit grid.

\begin{lemma}[Poisson limit for Gauss digits]\label[lemma]{lem:metricmarked}
Under \(\muG\),
\begin{equation}
 \Xi_n\Longrightarrow\PRM(\dd t\,\nu)
 \label{eq:metricmarked}
\end{equation}
in the vague topology on Radon point measures on \(E\).
\end{lemma}
\begin{proof}
For \(0\le f\in C_c(E)\), choose \(\delta>0\) with
\(\supp f\subset E_\delta\). In the coordinates \((t,1/v)\),
\(1-e^{-f}\) extends by zero to a continuous function on
\([0,1]\times[0,1/\delta]\). Approximate it uniformly by step
functions on rectangles. The rectangle estimate
for \(\Lambda_{n,\delta}\) after \eqref{eq:raremarginal} in the proof
of \cref{prop:markedquantitative} gives convergence for each step
function on \(E_\delta\).
Since \(\Lambda_{n,\delta}(E_\delta)=np_\delta\le1/\delta\) and the
limiting intensity gives \(E_\delta\) mass \(1/\delta\), we obtain
\[
 \int (1-e^{-f})\,\dd\Lambda_{n,\delta}
 \longrightarrow\int_0^1\int_{(0,\infty]}
                  (1-e^{-f(t,v)})\,\nu(\dd v)\dd t.
\]
Since \(f\) vanishes outside \(E_\delta\) and
\(0\le\exp(-\int f\dd\Xi_n)\le1\), \eqref{eq:discretePRM} and the
Poisson Laplace functional give
\[
 \E_{\muG}\exp\Bigl(-\int f\dd\Xi_n\Bigr)
 =\exp\Bigl(-\int(1-e^{-f})\dd\Lambda_{n,\delta}\Bigr)
   +O_\delta(n^{-1}).
\]
This converges to the Laplace functional of \(\PRM(\dd t\,\nu)\)
for every nonnegative \(f\in C_c(E)\). The Laplace functional
criterion \cite[\S2]{TyranKaminska2010} now gives \eqref{eq:metricmarked}.
\end{proof}

\Needspace{6\baselineskip}
\begin{theorem}[Sizes and locations of the largest digits]\label[theorem]{thm:marked}
In either ensemble, sample states uniformly up to height \(X\) or in a
nonempty height window. Suppose \(n=n(X)\to\infty\) and the total
variation distance between the \(n\)-digit law and \(\muG^{(n)}\)
tends to zero.
Then, in the vague topology on Radon point measures on \(E\),
\begin{equation}
 \Xi_{X,n}\ \Longrightarrow\ \PRM(\dd t\,\nu).
 \label{eq:markedlimit}
\end{equation}
Order \(A_1,\ldots,A_n\) by decreasing size, breaking ties by
increasing index. Let \(J_{X,n}^{(i)}\) denote the index of the
\(i\)th digit in this order, with rescaled size \(M_{X,n}^{(i)}\)
as in \cref{thm:poisson}. For every fixed integer \(r\ge1\),
\begin{equation}
 \left(\frac{J_{X,n}^{(i)}}n,M_{X,n}^{(i)}\right)_{i=1}^r
 \Longrightarrow
 \left(U_i,\frac1{E_1+\cdots+E_i}\right)_{i=1}^r,
 \label{eq:locations}
\end{equation}
where \(U_1,\ldots,U_r\) are independent uniform variables on \([0,1]\),
\(E_1,\ldots,E_r\) are independent exponential variables of mean one,
and the two families are independent. In particular, for the first
index \(J_{X,n}^{(1)}\) at which the maximum is attained,
\begin{equation}
 \left(\frac{J_{X,n}^{(1)}}n,\frac{\log2}{n}\max_{j\le n}A_j\right)
 \Longrightarrow(U,M),\qquad
 \Prb(U\le t,M\le u)=t e^{-1/u}
 \label{eq:argmaxintro}
\end{equation}
for \(0\le t\le1\) and \(u>0\).
\end{theorem}
\begin{proof}
By \cref{prop:transfer}, the total variation distance between the
laws of \(\Xi_{X,n}\) and \(\Xi_n\) tends to zero.
Thus \eqref{eq:metricmarked} gives \eqref{eq:markedlimit}.

With \(w=1/v\) the limiting intensity is \(\dd t\dd w\).
The increasing \(w\)-coordinates are the arrival times
\(E_1+\cdots+E_i\) of a rate-one Poisson process. Their marks
\(U_i\) are independent uniform locations on \([0,1]\), independent
of the arrivals. Thus the sizes almost surely decrease strictly
from a finite maximum to zero.

Select the \(r\) atoms of largest size in the stated order, assigning
a fixed value to configurations with fewer than \(r\) atoms.
To check continuity, choose a level strictly between the \(r\)th and
\((r+1)\)st largest limiting sizes. The region above it is relatively
compact and has no boundary atoms. Inside it choose arbitrarily small
neighborhoods of the selected atoms with disjoint size intervals and
no boundary atoms. Under vague convergence the region eventually
contains exactly \(r\) atoms, one in each neighborhood, in the same
order. The continuous mapping theorem gives \eqref{eq:locations},
and \(r=1\) gives \eqref{eq:argmaxintro} with \(U=U_1\) and \(M=1/E_1\).
\end{proof}

\Needspace{10\baselineskip}
Projecting \eqref{eq:markedlimit} onto the size coordinate gives
\[
 Q_{X,n}=\sum_{j=1}^n\delta_{A_j\log2/n}
        \Longrightarrow\PRM(\nu)
\]
in the vague topology on point measures on \((0,\infty]\).
Indeed, for \(g\in C_c((0,\infty])\), the function
\((t,v)\mapsto g(v)\) is continuous with compact support in
\([0,1]\times\supp g\).
Ghosh, Kirsebom and Roy \cite[(1.9) and \S2.3]{GhoshKirsebomRoy2021}
give a Chen--Stein proof of the corresponding limit for Gauss digits.

\begin{remark}[Total variation and vague convergence]
The intensity \eqref{eq:discreteintensity} in
\cref{eq:discretePRM,eq:arithmeticdiscretePRM} is supported on the
digit grid. Put \(G_n=\{j/n:1\le j\le n\}\). The limiting intensity
in \eqref{eq:markedlimit} assigns mass \(1/\delta\) to
\(([0,1]\setminus G_n)\times(\delta,\infty]\).
The limiting process therefore has a point in this set with
probability \(1-e^{-1/\delta}\), whereas the digit process never does.
Thus the total variation distance between the restricted laws
is at least \(1-e^{-1/\delta}\). On all of \(E\) the distance is one.
The digit process has exactly \(n\) points, while the limit has
infinitely many almost surely since \(\nu((0,1])=\infty\).
\end{remark}

\appendix
\Needspace{12\baselineskip}
\section{Pressure derivatives and denominator fluctuations}\label[appendix]{app:variance}
By \eqref{eq:derivative-denominator}, \(Y_n=2\log q_n\) differs from
the Birkhoff sum of \(\log|T'|\) by at most \(\log4\).
Under \(\muG\) the two quantities have the same asymptotic variance
and the same moderate-deviation rate. The mean shift contributes to
the first Edgeworth correction at order \(n^{-1/2}\) after standardization.
Indeed,
\[
 \E_{\muG}Y_n=n\hG-b+o(1),\qquad b=2+\log2-\hG>0.
\]
The weighted local limit \eqref{eq:weightedYshell} gives the Gaussian
factor in \eqref{eq:weightedcusp}. For words in a denominator shell,
\cref{lem:centralendpoints} also describes the joint distribution of
the forward and reversed convergents. Their limiting product measure
\(\muG\otimes\muG\) enters the calculation of \(B_\eta\) in
\cref{sec:signedtailproof}. The bounds in \cref{app:pressurebounds}
determine the signs of the coefficients in \eqref{eq:gausscoeff}.

\subsection{Spectral estimates for the Gauss map}

The Gauss transfer operator relative to $\muG$ is
\begin{equation}
 (\PP f)(x)=\sum_{a=1}^\infty
       \frac{1+x}{(a+x)(a+x+1)}f\left(\frac1{a+x}\right).
 \label{eq:PF}
\end{equation}
We have \(\PP1=1\) and, for \(f,\ell\in L^2(\muG)\),
\(\int(\PP f)\ell\dd\muG=\int f(\ell\circ T)\dd\muG\).
The branch formula gives this identity for bounded functions.
Jensen's inequality and invariance of \(\muG\) extend it to \(L^2\).

\Needspace{9\baselineskip}
Let $\mathcal B=\Lip([0,1];\C)$ with norm
$\|f\|_{\mathcal B}=\|f\|_\infty+\Lip(f)$. For $0<x\le1$ put
\begin{equation}
 \psi(x)=-2\log x,\qquad g(x)=\psi(x)-\hG.
 \label{eq:lyapobservable}
\end{equation}
Then $\psi=\log|T'|$ almost everywhere with respect to $\muG$.
Integrating the partial sums of the geometric series for \((1+x)^{-1}\)
against \(-2\log x\,\dd x/\log 2\) and using dominated convergence gives
\(\int\psi\dd\muG=\pi^2/(6\log2)=\hG\). The centered observable \(g\)
belongs to \(L^2(\muG)\) but is unbounded near zero. We apply the
spectral gap estimate to the Lipschitz function \(\PP g\).

\Needspace{5\baselineskip}
\begin{lemma}[Spectral gap on Lipschitz functions]\label[lemma]{lem:gap}
There are $C_0>0$ and $0<\tau<1$ such that
\begin{equation}
 \|\PP^n f-\muG(f)\|_{\mathcal B}
          \le C_0\tau^n\|f\|_{\mathcal B}
          \qquad(f\in\mathcal B,n\ge1).
 \label{eq:gap}
\end{equation}
Moreover $\PP g\in\mathcal B$, so
\begin{equation}
 u:=\sum_{j=1}^\infty\PP^jg
 \label{eq:poissonsolution}
\end{equation}
converges in $\mathcal B$ and satisfies $(I-\PP)u=\PP g$ and
$\muG(u)=0$.
\end{lemma}
\begin{proof}
Let \(D(x)\) have the distribution on \(\N\) given by the weights in
\eqref{eq:PF}, and put \(V(x)=1/(D(x)+x)\). Since
\(\Prb\{D(x)\ge k\}=(1+x)/(k+x)\) is nondecreasing in \(x\), using
the same uniform random variable in the quantile functions gives
\(D(x)\le D(x')\) and hence \(V(x)\ge V(x')\) for \(x<x'\).
Thus \(m(x)=\E V(x)\) is nonincreasing and, for \(f\in\mathcal B\),
\[
 |\PP f(x)-\PP f(x')|\le\Lip(f)\,\E|V(x)-V(x')|
 =\Lip(f)\bigl(m(x)-m(x')\bigr).
\]
Partial fractions and termwise differentiation give
\begin{equation}
 m(x)=(1+x)\sum_{a\ge1}(a+x)^{-2}-1,\qquad
 -m'(x)=\sum_{a\ge1}\frac{2+x-a}{(a+x)^3}.
\end{equation}
For \(1/5\le x\le1\) the first two terms of \(-m'(x)\) sum to at
most \(25/36+1/27\), and the rest are nonpositive. For \(0\le x\le1/5\)
the first two terms satisfy
\[
 \frac1{(1+x)^2}+\frac{x}{(2+x)^3}\le\frac{1+x}{(1+x)^2}\le1.
\]
Each remaining term is negative and has absolute value at least
\(v(a)=(a-11/5)/(a+1/5)^3\). Since \(v\) decreases
on \([4,\infty)\),
\[
 \sum_{a\ge3}v(a)\ge v(3)+\int_4^\infty v(t)\dd t
   =\frac{25}{1024}+\frac{25}{147}>0.19 .
\]
Thus \(0\le -m'\le0.81\), and the coupling gives
\begin{equation}
 \Lip(\PP f)\le0.81\,\Lip(f).
 \label{eq:lipcontraction}
\end{equation}
By invariance, \(|\PP^n f(x)-\muG(f)|\le
\int|\PP^n f(x)-\PP^n f(y)|\dd\muG(y)\le\Lip(\PP^n f)\).
Iterating \eqref{eq:lipcontraction} now gives \eqref{eq:gap}
with \(C_0=2\) and \(\tau=0.81\).

Finally,
\[
 \PP g(x)=\sum_{a\ge1}\frac{1+x}{(a+x)(a+x+1)}
                         \{2\log(a+x)-\hG\}.
\]
The terms and their first derivatives are bounded by constant multiples
of $(1+\log(a+1))/a^2$, a summable sequence. Hence $\PP g$ is
Lipschitz and has mean zero. Apply \eqref{eq:gap} to $\PP g$ to obtain
\eqref{eq:poissonsolution} and its stated properties.
\end{proof}

\Needspace{4\baselineskip}
\begin{proposition}[The Green--Kubo formula and positivity of the variance]
\label[proposition]{prop:variance}
With $g$ as in \eqref{eq:lyapobservable}, the series below converges
absolutely and
\begin{align}
 \pressure''(1)
 &=\int g^2\dd\muG+2\sum_{j=1}^\infty
                         \int g\,(g\circ T^j)\dd\muG\label{eq:GreenKubo}\\
 &=\lim_{n\to\infty}\frac1n\int\left(\sum_{j=0}^{n-1}g\circ T^j\right)^2
                         \dd\muG>0.\label{eq:asvariance}
\end{align}
\end{proposition}
\begin{proof}
For complex \(t\) near zero define \(Q_tf=\PP(e^{tg}f)\).
Since \(g\) is unbounded, we estimate \(Q_t\) branch by branch.
The \(a\)th branch composes \(f\) with \(h_a(x)=(a+x)^{-1}\)
and multiplies the result by the weight in \eqref{eq:PF} times
\(e^{-t\hG}(a+x)^{2t}\).
Fix a compact set \(K\subset\{\Re t<1/2\}\) and choose
\(\sup_{t\in K}\Re t<\epsilon<1/2\). For each integer \(r\ge0\), the
$r$th $t$-derivative of this weight has Lipschitz norm at most
$C_{K,r}a^{-2+2\epsilon}(1+\log(a+1))^r$, uniformly on $K$.
Since $\Lip(h_a)\le a^{-2}$, the same bound, up to a constant, holds
for the operator norm of the $r$th $t$-derivative of the branch.
Summing over \(a\) shows that \(t\mapsto Q_t\) is analytic in operator norm.
By \cref{lem:gap}, $Q_0=\PP$ has a simple isolated eigenvalue $1$.
A small contour around $1$ and the resolvent Neumann series give an
analytic rank-one spectral projector for $Q_t$. Hence there are analytic
$\lambda(t)$ and $v_t\in\mathcal B$ with
$Q_tv_t=\lambda(t)v_t$, $\muG(v_t)=1$, $\lambda(0)=1$, and $v_0=1$.

Differentiating once and using invariance of $\muG$ gives
$\lambda'(0)=\muG(g)=0$ and
$(I-\PP)v'_0=\PP g$. Since $\muG(v'_0)=0$, \cref{lem:gap} gives $v'_0=u$.
Differentiating twice and integrating gives
\begin{equation}
 (\log\lambda)''(0)=\lambda''(0)
                 =\muG(g^2)+2\muG(gu).
 \label{eq:eigendiff}
\end{equation}
For real \(t\) near zero, \(Q_t\) commutes with complex conjugation,
so the simple eigenvalue near \(1\) and its mean-one eigenfunction
are real. Since \(v_t\to1\) uniformly, \(v_t\) is strictly positive.
Write \(\rho_{\mathrm G}(x)=1/((1+x)\log2)\) for the Gauss density and put
\[
 L_s f(x)=\sum_{a\ge1}(a+x)^{-2s}f(h_a(x)).
\]
Then \(w=\rho_{\mathrm G}v_t\) satisfies \(L_{1-t}w=\alpha w\), where
\(\alpha=e^{t\hG}\lambda(t)\). Choose \(0<m\le w\le M\).
By positivity and the inverse branch formula \eqref{eq:inversebranch},
\[
 \frac mM\alpha^n\le L_{1-t}^n1(0)=Z_n(1-t)\le\frac Mm\alpha^n .
\]
It follows from the definition of pressure in \cref{sec:metricwordbounds}
that \(\pressure(1-t)=\lim_n n^{-1}\log Z_n(1-t)=\log\alpha\)
(see also \cite[\S5, proof of Proposition~5]{PollicottWeiss1999}).
Thus \(\log\lambda(t)+t\hG\), with \(\log\lambda(0)=0\), extends
\(\pressure(1-t)\) analytically to a complex neighborhood of zero.
Differentiation gives \(-\pressure'(1)=\hG\) and
\((\log\lambda)''(0)=\pressure''(1)\).

By \eqref{eq:gap} applied to \(\PP g\), we have
\(\sum_{j\ge1}\|\PP^jg\|_\infty<\infty\). Since \(g\in L^1(\muG)\),
\[
 \muG(gu)=\sum_{j\ge1}\muG(g\PP^jg)
         =\sum_{j\ge1}\muG(g(g\circ T^j)).
\]
Both series converge absolutely. Substitution in \eqref{eq:eigendiff}
gives \eqref{eq:GreenKubo}. Writing \(S_nf=\sum_{i=0}^{n-1}f\circ T^i\),
we have by stationarity
\[
 \frac1n\muG((S_ng)^2)=\muG(g^2)+
 2\sum_{j=1}^{n-1}(1-j/n)\muG(g(g\circ T^j)).
\]
Absolute summability now gives \eqref{eq:asvariance}.

To prove strict positivity, set
$d_0=g+u-u\circ T$. In $L^2(\muG)$ the identity $\PP(u\circ T)=u$
and the Poisson equation give $\PP d_0=0$. Hence
$\int d_0(d_0\circ T^j)\dd\muG=0$ for every $j\ge1$.
Thus \(\|S_nd_0\|_2=\sqrt n\,\|d_0\|_2\), while
\(S_ng-S_nd_0=u\circ T^n-u\) is bounded. By Cauchy--Schwarz,
the two variances divided by \(n\) differ by \(O(n^{-1/2})\)
and both tend to \(\int d_0^2\dd\muG\). If this limit vanished,
then \(g=u\circ T-u\)
almost everywhere, contradicting the essential unboundedness of \(g\).
\end{proof}

\subsection{The denominator distribution}
For the Gauss density, Vall\'ee's estimates imply the Berry--Esseen
bound \eqref{eq:denominatorBE} and the logarithmic tail asymptotic
\eqref{eq:denominatorMDP} (see \cref{sec:priorwork,sec:moddev}).
The two Gaussian approximations in \eqref{eq:prescribedsharpness}
require the first Edgeworth correction for \(2\log q_n\).
We derive it together with a local limit for Lipschitz weights.

\begin{proposition}[Edgeworth expansion and weighted local limit for \(2\log q_n\)]
\label[proposition]{cor:denominatorCLT}
Write $Y_n=2\log q_n$, $Z_n=(Y_n-n\hG)/(\sigG\sqrt n)$,
$b=2+\log2-\hG$, and $\kappa_3=-\pressure'''(1)$. Let $\phi=\Phi'$
be the standard normal density. Uniformly for $x\in\R$,
\begin{equation}\label{eq:edgeY}
 \muG\{Z_n\le x\}=\Phi(x)+\frac{\phi(x)}{\sqrt n}
 \left(\frac b{\sigG}+\frac{\kappa_3}{6\sigG^3}(1-x^2)\right)
 +o(n^{-1/2}).
\end{equation}
At \(x=1\), the difference \(\muG\{Z_n\le1\}-\Phi(1)\) is asymptotic
to \(b\phi(1)/(\sigG\sqrt n)>0\). For some \(C\) and every \(n\ge1\),
\begin{equation}\label{eq:denominatorBE}
 \sup_{x\in\R}\big|\muG\{Z_n\le x\}-\Phi(x)\big|\le C/\sqrt n.
\end{equation}
In particular, as \(n\to\infty\),
\begin{equation}\label{eq:denominatorCLT}
 Z_n\Longrightarrow N(0,1)\quad\text{under }\muG.
\end{equation}
Let \(H\) be a nonnegative Lipschitz function on \([0,1]\).
If \(\muG(H)>0\), then \eqref{eq:denominatorCLT} also holds under
the probability measure \(\mu_H=H\muG/\muG(H)\).
For the unnormalized measure \(H\muG\) and each fixed bounded
interval \(J\), we have uniformly in \(v\in\R\)
\begin{equation}\label{eq:weightedYshell}
 \sqrt n\int H\,\1_{\{Y_n-v\in J\}}\dd\muG
 =\frac{|J|\muG(H)}{\sigG}
    \phi\!\left(\frac{v-n\hG}{\sigG\sqrt n}\right)+o_{H,J}(1).
\end{equation}
Either endpoint of $J$ may be included or excluded.
\end{proposition}

\begin{proof}
\textit{The moment identity and spectral decomposition.}
We use Vall\'ee's two-variable operator \(G_{2,-2t}\) and the
moment identity \cite[Proposition~1(ii), (15)]{Vallee1997}
with \(s=2t\). To allow Lipschitz weights \(H\) in \eqref{eq:weightedYshell},
we work on \(\mathcal B_2=\Lip([0,1]^2;\C)\) with the sum of the
supremum norm and the Lipschitz seminorm. Put
\[
 (\mathcal L_t F)(u,v)=\sum_{a\ge1}
     (a+u)^{-2}(a+v)^{2t}F(h_a(u),h_a(v)).
\]
The \(j\)th derivative in \(t\) introduces a factor
\((2\log(a+v))^j\). As in the proof of \cref{prop:variance},
the branch norms are locally uniformly summable for \(\Re t<1/2\),
so \(\mathcal L_t\) is analytic in operator norm there.

For a word \(w\) of length \(n\), put \(q=q_n(w)\), \(q'=q_{n-1}(w)\).
The corresponding weight in \(\mathcal L_t^n\) is
\[
 |h_w'(u)|\,|h_w'(v)|^{-t}=(q+q'u)^{-2}(q+q'v)^{2t}.
\]
At \(v=0\) the second factor is \(q^{2t}=e^{tY_n}\) on \(I_w\).
The first is the Jacobian of the map \(x=h_w(u)\) from \((0,1)\)
onto \(J_w\). Thus for \(\widetilde H(u,v)=\rho_{\mathrm G}(u)H(u)\),
summing the integrals over \(J_w\) gives
\[
 \int H e^{tY_n}\dd\muG=\int_0^1(\mathcal L_t^n\widetilde H)(u,0)\dd u .
\]

Let \((F_j)\) be the Fibonacci sequence with \(F_1=F_2=1\).
Since \(q\ge F_{n+1}\), we have
\(\Lip(h_w)\le q^{-2}\le\delta_n:=F_{n+1}^{-2}\).
Since \(q'\le q\) and \(\sum_{|w|=n}q_w^{-2}\le2\sum_{|w|=n}|J_w|=2\),
the branch formula gives, for real \(t\),
\[
 \|\mathcal L_{it}^n F\|_\infty\le2\|F\|_\infty,\qquad
 \Lip(\mathcal L_{it}^n F)
 \le C(1+|t|)\|F\|_\infty+C\delta_n\Lip(F).
\]
If \(F\) vanishes on the diagonal, then
\(\|\mathcal L_{it}^n F\|_\infty\le2\delta_n\Lip(F)\), since
\(|h_w(u)-h_w(v)|\le\delta_n\). Applying both estimates again gives
\[
 \|\mathcal L_{it}^{2n}F\|_{\mathcal B_2}
 \le C_t\bigl(\|\mathcal L_{it}^nF\|_\infty
       +\delta_n\Lip(\mathcal L_{it}^nF)\bigr)
 \le C'_t\delta_n\|F\|_{\mathcal B_2}.
\]
One further iterate gives exponential decay for odd powers as well.
At \(t=0\) write \(F(u,v)=F(u,u)+[F(u,v)-F(u,u)]\).
The functions of \(u\) alone form an invariant complement to the
functions vanishing on the diagonal. On this complement
\(\mathcal L_0\) is conjugate to \(\PP\) by multiplication by
\(\rho_{\mathrm G}\). Thus \cref{lem:gap} gives a simple eigenvalue \(1\)
and a spectral gap.

Restriction to the diagonal intertwines \(\mathcal L_t\) with
\(L_{1-t}\). For small \(t\), the perturbed eigenfunction of
\(\mathcal L_t\) still has nonzero restriction by continuity.
Its eigenvalue is therefore the unique eigenvalue of \(L_{1-t}\)
near \(1\), namely \(e^{\pressure(1-t)}=e^{t\hG}\lambda(t)\)
by the proof of \cref{prop:variance}. On a small complex disk
about zero, the spectral projection \(\Pi_t^{(2)}\) and the resolvent
bound on a circle enclosing the rest of the spectrum give
\begin{equation}\label{eq:uniformspectralremainder}
 \mathcal L_t^n=e^{n\pressure(1-t)}\Pi_t^{(2)}+\mathcal R_n(t),\qquad
 \|\mathcal R_n(t)\|_{\mathcal B_2\to\mathcal B_2}\le C\rho^n,
 \qquad 0<\rho<1 .
\end{equation}
Shrink the disk so that \(\inf_t|e^{\pressure(1-t)}|>\rho\).
Integrating at \(v=0\) gives
\begin{equation}\label{eq:denominatormoment}
 \begin{aligned}
 \int H e^{tY_n}\dd\muG
 &=e^{n\pressure(1-t)}A_H(t)+r_{n,H}(t),\\
 A_H(t)&=\int_0^1(\Pi_t^{(2)}\widetilde H)(u,0)\dd u .
 \end{aligned}
\end{equation}
Both \(A_H\) and \(r_{n,H}\) are analytic. At \(t=0\), the action on
functions of \(u\) gives \(A_H(0)=\muG(H)\), the full mass on the
left of \eqref{eq:denominatormoment}. Hence \(r_{n,H}(0)=0\), and
Cauchy's estimate gives \(r_{n,H}(t)=O_H(\rho^n|t|)\) on a smaller disk.

\smallskip\noindent\textit{The mean of the log denominator.}
To compute the constant term in \(\E_{\muG}Y_n-n\hG\), take \(H=1\)
in \eqref{eq:denominatormoment} and differentiate at zero. Writing
\(A_{\mathbf 1}\) for the amplitude at the constant weight gives
\(\E_{\muG}Y_n=n\hG+A_{\mathbf 1}'(0)+O(\rho^n)\).
For fixed digits the recurrence in \eqref{eq:naturalmap}, started
at \(y_0=0\), gives \(q_{n-1}/q_n\) at time \(n\).
For the same digits, the stationary backward coordinate \(y_n\)
differs from this ratio by at most \(\delta_n\), the Lipschitz bound
for the inverse branch of the reversed word. With \(x_n=T^nx_0\),
replacing \(q_{n-1}/q_n\) by \(y_n\) in
\(2\log(1+x_n q_{n-1}/q_n)\) changes the expression by at most
\(2\delta_n\). By \eqref{eq:derivative-denominator} and stationarity
of \((x_n,y_n)\) under \eqref{eq:naturalmeasure}, we therefore obtain
\begin{align*}
 n\hG-\E_{\muG}Y_n
 &=\int 2\log(1+xy)\dd\muh(x,y)+O(\delta_n)\\
 &=\frac2{\log2}\int_0^1\left(\frac1{1+y}
       -\frac{\log(1+y)}{y(1+y)}\right)\dd y+O(\delta_n)\\
 &=2+\log2-\hG+O(\delta_n).
\end{align*}
Here we split \(1/(y(1+y))=1/y-1/(1+y)\) and used
\(\int_0^1\log(1+y)\dd y/y=\pi^2/12\). Comparing the two expressions
for the mean gives \(A_{\mathbf 1}'(0)=-b\).

\smallskip\noindent\textit{Nonzero frequencies.}
For each real \(t\ne0\), the Lipschitz estimates above bound the powers
of \(\mathcal L_{it}\) uniformly in \(n\), so its spectral radius is at
most one. Piecewise affine interpolation \(I_\epsilon\) on a triangulated
square mesh of width \(\epsilon\) has finite rank, uniformly bounded
operator norm on \(\mathcal B_2\) and supremum norm error
\(O(\epsilon\Lip(F))\). Thus
\[
 \|\mathcal L_{it}^n(I-I_\epsilon)\|_{\mathcal B_2\to\mathcal B_2}
 \le C(1+|t|)\epsilon+C\delta_n .
\]
Letting \(\epsilon\to0\) bounds the essential norm of the \(n\)th
power by \(C\delta_n\). Taking \(n\)th roots shows that the essential
spectral radius is at most \(\varphi^{-2}<1\). If the spectral radius
were one, there would therefore be an eigenvalue on the unit circle.

Suppose \(\mathcal L_{it}F=\xi F\) with \(F\ne0\) and \(|\xi|=1\).
Exponential decay on functions vanishing on the diagonal implies that
\(F(u,u)=\rho_{\mathrm G}(u)f(u)\) with \(f\not\equiv0\).
The diagonal equation gives \(|f|\le\PP|f|\). Invariance and full support
of $\muG$ imply equality everywhere, and \cref{lem:gap} makes $|f|$
a positive constant. Since every branch weight in \eqref{eq:PF}
is positive, equality in the triangle inequality gives
\((a+u)^{2it}f(h_a(u))=\xi f(u)\) for every \(a\) and \(u\).
At the fixed point of \(h_a\) we can cancel \(f(u)\), obtaining
\[
 e^{2it\log((a+\sqrt{a^2+4})/2)}=\xi\qquad(a\ge1).
\]
The successive logarithmic differences are positive and tend to zero,
so they cannot all lie in $(\pi/t)\Z$. Thus the spectral radius is less
than one. By continuity, some power has norm bounded by a constant
less than one throughout a neighborhood of \(t\). A finite cover of
\(\epsilon\le |t|\le M\) now gives uniform exponential decay for
\(0<\epsilon<M<\infty\).

\smallskip\noindent\textit{Fourier inversion.}
For \(\muG(H)>0\), put \(c_H=A_H'(0)/(\sigG\muG(H))\).
To expand the characteristic function of \(Z_n\) under \(\mu_H\),
set \(t=i\xi\), where \(\xi=v/(\sigG\sqrt n)\), in
\eqref{eq:denominatormoment} and multiply by \(e^{-tn\hG}/\muG(H)\).
The first two terms are
\[
 e^{-v^2/2}\left[1+n^{-1/2}
 \left(c_H iv+\frac{\kappa_3}{6\sigG^3}(iv)^3\right)\right].
\]
For \(|v|\le n^{1/12}\), Taylor expansion of \(A_H\) and the pressure
bounds the error by
\(O_H(n^{-1}(v^2+v^4+v^6)e^{-v^2/4}+\rho^n|v|/\sqrt n)\).
For \(n^{1/12}<|v|\le\epsilon\sqrt n\) with \(\epsilon\) small, the
positive variance gives a bound \(O_H(e^{-c v^2}+\rho^n)\) for some
\(c>0\). For \(\epsilon\sqrt n\le|v|\le M\sqrt n\) we have
\(\epsilon/\sigG\le|\xi|\le M/\sigG\), so the error decays exponentially
in \(n\). In the first range the factor \(|v|\) in the remainder
cancels the singularity at zero. Thus for each fixed \(M\) the integral
of the absolute error divided by \(|v|\) over \(|v|\le M\sqrt n\)
is \(o_H(n^{-1/2})\).

The displayed approximation is the Fourier transform of the signed
measure with density
\[
 \phi(x)\left[1+\frac1{\sqrt n}
 \left(c_H x+\frac{\kappa_3}{6\sigG^3}(x^3-3x)\right)\right].
\]
Its cumulative function has bounded variation, limits \(0\) and \(1\)
at \(-\infty\) and \(+\infty\), and a derivative bounded uniformly in
\(n\) for fixed \(H\). Thus Esseen's smoothing inequality
\cite[Chapter~II, Theorem~2a, p.~32]{Esseen1945} adds
\(O_H(1/(M\sqrt n))\) to the error bound. Integrating the density
and letting first \(n\) and then \(M\) tend to infinity gives,
uniformly in \(x\),
\[
 \mu_H\{Z_n\le x\}=\Phi(x)+\frac{\phi(x)}{\sqrt n}
 \left(-c_H+\frac{\kappa_3}{6\sigG^3}(1-x^2)\right)+o_H(n^{-1/2}).
\]
For \(H=1\), \(c_1=-b/\sigG\), proving \eqref{eq:edgeY}. At \(x=1\)
only the bias term remains. Boundedness of the correction gives
\eqref{eq:denominatorBE} and \eqref{eq:denominatorCLT}, including
convergence under \(\mu_H\).

\smallskip\noindent\textit{The weighted local limit.}
Let \(l\le r\) be the endpoints of \(J\) and put
\(z=(v-n\hG)/(\sigG\sqrt n)\). Take the increment of the distribution
function from \(z+l/(\sigG\sqrt n)\) to \(z+r/(\sigG\sqrt n)\).
Since \(\phi'\) is bounded, the normal increment is
\(|J|\phi(z)/(\sigG\sqrt n)+O_J(n^{-1})\), uniformly in \(v\).
The first-order corrections differ by \(O_{H,J}(n^{-1})\), since
the product of \(\phi\) and the correction polynomial has bounded derivative.
Multiplication by \(\sqrt n\,\muG(H)\) gives \eqref{eq:weightedYshell}.
Each jump is at most twice the uniform error in the continuous
approximation, hence \(o_H(n^{-1/2})\). This allows either endpoint
convention. If \(\muG(H)=0\), both sides vanish.
\end{proof}

For \(H(x)=(1+x)\log2\) we have \(H\dd\muG=\dd x\).
Taking \(J=2I\) and \(v=2u\) in \eqref{eq:weightedYshell} gives,
for each fixed bounded interval \(I\) and uniformly in \(u\in\R\),
\[
 \sqrt n\,\bigl|\{x\in(0,1):\log q_n(x)-u\in I\}\bigr|
 =\frac{2|I|}{\sigG}\,
    \phi\!\left(\frac{2u-n\hG}{\sigG\sqrt n}\right)+o_I(1).
\]

\begin{lemma}[Forward and reversed convergents in a denominator shell]
\label[lemma]{lem:centralendpoints}
For a word \(w\) of length \(n\), put \(r_w=p_n/q_n\),
\(v_w=q_{n-1}/q_n\), \(Y_w=2\log q_n\), and \(g_w=\muG(J_w)\).
Thus \(r_w=[0;w]\) and \(v_w=[0;\overleftarrow w]\).
Let \(H,G\in C([0,1])\) and let \(J\subset\R\) be a fixed bounded
interval. As \(n\to\infty\), uniformly in \(A\in\R\),
\[
 \sqrt n\sum_{|w|=n}g_w H(r_w)G(v_w)\1_{\{Y_w-A\in J\}}
 =\frac{|J|}{\sigG}\phi\!\left(\frac{A-n\hG}{\sigG\sqrt n}\right)
           \muG(H)\muG(G)+o_{H,G,J}(1).
\]
Either endpoint of \(J\) may be included or excluded.
\end{lemma}

\Needspace{7\baselineskip}
\begin{proof}
First let \(H\) be nonnegative and Lipschitz with \(\muG(H)>0\).
For fixed \(a\in[0,1]\), evaluate the operator of
\cref{cor:denominatorCLT} at \((a,0)\) with
\(F(u,v)=(\rho_{\mathrm G}H)(v)\). The second coordinate evaluates
\(\rho_{\mathrm G}H\) at \(h_w(0)=r_w\), while the first contributes
the factor \((1+a v_w)^{-2}\) through the Jacobian. Thus
\[
 D_n(t):=(\mathcal L_t^n F)(a,0)
   =\sum_{|w|=n} d_w(a)e^{tY_w},\qquad
 d_w(a)=\frac{q_n^{-2}\rho_{\mathrm G}(r_w)H(r_w)}{(1+a v_w)^2}.
\]
Put \(C(t)=(\Pi_t^{(2)}F)(a,0)\).
The difference \(F(u,v)-(\rho_{\mathrm G}H)(u)\) vanishes on the
diagonal. Since \(\mathcal L_0\) acts on functions of \(u\) by
the transfer operator relative to Lebesgue measure, we obtain
\(C(0)=\rho_{\mathrm G}(a)\muG(H)>0\).

On the disk chosen after \eqref{eq:uniformspectralremainder}, we have
\[
 B_n(t):=e^{-n\pressure(1-t)}D_n(t)=C(t)+O_{H,a}(\theta^n),
 \qquad 0<\theta<1.
\]
In particular, \(D_n(0)=B_n(0)\to C(0)\).
For large \(n\), normalize the weights by \(D_n(0)\). Since the two
ratios below agree at zero, Cauchy's estimate gives, on a smaller disk,
\[
 \frac{B_n(t)}{B_n(0)}=\frac{C(t)}{C(0)}+O_{H,a}(\theta^n|t|).
\]
For small real \(\xi\), the pressure expansion gives
\(|e^{\pressure(1-i\xi)}|\le1\), so restoring the exponential factor
preserves the error bound. Away from zero on compact frequency
intervals, \(D_n(i\xi)\) decays exponentially by boundedness of point
evaluation. The inversion and interval argument in the proof of
\cref{cor:denominatorCLT} therefore applies to the weights
\(d_w(a)/D_n(0)\), with \(c_H\) replaced by \(C'(0)/(\sigG C(0))\).
Restoring the mass \(D_n(0)\to C(0)\) gives, uniformly in \(A\),
\[
 \sqrt n\sum_{\substack{|w|=n\\Y_w-A\in J}}d_w(a)
 =\frac{|J|C(0)}{\sigG}
      \phi\!\left(\frac{A-n\hG}{\sigG\sqrt n}\right)+o_{H,a,J}(1).
\]
At most \(2Q\) words have \(q_n=Q\), since each reduced fraction has
at most two finite expansions. For these words \(d_w(a)\ll_H Q^{-2}\).
Since \(Q\ge F_{n+1}\), either endpoint of \(J\) contributes
\(O_H(\sqrt n/F_{n+1})=o(1)\) to the scaled sum, uniformly in \(A\).

The cylinder has length \(q_n^{-2}/(1+v_w)\) and endpoint \(r_w\).
Since \(\rho_{\mathrm G}\) is positive and Lipschitz,
\[
 g_w=\frac{q_n^{-2}\rho_{\mathrm G}(r_w)}{1+v_w}(1+O(q_n^{-2})).
\]
Hence \(g_w H(r_w)G_a(v_w)=d_w(a)(1+O(F_{n+1}^{-2}))\), where
\[
 G_a(v)=\frac{1+v}{(1+a v)^2},\qquad
 \muG(G_a)=\frac1{\log2}\int_0^1\frac{\dd v}{(1+a v)^2}=\rho_{\mathrm G}(a).
\]
The interval formula for \(d_w(a)\) thus proves the assertion for \(G=G_a\).
The closed linear span of the \(G_a\), \(0\le a\le1\), contains
every \((1+v)v^k\). Indeed, the \(k\)th right derivative at \(a=0\)
equals \((-1)^k(k+1)!(1+v)v^k\) in the uniform norm and is a limit
of finite differences. Polynomial approximation of \(G(v)/(1+v)\)
therefore gives all continuous \(G\). The bound \eqref{eq:weightedYshell}
with \(H=1\) controls the scaled mass of the interval uniformly in \(A\).
This bound justifies uniform approximation first in \(G\), then
in \(H\), since every real continuous \(H\) is a uniform limit of
differences of nonnegative Lipschitz functions. Complex weights
follow by linearity.
\end{proof}

\Needspace{14\baselineskip}
\begin{lemma}[Tail bounds and moderate deviations for \(2\log q_n\)]
\label[lemma]{lem:denominatormoderate}
Put $Y_n=2\log q_n$. There are constants $\eta>0$ and $n_0$ such that,
uniformly for $n\ge n_0$, $0\le x\le\eta n$, and either sign,
\begin{equation}
 \log\muG\{\pm(Y_n-n\hG)>x\}
 =-\frac{x^2}{2\sigG^2n}
       +O\!\left(\frac{x^3}{n^2}+\frac{x}{\sqrt n}+1\right).
 \label{eq:denominatormoderate}
\end{equation}
The same estimate holds with $\ge$ in place of $>$.
Consequently, whenever $x_n/\sqrt n\to\infty$ and $x_n/n\to0$,
\begin{equation}
 \log\muG\{\pm(Y_n-n\hG)>x_n\}
 =-\left(\frac1{2\sigG^2}+o(1)\right)\frac{x_n^2}{n}.
 \label{eq:denominatorMDP}
\end{equation}
\end{lemma}
\begin{proof}
Fix \(s\in\{-1,1\}\). Write \(X_n=s(Y_n-n\hG)\),
\(M_n(t)=\E_{\muG}e^{tX_n}\) and
\[
 \Lambda(t)=\pressure(1-st)-st\hG
        =\frac{\sigG^2 t^2}{2}+O(t^3),\qquad A(t)=A_{\mathbf 1}(st).
\]
On a small complex disk about zero, \(|A(t)|\ge1/2\) and
\(\inf_t|e^{\pressure(1-st)}|>\rho\). Thus \eqref{eq:denominatormoment} gives
\[
 M_n(t)=e^{n\Lambda(t)}A(t)(1+O(\theta^n)),\qquad 0<\theta<1,
\]
with analytic relative error. For large \(n\) this error has modulus
less than \(1/2\). Taking the analytic logarithms of \(M_n\) and
\(A\) that vanish at zero and using Cauchy's estimates on a smaller
disk gives
\begin{equation}
 \frac{\mathrm d^j}{\mathrm dt^j}\log M_n(t)
   =n\Lambda^{(j)}(t)+(\log A)^{(j)}(t)+O(\theta^n),
 \qquad j=0,1,2.
 \label{eq:tiltedcumulants}
\end{equation}

On a small real interval about zero, \(\Lambda''\ge\sigG^2/2\).
Choose \(\eta>0\) so that the range of \(\Lambda'\) on this interval
contains \([0,2\eta]\). Define the local Legendre transform by
\(J(u)=tu-\Lambda(t)\) with \(\Lambda'(t)=u\). Then
\(J'(u)=t=O(u)\) and \(J(u)=u^2/(2\sigG^2)+O(u^3)\) near zero.
For \(0\le x\le\eta n\), choose \(t_0\ge0\) with
\(\Lambda'(t_0)=x/n\). Markov's inequality applied to \(e^{t_0 X_n}\) gives
\[
 \log\muG\{X_n\ge x\}\le-nJ(x/n)+O(1).
\]
For the lower bound, use the tilted probability
\(\dd\Prb_t=e^{tX_n}\dd\muG/M_n(t)\). By \eqref{eq:tiltedcumulants},
the mean of \(X_n\) is \(n\Lambda'(t)+O(1)\) and the variance is at
most \(Cn\), uniformly on this interval. Fix \(B>0\) with
\(4C/B^2<1/2\) and put \(q=x+B\sqrt n\). For all sufficiently large
\(n\), \(q/n\le2\eta\), so we can choose \(t>0\) with
\(\Lambda'(t)=q/n\). The tilted mean then differs from \(q\) by at
most \(B\sqrt n/2\). Chebyshev's inequality gives
\[
 \Prb_t\{x<X_n<x+2B\sqrt n\}\ge\frac12.
\]
Returning to \(\muG\) yields
\begin{align*}
 \log\muG\{X_n>x\}
 &\ge\log M_n(t)-t(x+2B\sqrt n)-\log2\\
 &\ge-nJ(q/n)-Bt\sqrt n-O(1)\\
 &\ge-nJ(x/n)-C\left(1+\frac{x}{\sqrt n}\right).
\end{align*}
Indeed, by convexity,
\(0\le n[J(q/n)-J(x/n)]\le B\sqrt n\,J'(q/n)=B\sqrt n\,t\),
and \(t=O(q/n)\).
The upper bound for \(\{X_n\ge x\}\) and the lower bound for
\(\{X_n>x\}\), together with the Taylor expansion of \(J\), give
\eqref{eq:denominatormoderate} for both threshold conventions.
Dividing the error by \(x_n^2/n\) gives
\(O(x_n/n+\sqrt n/x_n+n/x_n^2)=o(1)\), proving
\eqref{eq:denominatorMDP}.
\end{proof}

\Needspace{12\baselineskip}
\subsection{Bounds for the pressure derivatives}\label[appendix]{app:pressurebounds}
For \(H=1\) in \eqref{eq:denominatormoment}, the argument giving
\eqref{eq:tiltedcumulants} also applies to the third derivative.
Taking the positive sign there shows that the variance and third
cumulant of \(Y_n\), each divided by \(n\), tend to \(\sigG^2\)
and \(\kappa_3=-\pressure'''(1)\), respectively.

Write \(\lambda_{\rm G}(s)=e^{\pressure(s)}\) for the leading Gauss
eigenvalue near \(s=1\). The eigenvalue of the centered operator is
\(\lambda(t)=e^{-t\hG}\lambda_{\rm G}(1-t)\). Flajolet and Vall\'ee
\cite[p.~76]{FlajoletVallee2000} computed
$\lambda_{\rm G}''(1)=9.0803731646\ldots$. Since $\lambda_{\rm G}(1)=1$
and $\lambda_{\rm G}'(1)=-\hG$, this gives
$\sigG^2=\pressure''(1)=\lambda_{\rm G}''(1)-\hG^2\simeq3.44858815$.
Lhote \cite[\S\S1.5 and~4.2]{Lhote2004} gives an algorithm for
computing Hensley's constant, the leading coefficient in
the variance of the number of steps of the Euclidean algorithm.

The independent bounds below give \(k_{\mathrm G}>0\),
\(d_{\mathrm G}>0\) and \(t_{\mathrm G}>0.98\) for the comparisons
in \eqref{eq:prescribedsharpness}.

\begin{lemma}[Pressure bounds]\label[lemma]{lem:pressurebounds}
Let \(\kappa_3=-\pressure'''(1)\) and \(b=2+\log 2-\hG\). Then
\[
 3.445<\sigG^2<3.452,\qquad 13.8<\kappa_3<14.5.
\]
In particular \(0<\hG\kappa_3<3\sigG^4\) and
\(b+\kappa_3/(6\sigG^2)>0.98\).
\end{lemma}

\begin{proof}
Write \(h=\hG\) and \(\mu=\muG\). For digit \(a\) and \(0\le x\le1\),
put
\[
 y=(a+x)^{-1},\qquad p_a=\frac{1+x}{(a+x)(a+1+x)},\qquad
 g_a=2\log(a+x)-h .
\]
We normalize \(v_t\) from the proof of \cref{prop:variance} at \(x=0\)
so that its \(t\)-derivatives vanish there, as do their approximations. Put
\[
 P_j f(x)=\left.\partial_t^j(Q_tf)(x)\right|_{t=0}
   =\sum_{a\ge1}p_a g_a^j f(y),\qquad
 \widetilde v_t=\frac{v_t}{v_t(0)}.
\]
Write \(u_j=\left.\partial_t^j\widetilde v_t\right|_{t=0}\) for \(j=1,2\).
Then \(u_j(0)=0\) and \(u_1=u-u(0)\), with \(u\) as in
\eqref{eq:poissonsolution}. The first three derivatives of
\(\lambda(t)=\exp(\pressure(1-t)-th)\) at zero are
\(0,\sigG^2,\kappa_3\). Differentiating the eigenfunction equation
and using invariance of \(\mu\) gives
\begin{align*}
 (I-\PP)u_1&=P_1 1,\\
 (I-\PP)u_2&=P_2 1+2P_1u_1-\sigG^2,\\
 \kappa_3&=\mu(P_3 1+3P_2u_1+3P_1u_2-3\sigG^2u_1).
\end{align*}
The last term is needed because \(\mu(u_1)\) need not vanish under
the normalization \(\widetilde v_t(0)=1\).

\paragraph{Stability under polynomial approximation.}
Let \(e(0)=0\) and \(E=\Lip(e)\). We claim that
\[
 \|P_j e\|_\infty\le h^j E\quad(j=1,2),\qquad
 \Lip(P_1 e)\le(2h+2)E .
\]
Indeed, \(|e(y)|\le yE\) and, for \(j=1,2\),
\(|g_a|^jy\le\max_{z\ge0}|2z-h|^je^{-z}
=\max\{h^j,(2j)^je^{-h/2-j}\}=h^j\).
For the second bound each summand \(p_a g_a e(y)\) is absolutely
continuous. Since \(y\le(1+x)^{-1}\),
\(\ell_a=p_a'/p_a=(1+x)^{-1}-y-y/(1+y)\) satisfies \(|\ell_a|\le1\).
Using \(y'=-y^2\) and \(g_a'=2y\) gives
\[
 |(p_a g_a e(y))'|\le p_a\bigl(|g_a|y+2y^2+|g_a|y^2\bigr)E
                    \le p_a(2h+2)E
\]
almost everywhere. Integrating over an interval and summing over \(a\)
gives the Lipschitz estimate because \(\sum_a p_a=1\).

\Needspace{14\baselineskip}
Take \(\nu_*=3448588/10^6\) and \(\tau_*=14159887/10^6\) as trial
values for \(\sigG^2\) and \(\kappa_3\). We approximate \(u_1,u_2\)
by \(U,V\). The term \(\PP W-W\) controls the third residual pointwise
and integrates to zero. The three polynomials have zero constant term
and coefficients of degree \(j\) given by
\begin{equation}\label{eq:pressure-trial-coefficients}
\begin{array}{r r r r}
\toprule
j & 10^8 U_j & 10^8 V_j & 10^8 W_j \\ \midrule
1&159328424&63419350&190736065\\
2&-59154860&194479400&112860219\\
3&27638902&-138978809&186899946\\
4&-13754561&84288773&-211548177\\
5&6734541&-46311952&152270753\\
6&-2893233&21319833&-80915529\\
7&897758&-6886811&28289463\\
8&-140060&1099624&-4723514\\ \bottomrule
\end{array}
\end{equation}
Form the residuals
\begin{align*}
 R_1&=P_1 1+\PP U-U,\\
 R_2&=P_2 1+2P_1U+\PP V-V-\nu_*,\\
 R_3&=P_3 1+3P_2U+3P_1V+\PP W-W-3\nu_*U-\tau_* .
\end{align*}
Set \(e_1=\Lip(u_1-U)\), \(e_2=\Lip(u_2-V)\), and
\(\Delta=|\sigG^2-\nu_*|\). Both \(u_1-U\) and \(u_2-V\) vanish at zero.
Subtracting the residual identities from the equations for \(u_1,u_2\)
and applying \eqref{eq:lipcontraction} gives the first two inequalities
below, with \(0.19=1-0.81\). Integrating \(R_2,R_3\) against \(\mu\)
gives the last two. For the final bound we use
\[
 \sigG^2u_1-\nu_*U=\sigG^2(u_1-U)+(\sigG^2-\nu_*)U,\qquad
 \sigG^2\le\nu_*+\Delta .
\]
\begin{equation}\label{eq:pressure-stability}
\begin{aligned}
 .19 e_1&\le \|R_1'\|_\infty,\\
 .19 e_2&\le \|R_2'\|_\infty+2(2h+2)e_1,\\
 \Delta&\le \|R_2\|_\infty+2he_1,\\
 |\kappa_3-\tau_*|&\le
 \|R_3\|_\infty+3(h^2+\nu_*+\Delta)e_1
             +3he_2+3\Delta\|U\|_\infty .
\end{aligned}
\end{equation}

\paragraph{Interval bounds at the Chebyshev nodes.}
At the nodes \(x_k=(1+\cos((2k+1)\pi/128))/2\), \(0\le k<64\),
interval arithmetic with outward rounding gives
\begin{equation}\label{eq:pressure-node-residuals}
\begin{array}{@{}c|cccc@{}}
 F&R_1'&R_2&R_2'&R_3\\ \hline
 \max_{0\le k<64}|F(x_k)|\le{}&5.56\cdot10^{-7}&7.84\cdot10^{-6}
                     &7.84\cdot10^{-6}&2.08\cdot10^{-4}.
\end{array}
\end{equation}
At each node \(x=x_k\), partition the digits \(1\le a<2^{51}\)
into blocks. Use consecutive integers as endpoints from \(1\) to
\(8192\). For \(8192\le a<2^{51}\) take
\(b'=\min(2^{51},a+\lfloor a/1024\rfloor)\) as the next endpoint
after \(a\). For a digit \(m\) in one of the resulting 35,242 blocks
\([a,b')\), write \(y=(m+x)^{-1}\) and \(g=-2\log y-h\).
After factoring out \(p_m\), the summands for \(R_1',R_2,R_2',R_3\)
are, respectively,
\begin{align*}
 D_1&=\ell_m(g+U(y))+2y-y^2U'(y),\\
 F_2&=g^2+2gU(y)+V(y),\\
 D_2&=\ell_m F_2+4y(g+U(y))-y^2(2gU'(y)+V'(y)),\\
 F_3&=g^3+3g^2U(y)+3gV(y)+W(y).
\end{align*}
Enclose each expression over the block using
\(y\in[(b'-1+x)^{-1},(a+x)^{-1}]\) and
\(\ell_m=(1+x)^{-1}-y-y/(1+y)\).
Since \(p_m>0\), multiplying each interval by
\[
 \sum_{a\le m<b'}p_m=\frac{(1+x)(b'-a)}{(a+x)(b'+x)}
\]
encloses the corresponding block sum. Add these intervals over all
blocks for each quantity and subtract \(U'(x)\), \(V(x)+\nu_*\),
\(V'(x)\), and \(W(x)+3\nu_*U(x)+\tau_*\), respectively.
\par
For \(a\ge2^{51}\), we have \(p_a\le2/a^2\), \(|\ell_a|\le1\) and
\(y\le2^{-51}\). At such \(y\) the three polynomials have absolute
value below one and their derivatives are bounded by \(360\).
Thus each omitted digit contributes at most \(12(2\log a+12)^3/a^2\)
in absolute value. The integral of this decreasing bound from
\(2^{51}-1\) to infinity is less than \(10^{-8}\).
Enlarge each interval by \(10^{-8}\) at both ends and take the
larger absolute value of its endpoints.

For the node and logarithm evaluations, Machin's identity and the
series for \(\operatorname{atanh}\) give
\[
\begin{aligned}
10^{18}\pi&\in[3141592653589793238,3141592653589793239],\\
10^{18}\log 2&\in[693147180559945309,693147180559945310].
\end{aligned}
\]
Since the term of degree \(51\) vanishes, the degree-\(50\)
Maclaurin polynomial for cosine has error at most
\(\pi^{52}/52!<10^{-36}\) on \([0,\pi]\).
For each logarithm, reduce the argument by powers of two to
\(z\in[1,2]\) and put \(v=(z-1)/(z+1)\le1/3\). Then
\[
 0\le\log z-2v\sum_{j=0}^{15}\frac{v^{2j}}{2j+1}
 \le\frac{2v^{33}}{33(1-v^2)}<2\cdot10^{-17}.
\]
Evaluate the trial polynomials and their derivatives by Horner's rule.

\paragraph{Bounds between nodes.}
On the Bernstein ellipse of parameter \(2\) for \([0,1]\),
\(\Re x\ge-1/8\), \(|x|\le9/8\) and \(|y|\le8/7\). Thus
\(|p_a|\le3/a^2\), \(|\ell_a|\le 16/7+8/15<3\), and the principal logarithm gives
\(|g_a|\le12+2\log a\). Each polynomial has absolute value less than
\(60\) and its derivative has absolute value less than \(360\) at \(x\)
or \(y\). Local uniform convergence on \(\Re x>-1\) makes the four
functions in \eqref{eq:pressure-node-residuals} holomorphic near the
closed ellipse. For \(0\le j\le3\), the integral test gives
\[
 \sum_{a\ge1}\frac{(12+2\log a)^j}{a^2}
 \le S_j:=12^j+\sum_{k=0}^j\binom jk 12^{j-k}2^k k!.
\]
These estimates bound all four functions by \(10^8\) on the ellipse.
For instance, \(|R_3|\) is at most
\(3(S_3+180S_2+180S_1+60S_0)+60+180\nu_*+\tau_*<215000\).

The Laurent coefficient formula bounds the \(m\)th Chebyshev coefficient
by \(2\cdot10^8\,2^{-m}\). Thus the degree-\(63\) partial sum \(S\) satisfies
\(\|F-S\|_\infty\le4\cdot10^8\,2^{-64}\). The interpolation operator
\(I_{63}\) has norm at most \(128\), since each of the 64 discrete cosine
coefficients is bounded by \(2\max_k|F(x_k)|\). As \(I_{63}S=S\),
\(\|F-I_{63}F\|_\infty\le(1+128)\|F-S\|_\infty\), so
\[
 \|F\|_\infty\le128\max_k|F(x_k)|
                  +129\cdot4\cdot10^8\,2^{-64}
              <128\max_k|F(x_k)|+10^{-8}.
\]
Combining this estimate with \eqref{eq:pressure-node-residuals}
bounds the residuals and derivatives in \eqref{eq:pressure-stability}.
The coefficients in \eqref{eq:pressure-trial-coefficients} give
\(\|U\|_\infty\le\sum_{j=1}^8|U_j|<2.71\). Hence
\(e_1<0.000375\), \(e_2<0.032\), \(\Delta<0.0028\), and
\(|\kappa_3-\tau_*|<0.29\). Substitution of \(\nu_*,\tau_*\) yields the
claimed enclosures. Since \(h\cdot14.5<3(3.445)^2\) and
\(b+13.8/(6\cdot3.452)>0.98\), we obtain \(0<h\kappa_3<3\sigG^4\)
and \(b+\kappa_3/(6\sigG^2)>0.98\).
\end{proof}

\section{Bounds for the lattice coefficients}\label[appendix]{app:pyramidpositive}

For both ensembles, \cref{lem:pyramidpositive,lem:pyramidupper} give
\(0<B_\eta<0.98\), while \cref{lem:pressurebounds} gives
\(t_{\mathrm G}>0.98\). Thus the coefficient \(B_\eta\) in
\eqref{eq:localsignedprofile} and the difference \(t_{\mathrm G}-B_\eta\)
in \eqref{eq:centralsharpness} are both positive.

Put \(z=\zeta(3)\), \(V=t/\eta\) and \(h=(3V)^{1/3}\).
Here \(t\) is the mean count and \(V\) is the volume.
Let \(\Lambda\) have distribution \(m_3\) as in
\cref{sec:latticecoefficient}. The map
\((x,s,y)\mapsto(s,y-s/2,x-s/2)\) has determinant one and takes
the reference pyramid \(\mathcal P_V\) to
\[
 C_V=\{(s,\xi,\upsilon):0<s<h,\ |\xi|,|\upsilon|<s/2\}.
\]
By invariance of \(m_3\), we may realize both counts on the same
random lattice in \(C_V\). At fixed volume \(V\), put
\(\mathcal S_V=\Lambda_{\mathrm{prim}}\cap C_V\) and
\(K_V=\#\mathcal S_V\). Then
\[
 N_1(V)=\#(\Lambda\cap C_V),\qquad N_{1/z}(V/z)=K_V .
\]
If \(ju\in C_V\) for a primitive lattice vector \(u\) and an integer
\(j\ge1\), then \(u\in C_V\). Hence the two counts vanish on the
same event, whose probability is
\[
 p_0(V):=\Prb(K_V=0)=\Prb(N_1(V)=0)=\Prb(N_{1/z}(V/z)=0).
\]
\Cref{rem:fareyvacancy} gives the Farey interpretation of \(p_0(V)\).

The expected relative shortfall \(f_\eta(t)\) is at least
\(p_0(t/\eta)\), with equality for \(0<t\le1\).
Thus \eqref{eq:pyramidfunctional} and \eqref{eq:signedprofileconstant} give
\[
 B_\eta=\log\frac{3}{2\eta}
 +\int_0^1\frac{p_0(t/\eta)-1}{t}\dd t
 +\int_1^\infty\frac{f_\eta(t)}{t}\dd t .
\]
For small volumes we estimate \(p_0\) by counting primitive vectors
in planes. The dual lattice gives a lower bound for larger volumes.
In the second integral we also use the fact that the count is
integer-valued. For large \(t\) the variance estimates in
\cref{sec:latticecoefficient} give the upper bound.
The accompanying Mathematica notebook
\mbox{\nolinkurl{Hickerson_Mathematica.nb}} reproduces the interval
calculations in \cref{app:pressurebounds}, the entries of
\cref{tab:pyramid-coefficients,tab:pyramid-sums} and the upper bounds
in \cref{lem:pyramidupper}.

\begin{lemma}[Lower bounds for the lattice coefficients]\label[lemma]{lem:pyramidpositive}
The coefficients in \eqref{eq:signedprofileconstant} satisfy
\[
 B_1>0.02464,\qquad B_{1/\zeta(3)}>0.02825 .
\]
\end{lemma}

\begin{proof}
By Siegel's mean value formula \cite{Siegel1945},
\(\E K_V=V/z\) and \(\E N_\eta(t)=t\). Since
\[
 p_0(V)=1-V/z+\E(K_V-1)_+,
\]
we first estimate the expected number of primitive points in excess
of the first.

\paragraph{Consecutive directions in a plane.}
For each plane \(\Pi\) spanned by two vectors in \(\mathcal S_V\), put
\(k_\Pi=\#(\mathcal S_V\cap\Pi)\). Let \(T\) count unordered linearly
independent triples in \(\mathcal S_V\). Then
\[
 0\le \sum_\Pi(k_\Pi-1)-(K_V-1)_+\le T .
\]
If \(K_V\ge1\), fix a vector in \(\mathcal S_V\). Distinct vectors in
\(\mathcal S_V\) are noncollinear since they are primitive and have
positive first coordinate. Each of the other \(K_V-1\) vectors
therefore spans a unique plane with the fixed vector. The planes
through it contribute exactly \(K_V-1\) to the sum. Each remaining
plane contributes at most its number of unordered pairs, each of
which forms a distinct linearly independent triple with the fixed
vector. For \(K_V=0\) both sides vanish.

Order the rays through \(\mathcal S_V\cap\Pi\) by angle in the
half-plane \(s>0\). The rays through distinct \(u,v\in\mathcal S_V\cap\Pi\)
are consecutive if and only if \(u,v\) form a basis of
\(\Lambda\cap\Pi\) and their first coordinates sum to at least \(h\).
Indeed, under these two conditions every lattice point strictly
between the rays is a positive integer combination of \(u,v\)
and has first coordinate at least \(h\).

Conversely, suppose the rays are consecutive. If \(u,v\) generate
a proper sublattice of \(\Lambda\cap\Pi\), their fundamental
parallelogram contains a nonzero lattice point \(x=bu+cv\) with
\(0\le b,c<1\). Primitivity of \(u,v\) gives \(b,c>0\).
Replacing \(x\) by \(u+v-x\) if \(b+c>1\), we obtain a point in the
triangle with vertices \(0,u,v\), strictly between the rays. This point
and the primitive lattice vector on its ray lie in \(C_V\), a
contradiction. If the first coordinates sum to less than \(h\),
then \(u+v\in C_V\) and the ray through \(u+v\) lies strictly between the two rays.

A pair spanning \(\Pi\) extends to a basis of \(\Lambda\) if and only
if it is a basis of \(\Lambda\cap\Pi\). In any such extension the third
vector lies outside \(\Pi\). Conversely, a basis of \(\Lambda\cap\Pi\)
extends by lifting a generator of the free rank-one quotient
\(\Lambda/(\Lambda\cap\Pi)\). By Kleinbock
and Margulis \cite[Theorem~7.3, p.~475]{KleinbockMargulis1999}
with \(k=3\) and \(d=2\), the mean measure of ordered pairs that
extend to a lattice basis is
\[
 \frac{\dd v_1\,\dd v_2}{z\zeta(2)} .
\]
The section of \(C_V\) at height \(s\) has area \(s^2\), so the
normalized height \(\tau=s/h\) of a uniform point has density
\(3\tau^2\) on \((0,1)\). For two independent such heights,
\(\Prb(\tau_1+\tau_2<1)=\int_0^1 3\tau^2(1-\tau)^3\dd\tau=1/20\).
Thus the height condition holds with probability \(19/20\).
Each plane contributes \(k_\Pi-1\) unordered consecutive pairs.
The mean value formula counts each twice. Hence
\[
 \E\sum_\Pi(k_\Pi-1)=C_0 V^2,\qquad C_0=\frac{19}{40z\zeta(2)}.
\]
Combining this identity with the bounds on \((K_V-1)_+\) gives
\begin{equation}
 1-\frac Vz+C_0 V^2-\E T\ \le\ p_0(V)\ \le\ 1-\frac Vz+C_0 V^2 .
 \label{eq:pyramidplanarlower}
\end{equation}

\paragraph{Counting linearly independent triples.}
To bound \(T\) from above, count all unordered linearly independent
triples in \(\Lambda\cap C_V\), including those with nonprimitive
vectors. Group them by their absolute determinant \(d\), a positive
integer since \(\Lambda\) is unimodular. Let \(I_\rho(V)\), for
\(\rho>0\), denote the density of the image of Lebesgue measure on
\(C_V^3\) under \(M\mapsto|\det M|\). This measure has mass \(V^3\).
We verify continuity of the density and the restriction \(d<3V\)
below.
Unfolding the sum over nonsingular integer matrices gives
\begin{equation}
 \E T\le\frac1{6z\zeta(2)}
       \sum_{1\le d<3V}\frac{a(d)}{d^2}\,I_d(V),\qquad
 a(d)=\sum_{ij\mid d} i^2j .
 \label{eq:pyramidtriples}
\end{equation}
To check the normalization, mark an ordered pair \(v_1,v_2\) that
extends to a basis, using counting measure on such pairs in each
lattice and \(m_3\) on the lattices. Unfolding identifies this
measure with the invariant measure on
\(\SL_3(\R)/\Gamma_{12}\), where \(\Gamma_{12}\) is the subgroup of
\(\SL_3(\Z)\) fixing the first two coordinate vectors.
Its projection to the pair is the measure
\(\dd v_1\dd v_2/(z\zeta(2))\) used above. The fiber over the pair
is the plane \(\det(v_1,v_2,v_3)=1\) modulo translations by
\(\Z v_1+\Z v_2\). The real stabilizer of the pair acts by all
translations of the plane, so the conditional measure is Haar
probability on this torus. A fundamental parallelogram has area
\(|v_1\times v_2|\). Unfolding the third column therefore gives
\[
 \frac{\dd S}{|v_1\times v_2|}
 =\delta(\det(v_1,v_2,v_3)-1)\dd v_3,
\]
where \(\dd S\) is Euclidean area on the plane. Multiplying by the
pair density gives the mean measure of positively oriented basis
matrices \(g\),
\[
 \frac{\delta(\det g-1)\dd g}{z\zeta(2)},
\]
where \(\dd g\) is Lebesgue measure on the space of real \(3\times3\)
matrices.

For each determinant sign, the lattice generated by the rows
identifies the left \(\SL_3(\Z)\)-orbits of integer matrices of
absolute determinant \(d\) with the sublattices of \(\Z^3\) of
index \(d\). In upper triangular row Hermite normal form with diagonal
\((k,j,i)\), where \(kji=d\), the three entries above the diagonal
have \(j,i,i\) choices, respectively. Summing gives \(a(d)\)
sublattices.
Fix an orbit representative \(H\). The corresponding ordered triples
in \(\Lambda\) are the columns of \(gH\) as \(g\) ranges over the
positively oriented basis matrices of \(\Lambda\). Each triple occurs
once because \(H\) is invertible. The substitution \(M=gH\) in the
ambient matrix space gives
\[
 \dd g=d^{-3}\dd M,\qquad
 \delta(\det g-1)=d\,\delta(\det M-\det H).
\]
This yields the factor \(d^{-2}\) in \eqref{eq:pyramidtriples}.
The two signs together give \(I_d(V)\), and each unordered triple has
six orderings.

\paragraph{Bounding the determinant density.}
A uniform point in \(C_V\) has the form \(h\tau(1,x,y)\), where
\(\tau\) is the normalized height and \((x,y)\) is independent of
\(\tau\) and uniform in the centered unit square. Take three independent
copies \(v_i=h\tau_i(1,x_i,y_i)\). Let \(R=\tau_1\tau_2\tau_3\) and
let \(A\) be twice the area of the triangle with vertices \((x_i,y_i)\).
Then \(R\) and \(A\) are independent and
\[
 |\det(v_1,v_2,v_3)|=3VRA .
\]
The signed doubled area is affine in each vertex separately, so its
absolute value attains its maximum on the closed square at a triple
of corners. Thus \(A\le1\). Since \(R<1\), only \(d<3V\) occurs in
\eqref{eq:pyramidtriples}. In particular \(T=0\) for \(0<V\le1/3\),
so \eqref{eq:pyramidplanarlower} gives \(p_0(V)=1-V/z+C_0V^2\)
on this interval.

For fixed \(\tau_1,\tau_2\), substitute \(w=\tau_1\tau_2\tau_3\)
in the integral over \(\tau_3\). The density of \(R\) is
\[
 f_R(w)=27w^2\int_w^1\frac{\dd\tau_1}{\tau_1}
                    \int_{w/\tau_1}^1\frac{\dd\tau_2}{\tau_2}
       =\frac{27}{2}w^2\log^2 w\qquad(0<w<1)
\]
and is zero elsewhere. For each \(\rho>0\) we can likewise evaluate
the integral of \(\delta(|\det M|-\rho)\) over \(C_V^3\) in the
coordinate \(\tau_3\). When \(A>0\), the substitution
\(\rho=3VA\tau_1\tau_2\tau_3\) has Jacobian \(3VA\tau_1\tau_2\).
The case \(A=0\) contributes nothing. Restoring the mass \(V^3\) gives
\[
 I_\rho(V)=\frac{V^2}3\,\E[A^{-1}f_R(\rho/(3VA))] .
\]
For \(\rho\ge\rho_0>0\) the integrand vanishes unless
\(A\ge\rho_0/(3V)\). Since \(f_R\) is bounded and continuous,
dominated convergence gives continuity in \(\rho\) on \((0,\infty)\).

We bound \(I_d(V)\) using moments of the doubled area \(A\).
For each integer \(m\ge0\), with \(H_j=\sum_{i=1}^j1/i\),
\[
 \E A^m=\frac{24H_{m+2}}{(m+1)(m+2)^2(m+3)^2}.
\]
To see this, translate the square to \((0,1)^2\) and relabel the
points so that \(x_0<x_1<x_2\). Set \(x_1=x_0+r\theta\) and
\(x_2=x_0+r\). The ordered abscissae have joint density \(6\), and
\(\dd x_0\dd x_1\dd x_2=r\dd x_0\dd r\dd\theta\).
Integrating over \(0<x_0<1-r\) gives the joint density \(6r(1-r)\)
of \((r,\theta)\) on \((0,1)^2\). Thus \(r\) and \(\theta\) are
independent and \(\theta\) is uniform. Put \(U=(1-\theta)y_0+\theta y_2\) and
\(Y=|y_1-U|\). Then \(A=rY\), with \(r\) and \(Y\) independent.
Integrating first in
\(y_1\) and using the symmetry of \(U\) about \(1/2\) gives
\(\E Y^m=2\E U^{m+1}/(m+1)\).
Expanding \(U^{m+1}\) and integrating in \(\theta\) gives
\[
 \E(U^{m+1}\mid y_0,y_2)=\frac{1}{m+2}
 \sum_{j=0}^{m+1}y_0^j y_2^{m+1-j}.
\]
Averaging over \(y_0,y_2\) yields
\[
 \E Y^m=\frac{2}{(m+1)(m+2)}
 \sum_{j=0}^{m+1}\frac1{(j+1)(m+2-j)}
 =\frac{4H_{m+2}}{(m+1)(m+2)(m+3)} .
\]
The last step uses partial fractions. Since \(\E r^m=6/((m+2)(m+3))\),
we obtain the stated moment from \(\E A^m=\E r^m\,\E Y^m\).

For \(V\le8/5\) only \(d=1,2,3,4\) can occur. Put \(w=d/(3VA)\)
for \(A>0\). Then
\[
 \frac{f_R(w)}{A}=\left(\frac{3V}{d}\right)^{m+1}A^m w^{m+1}f_R(w),
 \qquad \sup_{w>0} w^{m+1}f_R(w)=\frac{54}{e^2(m+3)^2}.
\]
Indeed, for \(0<w<1\), setting \(y=-\log w\) gives
\(w^{m+1}f_R(w)=(27/2)y^2e^{-(m+3)y}\), maximized at \(y=2/(m+3)\).
Taking \(m=m_d\) now bounds the \(d\)th term in \eqref{eq:pyramidtriples}
by \(b_dV^{m_d+3}\) whenever
\[
 b_d\ge \frac{a(d)}{6d^2 z\zeta(2)}
 \frac{18}{e^2(m_d+3)^2}\left(\frac{3}{d}\right)^{m_d+1}
 \frac{24H_{m_d+2}}{(m_d+1)(m_d+2)^2(m_d+3)^2}.
\]
\begin{center}
\begin{minipage}{\linewidth}
\captionof{table}{Upper bounds \(b_dV^{m_d+3}\) for the terms of
\eqref{eq:pyramidtriples}, including the prefactor, when \(V\le8/5\).
The displayed \(b_d\) are exact rational upper bounds.}
\label{tab:pyramid-coefficients}
\[
\begin{array}{c|r|r|l}
 d&m_d&a(d)&b_d\\ \hline
 1&3&1 &0.00704\\
 2&7&7 &0.0000965\\
 3&14&13&0.0000000751\\
 4&25&35&0.00000000000204
\end{array}
\]
\end{minipage}
\end{center}
Thus \(\E T\le Q(V):=\sum_{d=1}^4 b_dV^{m_d+3}\) for \(V\le8/5\),
since including terms with \(d\ge3V\) can only increase the bound.

\paragraph{A lower bound from the dual lattice.}
For a lower bound on \(p_0(V)\) that also applies at large volumes,
we look for a dual vector whose scalar product with every point
of \(C_V\) lies in \((0,1)\). Let \(Z\) count the primitive vectors
\(w\in\Lambda^*\) for which \((a,b,c)=hw\) satisfies
\[
 0<a<1,\qquad |b|+|c|<2\min(a,1-a).
\]
For such a vector put \(q=(|b|+|c|)/2\). If \(x=(s,\xi,\upsilon)\in C_V\),
then
\[
 0<\frac{s}{h}(a-q)\le\langle w,x\rangle\le\frac{s}{h}(a+q)<1 .
\]
Since \(\langle w,x\rangle\) is an integer for \(x\in\Lambda\), the
event \(Z\ge1\) implies \(\Lambda\cap C_V=\varnothing\).

The region in \((a,b,c)\) has volume
\(\int_0^1 8\min(a,1-a)^2\dd a=2/3\). The dual lattice also has
distribution \(m_3\), so Siegel's formula gives
\(\E Z=\nu=2/(3zh^3)=2/(9zV)\).
In Rogers' second moment formula for primitive vectors
\cite[Theorem~5, formula~(12), p.~252]{Rogers1955}, the linearly
independent pairs contribute \(\nu^2\) to \(\E Z^2\) and the diagonal
contributes \(\nu\). Here the two primitive vectors need not extend
to a lattice basis. Since \(a>0\), the region contains no pair
\(w,-w\). Thus \(\E[Z(Z-1)]=\nu^2\), and
\(\1_{\{Z\ge1\}}\ge Z-Z(Z-1)/2\) gives
\begin{equation}
 p_0(V)\ge\Prb(Z\ge1)\ge\nu-\nu^2/2 .
 \label{eq:pyramidduallower}
\end{equation}

\paragraph{A bound for integer-valued counts.}
Fix \(t=k+r\), where \(k=\lfloor t\rfloor\ge1\) and \(0\le r<1\),
and put \(N=N_\eta(t)\). With this integer count held fixed,
\(x\mapsto(x-N)_+\) is affine on \([k,k+1]\). Hence
\[
 \E(t-N)_+=(1-r)\E(k-N)_++r\E(k+1-N)_+ .
\]
Here \(\E(k-N)_+\ge k p_0(V)\) and
\(\E(k+1-N)_+=1-r+\E(N-k-1)_+\) since \(\E N=t\).

For the ordinary count, write \(N=\sum_{u\in\mathcal S_V}\ell_u\),
where \(u,2u,\ldots,\ell_u u\) are the multiples of \(u\) in \(C_V\).
Counting \(ju\) with \(j\ge k+2\) gives
\[
 \sum_{j\ge k+2}\#\{u\in\mathcal S_V:ju\in C_V\}
 =\sum_{u\in\mathcal S_V}(\ell_u-k-1)_+\le (N-k-1)_+ .
\]
Indeed, if the sum is nonzero, it omits at least the first \(k+1\)
points on one contributing ray. Siegel's formula on \(j^{-1}C_V\)
gives \(V/(zj^3)\)
for the expected number of \(j\)th multiples of primitive vectors.
Taking expectations, using \(V=t\) when \(\eta=1\) and dividing by
\(t\), we obtain
\begin{equation}
 f_\eta(t)\ge
 \frac{(1-r)(r+kp_0(V))}{t}
 +\1_{\{\eta=1\}}\frac{r}{z}\sum_{j\ge k+2}j^{-3}.
 \label{eq:pyramidround}
\end{equation}
At integer \(t\) the right side equals \(p_0(V)\).

\paragraph{Evaluation of the lower bound.}
We estimate the contributions from \((0,1]\), \([1,200]\) and
\((200,\infty)\) separately. For rational bounds on \(z\) and
\(\zeta(2)\), put
\[
 z_-=1.20205,\qquad z_+=1.20206,\qquad
 w_-=1.6449,\qquad w_+=1.6450 .
\]
For \(p>1\), the remainder of \(\sum_{j\ge1}j^{-p}\) after \(n\)
terms lies between
\((n+1)^{1-p}/(p-1)\) and \(n^{1-p}/(p-1)\). Taking \(n=100\) for
\(p=3\) and \(n=200\) for \(p=2\) gives \(z_-<z<z_+\) and
\(w_-<\zeta(2)<w_+\). The bounds in \cref{tab:pyramid-coefficients}
follow from \(z\zeta(2)>z_-w_-\) and
\(e>\sum_{i=0}^{11}1/i!>2.71828\).

Put \(C_-=19/(40w_+z_+)\le C_0\). For \(\alpha=1/\eta\) take
\([\alpha_-,\alpha_+]=[1,1]\) for the ordinary count and
\([z_-,z_+]\) for the primitive count. Define
\[
 \begin{aligned}
 p(t)&=1-\frac{\alpha_+}{z_-}t+C_-\alpha_-^2 t^2
                -Q(\alpha_+t),\\
 D&=\frac{2}{9z_+\alpha_+},\qquad
 g(t)=\frac Dt-\frac{D^2}{2t^2}.
 \end{aligned}
\]
For \(\alpha_+t\le8/5\), \eqref{eq:pyramidplanarlower} gives
\(p_0(\alpha t)\ge p(t)\). Here we use \(\alpha_+t\) in the negative
terms and \(\alpha_-t\) in the positive quadratic term.
For \(t\ge1\) we have \(D/t\le\nu\le1\). Since \(u-u^2/2\) is
increasing on \([0,1]\), \eqref{eq:pyramidduallower} gives
\(p_0(\alpha t)\ge g(t)\).

\Needspace{8\baselineskip}
For \(x\ge1\), put \(u=(x-1)/(x+1)\) and
\begin{equation}
 L_-(x)=2\sum_{i=0}^{15}\frac{u^{2i+1}}{2i+1},\qquad
 L_+(x)=L_-(x)+\frac{2u^{33}}{33(1-u^2)} .
 \label{eq:latticelog}
\end{equation}
Expanding \(\log((1+u)/(1-u))\) and bounding the remaining terms
by a geometric series gives \(L_-(x)\le\log x\le L_+(x)\).
Since \(\alpha_+\le z_+<8/5\), the sum of \(\log(3\alpha/2)\) and
the integral over \((0,1]\) in the expression for \(B_\eta\) is at least
\[
 A_0=L_-(3\alpha_-/2)+\int_0^1\frac{p(t)-1}{t}\dd t .
\]

For each integer \(k\ge1\), put
\[
 h_k=\frac1{(k+2)^3}+\frac1{(k+3)^3}+\frac1{2(k+4)^2}
 \le\sum_{j\ge k+2}j^{-3},
\]
where the inequality follows by integration from \(k+4\) to infinity.
On an interval \([a,b]\subseteq[k,k+1]\) use \(v=g\), and also
\(v=p\) if \(\alpha_+ b\le8/5\). For each such \(v\), the integrand
\(f_\eta(t)/t\) is bounded below by each of the Laurent polynomials
\begin{equation}
 \frac{v(t)}{t},\qquad
 \frac{(k+1-t)(t-k+kv(t))}{t^2}
    +\1_{\{\eta=1\}}\frac{h_k(t-k)}{z_+t}.
 \label{eq:latticeintegrands}
\end{equation}
The first bound follows from \(f_\eta(t)\ge p_0(\alpha t)\ge v(t)\).
For \(t<k+1\) the second follows from \eqref{eq:pyramidround}.
If \(b=k+1\), let \(t\) increase to \(b\) with \(k\) fixed and use
the continuity of \(f_\eta\) proved in \cref{sec:latticecoefficient}.

For a Laurent polynomial \(\sum_j c_j t^j\) in
\eqref{eq:latticeintegrands}, a lower bound for its integral on
\([a,b]\) is
\[
 \sum_{j\ne-1}c_j\frac{b^{j+1}-a^{j+1}}{j+1}
 +c_{-1}
 \begin{cases}
 L_-(b/a),&c_{-1}\ge0,\\
 L_+(b/a),&c_{-1}<0 .
 \end{cases}
\]
Divide \([1,2]\) into 20 equal intervals and split each
\([k,k+1]\), \(2\le k<200\), at \(k+3/4\). On each of the resulting
416 intervals \([a,b]\), integrate the available polynomials separately
and let \(I_\eta(a,b)\) be the largest of the resulting lower bounds.
We round each contribution down separately before summing.
For \(S=10^{14}\) and integers \(1\le K\le200\), set
\[
 T_\eta(K)=\lfloor SA_0\rfloor+
 \sum_{[a,b]\subseteq[1,K]}\lfloor S I_\eta(a,b)\rfloor ,
\]
where the sum is over intervals of this partition. The remaining
integral at \(K=200\) is bounded below by
\[
 \int_{200}^\infty g(t)\,\frac{\dd t}{t}
 =\frac D{200}-\frac{D^2}{4\cdot200^2}.
\]
Write \(T_\eta^{\rm tail}\) for the floor of \(S\) times this quantity.

\begin{center}
\begin{minipage}{\linewidth}
\captionof{table}{Lower bounds for the cumulative contributions
through \(K\) and for the tail beyond \(200\).
Divide each entry by \(10^{14}\).}
\label{tab:pyramid-sums}
\[
\begin{array}{l|rr}
 &\eta=1 &\eta=1/z\\ \hline
 T_\eta(1)   & -30752213186446 & -24056865115579\\
 T_\eta(2)   & -11694759319516 &  -9469708849993\\
 T_\eta(5)   &  -3087897410174 &  -2120535868961\\
 T_\eta(10)  &   -264808162329 &    368840047692\\
 T_\eta(20)  &   1130486614322 &   1619516751394\\
 T_\eta(200) &   2371813124604 &   2748136777292\\
 T_\eta^{\rm tail}&92412554301 & 76881474150\\ \hline
 T_\eta(200)+T_\eta^{\rm tail}&2464225678905&2825018251442
\end{array}
\]
\end{minipage}
\end{center}
The last row of \cref{tab:pyramid-sums} gives the stated bounds.
\end{proof}

\begin{lemma}[Upper bounds for the lattice coefficients]
\label[lemma]{lem:pyramidupper}
The coefficients in \eqref{eq:signedprofileconstant} satisfy
\(B_1<0.958051\) and \(B_{1/\zeta(3)}<0.763063\).
\end{lemma}

\begin{proof}
Put \(a=1/z\) and \(C_{\rm var}=2\zeta(2)/z-1\). The upper bound
in \eqref{eq:pyramidplanarlower} holds for every \(V>0\).
We imposed \(V\le8/5\) only when bounding \(\E T\) by \(Q(V)\).

For the ordinary count, split \(J_1\) in \eqref{eq:pyramidfunctional}
at \(1\) and \(3/2\). On \(0<t\le1\) we have
\(f_1(t)-1=p_0(t)-1\le-at+C_0t^2\).
On \(1<t\le3/2\), the count \(N=N_1(t)\) satisfies
\(\min(N,t)\ge\1_{\{N\ge1\}}\). Thus
\[
 f_1(t)=1-\frac{\E\min(N,t)}t
 \le 1-\frac{1-p_0(t)}t\le 1-a+C_0t .
\]
For \(t>3/2\), the variance estimate in \cref{sec:latticecoefficient}
gives \(f_1(t)\le\sqrt{C_{\rm var}/t}/2\).
Integrating the three bounds against \(\dd t/t\) and adding
\(\log(3/2)\) as in \eqref{eq:signedprofileconstant}, we obtain
\[
 B_1\le (2-a)\log(3/2)-a+C_0+\sqrt{2C_{\rm var}/3}.
\]

For the primitive count, \(V=zt\). By \eqref{eq:pyramidplanarlower},
\(f_{1/z}(t)-1\le -t+C_0z^2t^2\) for \(0<t\le1\). For \(t>1\),
\cref{sec:latticecoefficient} gives \(f_{1/z}(t)\le1/(2\sqrt t)\).
Thus \eqref{eq:pyramidfunctional} and \eqref{eq:signedprofileconstant}
give
\[
 B_{1/z}\le\log(3z/2)+\left(-1+\frac{C_0z^2}2\right)+1
 =\log(3z/2)+\frac{19z}{80\zeta(2)} .
\]
For \(S=10^{14}\) and \(x\ge0\), put \(U(x)=(1+\lfloor S\sqrt x\rfloor)/S\).
The integer \(j=\lfloor S\sqrt x\rfloor\) is determined by
\(j^2\le S^2x<(j+1)^2\) and \(j\ge0\).
We use \(L_+\) from \eqref{eq:latticelog} and the rational bounds
for \(z,\zeta(2)\) from the proof of \cref{lem:pyramidpositive}.
We then round each rational bound upward to a multiple of \(1/S\),
obtaining
\[
 \begin{aligned}
 B_1&\le (2-1/z_+)L_+(3/2)-1/z_+
       +\frac{19}{40z_-w_-}
       +U\!\left(\frac23\left(\frac{2w_+}{z_-}-1\right)\right)\\
    &\le 95805012920865/S<0.958051,\\
 B_{1/z}&\le L_+(3z_+/2)+\frac{19z_+}{80w_-}
          \le 76306210660422/S<0.763063 .
 \end{aligned}
\]
\end{proof}

\begingroup
\let\scshape\bfseries
\section*{Declaration of AI use}
The author used ChatGPT (OpenAI), Gemini (Google), and Kimi K3.1 Pro
(Moonshot AI) in developing and reviewing mathematical arguments,
revising the exposition, and performing computational checks of
selected estimates.\par
\endgroup

\raggedbottom

\end{document}